\documentclass[10pt,a4paper,reqno]{amsart}
\usepackage[margin=29mm]{geometry}
\usepackage[T1]{fontenc}
\usepackage{lmodern}
\usepackage{amsmath,amssymb,amsthm,mathtools,mathrsfs}

\usepackage{mycom}
\usepackage{myarrows}

\usepackage{enumitem}
\numberwithin{equation}{section}
\newtheorem{theorem}{Theorem}[section]
\newtheorem{proposition}[theorem]{Proposition}
\newtheorem{lemma}[theorem]{Lemma}
\newtheorem{corollary}[theorem]{Corollary}

\newtheorem{maintheorem}{Theorem}

\newtheorem{lcnstheorem}{Theorem}

\theoremstyle{definition}
\newtheorem{definition}[theorem]{Definition}
\theoremstyle{remark}
\newtheorem{remark}[theorem]{Remark}

\usepackage[style=alphabetic,sorting=nyt, backend=biber, backref=true]{biblatex}
\usepackage{microtype}
\usepackage[dvipsnames]{xcolor}
\usepackage[unicode, colorlinks, linktocpage=true]{hyperref}
\hypersetup{
	linkcolor = blue,
	citecolor = Red,
	urlcolor = PineGreen,
	bookmarksnumbered = true
}

\title[Higher-rank Euler system arguments without big-image hypotheses]{Higher-rank Euler system arguments without big-image hypotheses}
\usepackage{orcidlink}
\author{Ruichen Xu \,\orcidlink{0009-0003-4555-2116}}
\address[Ruichen Xu]{Faculty of Mathematics, University of Vienna. Oskar-Morgenstern-Platz 1, 1090 Vienna, Austria.}
\email{ruichen.xu@univie.ac.at}
\date{\today}

\begin{document}
\begin{abstract}
Let $p$ be an odd prime and let $T$ be a $p$-adic Galois representation of a number field $F$ with absolutely irreducible residual representation. We give an Euler system argument at the height-one prime $(\varpi)$ of the cyclotomic Iwasawa algebra that needs no big image hypothesis and applies to Euler systems of arbitrary rank, and alongside we show that a nonzero Euler system forces the weak Leopoldt property. The method builds on the recent work of Yangyu Fan and Xin Wan for elliptic curves. As an application, we prove the cyclotomic Iwasawa main conjecture for $p$-ordinary modular forms under a residual hypothesis much weaker than big image.
\end{abstract}

\maketitle
\tableofcontents

\section{Introduction}

\subsection{Background}\label{sec:background}
Let $p$ be an odd prime and let $F$ be a number field. Let $L/\QQ_p$ be a finite extension with ring of integers $\calO$ and uniformizer $\varpi$, and let $T$ be a finite free $\calO$-module with a continuous $\calO$-linear action of $G_F=\Gal(\barF/F)$, unramified outside finitely many places. We call $T$ a \emph{$p$-adic Galois representation} of $F$, and we put
\[
 V=T\otimes_\calO L,\quad \barT=T/\varpi T,\quad T^\dagger=\Hom_\calO(T,\calO)(1),\quad V^\dagger=T^\dagger\otimes_\calO L,\quad W^\dagger=T^\dagger\otimes_\calO L/\calO .
\]
A central problem in number theory is to understand the Selmer groups attached to such representations. Since the work of Kolyvagin \cite{Kolyvagin}, Euler systems have been the main tool to bound Selmer groups from above. The general machinery, usually called the \emph{Euler system argument}, was developed by Kato \cite{Kato1999} and Rubin \cite{Ru}.

We recall Rubin's result over the cyclotomic $\ZZ_p$-extension. Let $F_\infty/F$ be the cyclotomic $\ZZ_p$-extension, let $F_n\subseteq F_\infty$ be its layer of degree $p^n$, and put $\Gamma=\Gal(F_\infty/F)\simeq\ZZ_p$ and $\Lambda=\calO\lrbracket{\Gamma}$. Following \cite[Chapter~II]{Ru}, an Euler system for $T$ is a family $c=(c_E)_E$ of classes $c_E\in\rmH^1(E,T)$, where $E$ runs through the finite extensions of $F$ inside a suitable abelian extension of $F$ containing $F_\infty$, which satisfy norm relations with Euler factors. Its classes along the cyclotomic tower form an element
\[
 c_{F,\infty}=(c_{F_n})_{n\geq0}\in\rmH^1_\infty(F,T):=\varprojlim_n\rmH^1(F_n,T),
\]
the limit being taken along corestriction, and the \emph{index ideal} of $c$ is
\[
 \ind_\Lambda(c)=\left\{\varphi(c_{F,\infty}):\varphi\in\Hom_\Lambda\left(\rmH^1_\infty(F,T),\Lambda\right)\right\}\subseteq\Lambda .
\]
On the Selmer side, let $\Sel_n(W^\dagger)\subseteq\rmH^1(F_n,W^\dagger)$ be the \emph{strict Selmer group}, whose classes vanish locally at the places above $p$ and are finite (in the sense of Bloch--Kato) at all other places, and let
\[
 X_\infty(W^\dagger)=\Hom_{\ZZ_p}\left(\varinjlim_n\Sel_n(W^\dagger),\QQ_p/\ZZ_p\right)
\]
be the Pontryagin dual of the strict Selmer group over $F_\infty$, see Definition~\ref{def:strict-Selmer}. It is a finitely generated $\Lambda$-module.

Rubin's hypotheses \cite[Chapter~II, \S3]{Ru} involve the field $F_{p^\infty}=\bigcup_{m\geq1}F(1)\left(\mu_{p^m},(\calO_F^\times)^{1/p^m}\right)$, where $F(1)$ is the maximal $p$-extension of $F$ inside its Hilbert class field. Since $\Gamma\simeq\ZZ_p$, they read as follows:
\begin{itemize}
\item $\Hyp(F_\infty,V)$: $V$ is irreducible over $L[G_{F_\infty}]$, and there is $\tau\in G_{F_{p^\infty}}$ with $\dim_L\left(V/(\tau-1)V\right)=1$;
\item $\Hyp(F_\infty,T)$: $\barT$ is irreducible over $\FF[G_{F_\infty}]$, where $\FF=\calO/\varpi\calO$, and there is $\tau\in G_{F_{p^\infty}}$ such that $T/(\tau-1)T$ is free of rank one over $\calO$;
\item $\Hyp(F_\infty/F)$: if $G_{F_\infty}$ acts on $V$ trivially or through the cyclotomic character, then either $F$ is totally real and satisfies Leopoldt's conjecture, or $F$ is imaginary quadratic.
\end{itemize}
In particular, $\Hyp(F_\infty/F)$ holds whenever $G_{F_\infty}$ acts on $V$ neither trivially nor through the cyclotomic character.
For a height-one prime $\frP$ of $\Lambda$ and a finitely generated torsion $\Lambda$-module $X$, we write $m_\frP(X)$ for the length of $X\otimes_\Lambda\Lambda_\frP$ over $\Lambda_\frP$, and $\Char_\Lambda(X)$ for the characteristic ideal (Section~\ref{sec:notation}).

\begin{theorem}[{Rubin, \cite[Chapter~II, Theorems~3.2, 3.3 and~3.4]{Ru}}]\label{thm:Rubin_original}
Let $c$ be an Euler system for $T$ such that $c_{F,\infty}$ is not $\Lambda$-torsion. Assume $\Hyp(F_\infty,V)$ and $\Hyp(F_\infty/F)$. Then $X_\infty(W^\dagger)$ is a torsion $\Lambda$-module, and there is an integer $t\geq0$ with
\[
 p^t\ind_\Lambda(c)\subseteq\Char_\Lambda\left(X_\infty(W^\dagger)\right).
\]
If moreover $\Hyp(F_\infty,T)$ holds, then $\ind_\Lambda(c)\subseteq\Char_\Lambda\left(X_\infty(W^\dagger)\right)$.
\end{theorem}

Since $p$ is a unit in $\Lambda_\frP$ for every height-one prime $\frP\neq(\varpi)$, the first part of Theorem~\ref{thm:Rubin_original} already gives
\[
 m_\frP\left(X_\infty(W^\dagger)\right)\leq v_\frP\left(\ind_\Lambda(c)\right)\qquad\text{for every height-one prime }\frP\neq(\varpi)
\]
under $\Hyp(F_\infty,V)$ and $\Hyp(F_\infty/F)$. The hypothesis $\Hyp(F_\infty,T)$ is needed only at the prime $(\varpi)$, that is, for the $\mu$-invariant. It is a \emph{big image hypothesis} on the residual representation. For instance, when $T$ is two-dimensional, it is usually verified by assuming that the residual image contains a conjugate of $\SL_2(\FF_p)$.

The main goal of this article is to give a new Euler system argument at the height-one prime $(\varpi)$, which needs no big image hypothesis: we only assume that $\barT$ is absolutely irreducible. Combined with Rubin's argument at the other height-one primes, it gives the divisibility $\ind_\Lambda(c)\subseteq\Char_\Lambda(X_\infty(W^\dagger))$ under $\Hyp(F_\infty,V)$ and $\Hyp(F_\infty/F)$, see Theorem~\ref{main:glue} and Corollary~\ref{cor:strict-Selmer}. This improves Theorem~\ref{thm:Rubin_original}. Our argument also applies to \emph{Euler systems of higher rank}: this notion went back to Rubin \cite{Rubin1996} and Perrin-Riou \cite{PR}, and were developed further by B\"uy\"ukboduk \cite{Bu1,Bu2} and by Burns, Sakamoto and Sano \cite{BS,BSS}.

\subsection{Setup and notation}\label{sec:notation}
We fix the following notation for the whole article.

\subsubsection*{Coefficients}
Let $\FF=\calO/\varpi\calO$ be the residue field of $\calO$, normalize $v_\varpi$ by $v_\varpi(\varpi)=1$, and let $e=v_\varpi(p)$ be the absolute ramification index of $L$.

\subsubsection*{Fields and places}
We write $G_F=\Gal(\barF/F)$. For a finite set $U$ of places of $F$, we write $G_{F,U}$ for the Galois group of the maximal extension of $F$ unramified outside $U$, and $U_{\mathrm{fin}}$ for the set of finite places in $U$. On a finite extension of $F$, the same letter $U$ also denotes the set of places above $U$. We write $S_p(F)$ and $S_\infty(F)$ for the sets of places of $F$ above $p$ and $\infty$. We fix embeddings into local algebraic closures when we define decomposition groups.

\subsubsection*{The Galois representation}
Let $T$ be as in Section~\ref{sec:background}, of rank $d\geq1$ over $\calO$, with action $\rho\colon G_F\rightarrow\GL_\calO(T)$, and write $\barrho$ for the action on $\barT$. Let $S_0\supseteq S_p(F)\cup S_\infty(F)$ be a finite set of places of $F$ outside of which $T$ is unramified. For each real place $v$ of $F$,  let $c_v$ be a complex conjugation at $v$, and let $r_2(F)$ be the number of complex places. We put
\[
 r := r_F(T) := \sum_{v\ \mathrm{real}}\dim_LV^{c_v=-1}+r_2(F)\,d=[F:\QQ]\,d-\sum_{v\mid\infty}\dim_L\rmH^0(F_v,V).
\]
Since $2\in\calO^\times$, the idempotents $(1\pm c_v)/2$ decompose $T$ into direct summands, so we also have $r=[F:\QQ]\,d-\sum_{v\mid\infty}\dim_\FF\rmH^0(F_v,\barT)$. For example, $r=\dim_LV^{c=-1}$ if $F=\QQ$, and $r=d$ if $F$ is imaginary quadratic.

We fix once and for all a finite set $S\supseteq S_0$ of places of $F$ with $\Cl(\calO_{F,S})=0$, where $\calO_{F,S}$ is the ring of $S$-integers of $F$. Such a set exists for every $F$: add to $S_0$ the prime divisors of ideals representing generators of the class group. Lemma~\ref{lem:support-F} shows that this enlargement does not change the cohomology localized at $(\varpi)$.

\subsubsection*{The cyclotomic tower}
Let $F_\infty=F\QQ_\infty$, where $\QQ_\infty/\QQ$ is the cyclotomic $\ZZ_p$-extension, let $F_m\subseteq F_\infty$ be the layer of degree $p^m$ over $F$, and put $\Gamma=\Gal(F_\infty/F)$, $\Gamma_m=\Gal(F_m/F)$ and $\Lambda=\calO\lrbracket{\Gamma}$. Fix a topological generator $\gamma$ of $\Gamma$ and put $t=\gamma-1$, so that $\Lambda\simeq\calO\lrbracket{t}$. Let $\Psi\colon G_{F,S_0}\rightarrow\Gamma\subseteq\Lambda^\times$ be the tautological character. Restriction identifies $\Gamma$ with an open subgroup of $\Gal(\QQ_\infty/\QQ)\simeq1+p\ZZ_p$. For a finite prime $\frq\nmid p$ of $F$, the image $[\frq]\in\Gamma$ of an arithmetic Frobenius at $\frq$ corresponds to the projection of the absolute norm $\Norm\frq$ to $1+p\ZZ_p$.

We put
\[
 D=\Lambda_{(\varpi)},\qquad k=D/\varpi D=\FF((t)),\qquad K=\Frac(D)=\Frac(\Lambda).
\]
Since $\Lambda$ is a regular local domain and $(\varpi)$ has height one, $D$ is a discrete valuation ring with uniformizer $\varpi$, and reduction modulo $\varpi$ inverts every nonzero element of $\FF\lrbracket{t}$, which gives the residue field $k$. We also write $v_\varpi$ for the normalized valuation of $K$, and we equip $k$ with its $t$-adic topology.

\subsubsection*{Modules over $\Lambda$}
For a $\Lambda$-module $X$ and a height-one prime $\frP$ of $\Lambda$ we put
\[
 X_D=X\otimes_\Lambda D,\qquad X_K=X\otimes_\Lambda K,\qquad X_\frP=X\otimes_\Lambda\Lambda_\frP .
\]
For a finitely generated torsion $\Lambda$-module $X$ we put $m_\frP(X)=\length_{\Lambda_\frP}X_\frP$, which vanishes for all but finitely many $\frP$. Since $\Lambda$ is a unique factorization domain, every height-one prime is principal, $\frP=(f_\frP)$, and the \emph{characteristic ideal} of $X$ is $\Char_\Lambda(X)=\left(\prod_\frP f_\frP^{m_\frP(X)}\right)$. In particular
\begin{equation}\label{eq:char-at-varpi}
 \Char_\Lambda(X)D=\varpi^{\length_DX_D}D .
\end{equation}

\subsubsection*{Iwasawa cohomology}
Let $E/F$ be a finite abelian extension with $E\cap F_\infty=F$, and let $U$ be a finite set of places of $F$ containing $S_0$ and the places ramified in $E$. The \emph{Iwasawa cohomology groups} of $T$ over $E$ are
\[
 \rmH^i_\Iw(E,U,T)=\varprojlim_m\rmH^i(G_{EF_m,U},T),
\]
the limit being taken along corestriction. They are finitely generated modules over $\Lambda[\Gal(E/F)]$. We write $\RG_\Iw(E,U,T)$ for the corresponding perfect complex, constructed in Section~\ref{sec:coh}, and $\RG_\Iw(E,U,T)_D=\RG_\Iw(E,U,T)\Lten_\Lambda D$ for its localization, whose cohomology groups are the $\rmH^i_\Iw(E,U,T)_D$. The most important modules in this article are the finitely generated $D$-modules $\rmH^1_\Iw(F,S,T)_D$ and $\rmH^2_\Iw(F,S,T)_D$.

\subsubsection*{Exterior biduals}
For a commutative noetherian ring $B$, a finitely generated $B$-module $X$ and $j\geq1$, we use the \emph{exterior bidual} $\bid{B}{j}X :=\left(\bigwedge^j_BX^*\right)^*$ with $X^*=\Hom_B(X,B)$, as in higher-rank Euler system theory \cite{BS,BSS}, see Section~\ref{sec:alt-cycles}.

\subsection{Main results}
Let $S_0\subseteq S'\subseteq S$. We use Euler systems of rank $j\geq1$ relative to $S'$ in the sense of Definition~\ref{def:ES}, following \cite{BS,BSS}. Such an Euler system $c=(c_E)_E$ consists of classes
\[
 c_E\in\bid{\calO[\Gal(E/F)]}{j}\rmH^1(G_{E,S'(E)},T),
\]
where $E$ runs through the finite subextensions of a fixed abelian extension $\scK/F$ containing $F_\infty$ and the auxiliary fields $E(\frq)$ of Section~\ref{sec:auxiliary} for all finite primes $\frq\notin S$, and $S'(E)$ is $S'$ together with the primes ramified in $E$. The classes satisfy the norm relations \eqref{eq:classical-es-relation} with Euler factors. In rank one, and under a mild hypothesis, this is Rubin's notion (Remark~\ref{rem:ES-literature}). If $\rmH^0(F,\barT)=0$, the classes $c_{F_m}$ glue to a unique class
\[
 \bfc_F\in\bid{\Lambda}{j}\rmH^1_\Iw(F,S',T),
\]
which we call the \emph{cyclotomic class} of $c$ (Proposition~\ref{prop:ES-to-Iw}(1)). For $r\geq1$, a finite set $U$ with $S_0\subseteq U\subseteq S$ and a nonzero $\bfc\in\bid{\Lambda}{r}\rmH^1_\Iw(F,U,T)$, we put
\[
 Q_\bfc := \bid{\Lambda}{r}\rmH^1_\Iw(F,U,T)\big/\Lambda\bfc .
\]
The cyclotomic Iwasawa main conjecture for the class $\bfc$ predicts the equality $\Char_\Lambda(Q_\bfc)=\Char_\Lambda\left(\rmH^2_\Iw(F,U,T)\right)$, see Definition~\ref{def:IMC}.

Our first main theorem is the divisibility at the height-one prime $(\varpi)$.

\begin{maintheorem}[{Theorem~\ref{thm:ES-main}: Euler systems divisibility at $(\varpi)$}]\label{main:ES-main-varpi}
Assume that $\barT$ is absolutely irreducible and that $\rmH^0(F,\barT)=0$. Let $S_0\subseteq S'\subseteq S$, let $j\geq1$, and let $c$ be an Euler system of rank $j$ relative to $S'$ such that $c_{F_m}\neq0$ for some $m\geq0$. Let $\bfc_F$ be its cyclotomic class.
\begin{enumerate}[label=\textup{(\arabic*)}]
\item The $\Lambda$-module $\rmH^2_\Iw(F,S',T)$ is torsion, $\rmH^1_\Iw(F,S',T)$ is a free $\Lambda$-module of rank $r$, the $D$-module $\rmH^1_\Iw(F,S',T)_D$ is free of rank $r$, and $j\leq r$.
\item Suppose that $j=r$. Then $Q_{\bfc_F}$ is a finitely generated torsion $\Lambda$-module, and
\[
 \Char_\Lambda\left(Q_{\bfc_F}\right)D\subseteq\Char_\Lambda\left(\rmH^2_\Iw(F,S',T)\right)D .
\]
Equivalently, $\length_D\left(\bigwedge^r_D\rmH^1_\Iw(F,S',T)_D/D\bfc_F\right)\geq\length_D\rmH^2_\Iw(F,S',T)_D$.
\end{enumerate}
\end{maintheorem}

The only hypothesis on the image of the Galois representation in Theorem~\ref{main:ES-main-varpi} is the absolute irreducibility of $\barT$. At the other height-one primes we use Rubin's theorem, together with a contraction of higher-rank Euler systems to rank-one Euler systems. Let $F^{\mathrm{ray}}(\frq)$ denote the maximal $p$-extension of $F$ inside the ray class field of modulus $\frq$.

\begin{maintheorem}[{Theorem~\ref{thm:glue}: Euler systems divisibility over $\Lambda$}]\label{main:glue}
Let $S_0\subseteq S'\subseteq S$. Assume that $\barT$ is absolutely irreducible, that $\rmH^0(F,\barT)=0$ and that $r\geq1$. Let $c$ be an Euler system of rank $r$ relative to $S'$, for a field $\scK$ containing $F_\infty$ and $F^{\mathrm{ray}}(\frq)$ for every finite prime $\frq\notin S'$, such that $c_{F_m}\neq0$ for some $m\geq0$. Let $\bfc$ be its cyclotomic class. Suppose that
\begin{enumerate}[label=\textup{(\roman*)}]
\item $\Hyp(F_\infty,V)$ holds;
\item $\rmH^0(F_{\infty,w},V^\dagger)=0$ for every place $w$ of $F_\infty$ above $S'_{\mathrm{fin}}$.
\end{enumerate}
Then $\rmH^1_\Iw(F,S',T)$ is a free $\Lambda$-module of rank $r$, the $\Lambda$-modules $\rmH^2_\Iw(F,S',T)$ and $Q_\bfc$ are torsion, and
\[
 \Char_\Lambda\left(Q_\bfc\right)\subseteq\Char_\Lambda\left(\rmH^2_\Iw(F,S',T)\right).
\]
\end{maintheorem}

Hypothesis (i) is the hypothesis $\Hyp(F_\infty,V)$ of Theorem~\ref{thm:Rubin_original}. Hypothesis (ii) is the price for working with Iwasawa cohomology instead of strict Selmer groups: under (ii), $X_\infty(W^\dagger)$ and $\rmH^2_\Iw(F,S',T)$ have the same characteristic ideal (Proposition~\ref{prop:selmer-X}), and (ii), together with $\rmH^0(F,\barT)=0$, also implies Rubin's hypothesis $\Hyp(F_\infty/F)$. For the strict Selmer group, (ii) is not needed: if (ii) is replaced by $\Hyp(F_\infty/F)$, then
\[
 \Char_\Lambda\left(Q_\bfc\right)\subseteq\Char_\Lambda\left(X_\infty(W^\dagger)\right)
\]
(Corollary~\ref{cor:strict-Selmer}). For $r=1$, the module $\rmH^1_\Iw(F,S',T)$ is free of rank one, so $\Char_\Lambda(Q_\bfc)=\ind_\Lambda(c)$, and we obtain $\ind_\Lambda(c)\subseteq\Char_\Lambda\left(X_\infty(W^\dagger)\right)$ under the hypotheses of Theorem~\ref{thm:Rubin_original}, without $\Hyp(F_\infty,T)$.

In practice, Theorem~\ref{main:ES-main-varpi} is often sufficient, because divisibilities over $\Lambda[1/\varpi]$ are available by other methods. To illustrate this, we apply Theorem~\ref{main:ES-main-varpi} to Kato's Euler system and prove the cyclotomic Iwasawa main conjecture for $p$-ordinary modular forms. This improves the main theorem of \cite{Xu}, where an additional big image hypothesis was imposed.

\begin{maintheorem}[{Theorem~\ref{thm:kimc}: Kato's Iwasawa main conjecture}]\label{main:kimc}
Let $f\in S_k(\Gamma_0(N))$ be a normalized newform of even weight $k\geq2$. Suppose that $p\geq5$, that $p\nmid N$, that $f$ is $p$-ordinary, and that the restriction $\barV_f|_{G_{\QQ(\mu_p)}}$ of the residual representation is absolutely irreducible. Then the dual ordinary Selmer group $X_{\ordi}(f/\QQ_\infty)$ is a torsion $\Lambda$-module, and
\[
 \left(\calL_p(f/\QQ)\right)=\Char_\Lambda X_{\ordi}(f/\QQ_\infty)
\]
as ideals of $\Lambda$, where $\calL_p(f/\QQ)\in\Lambda$ is the $p$-adic $L$-function of $f$, normalized as in Section~\ref{sec:application}.
\end{maintheorem}

In Theorem~\ref{main:kimc} (and in Section~\ref{sec:application}) the letter $k$ denotes the weight of $f$, not the field $\FF((t))$. The hypothesis on $\barV_f|_{G_{\QQ(\mu_p)}}$ holds automatically unless $p\equiv3\pmod4$ and $k\equiv(p+1)/2\pmod{p-1}$, in particular for $k=2$. It is used, through \cite[Section~5.1.1]{Xu}, to construct auxiliary quadratic fields for the base change argument. The divisibility at $(\varpi)$ given by Kato's Euler system, i.e. Theorem~\ref{thm:imc-at-p}, only needs $\barV_f$ to be absolutely irreducible.

\subsection{The main tool: localized cyclic norm systems}\label{sec:intro-norm-systems}
The new Euler system argument is formulated for \emph{localized cyclic norm systems}. The word ``localized'' means that these systems are defined over the localization $D=\Lambda_{(\varpi)}$, and the word ``cyclic'' refers to the auxiliary extensions, which are cyclic of $p$-power degree.

\subsubsection*{Auxiliary extensions}
For a finite prime $\frq\notin S$, let $E(\frq)$ be the maximal $p$-extension of $F$ of conductor dividing $\frq$ in which every place of $S$ splits completely. Since $\Cl(\calO_{F,S})=0$, the extension $E(\frq)/F$ is cyclic of degree $p^{a(\frq)}$ for some $a(\frq)\geq0$, and it is totally ramified at $\frq$ (Section~\ref{sec:auxiliary}). A pair $(\frq,n)$ with $1\leq n\leq a(\frq)$ is called \emph{admissible}, and $E_{\frq,n}\subseteq E(\frq)$ denotes the subextension of degree $p^n$, with Galois group $G_{\frq,n}$. We put $S_\frq=S\cup\{\frq\}$ and $R_{\frq,n}=D[G_{\frq,n}]$.

\subsubsection*{Corestriction and norm systems}
For an admissible pair $(\frq,n)$ and $j\geq1$, we construct in Section~\ref{sec:cor-def} an integral corestriction map
\[
 \cor^{(j)}_{\frq,n}\colon\bid{R_{\frq,n}}{j}\rmH^1_\Iw(E_{\frq,n},S_\frq,T)_D\rightarrow\bigwedge^j_D\rmH^1_\Iw(F,S,T)_D .
\]
After extension of scalars to $K$, it is the $j$-th exterior power of corestriction from $E_{\frq,n}$ to $F$, followed by the change of support from $S_\frq$ to $S$, which is an isomorphism after localization at $(\varpi)$. A \emph{localized cyclic norm system of rank $j$} (Definition~\ref{def:norm}) consists of a \emph{base class} $z\in\bigwedge^j_D\rmH^1_\Iw(F,S,T)_D$ and, for every admissible pair $(\frq,n)$, a class $z_{\frq,n}$ in the source of $\cor^{(j)}_{\frq,n}$ with $\cor^{(j)}_{\frq,n}(z_{\frq,n})\in D^\times z$. In other words, $z$ is, up to units of $D$, a norm from every admissible auxiliary extension. The cyclotomic class of an Euler system relative to $S$ gives such a system, with the usual Euler factors as units (Proposition~\ref{prop:classical-to-cyclic}).

\subsubsection*{Main theorems on localized cyclic norm systems}
We call the assertion that $\rmH^2_\Iw(F,S,T)$ is $\Lambda$-torsion the \emph{weak Leopoldt property} for $T$ in the cyclotomic tower. For a finite-length $D$-module $X$, its zeroth fitting ideal is $\Fitt^0_D(X)=\varpi^{\length_DX}D$. For $n\geq1$ put
\[
 d_e(n)=\min_{0\leq s\leq n}\left\{e(n-s)+p^s-1\right\}.
\]
Then $n\leq d_e(n)\leq en$, and $d_e(n)=en$ if $e\leq p-1$ (see \eqref{eq:depth-bounds} and Theorem~\ref{thm:algebra}). The new Euler system argument consists of the following three theorems.

\begin{lcnstheorem}[Weak Leopoldt property]\label{thm:WL}
Assume that $\barT$ is absolutely irreducible. Suppose that there exists a nonzero localized cyclic norm system of some rank $j\geq1$. Then $\rmH^2_\Iw(F,S,T)$ is a torsion $\Lambda$-module, $\rank_\Lambda\rmH^1_\Iw(F,S,T)=r$, the $D$-module $\rmH^1_\Iw(F,S,T)_D$ is free of rank $r$, and $j\leq r$. In particular $r\geq1$.
\end{lcnstheorem}

\begin{lcnstheorem}\label{thm:corestr}
Assume that $r\geq1$ and that $\rmH^2_\Iw(F,S,T)$ is a torsion $\Lambda$-module. Then $\rmH^1_\Iw(F,S,T)_D$ is free of rank $r$ over $D$ and $\rmH^2_\Iw(F,S,T)_D$ has finite length $b$. For an admissible pair $(\frq,n)$ put
\[
 \calN^{(r)}_{\frq,n}=\im\left(\cor^{(r)}_{\frq,n}\right)\subseteq\bigwedge^r_D\rmH^1_\Iw(F,S,T)_D .
\]
\begin{enumerate}[label=\textup{(\roman*)}]
\item For every admissible pair $(\frq,n)$,
\[
 \varpi^{\min(b,en)}\bigwedge^r_D\rmH^1_\Iw(F,S,T)_D\subseteq\calN^{(r)}_{\frq,n}.
\]
\end{enumerate}
Assume moreover that $\barT$ is absolutely irreducible. Then the following also hold.
\begin{enumerate}[label=\textup{(\roman*)},start=2]
\item For every $m\geq1$ there are infinitely many primes $\frq\notin S$ with $a(\frq)\geq m$ such that
\[
 \calN^{(r)}_{\frq,n}\subseteq\varpi^{\min(b,d_e(n))}\bigwedge^r_D\rmH^1_\Iw(F,S,T)_D\qquad\text{for all }1\leq n\leq m.
\]
For each such prime and each $1\leq n\leq m$ with $d_e(n)\geq b$, one has $\calN^{(r)}_{\frq,n}=\varpi^b\bigwedge^r_D\rmH^1_\Iw(F,S,T)_D$.
\item One has the equality of lattices
\[
 \bigcap_{(\frq,n)\ \mathrm{admissible}}\calN^{(r)}_{\frq,n}=\Fitt^0_D\left(\rmH^2_\Iw(F,S,T)_D\right)\bigwedge^r_D\rmH^1_\Iw(F,S,T)_D=\varpi^b\bigwedge^r_D\rmH^1_\Iw(F,S,T)_D .
\]
\item Suppose that $e\leq p-1$. Then $\length_D\left(\bigwedge^r_D\rmH^1_\Iw(F,S,T)_D/\calN^{(r)}_{\frq,n}\right)\leq\min(b,en)$ for every admissible pair $(\frq,n)$. For every $m\geq1$ there are infinitely many primes $\frq\notin S$ with $a(\frq)\geq m$ for which equality holds for all $1\leq n\leq m$. In particular, for every $n\geq1$,
\[
 \max_{\frq\notin S,\ a(\frq)\geq n}\length_D\left(\bigwedge^r_D\rmH^1_\Iw(F,S,T)_D\Big/\calN^{(r)}_{\frq,n}\right)=\min(b,en).
\]
\end{enumerate}
\end{lcnstheorem}

\begin{lcnstheorem}[Euler system divisibility]\label{thm:main}
Assume that $\barT$ is absolutely irreducible and that $r\geq1$. Let $z$ be the base class of a nonzero localized cyclic norm system of rank $r$. Then the following hold.
\begin{enumerate}[label=\textup{(\arabic*)}]
\item $\rmH^2_\Iw(F,S,T)$ is a torsion $\Lambda$-module, and $\rmH^1_\Iw(F,S,T)_D$ is free of rank $r$ over $D$.
\item One has $z\in\Fitt^0_D\left(\rmH^2_\Iw(F,S,T)_D\right)\bigwedge^r_D\rmH^1_\Iw(F,S,T)_D$. Equivalently,
\begin{equation}\label{eq:mainlength}
 \length_D\left(\bigwedge^r_D\rmH^1_\Iw(F,S,T)_D\Big/Dz\right)\geq\length_D\rmH^2_\Iw(F,S,T)_D .
\end{equation}
\item Let $\Delta_\Iw(F,S,T)_D=\det^{-1}_D\RG_\Iw(F,S,T)_D$ be the inverse determinant line, and let $\vartheta\colon\Delta_\Iw(F,S,T)_D\otimes_DK\xrightarrow{\sim}\bigwedge^r_K\rmH^1_\Iw(F,S,T)_K$ be its trivialization by cohomology \eqref{eq:trivialization_map}. Then $\vartheta^{-1}(z)\in\Delta_\Iw(F,S,T)_D$.
\item Suppose that $z=\bfc_F\otimes1$ for some $\bfc_F\in\bid{\Lambda}{r}\rmH^1_\Iw(F,S,T)$. Then $Q_{\bfc_F}$ is a finitely generated torsion $\Lambda$-module, and
\begin{equation}\label{eq:mainchar}
 \Char_\Lambda\left(Q_{\bfc_F}\right)D\subseteq\Char_\Lambda\left(\rmH^2_\Iw(F,S,T)\right)D .
\end{equation}
\end{enumerate}
\end{lcnstheorem}

Theorem~\ref{main:ES-main-varpi} follows from Theorems~\ref{thm:WL} and~\ref{thm:main} applied to the localized cyclic norm system attached to an Euler system (Section~\ref{sec:mainproof-ES}). By Theorem~\ref{thm:main}(3) and Corollary~\ref{cor:det}, the localized cyclic norm systems recover the determinant lattice of $\RG_\Iw(F,S,T)_D$ exactly.

\subsection{Strategy of the proof}
Over the discrete valuation ring $D$, the complex $\RG_\Iw(F,S,T)_D$ has a two-term model $[D^{h+q+r}\xrightarrow{B_0}D^{h+q}]$ in Smith normal form, with $h$ nonzero diagonal entries $\varpi^{a_1},\ldots,\varpi^{a_h}$ and $q$ zero rows. The number $q$ is the $D$-rank of $\rmH^2_\Iw(F,S,T)_D$, and $\varpi^{a_1+\cdots+a_h}$ generates the fitting ideal of its torsion part. For an admissible pair $(\frq,n)$, the complex $\RG_\Iw(E_{\frq,n},S_\frq,T)_D$ has a two-term model $[R^{h+q+r}\xrightarrow{B}R^{h+q}]$ over $R=R_{\frq,n}=D[u]/((1+u)^{p^n}-1)$, where $u=\delta-1$ for a generator $\delta$ of $G_{\frq,n}$, whose augmentation is $B_0$. The corestriction $\cor^{(j)}_{\frq,n}$ is the augmentation of exterior biduals of kernels (Proposition~\ref{prop:cor-welldef}).

\emph{Weak Leopoldt.} A zero row of $B_0$ lifts to a row of $B$ which is divisible by $u$. The norm element $\sum_{\sigma\in G_{\frq,n}}\sigma$ annihilates $u$, and its augmentation is $p^n$. Hence the contraction of every class $\cor^{(j)}_{\frq,n}(x)$ by the linear coefficient of this row is divisible by $p^n$ (Lemma~\ref{lem:zero}). For an auxiliary prime whose linear coefficient is chosen generically and for $n$ large, this is incompatible with a nonzero base class. Hence $q=0$.

\emph{The two bounds.} When $q=0$, contracting by all rows of $B$ produces classes whose augmentations generate $(\varpi^b,p^n)$, which gives the lower bound in Theorem~\ref{thm:corestr}. For the upper bound, one contracts an arbitrary top-degree class down to a vector in the kernel of a $h\times(h+1)$ matrix over $R$, and controls its augmentation through the maximal minors of a lift of this matrix to $D[u]$ (Lemmas~\ref{lem:minors} and~\ref{lem:rankone}). This requires the linear coefficient $[u]B$ to lie in an explicit nonempty Zariski-open subset of a matrix space over $k$, and the same open subset works at all depths $n$ (Theorem~\ref{thm:algebra}).

\emph{Choosing the auxiliary primes.} The linear coefficient $[u]B$ is the matrix of a first-order Bockstein map, given by cup product with the character of $E_{\frq,1}$ (Lemma~\ref{lem:bockstein}). By local Tate duality at $\frq$, it is a nonzero multiple of an explicit matrix built from cochains evaluated at a Frobenius element (Lemma~\ref{lem:eval}). This uses the scalar cochains and commutators of \cite[\S4]{OAI} and \cite[\S4]{FW}. The cyclotomic variable $t$ separates the residual representation $M=\barT\otimes_\FF k(\barPsi^{-1})$ from its Tate dual, even when $\barT$ and $\barT^\vee(1)$ are isomorphic, and it provides a Frobenius element on which the cochains can be evaluated. Absolute irreducibility of $\barT$ enters in the Zariski density of cocycle values on a suitable normal subgroup (Lemma~\ref{lem:density}). A Chebotarev argument in a finite Kummer extension, which makes all $S$-units into $p^m$-th powers modulo $\frq$, then gives infinitely many primes $\frq$ with $a(\frq)\geq m$ whose Bockstein matrix is generic (Proposition~\ref{prop:generic}).

The construction of a nonzero Euler system, and its comparison with $p$-adic $L$-functions, are separate arithmetic inputs, which we use in Section~\ref{sec:application} for Kato's Euler system.

\subsection{Guide for the reader}
This article is rather technical, and we hope that the following guide helps.

\subsubsection*{Organization of the article}
Section~\ref{sec:algebra} is purely algebraic. We compute the images of augmentation maps on exterior biduals over cyclic group rings, including the obstruction for zero rows and the bound by maximal minors. In Section~\ref{sec:coh}, we define the auxiliary extensions, construct the localized Iwasawa cohomology complexes, and relate their minimal two-term models over $D$ and over $R_{\frq,n}$ to each other and to residual cohomology over $k$. Section~\ref{sec:bockstein} studies the first-order Bockstein maps and proves that suitable auxiliary primes exist, by the density and Chebotarev arguments. In Section~\ref{sec:classical-to-cyclic}, we construct the corestriction maps $\cor^{(j)}_{\frq,n}$, define localized cyclic norm systems, and show that Euler systems give rise to them. In Section~\ref{sec:mainproof}, we combine these ingredients to prove Theorems~\ref{thm:WL}, \ref{thm:corestr}, \ref{thm:main} and~\ref{main:ES-main-varpi}. In Section~\ref{sec:allprimes}, we treat the height-one primes other than $(\varpi)$ by Rubin's theorem and prove Theorem~\ref{main:glue}. In Section~\ref{sec:application}, we prove Theorem~\ref{main:kimc}.

\subsubsection*{On a first reading}
The core of the argument consists of the definitions in Sections~\ref{sec:cor-def} and~\ref{sec:norm-systems}, the statements of Theorem~\ref{thm:algebra} and Proposition~\ref{prop:generic}, and the proofs in Sections~\ref{sec:proof-WL}--\ref{sec:proof-main}, which are short once these inputs are granted. On a first reading, we suggest skipping the following parts and returning to them later:
\begin{itemize}
\item the general multilinear algebra of Section~\ref{sec:alt-cycles} and the proof of Lemma~\ref{lem:minors}, which is elementary but long;
\item the base change, minimal complexes and integral models of Sections~\ref{sec:base-change}--\ref{sec:integral-models}, apart from the statements of Propositions~\ref{prop:basechange} and~\ref{prop:minimal};
\item the cocycle computations in Sections~\ref{sec:UW} and~\ref{sec:scalar}, the density result of Section~\ref{sec:density} and the Chebotarev argument of Section~\ref{sec:chebotarev}, apart from the statements of Lemmas~\ref{lem:bockstein} and~\ref{lem:eval};
\item the comparison with classical Euler systems in Sections~\ref{sec:higher-rank-ES}--\ref{sec:ES-to-norm}, apart from the statement of Proposition~\ref{prop:classical-to-cyclic}.
\end{itemize}
Readers mainly interested in applications can read Theorems~\ref{main:ES-main-varpi} and~\ref{main:glue} and then go directly to Section~\ref{sec:application}.

\subsubsection*{The simplest case}
Many features of the argument are already visible for an Euler system of rank one over $F=\QQ$, where $F_\infty=\QQ_\infty$ is the cyclotomic $\ZZ_p$-extension of $\QQ$ and $\Gamma\simeq1+p\ZZ_p$. 

\begin{itemize}
    \item \emph{The finite set $S$}: Take $S$ to consist of $\infty$, $p$ and the primes where $T$ ramifies. Then $\Cl(\ZZ[1/S_{\mathrm{fin}}])=0$, so we may take $S_0=S$.
    \item \emph{The rank $r$}: The integer $r=r_\QQ(T)=\dim_LV^{c=-1}$ is the dimension of the $(-1)$-eigenspace of complex conjugation, and $r=1$ for instance when $T$ is the Galois lattice attached to a modular form, as in Section~\ref{sec:application}.
    \item \emph{Admissible pairs}: For a prime $\ell\notin S$, the ray class group of $\QQ$ of modulus $\ell$ is $(\ZZ/\ell\ZZ)^\times/\{\pm1\}$, so the $p$-part of $(\ZZ/\ell\ZZ)^\times/\left\langle -1,v:v\in S_{\mathrm{fin}}\right\rangle$ is cyclic of order $p^{a(\ell)}$, where $a(\ell)$ is the largest integer $a\geq0$ such that $p^a\mid\ell-1$ and every prime $v\in S_{\mathrm{fin}}$ is a $p^a$-th power modulo $\ell$. For $1\leq n\leq a(\ell)$, the field $E_{\ell,n}$ is the unique subfield of $\QQ(\mu_\ell)$ of degree $p^n$ over $\QQ$. Thus $(\ell,n)$ is \emph{admissible} exactly when $p^n\mid\ell-1$ and every prime of $S_{\mathrm{fin}}$ splits completely in $E_{\ell,n}$.
\end{itemize}

In rank one the exterior biduals are the modules themselves (Proposition~\ref{prop:cor-welldef}(4)). A localized cyclic norm system of rank one therefore consists of a class $z\in\rmH^1_\Iw(\QQ,S,T)_D$ and classes $z_{\ell,n}\in\rmH^1_\Iw(E_{\ell,n},S\cup\{\ell\},T)_D$ with $\cor_{\ell,n}(z_{\ell,n})=a_{\ell,n}z$ for some $a_{\ell,n}\in D^\times$. Here $\cor_{\ell,n}$ is the corestriction from $E_{\ell,n}$ to $\QQ$ along the cyclotomic tower, followed by the inverse of the inflation from $S$ to $S\cup\{\ell\}$, which is an isomorphism after localization at $(\varpi)$ (Lemma~\ref{lem:support-F}). For Kato's Euler system the units $a_{\ell,n}$ are the Euler factors $P_\ell([\ell]^{-1})$, which lie in $D^\times$ by Lemma~\ref{lem:unit}.

In this case, Theorem~\ref{thm:main} says that, if $\barT$ is absolutely irreducible and $r=1$, then $\rmH^2_\Iw(\QQ,S,T)$ is $\Lambda$-torsion, $\rmH^1_\Iw(\QQ,S,T)_D\simeq D$, and
\[
 \length_D\left(\rmH^1_\Iw(\QQ,S,T)_D/Dz\right)\geq b=\length_D\rmH^2_\Iw(\QQ,S,T)_D .
\]
The proof is transparent. 

The complex $\RG_\Iw(\QQ,S,T)_D$ has a model $[D^{h+1}\xrightarrow{B_0}D^h]$ with
$B_0=[\diag(\varpi^{a_1},\ldots,\varpi^{a_h})\mid0]$, so that $b=a_1+\cdots+a_h$ and $\rmH^1_\Iw(\QQ,S,T)_D=D\tte_{h+1}$, where $\tte_1,\ldots,\tte_{h+1}$ is the standard basis of $D^{h+1}$. For an admissible pair $(\ell,n)$ the complex $\RG_\Iw(E_{\ell,n},S\cup\{\ell\},T)_D$ has a model $[R^{h+1}\xrightarrow{B}R^h]$ with augmentation $B_0$. A class $z_{\ell,n}$ is a vector $x\in R^{h+1}$ with $Bx=0$, and its corestriction is the augmentation of $x$. If the linear coefficient $[u]B$ is generic, the maximal minors of a lift of $B$ to $D[u]$ show that the augmentation of $x$ lies in $\varpi^{\min(b,d_e(n))}D\tte_{h+1}$ (Lemma~\ref{lem:rankone}). Proposition~\ref{prop:generic} provides infinitely many such primes $\ell$ with $a(\ell)\geq n$, and taking $n\geq b$ gives $z\in\varpi^bD\tte_{h+1}$.

\subsection{A historical note} \label{sec:history}
We have recalled the background on Euler systems and Euler system arguments in Section~\ref{sec:background}. Here we introduce the developments since October 2026.

On 6 October 2026, OpenAI released $722$ mathematical manuscripts written by its models, organized into $372$ problem families, in a public repository.\footnote{See \url{https://github.com/openai/math}.} Among them is a claimed proof of the exact Birch--Swinnerton-Dyer formula for every elliptic curve $E/\QQ$ whose $q^\infty$-Selmer group has corank $0$ or $1$ for some prime $q$ \cite{OAI}.\footnote{This release should not be confused with the release of 19 December 2026 in the same repository, which claims a proof of the Birch--Swinnerton-Dyer conjecture on the rank of every elliptic curve $E/\QQ$, of arbitrary rank, by a method called ``arithmetic tensor geometry''.} The claim surprised the author and the community of Iwasawa theorists. The first question of the author, shared by several experts, was how the proof removed the big image hypothesis, that is, the hypothesis $\Hyp(F_\infty,T)$ in the Euler system argument of Theorem~\ref{thm:Rubin_original}.

After several weeks of study of this proof, Xin Wan observed \footnote{See his post on the forum \texttt{MathHelm}: \url{https://mathhelm.org/t/2/the-full-bsd-formula-from-low-selmer-corank}.} that it does not use a family related to the reduction type at $p$. Instead, it uses auxiliary tame primes in the level, patched together by means of ultrafilters, in the spirit of earlier uses of ultrafilters in Taylor--Wiles patching and for Euler and Kolyvagin systems.

A month later, Yangyu Fan and Xin Wan wrote the article \cite{FW} posted on \texttt{Hexagon} \footnote{Later, the author posted a generalization of their work as \cite{xu-Hex} on \texttt{Hexagon} under the assistance of OpenAI's \texttt{ChatGPT 6.2 Sol} model.}. It gives a proof of the Iwasawa main conjecture for $p$-ordinary elliptic curves $E/\QQ$ with irreducible $E[p]$, without the big image hypothesis $\Hyp(F_\infty,T)$. One of its main ideas is to develop the observation above, hidden in the October release of OpenAI, in order to remove the big image hypothesis.

Encouraged generously by Xin Wan, and motivated by the work in preparation of the author with Olivier Fouquet and Arthur G\'erard on universal Iwasawa theory for weight one modular forms, the author gives in this article an axiomatic generalization of the core technique of \cite{FW}, from elliptic curves to general $p$-adic Galois representations over number fields and to Euler systems of higher rank.

The story does not stop here. In future work we plan to study Euler system arguments without big image hypotheses over more general coefficient rings, and to give further applications.

\subsection*{Acknowledgements}
The author would like to thank Professor Xin Wan for his generous support and guidance on this project. This work was carried out during the author's postdoctoral appointment at the University of Vienna under the supervision of Professor Harald Grobner and the co-supervision of Professor Adel Betina, to whom the author expresses sincere gratitude for their support and guidance. This work, together with the author's postdoctoral position, is supported by the \emph{FWF Principal Investigator Project (PAT-2584625): Eigenvarieties and $p$-adic $L$-functions}.

\subsection*{Disclosure of AI use} The relation between this work and OpenAI's release is discussed in Section~\ref{sec:history}. During the preparation of this preprint, Anthropic's Claude Code was used to edit and polish the language. In a preliminary draft, the author overlooked a subtlety in the choice of the finite set $S$ of primes of $F$. Claude Code guided the author through the compatibility checks needed when enlarging or shrinking $S$. ChatGPT and Claude Code were also used alternately as referees to help check the mathematical correctness of the manuscript.

\section{Linear algebras over cyclic group rings}\label{sec:algebra}

In this section, let $D$ be any characteristic-zero discrete valuation ring of residue characteristic $p$, uniformizer $\varpi$, residue field $k$, fraction field $K$, and ramification index $e=v_\varpi(p)$. We first collect the multilinear algebra over group rings of finite abelian groups that is used throughout the article. We then specialize to cyclic $p$-groups over $D$, define the augmentation maps on exterior biduals, and bound their images.

\subsection{Multilinear algebra over group rings}\label{sec:alt-cycles}
In this subsection, $A$ denotes a commutative noetherian ring. This notation is local to the subsection; from Section~\ref{sec:minors} on, $A$ denotes a matrix.

We begin with the self-duality of group rings. Let $\Lambda_0$ be a commutative ring, $G_0$ a finite abelian group and $A_0=\Lambda_0[G_0]$. For $x\in A_0$ let $[1](x)$ be the coefficient of the identity element of $G_0$ in $x$.
\begin{lemma}\label{lem:group-ring-duality}
\begin{enumerate}[label=\textup{(\arabic*)}]
\item The map $a\mapsto\left(b\mapsto[1](ab)\right)$ is an isomorphism of $A_0$-modules $A_0\xrightarrow{\sim}\Hom_{\Lambda_0}(A_0,\Lambda_0)$, where $A_0$ acts on the target by $(c\phi)(b)=\phi(cb)$.
\item For every $A_0$-module $X$, there is an isomorphism of $A_0$-modules
\begin{equation}\label{eq:N^prime-isom}
\Hom_{A_0}(X,A_0)\xrightarrow{\sim}\Hom_{\Lambda_0}(X,\Lambda_0),\qquad f\mapsto[1]\circ f,
\end{equation}
where $(c\phi)(x)=\phi(cx)$ on the target.
\end{enumerate}
\end{lemma}
\begin{proof}
(1) The map is $A_0$-linear. In the $\Lambda_0$-basis $G_0$ of $A_0$ one has $[1](gh)=1$ if $h=g^{-1}$ and $0$ otherwise. So the matrix of the pairing $(a,b)\mapsto[1](ab)$ is a permutation matrix, and the pairing is perfect.

(2) By (1) and the Hom-tensor adjunction,
\[
\Hom_{A_0}(X,A_0)\simeq\Hom_{A_0}\left(X,\Hom_{\Lambda_0}(A_0,\Lambda_0)\right)\simeq\Hom_{\Lambda_0}(X,\Lambda_0),
\]
and the composite is $f\mapsto[1]\circ f$.
\end{proof}

For a finitely generated $A$-module $N$, define $N^*=\Hom_A(N,A)$ and the \emph{$j$-th exterior bidual}
\[
 \bid{A}{j}N :=\left(\bigwedge_A^j N^*\right)^*,\qquad j\geq 1.
\]
The star is taken over the indicated ring in both occurrences. For $j=0$ we set both the exterior power and the exterior bidual equal to $A$. A homomorphism $f\colon N\rightarrow N'$ of finitely generated $A$-modules induces
\[
 \bid{A}{j}f:=\left(\textstyle\bigwedge_A^jf^*\right)^*\colon\bid{A}{j}N\rightarrow\bid{A}{j}N'.
\]
The \emph{evaluation map} $\ev_N\colon\bigwedge_A^jN\rightarrow\bid{A}{j}N$ sends a pure wedge of elements of $N$ to the functional that evaluates a wedge of $j$ linear forms on it by a determinant:
\[
\ev_N(x_1\wedge\cdots\wedge x_j)\left(f_1\wedge\cdots\wedge f_j\right)=\det\left(f_i(x_l)\right)_{1\le i,l\le j}\qquad(x_l\in N,\ f_i\in N^*).
\]
The right side is multilinear and alternating both in the $f_i$ and in the $x_l$, so $\ev_N$ is a well-defined $A$-linear map. It is natural in $N$: $\bid{A}{j}f\circ\ev_N=\ev_{N'}\circ\bigwedge_A^jf$. For a finite free $A$-module $P$ the determinant pairing
\[
 \lrangle{-,-}: \bigwedge_A^jP \times \bigwedge_A^jP^* \rightarrow A, \quad \langle v_1\wedge\cdots\wedge v_j,\ f_1\wedge\cdots\wedge f_j\rangle:=\det\left(f_i(v_l)\right)_{1\leq i,l\leq j},
\]
is perfect, since dual bases of $P$ and $P^*$ give dual bases of the two exterior powers. Hence $\ev_P$ is an isomorphism, and we use it to identify $\bigwedge_A^jP$ with $\bid{A}{j}P=(\bigwedge_A^jP^*)^*$.

For $\alpha\in P^*$, the \emph{contraction operator} is defined by
\[
 \iota_{\alpha}: \bigwedge_{A}^{j} P \rightarrow \bigwedge_{A}^{j-1} P , \quad  \iota_\alpha(v_1\wedge\cdots\wedge v_j):=\sum_{i=1}^j(-1)^{i-1}\alpha(v_i)v_1\wedge\cdots\wedge\widehat v_i\wedge\cdots\wedge v_j,
\]
where $\widehat v_i$ means that $v_i$ is omitted. For $j=1$ the target is $\bigwedge_A^0P=A$, and $\iota_\alpha(v)=\alpha(v)$. One checks directly that these operators anticommute, which means that $\iota_{\alpha}\iota_{\beta} + \iota_{\beta}\iota_{\alpha} = 0$, and $\iota_\alpha^2=0$. Moreover, expanding the determinant along the row of $\alpha$ gives the adjunction
\begin{equation}\label{eq:contraction-adjoint}
 \langle\iota_\alpha x,\xi\rangle=\langle x,\alpha\wedge\xi\rangle
 \text{ for } x\in\bigwedge_A^jP, \, \xi\in\bigwedge_A^{j-1}P^*.
\end{equation}

More generally, we define the contraction operator on finitely generated modules over $A$.

\begin{definition}\label{def:contraction}
Let $A$ be a noetherian ring, $M$ a finitely generated $A$-module and $j\geq1$. For $\lambda\in M^*=\Hom_A(M,A)$ and $\varphi\in\bid{A}{j}M=\left(\bigwedge_A^jM^*\right)^*$, we define the \emph{contraction operator} as 
\[
(\iota_\lambda\varphi)(\xi)=\varphi(\lambda\wedge\xi)
\]
for $\xi\in\bigwedge_A^{j-1}M^*$. This defines an $A$-linear map $\iota_\lambda\colon\bid{A}{j}M\rightarrow\bid{A}{j-1}M$. For $x_1,\ldots,x_j\in M$,
\begin{equation}\label{eq:contraction-formula}
 \iota_\lambda\,\ev(x_1\wedge\cdots\wedge x_j)=\sum_{i=1}^j(-1)^{i-1}\lambda(x_i)\,\ev(x_1\wedge\cdots\widehat{x_i}\cdots\wedge x_j).
\end{equation}
For $\lambda_1,\ldots,\lambda_s$ we write $\iota_{\lambda_1\wedge\cdots\wedge\lambda_s}=\iota_{\lambda_s}\circ\cdots\circ\iota_{\lambda_1}$.
\end{definition}
For $\xi=\mu_1\wedge\cdots\wedge\mu_{j-1}$, $\ev(x_1\wedge\cdots\wedge x_j)(\lambda\wedge\xi)$ is the determinant with first row $(\lambda(x_i))_i$ and the other rows $(\mu_a(x_i))_i$. Expanding along the first row gives \eqref{eq:contraction-formula}. When $M$ is free, this coincides with the contraction operator defined before \eqref{eq:contraction-adjoint}.

\begin{lemma}\label{lem:bidual-basic}
Let $A$ be noetherian, let $N$ be a finitely generated $A$-module and let $j\geq1$.
\begin{enumerate}[label=\rm {(\arabic*)}]
\item If $A\rightarrow A'$ is a flat ring homomorphism, there is a canonical isomorphism $(\bid{A}{j}N)\otimes_AA'\simeq\bid{A'}{j}(N\otimes_AA')$. It is compatible with the maps $\bid{A}{j}f$ and with evaluation maps.
\item If $A$ is a finite product of fields, then $\ev_N$ is an isomorphism.
\item If $A=\Lambda_0[G_0]$ for a domain $\Lambda_0$ and a finite group $G_0$, then $\bid{A}{j}N$ is a torsion-free $\Lambda_0$-module.
\end{enumerate}
\end{lemma}
\begin{proof}
We show (1). Every finitely generated module $X$ over the noetherian ring $A$ is finitely presented. For such $X$, the natural map $\Hom_A(X,A)\otimes_AA'\rightarrow\Hom_{A'}(X\otimes_AA',A')$ is an isomorphism: both sides are left exact in $X$, and for the left side this uses flatness of $A'$, so one reduces to $X$ finite free, which is clear. Exterior powers commute with every base change. Applying these facts to $X=N$, and then to the finitely generated module $X=\bigwedge_A^jN^*$, gives the isomorphism. The compatibilities hold by construction.

For (2), it suffices to treat one factor field $\kappa$ at a time. There $N$ is a finite-dimensional vector space, the determinant pairing between $\bigwedge^j_\kappa N$ and $\bigwedge^j_\kappa N^*$ is perfect, and $\ev_N$ is the induced isomorphism.

To prove (3), since the ring $A$ is free over $\Lambda_0$, it is $\Lambda_0$-torsion-free. So is every module of homomorphisms with values in $A$, in particular $\bid{A}{j}N=\Hom_A(\bigwedge_A^jN^*,A)$.
\end{proof}

Let $B\colon P\rightarrow Q$ be a homomorphism of finite free $A$-modules. Choose an $A$-basis of $Q$ and let $\beta_1,\ldots,\beta_M\in P^*$ be the rows of $B$. The module of \emph{alternating cycles} of $B$ is
\[
 \mathrm{Alt}^j(B)=\left\{x\in\textstyle\bigwedge_A^jP:\ \iota_{\beta_i}(x)=0\text{ for }1\leq i\leq M\right\}.
\]
The map $\alpha\mapsto\iota_\alpha$ is $A$-linear, and the rows generate the image of $B^*\colon Q^*\rightarrow P^*$. Hence $\mathrm{Alt}^j(B)$ does not depend on the choice of basis of $Q$. Put $J=\ker B$ and let
\[
 \varepsilon_B\colon\bid{A}{j}J\rightarrow\left(\bigwedge_A^jP^*\right)^*=\bigwedge_A^jP
\]
be the dual of the restriction map $\bigwedge_A^jP^*\rightarrow\bigwedge_A^jJ^*$. Two facts follow directly from the definitions. First, $\varepsilon_B\circ\ev_J$ is the map $\bigwedge_A^jJ\rightarrow\bigwedge_A^jP$ induced by the inclusion $J\subseteq P$. Second, $\varepsilon_B$ takes values in $\mathrm{Alt}^j(B)$. Indeed, each row vanishes on $J$, so for $f\in\bid{A}{j}J$ and $\xi\in\bigwedge_A^{j-1}P^*$, \eqref{eq:contraction-adjoint} gives
\[
 \langle\iota_{\beta_i}\varepsilon_B(f),\xi\rangle=f\left(\beta_i|_J\wedge\xi|_J\right)=0,
\]
and the pairing on $\bigwedge_A^{j-1}P$ is perfect.

The next lemma describes exterior biduals of kernels by contraction equations. It is used throughout the article.

\begin{lemma}\label{lem:alt-cycles}\label{lem:cycles}
Let $\Lambda_0$ be either a discrete valuation ring of characteristic zero or the Iwasawa algebra $\Lambda$, and put $K_0=\Frac(\Lambda_0)$. Let $G_0$ be a finite abelian group and $A=\Lambda_0[G_0]$. Let $B\colon P\rightarrow Q$ be a homomorphism of finite free $A$-modules with rows $\beta_1,\ldots,\beta_M\in P^*$, put $J=\ker B$, and let $j\geq1$.
\begin{enumerate}[label=\textup{(\arabic*)}]
\item The map $\varepsilon_B$ is injective, with image $\mathrm{Alt}^j(B)$. In other words, the inclusion $J\subseteq P$ induces an identification
\begin{equation}\label{eq:cycles}
 \bid{A}{j}J=\left\{z\in\textstyle\bigwedge_A^jP:\ \iota_{\beta_i}(z)=0\text{ for }i=1,\ldots,M\right\}.
\end{equation}
\item The ring $K_0[G_0]$ is a finite product of fields. Write a subscript $K_0$ for $-\otimes_{\Lambda_0}K_0$, so that $J_{K_0}=\ker B_{K_0}$. Then $\mathrm{Alt}^j(B)_{K_0}=\mathrm{Alt}^j(B_{K_0})$, and this is the image of the injective map $\bigwedge^j_{K_0[G_0]}J_{K_0}\rightarrow\bigwedge^j_{K_0[G_0]}P_{K_0}$ induced by inclusion.
\item If $\Lambda_0$ is a discrete valuation ring and $G_0=1$, then $J$ is a direct summand of $P$ and $\mathrm{Alt}^j(B)=\bigwedge^j_{\Lambda_0}J$.
\end{enumerate}
\end{lemma}
\begin{proof}
\emph{Proof of \textup{(2)}.} The ring $K_0[G_0]$ is a finite product of fields by Maschke's theorem, since $K_0$ has characteristic zero and $G_0$ is abelian. As $K_0$ is flat over $\Lambda_0$, we have $J_{K_0}=\ker B_{K_0}$. Moreover, $\mathrm{Alt}^j(B)$ is the kernel of the map $x\mapsto(\iota_{\beta_i}x)_i$ from $\bigwedge^j_AP$ to $\bigoplus_i\bigwedge_A^{j-1}P$, so $\mathrm{Alt}^j(B)_{K_0}=\mathrm{Alt}^j(B_{K_0})$. To compute the latter, we work over one factor field $L$ of $K_0[G_0]$ at a time. Let $V$ be the $L$-component of $P_{K_0}$, let $B_L$ be the $L$-component of $B_{K_0}$, and put $W=\ker B_L\subseteq V$. The rows of $B_L$ span the annihilator of $W$ in $V^*$. Choose a basis $\ttw_1,\ldots,\ttw_s,\tte_1,\ldots,\tte_t$ of $V$ such that the $\ttw_b$ form a basis of $W$. Then the rows of $B_L$ and the dual functionals $\tte_1^*,\ldots,\tte_t^*$ have the same span. Since $\alpha\mapsto\iota_\alpha$ is linear, $z\in\bigwedge_L^jV$ satisfies all contraction equations if and only if $\iota_{\tte_a^*}z=0$ for all $a$. The operator $\iota_{\tte_a^*}$ kills the basis wedges not containing $\tte_a$, and sends those containing $\tte_a$ to linearly independent wedges. Hence $z$ involves no $\tte_a$, that is, $z\in\bigwedge_L^jW$. The converse inclusion is clear.

\emph{Proof of \textup{(1)} when $\Lambda_0$ is a discrete valuation ring.} The module $\im B\subseteq Q$ is finitely generated and torsion-free over $\Lambda_0$, hence free. So the sequence $0\rightarrow J\rightarrow P\rightarrow\im B\rightarrow0$ splits over $\Lambda_0$; let $s\colon P\rightarrow J$ be a $\Lambda_0$-linear retraction. We claim that the restriction map $P^*\rightarrow J^*$ is surjective. Let $f\in J^*=\Hom_A(J,A)$. By Lemma~\ref{lem:group-ring-duality}(2), applied to $X=P$, there is $g\in P^*$ with $[1]\circ g=[1]\circ f\circ s$. Then $[1]\circ g|_J=[1]\circ f$, so $g|_J=f$ by Lemma~\ref{lem:group-ring-duality}(2), applied to $X=J$. Exterior powers preserve surjections, so
\[
 \pi\colon\textstyle\bigwedge_A^jP^*\rightarrow\bigwedge_A^jJ^*
\]
is surjective, and its dual $\varepsilon_B$ is injective. We have seen above that $\im\varepsilon_B\subseteq\mathrm{Alt}^j(B)$. Conversely, let $z\in\mathrm{Alt}^j(B)$. By \textup{(2)}, the image of $z$ in $\bigwedge^j_{K_0[G_0]}P_{K_0}$ lies in $\bigwedge^j_{K_0[G_0]}J_{K_0}$. Hence, for $\lambda\in\ker\pi$, the element $\lrangle{z,\lambda}\in A$ vanishes in $K_0[G_0]$. Since $A\subseteq K_0[G_0]$, we get $\lrangle{z,\lambda}=0$. Thus the functional $\lrangle{z,-}$ factors through $\pi$, giving $f\in\bid{A}{j}J$ with $\varepsilon_B(f)=z$.

\emph{Proof of \textup{(3)}.} As above, $\im B$ is free, so $P=J\oplus C$ with $J$ free over $\Lambda_0$. Then $\ev_J$ is an isomorphism. Since $\varepsilon_B\circ\ev_J$ is induced by the inclusion $J\subseteq P$, \textup{(1)} gives $\mathrm{Alt}^j(B)=\bigwedge^j_{\Lambda_0}J$.

\emph{Proof of \textup{(1)} when $\Lambda_0=\Lambda$.} Let $\frp$ be a height-one prime of $\Lambda$. Then $\Lambda_{\frp}$ is a discrete valuation ring of characteristic zero, since $\Lambda\simeq\calO\lrbracket{t}$ is a regular local domain containing $\ZZ_p$. Put $A_{\frp}=A\otimes_\Lambda\Lambda_{\frp}=\Lambda_{\frp}[G_0]$, a flat $A$-algebra. Lemma~\ref{lem:bidual-basic}(1) identifies $(\bid{A}{j}J)\otimes_\Lambda\Lambda_{\frp}$ with $\bid{A_{\frp}}{j}J_{\frp}$, where $J_{\frp}=\ker B_{\frp}$, and it identifies $\varepsilon_B\otimes\Lambda_{\frp}$ with $\varepsilon_{B_{\frp}}$. As above, $\mathrm{Alt}^j(B)_{\frp}=\mathrm{Alt}^j(B_{\frp})$. By the case already proved, $\varepsilon_{B_{\frp}}$ is injective with image $\mathrm{Alt}^j(B_{\frp})$.

\emph{Injectivity.} The kernel of $\varepsilon_B$ is a submodule of $\bid{A}{j}J$, which is $\Lambda$-torsion-free by Lemma~\ref{lem:bidual-basic}(3), and its localization at $\frp$ is $\ker\varepsilon_{B_{\frp}}=0$. A torsion-free module whose localization at a prime vanishes is zero.

\emph{Image.} We have already seen that the image lies in $\mathrm{Alt}^j(B)$. Conversely, let $x\in\mathrm{Alt}^j(B)$. For every height-one prime $\frp$ there is a unique $f_{\frp}\in\bid{A_{\frp}}{j}J_{\frp}$ with $\varepsilon_{B_{\frp}}(f_{\frp})=x$. After extension to $K_0=\Frac(\Lambda)$ the map $\varepsilon_{B_{K_0}}$ is still injective. Hence all the $f_{\frp}$ have the same image $f_{K_0}$ in
\[
 \bid{K_0[G_0]}{j}J_{K_0}=\Hom_{K_0[G_0]}\left(\textstyle\bigwedge^j_{K_0[G_0]}J_{K_0}^*,K_0[G_0]\right).
\]
Let $\omega\in\bigwedge_A^jJ^*$. For every $\frp$ we have $f_{K_0}(\omega)=f_{\frp}(\omega)\in\Lambda_{\frp}[G_0]$. So the coordinates of $f_{K_0}(\omega)$ with respect to the basis $G_0$ of $K_0[G_0]$ lie in $\bigcap_{\operatorname{ht}\frp=1}\Lambda_{\frp}$, which equals $\Lambda$ because $\Lambda$ is a noetherian normal domain. Thus the restriction $f$ of $f_{K_0}$ to $\bigwedge_A^jJ^*$ takes values in $A$, and $f\in\bid{A}{j}J$. The elements $\varepsilon_B(f)$ and $x$ of the free $\Lambda$-module $\bigwedge^j_AP$ have the same image in its localization at any height-one prime, hence $\varepsilon_B(f)=x$.
\end{proof}

In particular, for $j=1$, \eqref{eq:cycles} recovers the trivial observation
\begin{equation} \label{eq:easy-J_B}
\ker B = \{x \in P: \beta_i(x) = 0 \text{ for every $i=1,\ldots, M$} \}.
\end{equation}

\begin{lemma}\label{lem:alt-functorial}
Let $B\colon P\rightarrow Q$ be a homomorphism of finite free $A$-modules, $J=\ker B$ and $j\geq1$.
\begin{enumerate}[label=\textup{(\arabic*)}]
\item Let $f\colon A\rightarrow A'$ be a homomorphism of commutative rings, and put $P'=P\otimes_AA'$ and $B'=B\otimes_AA'$. The map $f_*\colon\bigwedge_A^jP\rightarrow\bigwedge_{A'}^jP'$, $x\mapsto x\otimes1$, has the following properties.
\begin{itemize}
\item It maps $\mathrm{Alt}^j(B)$ into $\mathrm{Alt}^j(B')$.
\item It satisfies $f_*(ax)=f(a)f_*(x)$ and $f_*(v_1\wedge\cdots\wedge v_j)=(v_1\otimes1)\wedge\cdots\wedge(v_j\otimes1)$.
\item In a basis of $P$ and the induced basis of $P'$, it applies $f$ to every coordinate.
\end{itemize}
If $f$ is flat, then $\mathrm{Alt}^j(B)\otimes_AA'=\mathrm{Alt}^j(B')$.
\item Let $\phi=(\phi^1,\phi^2)$ be a morphism of complexes from $[P\xrightarrow{B}Q]$ to $[P'\xrightarrow{B'}Q']$, with $P',Q'$ finite free, so that $B'\phi^1=\phi^2B$. Then $\bigwedge^j\phi^1$ maps $\mathrm{Alt}^j(B)$ into $\mathrm{Alt}^j(B')$. Moreover
\[
 \varepsilon_{B'}\circ\bid{A}{j}\left(\phi^1|_J\right)=\textstyle\bigwedge^j\phi^1\circ\varepsilon_B,
\]
where $\phi^1|_J\colon J\rightarrow\ker B'$ is the induced map.
\end{enumerate}
\end{lemma}
\begin{proof}
(1) For $\beta\in P^*$ one checks on pure wedges that $\iota_{\beta\otimes1}(x\otimes1)=\iota_\beta(x)\otimes1$. Since the rows of $B'$ are the $\beta_i\otimes1$, the first property follows. The other properties are clear. If $f$ is flat, the kernel of $x\mapsto(\iota_{\beta_i}x)_i$ commutes with base change along $f$.

(2) For $\alpha\in P'^*$ one checks on pure wedges that $\iota_\alpha\circ\bigwedge^j\phi^1=\bigwedge^{j-1}\phi^1\circ\iota_{\alpha\circ\phi^1}$. Let $\beta'_i=e_i^*\circ B'$ be a row of $B'$. Then $\beta'_i\circ\phi^1=(e_i^*\circ\phi^2)\circ B$ is an $A$-linear combination of the rows of $B$, so $\bigwedge^j\phi^1$ preserves alternating cycles. For the displayed identity, let $f\in\bid{A}{j}J$ and pair both sides with $\xi\in\bigwedge^jP'^*$. The left side gives $f\left(\bigwedge^j(\phi^1|_J)^*(\xi|_{\ker B'})\right)$ and the right side gives $f\left((\bigwedge^j\phi^{1*}\xi)|_J\right)$. These agree, since $(\phi^1|_J)^*(\eta|_{\ker B'})=(\eta\circ\phi^1)|_J$ for $\eta\in P'^*$.
\end{proof}

A \emph{two-term model} of an object $X$ of the derived category $\bfD(A)$ is a complex $[P\xrightarrow{B}Q]$ of finite free $A$-modules placed in degrees $1$ and $2$, together with an isomorphism $\alpha\colon[P\rightarrow Q]\xrightarrow{\sim}X$ in $\bfD(A)$. It induces an isomorphism $\ker B\simeq\rmH^1(X)$. If $(P',Q',B',\alpha')$ is another two-term model of $X$, then $\alpha'^{-1}\circ\alpha$ is represented by a morphism of complexes $\phi$, because the source is a bounded complex of projectives. Any two such morphisms differ by a homotopy $h\colon Q\rightarrow P'$. Such a homotopy changes $\phi^1$ by $h\circ B$, which vanishes on $\ker B$. Hence $\phi^1|_{\ker B}$ is the isomorphism $\ker B\simeq\rmH^1(X)\simeq\ker B'$ given by the two models.

\subsection{Cyclic group rings}\label{sec:cyclic}
From now on, let $G=\langle\delta\rangle$ be a cyclic group of order $p^n$, with generator $\delta \in G$ and $n \geq 1$. Write
\[
R=D[G], \quad u=\delta-1, \quad \calN_G=\sum_{\sigma\in G}\sigma,
\]
and $\aug: R\rightarrow D$ for the augmentation map. An element $r \in R$ is said to have \emph{zero augmentation} if $r \in \ker(\aug)$. Lemma~\ref{lem:group-ring-duality} and Lemma~\ref{lem:alt-cycles} apply with $\Lambda_0=D$, $G_0=G$ and $A=R$. We further need the following properties of $R$.
\begin{lemma} \label{lem:property-R}
We have the following results regarding the group ring $R$.
    \begin{enumerate}[label = \rm (\arabic*)]
        \item $R$ is a local ring with maximal ideal $(\varpi, u)$.
        \item We have
            \begin{equation} \label{eq:cycring}
    R = D[u]_{(\varpi,u)}/(q_n), \quad \calN_{G} = q_n/u \in R.
    \end{equation}
    \end{enumerate}
\end{lemma}

\begin{proof}
    We have
    \[
    R = D[G] \simeq D[u]/(q_n), \quad q_n := (1+u)^{p^n}-1 \in D[u].
    \]
    Here $q_n$ is a monic polynomial of degree $p^{n}$, so the quotient $R$ is finite free over $D$ with basis $1, u, \ldots, u^{p^n - 1}$. Since $R$ is finite over the local ring $D$, every maximal ideal of $R$ lies above $(\varpi)$. Reduce modulo the uniformizer $\varpi$, since the residual field $k$ has characteristic $p$, we have
    \[
    q_n = (1+u)^{p^n}-1 \equiv u^{p^{n}} \pmod{\varpi},
    \]
    and hence $R/\varpi R \simeq k[u]/(u^{p^n})$, which has exactly one maximal ideal $(u)$. This proves that $R$ is a local ring with the unique maximal ideal $(\varpi, u)$. This proves (1). 

    To prove (2), the first equality in \eqref{eq:cycring} follows directly from $R \simeq D[u]/(q_n)$ and the fact that $R$ is local with maximal ideal $(\varpi, u)$. For the second, one computes that
    \[
    \dfrac{q_n}{u} = \dfrac{(1+u)^{p^n}-1}{(1+u)-1} = \sum_{i=0}^{p^n-1} (1+u)^{i}.
    \]
    Since $1+u = \delta \in R$, this is exactly $\calN_{G} = \sum_{i=0}^{p^{n}-1} \delta^{i}$.
\end{proof}

We use the following notation for coefficients. For a polynomial $x\in D[u]$ and $j\geq0$, let $[u^j]x\in D$ be the coefficient of $u^j$ in $x$. By the proof of Lemma~\ref{lem:property-R}, $R/\varpi R=k[u]/(u^{p^n})$. For $x\in R$ and $0\leq j<p^n$, let $[u^j]x\in k$ be the coefficient of $u^j$ of the image of $x$ in $k[u]/(u^{p^n})$. We extend both notations entrywise to vectors and matrices. If $\tilde x\in D[u]$ is a lift of $x\in R$, then $[u^j]x=[u^j]\tilde x\bmod\varpi$ for $j<p^n$, and $[u^0]\tilde x=\tilde x(0)=\aug(x)$, since $q_n(0)=0$. In particular, $\aug(x)$ and $[u]x$ do not depend on the lift.

Let $P=R^{N_P}$, $Q=R^{N_Q}$ and let $B\colon P\rightarrow Q$ be an arbitrary $R$-linear map, regarded as a matrix in $\Mat_{N_Q,N_P}(R)$ with rows $\beta_1,\ldots,\beta_{N_Q}\in P^*$. Set $J_B=\ker B$. By Lemma~\ref{lem:alt-cycles}(1), we regard $\bid{R}{j}J_B$ as the submodule of $\bigwedge_R^jP$ cut out by the equations $\iota_{\beta_i}z=0$.

Put $B_0=\aug(B)$, defined by augmenting every entry of $B$, and put $P_0=D^{N_P}$ and $J_0=\ker B_0$. The rows of $B_0$ are the $\aug(\beta_i)$. By Lemma~\ref{lem:alt-functorial}(1), applying $\aug$ to coordinates maps $\mathrm{Alt}^j(B)$ into $\mathrm{Alt}^j(B_0)$. By Lemma~\ref{lem:alt-cycles}(3), $J_0$ is a direct summand of $P_0$ and $\mathrm{Alt}^j(B_0)=\bigwedge_D^jJ_0$. We therefore obtain a well-defined \emph{$j$-th augmentation map}
\begin{equation}\label{eq:augj}
 \aug^{(j)}:\bid{R}{j}J_B\rightarrow \bid{D}{j} J_0 \simeq \bigwedge_D^jJ_0,\qquad z\mapsto\aug(z).
\end{equation}

\subsection{Bounding the augmentation image}\label{sec:minors}

We retain the notation that $B_0 = \aug(B)$, $P_0 = D^{N_P}$ and $J_{0} = \ker B_0$. Recall that $R = D[u]/(q_n)$. 
We start with the following lemma.

\begin{lemma}\label{lem:zero}
Suppose that one row $\beta$ of $B$ has zero augmentation, and hence we can write $\beta=u\eta$ with some $\eta\in P^*$, and let $\eta_0=\aug(\eta) \in P_0^{\ast}$. For all $z\in\bid{R}{j}J_B$ one has
\begin{equation}\label{eq:zero}
 \iota_{\eta_0}\left(\aug^{(j)}z\right)\in p^n\bigwedge_D^{j-1}P_0.
\end{equation}
Moreover, $\eta_0\bmod\varpi$ is the corresponding row of $[u]B\in\Mat_{N_Q,N_P}(k)$. In particular, it does not depend on the choice of $\eta$.
\end{lemma}

\begin{proof}
We regard $z \in \bid{R}{j} J_B$ as an element of $\bigwedge_{R}^{j} P$ using Lemma \ref{lem:cycles}. Since $\beta$ is a row of $B$, Lemma \ref{lem:cycles} gives $\iota_{\beta}(z) = 0$. The contraction operator is $R$-linear, and hence $\iota_{u\eta} = u \iota_{\eta}$. Therefore, if $w := \iota_{\eta}(z) \in \bigwedge_{R}^{j-1} P$, we have $uw = 0$.

We determine the annihilator of $u$. Let $a = \sum_{i=0}^{p^n-1} a_i \delta^{i} \in R$ for $a_i \in D$. Then
\[
ua = \sum_{i=0}^{p^n-1} (a_{i-1}-a_i) \delta^{i},
\]
Thus $ua= 0$ precisely when all $a_i$ are equal, or equivalently,
\begin{equation} \label{eq:ann_u}
\Ann_{R}(u) = D \calN_{G}, \quad \calN_{G} = 1+\delta+\cdots+\delta^{p^n-1}.
\end{equation}
The $R$-module $\bigwedge_{R}^{j-1} P$ is free. Expanding $w$ in its standard exterior $R$-basis $\{\tte_{I}\}$ of $\bigwedge_{R}^{j-1} P$, then $uw=0$ says that $u$ kills each coordinate, and hence each coordinate of $w$ is a $D$-multiple of $\calN_{G}$. Hence for some $d_{I} \in D$, we can write $w = \sum_{I} d_{I} \calN_{G} \tte_{I}$. Augmenting gives
\begin{equation} \label{eq:aug-w}
\aug(w) = \sum_{I} d_I \aug(\calN_G) \tte_{I} = p^n \sum_{I} d_{I} \tte_{I} \in p^{n} \bigwedge_{D}^{j-1} P_0.
\end{equation}
By Lemma~\ref{lem:alt-functorial}(1), coordinatewise augmentation commutes with contraction, i.e. $\aug(\iota_{\eta}z) = \iota_{\aug(\eta)}(\aug^{(j)}z)$. Since $\eta_0 = \aug(\eta)$, equation \eqref{eq:aug-w} is exactly 
\[
\iota_{\eta_0}(\aug^{(j)}z) = \aug(\iota_{\eta}(z)) = \aug(w) \in p^{n} \bigwedge_{D}^{j-1} P_0.
\]

Finally, $\eta-\eta_0$ has zero augmentation, where $P_0^*\subseteq P^*$ via $D\subseteq R$. Since $\ker(\aug)=uR$, we can write $\eta=\eta_0+u\eta'$ with $\eta'\in P^*$, so $\beta=u\eta_0+u^2\eta'$. Reducing modulo $\varpi$ gives $[u]\beta=\eta_0\bmod\varpi$, which proves the last assertion.
\end{proof}

Fix integers $h\geq1$, $r\geq1$ and $1\leq a_1\leq\cdots\leq a_h$. Let $s_i=\sum_{j=1}^i a_j$ for $0\leq i\leq h$ (with $s_0=0$), and $b=s_h$. Put
\begin{equation}\label{eq:depth}
 d_e(n)=\min_{0\le s\le n}\left\{e(n-s)+p^s-1\right\}.
\end{equation}
Consider $B\in\Mat_{h,h+r}(R)$ such that
\[
 B_0=\aug(B)=[\diag(\varpi^{a_1},\ldots,\varpi^{a_h})\mid0_{h\times r}].
\]
Let $\tte_1,\ldots,\tte_{h+r}$ be a $D$-basis of $P_0$, so that $J_0=\bigoplus_{j=1}^r D\tte_{h+j}$. We write $\omega_0= \tte_{h+1}\wedge\cdots\wedge \tte_{h+r} \in \bigwedge_{D}^{r} J_0$, also regarded in $\bigwedge_{R}^{r} P$ via $D \subset R$, so $\bigwedge_{D}^{r} J_0 = D \omega_0$. Consider the augmentation map $\aug^{(r)}: \bid{R}{r} J_B \rightarrow D \omega_0$. The following theorem bounds the image of this $r$-th augmentation map.

\begin{theorem}\label{thm:algebra}
For every $n \geq 1$, we have the following result.
\begin{enumerate}[label = \rm (\arabic*)]
    \item We have
    \begin{equation}
 \aug^{(r)} \left(\bid{R}{r}J_B \right) \supseteq (\varpi^b,p^n)D\omega_0.\label{eq:lower}
 \end{equation}
 \item Put $\dot B :=[u]B\in\Mat_{h,h+r}(k)$. There exists a nonempty Zariski-open subset $\scU\subset\Mat_{h,h+r}(k)$ invariant under multiplication by $k^\times$, depending only on the $a_i$ and $r$, such that for $\dot B\in\scU$, 
  \begin{equation}
 \aug^{(r)} \left(\bid{R}{r}J_B \right) \subseteq\varpi^{\min(b,d_e(n))}D\omega_0. \label{eq:upper}
\end{equation}
Here $d_e(n)$ is given by \eqref{eq:depth}. 
\end{enumerate}
The Zariski-open subset $\scU \subset \Mat_{h,h+r}(k)$ does not depend on $n$. The bounds in (1) and (2) coincide whenever $d_e(n)\geq b$, and for every $n \geq 1$ if $e\leq p-1$.
\end{theorem}

We devote the remaining part of this section to prove Theorem \ref{thm:algebra}. We start by proving the lower bound inclusion, i.e. \eqref{eq:lower}. 
\begin{proof}[Proof of \eqref{eq:lower}]
To prove this lower bound, we construct two particular elements of $\bid{R}{r} J_{B}$ whose augmentations generate the ideal $(\varpi^{b}, p^n)$.

We first set 
\[
z_1 := \iota_{\beta_{h}} \cdots \iota_{\beta_1}(\tte_1 \wedge \cdots \wedge \tte_{h+r}).
\]
Each contraction lowers exterior degree by one, and hence $z_1 \in \bigwedge_{R}^{r} P$. Fix any row $\beta_i$ of $B$ and consider $\iota_{\beta_i}(z_1)$. Since contraction operators anticommute, we can move $\iota_{\beta_i}$ through the operators defining $z_1$ until it sits next to the existing $\iota_{\beta_i}$. This shows that $\iota_{\beta_i}(z_1) = 0$ because $\iota_{\beta_i}^{2} = 0$. Lemma \ref{lem:cycles} then implies that $z_1 \in \bid{R}{r} J_B$. Moreover, augmentation commutes with contraction. After augmenting, row $\beta_i$ becomes $\varpi^{a_i} \tte_{i}^{\ast}$. Therefore,
\begin{equation} \label{eq:aug-z1}
\aug^{(r)}(z_1) = \iota_{\varpi^{a_h}\tte_{h}^{\ast}} \cdots \iota_{\varpi^{a_1}\tte_{1}^{\ast}}(\tte_1 \wedge \cdots \wedge \tte_{h+r}) = \pm \left( \prod_{i=1}^{h} \varpi^{a_i} \right) \omega_0 = \pm \varpi^{b} \omega_0.
\end{equation}

For the other element, we put $z_2 := \calN_{G} \omega_0$. The final $r$ columns of $B_0$ are zero. Hence, for every row $\beta_i$ and every $k = 1,\ldots, r$, the entry $\beta_i(\tte_{h+k}) \in R$ has zero augmentation, so it lies in the augmentation ideal $(u)$. By the definition of the contraction $\iota_{\beta_i}(\omega_0)$, its coefficients are all divisible by $u$. Since $u\calN_{G} = 0$ by \eqref{eq:ann_u}, this shows that $\iota_{\beta_i}(z_2) = \calN_{G} \iota_{\beta_i}(\omega_0) = 0$. Again Lemma \ref{lem:cycles} gives $z_2 \in \bid{R}{r} J_B$. Its augmentation is 
\begin{equation} \label{eq:aug-Z2}
\aug^{(r)}(z_2) = \aug(\calN_G) \omega_0 = p^{n} \omega_0.
\end{equation}
The image of $\aug^{(r)}$ is a $D$-submodule of $D\omega_0$. Since it contains both $\varpi^{b}\omega_0$ and $p^{n}\omega_0$ by \eqref{eq:aug-z1} and \eqref{eq:aug-Z2}, it follows that  
\[
(\varpi^b,p^n)D\omega_0 \subseteq \aug^{(r)} \left(\bid{R}{r}J_B \right),
\]
which proves \eqref{eq:lower}.
\end{proof}

Next we deal with the upper bound inclusion \eqref{eq:upper}, which is more challenging.

\begin{lemma}\label{lem:minors}
Consider a polynomial matrix 
\begin{equation} \label{eq:augumentation-minors}
A := A(u)\in\Mat_{h,h+1}(D[u]), \quad \text{with }A(0)=[\diag(\varpi^{a_1},\ldots,\varpi^{a_h})\mid0],
\end{equation}
with $1 \leq a_1 \leq \cdots \leq a_h$. For $1 \leq i \leq h+1$, let $A_{\hati}$ be the $h \times h$ matrix obtained by deleting column $i$, and define 
\[
d(A) = [(-1)^{i-1} \det A_{\hati}]_{i=1,\ldots, h+1}^{\rmt} = [\det A_{\widehat{1}}, - \det A_{\widehat{2}}, \ldots, (-1)^{h} \det A_{\widehat{h+1}}]^{\rmt}
\]
be a column vector in $D[u]^{h+1}$. Let $I_h(A)$ be the ideal in $D[u]_{(\varpi,u)}$ generated by the $h+1$ entries of $d(A)$. There is a nonempty scalar-invariant Zariski-open subset $\scU_1\subset\Mat_{h,h+1}(k)$ such that, if $\dot A := [u]A\bmod\varpi\in\scU_1$, then
\begin{equation}
    I_h(A)=(\varpi^{s_h},\varpi^{s_{h-1}}u,\ldots,\varpi^{s_1}u^{h-1},u^h)\supseteq(\varpi,u)^b,\label{eq:minors}
\end{equation}
where $s_0 := 0$, $s_{t} := a_1+\cdots+a_t$ for $1 \leq t \leq h$ and $b := s_h$, and
\begin{equation}
 \ker_{D[u]_{(\varpi,u)}} A = D[u]_{(\varpi,u)} d(A).\label{eq:kerlift}
\end{equation}
\end{lemma}

\begin{proof}
The proof of this lemma is extremely technical. We split the proof into the following steps.

\textbf{Step 1}: \emph{We prove that $A \cdot d(A) = 0$}.

Write $A=(A_{ki})$, with $1\leq k\leq h$ and $1 \leq i \leq h+1$. The $k$-th coordinate of $A \cdot d(A)$ is
\[
(A\,d(A))_k=\sum_{i=1}^{h+1}A_{ki}\,(-1)^{i-1}\det A_{\hat i}.
\]
We shall show that this is $0$ for every $1 \leq k \leq h$. To show this, we define $A^{(k)}$ be the $(h+1)\times(h+1)$ matrix obtained by stacking the $k$-th row of $A$ on top of $A$. Since the $k$-row $\alpha_k$ of $A$ appears twice in $A^{(k)}$, $\det A^{(k)}=0$. Laplace expansion along the first row of $A^{(k)}$ then gives
\begin{align*}
0=\det A^{(k)} &=\sum_{i=1}^{h+1}(-1)^{1+i}\,A^{(k)}_{1i}\,\det\left(A^{(k)}\text{ with row }1\text{ and column }i\text{ deleted}\right) \\ 
&= \sum_{i=1}^{h+1}(-1)^{i-1}A_{ki}\det A_{\hat i} =\sum_{i=1}^{h+1}A_{ki}\,d(A)_i=(A\,d(A))_k.
\end{align*}
This shows that $A \cdot d(A) = 0$. \hfill\qedsymbol

\textbf{Step 2}: \emph{For $0 \leq j \leq h$ and every $i$, the coefficient $[u^j]d(A)_{i} \in D$ is divisible by $\varpi^{s_{h-j}}$. As a result, $w_j := \varpi^{-s_{h-j}}[u^j]d(A) \in D^{h+1}$}.

We write each entry of $A$ as a polynomial in $u$:
\[
A_{kc}(u)=\sum_{m\geq0} \alpha^{(m)}_{kc}\,u^m,\quad\text{ where } \alpha^{(m)}_{kc}\in D,\quad 1\leq k\leq h,\ 1\leq c\leq h+1.
\]
The hypothesis $A(0)=[\diag(\varpi^{a_1},\dots,\varpi^{a_h})\mid0]$ says exactly
\begin{equation} \label{eq:alpha_kc}
\alpha^{(0)}_{kc}=\begin{cases}\varpi^{a_k}&c=k, \quad \text{so }k\leq h,\\0&c\ne k.\end{cases}
\end{equation}
So the constant term of the $k$-th row of $A$ has a single possibly nonzero entry $\varpi^{a_k}$ in the $k$-th column. The last column has constant term $0$.

Let $c_1<\dots<c_h$ be the columns other than $i$. By the Leibniz formula,
\begin{equation} \label{eq:leibniz_formula}
\det A_{\hat i}=\sum_{\sigma\in \frS_h}\mathrm{sgn}(\sigma)\prod_{k=1}^hA_{k,c_{\sigma(k)}}(u) = \sum_{\sigma\in \frS_h}\mathrm{sgn}(\sigma)\sum_{(m_1,\dots,m_h)}\left(\prod_{k=1}^h \alpha^{(m_k)}_{k,c_{\sigma(k)}}\right)u^{m_1+\dots+m_h}.
\end{equation}
So $[u^j]\det A_{\hat i}$ is a sum, with signs, of products $\prod_k\alpha^{(m_k)}_{k,c_{\sigma(k)}}$ over pairs $(\sigma,(m_k))$ with $\sum m_k=j$. It suffices to show that every such product is divisible by $\varpi^{s_{h-j}}$.

We analyze one term $(\sigma,(m_k))$ with $\sum m_k=j$. Let 
\[
Z=\{k = 1, \ldots, h \text{ such that}\ m_k=0\}
\]
be the set of rows that contribute their constant coefficient. Rows not in $Z$ have $m_k\ge1$, and their exponents $m_k$ add up to at most $j$. So at most $j$ rows are outside $Z$, i.e. $\boxed{|Z|\geq h-j}$. For $k\in Z$ the factor is $\alpha^{(0)}_{k,c_{\sigma(k)}}$, which is nonzero only if the chosen column is the $k$-th column, and then it equals $\varpi^{a_k}$, by \eqref{eq:alpha_kc}. So either the term is $0$, or $\sigma$ places every $k\in Z$ in column $k$ (in particular $k\neq i$), and the term is divisible by
\[
\prod_{k\in Z}\varpi^{a_k}=\varpi^{\sum_{k\in Z}a_k},\qquad \sum_{k\in Z}a_k\ \geq\ a_1+\dots+a_{|Z|} = s_{\abs{Z}}\ \geq\ s_{h-j}.
\]
Here the first inequality holds because $a_1\le\cdots\le a_h$, and the last inequality follows from the boxed inequality $|Z|\ge h-j$: because $a_k\ge1$, the sequence $s_t$ is increasing, so $s_{|Z|}\ge s_{h-j}$.

This shows that every nonzero term of $\det A_{\hati}$ is divisible by $\varpi^{s_{h-j}}$. Summing over $\sigma$ and $(m_k)$ gives $\varpi^{s_{h-j}}\mid[u^j]\det A_{\hat i}$. Multiplying by the sign $(-1)^{i-1}$ doesn't change this, and the argument works for every $i$. Hence $w_j\in D^{h+1}$. \hfill\qedsymbol

\textbf{Step 3}: \emph{We reduce $w_j=\varpi^{-s_{h-j}}[u^j]d(A)\in D^{h+1}$ mod $\varpi$ to get $\barw_j\in k^{h+1}$. Then $\barw_j$ depends only on $\dot A:=[u]A\bmod\varpi$, i.e. the matrix of linear coefficients. Each entry of $\barw_j$ is a homogeneous polynomial of degree $j$ in the entries of $\dot A$, with coefficients in $\{0,\pm1\}$ depending only on $(a_i)$.}

We keep the notations in \textbf{Step 2}, and let $C^{(1)}=(c^{(1)}_{kc})=[u]A$, so $\dot A=C^{(1)}\bmod\varpi$. We further split the pairs $(\sigma, (m_k))$ into two types.

\underline{Type (i): some $m_k\ge2$}. Let $Z^c=\{1,\ldots,h\}\sminus Z$ be the set of rows with $m_k\geq1$. If some $m_k\ge2$, then $j=\sum m_k\ge |Z^c|+1$, so $|Z|=h-|Z^c|\ge h-j+1$. By the ordering of the $a_i$ and $a_i\ge1$,
\[
\sum_{k\in Z}a_k\ \ge\ s_{|Z|}\ \ge\ s_{h-j+1}=s_{h-j}+a_{h-j+1}\ \ge\ s_{h-j}+1.
\]
So such a term is divisible by $\varpi^{s_{h-j}+1}$. After dividing by $\varpi^{s_{h-j}}$, it is still divisible by $\varpi$ and vanishes in $\bar w_j$.

\underline{Type (ii): all $m_k\in\{0,1\}$}.
Here exactly $j$ rows have $m_k=1$, so $|Z|=h-j$. Fix such a $Z$, with complement $Z^c$, with $|Z^c|=j$. The rows in $Z$ are matched to their own columns, so $Z\subseteq\{1,\dots,h\}\setminus\{i\}$. (Otherwise the $i$-th would need the deleted $i$-th column, and the term is $0$). The rows in $Z^c$ are matched bijectively to the remaining columns
\[
\calC(Z,i):=\{1,\dots,h+1\}\setminus(Z\cup\{i\}),\quad\text{with }|\calC(Z,i)|=j,
\]
and each contributes its linear coefficient $\alpha^{(1)}_{k,c}$.

Summing over all such $\sigma$ with the signs from the Leibniz formula is exactly a partial Laplace expansion along the rows $Z$ of $\det A_{\hat i}$. It gives

$$\pm\ \varpi^{\sum_{k\in Z}a_k}\cdot\det\left(C^{(1)}_{Z^c,\ \calC(Z,i)}\right),$$
where the sign depends only on $Z$ and $i$, and $C^{(1)}_{Z^c,\calC}$ is the $j\times j$ submatrix of rows $Z^c$ and columns $\calC$. Altogether,

$$[u^j]d(A)_i=\ (-1)^{i-1}\sum_{\substack{|Z|=h-j\\ i\notin Z}}\pm\varpi^{\sum_Za_k}\det C^{(1)}_{Z^c,\calC(Z,i)}\ +\ (\text{terms divisible by }\varpi^{s_{h-j}+1}).$$

For a type (ii) term, $\sum_{k\in Z}a_k\ge s_{h-j}$ by \textbf{Step 2}. After dividing by $\varpi^{s_{h-j}}$ it survives mod $\varpi$ only if $\sum_{k\in Z}a_k=s_{h-j}$. Let $\calZ_j$ be the set of such $Z\subseteq\{1,\dots,h\}$ with $|Z|=h-j$. If $a_1<\dots<a_h$, then $\calZ_j=\{\{1,\dots,h-j\}\}$. If some $a_i$ are equal, $\calZ_j$ can have several elements. Hence
\[
(\barw_j)_i=(-1)^{i-1}\sum_{\substack{Z\in\calZ_j\\ i\notin Z}}\pm \det\dot A_{Z^c,\ \calC(Z,i)}.
\]
Each term is a $j\times j$ minor of $\dot A$, so it is a homogeneous polynomial of degree $j$ in the entries of $\dot A$. Only $\dot A$ enters because every entry of degree $\ge2$ in $u$ was killed in type (i). The coefficients are $0,\pm1$ and depend on $(a_i)$ only through $\calZ_j$. This proves the claim. \hfill\qedsymbol

\textbf{Step 4}: \emph{Define the polynomial map
\[
\Phi:\Mat_{h,h+1}(k)\rightarrow k,\quad \Phi(\dot A)=\det\left(\bar w_0(\dot A),\dots,\bar w_h(\dot A)\right),
\]
using the formulas for $\barw_j$ obtained from \textbf{Step 3}. Set $\scU_1$ as the nonzero locus of $\Phi$. Then $\scU_1$ is Zariski-open, invariant under $k^\times$, and nonempty. Also $\scU_1$ depends only on $h$ and $(a_i)$.}

Indeed, the map $\Phi$ is well-defined: By \textbf{Step 3}, each entry of $\barw_j$ is a polynomial of degree $j$ in the entries of $\dot A$, with coefficients in $\{0,\pm1\}$ that depend only on $(a_i)$. So $\Phi$ is a polynomial in the $h(h+1)$ entries of $\dot A$. It does not depend on the choice of lift $A$ of $\dot A$. So $\scU_1\subset\Mat_{h,h+1}(k)$ makes sense and the condition "$[u]A\bmod\varpi\in\scU_1$" is meaningful.

The complement of $\scU_1$ is the zero locus $V(\Phi)$ of one polynomial, so $\scU_1$ is Zariski-open. To show the scalar-invariance property of $\scU_1$, let $\lambda\in k^\times$, the column $\barw_j$ is homogeneous of degree $j$, so $\barw_j(\lambda\dot A)=\lambda^j\barw_j(\dot A)$. The determinant is multilinear in its columns, hence
\[
\Phi(\lambda\dot A)=\lambda^{0+1+\cdots+h}\,\Phi(\dot A)=\lambda^{h(h+1)/2}\,\Phi(\dot A).
\]
Since $\lambda\ne0$, $\Phi(\lambda\dot A)\ne0$ if and only if $\Phi(\dot A)\ne0$.

To show that $\scU_1$ is nonempty, we take a particular test matrix
\[
    A_{\circ} := \begin{bmatrix}
        \varpi^{a_1} & u & & & \\ 
        & \varpi^{a_2} & u & &  \\ 
        & & \ddots & \ddots &  \\
        & & & \varpi^{a_h} & u
    \end{bmatrix} = [\diag[\varpi^{a_1}, \ldots, \varpi^{a_h}] \mid 0] + u E,
    \]
where $E \in \Mat_{h,h+1}(D[u])$ has $1$ in the entry $(i,i+1)$ for $i=1,\ldots, h$ and zeros elsewhere. Then one computes directly that 
\[
\det(A_{\circ, \hati}) = \varpi^{s_{i-1}} u^{h-i+1}, \quad \text{hence } d(A_{\circ})_i = (-1)^{i-1} \varpi^{s_{i-1}} u^{h-i+1}.
\]
From this, we see that $[u^j]d(A_{\circ})_i\ne0$ only when $h-i+1=j$, i.e. $i=h-j+1$, and then
\[
[u^j]d(A_{\circ})_{h-j+1}=(-1)^{h-j}\varpi^{s_{h-j}}.
\]
So
\[
w_j(A_{\circ})=\varpi^{-s_{h-j}}[u^j]d(A_{\circ})=(-1)^{h-j}\tte_{h-j+1},\quad j=0,\dots,h,
\]
where $\tte_i$ is the $i$-th standard basis column vector of $D^{h+1}$. The matrix $[w_0(A_{\circ}),\dots,w_h(A_{\circ})]$ is the reversal permutation matrix with signs, so its determinant is $\pm1$, a unit in $D$, so it is nonzero in $k$. Moreover, $\dot A_\circ=E\bmod\varpi$, so $\barw_j(E)$ is the reduction of $w_j(A_{\circ})$ and $\Phi(E)=\pm1\ne0$. This shows that $\Phi$ is a nonzero polynomial and finishes the proof of \textbf{Step 4}. \hfill\qedsymbol

\textbf{Step 5}. \emph{Assume $\dot A = [u]A \bmod{\varpi} \in \scU_1$. In $\scS=D[u]_{(\varpi,u)}$, there is a factorization $d(A)=Mm$, where $M$ is an invertible $(h+1)\times(h+1)$ matrix and $m=(m_0,\dots,m_h)^{\rmt}$ with $m_j :=\varpi^{s_{h-j}}u^j$. As a consequence,
\begin{equation} \label{eq:I_h(A)-equality}
    I_h(A)=(m_0,\dots,m_h)=(\varpi^{s_h},\varpi^{s_{h-1}}u,\dots,\varpi^{s_1}u^{h-1},u^h) \supseteq (\varpi, u)^{b}.
\end{equation}
}

As $d(A)\in D[u]^{h+1}$ is a polynomial vector, we can write $d(A)=\sum_{j\ge0}u^j\,[u^j]d(A)$. Split the sum at $j=h$:
\begin{equation} \label{eq:two-part-dA}   
d(A)=\sum_{j=0}^{h-1}u^j[u^j]d(A)\ +\ u^h\sum_{j\ge h}u^{j-h}[u^j]d(A).
\end{equation}
By definition, $[u^j]d(A)=\varpi^{s_{h-j}}w_j$, and hence
\[
u^j[u^j]d(A)=\varpi^{s_{h-j}}u^j\,w_j=m_j w_j,\quad\text{for } 0\le j\le h-1.
\]
The $j=h$ term in \eqref{eq:two-part-dA} is $[u^h]d(A)=\varpi^{s_0}w_h=w_h$, since $s_0=0$. The terms $j>h$ in \eqref{eq:two-part-dA} are
\[
\sum_{j>h}u^{j-h}[u^j]d(A)=u\cdot w(u),\quad\text{where } w(u):=\sum_{j>h}u^{\,j-h-1}[u^j]d(A)\in D[u]^{h+1}.
\]
Thus the second part of \eqref{eq:two-part-dA} equals $u^h\left(w_h+u\cdot w(u)\right)=m_h \cdot (w_h+u \cdot w(u))$.

Let $M(u)$ be the $(h+1)\times(h+1)$ matrix over $D[u]$ given by $M(u)=[w_0, w_1, \dots, w_{h-1}, w_h+u \cdot w(u)]$. Combining the two parts of \eqref{eq:two-part-dA},
\[
d(A)=\sum_{j=0}^hm_j\cdot(\text{$j$-th column of }M)=M m.
\]
We next show that $M$ is invertible over $\scS$. Let $\frm=(\varpi,u)$ be the unique maximal ideal of the local ring $\scS$. Equivalently, we show that the reduction of $M$ modulo $\frm$ is invertible over the residue field $\scS/\frm=k$. Reducing mod $\frm$ means reducing the coefficients mod $\varpi$ and setting $u=0$:
\begin{itemize}
    \item columns $w_0,\dots,w_{h-1}$ are constant (in $D^{h+1}$), so they reduce to $\barw_0,\dots,\barw_{h-1}$;
    \item the last column $w_h+u\cdot w(u)$ reduces to $\barw_h$, since the term $u \cdot w(u)$ vanishes at $u=0$.
\end{itemize}
So $\det M\bmod\frm=\det(\bar w_0,\dots,\bar w_h)=\Phi(\dot A)\ne0$ because $\dot A\in \scU_1$. Hence $\det M\in\scS^\times$, i.e. $M$ is an invertible matrix over $\scS$.

Finally, we show \eqref{eq:I_h(A)-equality} (i.e. \eqref{eq:minors}). This is straightforward, and we put $\fra:=(m_0,\dots,m_h)\subseteq\scS$ for simplicity.
\begin{itemize}
    \item \underline{$I_h(A)\subseteq\fra$}. From $d(A)=Mm$, each entry is $d(A)_i=\sum_j M_{ij} m_j\in\fra$.
    \item \underline{$\fra\subseteq I_h(A)$}. From $m=M^{-1}d(A)$, each $m_j=\sum_i(M^{-1})_{ji}d_i$ is an $\scS$-linear combination of the entries of $d(A)$, so $m_j\in I_h(A)$.
\end{itemize}
Therefore the equality in \eqref{eq:I_h(A)-equality} (i.e. \eqref{eq:minors}) holds. 

Finally, we show the containment $(\varpi, u)^{b} \subseteq \fra$ in \eqref{eq:I_h(A)-equality} (i.e. \eqref{eq:minors}). This is straightfoward: since $(\varpi,u)^b$ is generated by the monomials $\varpi^{b-j}u^j$ for $0\le j\le b$, it suffices to show that each of these lies in $\fra$. There are two cases.
\begin{itemize}
    \item \underline{Case $0 \leq j \leq h$}. Here we compare $\varpi^{b-j}u^j$ with the generator $\varpi^{s_{h-j}}u^j$ of $\fra$. The monomial $\varpi^{b-j}u^j$ lies in $\fra$ as soon as $b-j\ge s_{h-j}$. Compute
    \[
    b-s_{h-j}=s_h-s_{h-j}=a_{h-j+1}+a_{h-j+2}+\dots+a_h \geq j,
    \]
    i.e. $b-j \geq s_{h-j}$. Hence $\varpi^{b-j}u^j=\varpi^{\,b-j-s_{h-j}}\cdot\varpi^{s_{h-j}}u^j\in\fra$.
    \item \underline{Case $h < j \leq b$}. We write $\varpi^{b-j}u^j=\varpi^{b-j}u^{\,j-h}\cdot u^h$. Since $u^h=m_h\in\fra$ and $\varpi^{b-j}u^{j-h}\in\scS$, this lies in $\fra$.
\end{itemize}
This finishes the proof of \textbf{Step 5}. \hfill\qedsymbol

\textbf{Step 6}: \emph{Under $\dot A\in\scU_1$, we have $\ker_{\scS}A=\scS d(A)$}.

The inclusion $\supseteq$ is proven in \textbf{Step 1}. Next we prove the inclusion $\subseteq$. First we note that $\scS$ is a unique factorization domain (UFD), ideals $(\varpi)$ and $(u)$ are two prime ideals and they are not associate. Let $\scF = \Frac(\scS)$.

By \textbf{Step 5}, $\varpi^{s_h}\in I_h(A)$, and $\varpi^{s_h}\ne0$. So some maximal minor of $A$ is nonzero, that is, $A$ has rank $h$ over $\scF$. By the rank--nullity theorem, $\dim_{\scF}\ker_{\scF}A=(h+1)-h=1$. Also $d(A)\ne0$ and $A \cdot d(A)=0$. So $\ker_{\scF}A=\scF\cdot d(A)$.

Let $x\in\ker_{\scS} A\subseteq\scS^{h+1}$. Then $x\in\ker_{\scF}A$, so $x=c \cdot d(A)$ for some $c\in \scF$. Since $\scS$ is a UFD, write $c=f/g$ with $f,g \in\scS$ and $g\ne0$, and no common irreducible factor. Coordinatewise, $g x_i=f d_i$ for $1\le i\le h+1$, where $d_i :=d(A)_i$. Fix an irreducible element $\pi\mid g$ and let $\pi^\epsilon$ be the exact power dividing $g$. Then $\pi^\epsilon\mid f d_i$, and $\pi\nmid f$, so $\pi^\epsilon\mid d_i$ for every $i$. Doing this for every prime factor shows $g\mid d_i$ for all $i$. Since $g$ divides every $d_i$, it divides every $\scS$-linear combination of them, i.e. every element of $I_h(A)$. In particular, using \textbf{Step 5},
\[
g\mid\varpi^{s_h}\quad\text{and}\quad g\mid u^h,
\]
because $m_0=\varpi^{s_h}$ and $m_h=u^h$ lie in $I_h(A)$. Since $g\mid\varpi^{s_h}$, $g$ is a unit times a power of $\varpi$; since $g\mid u^h$ and $(\varpi)$, $(u)$ are not associate, this power is $\varpi^0$. Hence $g \in \scS^{\times}$. Now that $c=f/g\in\scS$, so $x=c \cdot d(A)\in\scS \cdot d(A)$. Therefore
\[
\ker_{\scS}A\subseteq\scS\,d(A)\subseteq\ker_{\scS}A,
\]
which gives \eqref{eq:kerlift}. \hfill\qedsymbol

These six steps finally establish the lemma, as desired.
\end{proof}

\begin{lemma}\label{lem:rankone}
Let $A_R \in \Mat_{h\times(h+1)}(R)$ with the augmentation
\[
\aug(A_R) = [\diag[\varpi^{a_1},\ldots,\varpi^{a_h}] \mid 0]
\]
as \eqref{eq:augumentation-minors} in Lemma~\ref{lem:minors}. If $[u]A_R\in\scU_1$, then
\[
 \aug(\ker_R A_R)\subseteq\varpi^{\min(b,d_e(n))}D \tte_{h+1}, \quad \tte_{h+1} := [0, \ldots, 0, 1]^{\rmt}.
\]
\end{lemma}

\begin{proof}
    By Lemma \ref{lem:property-R}(2), $R \simeq \scS/(q_n)$, and we write $\varrho\colon\scS\rightarrow R$ for the quotient map. Choose a lift $A := A(u) \in \Mat_{h,h+1}(D[u])$ of $A_R$. By the notation of Section~\ref{sec:cyclic}, $A(0)=\aug(A_R)$ and $\dot A=[u]A\bmod\varpi=[u]A_R$.
    Therefore $A$ satisfies the hypotheses of Lemma \ref{lem:minors}, with $\dot A \in \scU_1$. So, regarding $A$ as a matrix over $\scS$, we have
    \begin{equation} \label{eq:from_long_lemma}
    I_h(A) \supseteq (\varpi, u)^{b}, \quad \ker_{\scS} A = \scS\, d(A).
    \end{equation}

    Next we show that $\boxed{\nu_n := q_n/u \in (\varpi, u)^{d_e(n)}}$. This is straightforward: we expand
    \[
    q_n=(1+u)^{p^n}-1=\sum_{j=1}^{p^n}\binom{p^n}{j}u^j,\quad \text{ and hence }\nu_n=\sum_{j=1}^{p^n}\binom{p^n}{j}u^{j-1}.
    \]
    From $j\binom{p^n}{j}=p^n\binom{p^n-1}{j-1}$ and the fact \footnote{ Note that $(1+X)^{p^n-1}=(1+X)^{p^n}/(1+X)\equiv\sum(-1)^iX^i$ in degrees $<p^n$.} that $\binom{p^n-1}{i}\equiv(-1)^i\bmod p$, we get $v_p\binom{p^n}{j}=n-v_p(j)$. Hence $\binom{p^n}{j}=\varpi^{e(n-s)} \epsilon$, where $s :=v_p(j)$ and $\epsilon \in D^{\times}$. This implies that 
    \[
    \binom{p^n}{j}u^{j-1} = \varpi^{e(n-s)} \epsilon u^{j-1} \in (\varpi, u)^{e(n-s)+j-1} \subseteq (\varpi, u)^{e(n-s)+p^s-1}.
    \]
    Here the last inclusion follows since among $j$ with $v_p(j)=s$, the smallest is $j=p^s$. Taking the minimum over $0\le s\le n$ gives
    \[
    \nu_n\in (\varpi, u)^{d_e(n)},\quad\text{ with } d_e(n) \text{ as in } \eqref{eq:depth}.
    \]
    Let $c_0 := \max(0, b-d_e(n))$, then $c_0 + d_e(n) \geq b$, so
    \begin{equation} \label{eq:varpi_c_0_nu_n}
    \varpi^{c_0} \nu_n \in (\varpi, u)^{c_0 + d_e(n)} \subseteq (\varpi, u)^{b} \subseteq I_h(A),
    \end{equation}
    where the last inclusion follows from \eqref{eq:from_long_lemma}. 

    Now we take $x_R \in R^{h+1}$ with $A_R x_R = 0$. Since $\varrho$ is surjective, we can choose $x \in \scS^{h+1}$ with $\varrho(x) = x_R$. Since $\varrho$ is a ring homomorphism, every coordinate of $Ax \in \scS^{h}$ lies in $\ker \varrho = q_n \scS = u\nu_n \scS$. For every row $k = 1, \ldots, h$, there then exists $y_k \in \scS$ with $(Ax)_k = u \nu_n y_k$. With $y = [y_1,\ldots, y_h]^{\rmt} \in \scS^{h}$, we have $Ax = u \nu_n y$.

    We claim that for any $g \in I_h(A)$ and any $z \in \scS^{h}$, we have $gz \in A(\scS^{h+1})$. Indeed, let $v = [v_1,\ldots, v_h]^{\rmt} \in \scS^h$, and define $v^{(i)} \in \scS^{h+1}$ by inserting a $0$ in the $i$-th coordinate, i.e.
    \[
    v^{(i)} := [v_1, \ldots, v_{i-1}, 0, v_i, \ldots, v_h]^{\rmt}.
    \]
    Then $A v^{(i)} = A_{\hati} v$. For $z \in \scS^{h}$, we put $v:= \adj(A_{\hati})z \in \scS^{h}$, then 
    \[
    A v^{(i)} = A_{\hati} \adj(A_{\hati})z = \det(A_{\hati}) z
    \]
    So $\det(A_{\hati}) z \in A(\scS^{h+1})$. Since $d(A)_i = \pm \det(A_{\hati})$, we have $d(A)_i z \in A(\scS^{h+1})$ for every $i$. Every $g\in I_h(A)$ is of the form $\sum_ic_id(A)_i$ with $c_i\in\scS$, and $A(\scS^{h+1})$ is an $\scS$-submodule of $\scS^{h}$. Hence $gz=\sum_i d(A)_i(c_iz)\in A(\scS^{h+1})$. This shows the claim. In particular, by \eqref{eq:varpi_c_0_nu_n}, we can apply this claim to the case $g = \varpi^{c_0}\nu_n$ and $z = y$ in the previous paragraph, we see that there is $w \in \scS^{h+1}$ with $Aw = \varpi^{c_0} \nu_n y$. Then
    \[
    A(\varpi^{c_0}x - uw) = \varpi^{c_0}u \nu_n y - u \varpi^{c_0}\nu_n y = 0.
    \]
    By \eqref{eq:from_long_lemma}, this implies that 
    \begin{equation} \label{eq:c_0inS}
        \varpi^{c_0}x - uw = s \cdot d(A)
    \end{equation}
    for some $s \in \scS$.

    Since $A(0) = [\diag[\varpi^{a_1}, \ldots, \varpi^{a_h}] \mid 0 ]$, we have $d(A)(0) = (-1)^{h} \varpi^b \tte_{h+1}$. Evaluating \eqref{eq:c_0inS} at $u=0$ then gives
    \[
    \varpi^{c_0} \aug(x_R) = \pm \ev_0(s) \varpi^{b} \tte_{h+1} \in \varpi^{b} D \tte_{h+1},
    \]
    where $\ev_0: \scS \rightarrow D$ is the evaluation map defined by $u \mapsto 0$. Since $D$ is a domain, the first $h$ coordinates of $\aug(x_R)$ vanish, and the last one lies in $\varpi^{b-c_0}D$. Finally $b-c_0 = \min(b, d_e(n))$, which completes the proof of the lemma. 
\end{proof}

Now we are ready to prove the upper bound inclusion \eqref{eq:upper} in Theorem  \ref{thm:algebra}.

\begin{proof}[Proof of \eqref{eq:upper}]
    Let the map $\pr: \Mat_{h, h+r}(k) \rightarrow \Mat_{h,h+1}(k)$ be the restriction to the first $h+1$ columns, and set $\scU := \pr^{-1}(\scU_1)$. It is straightforward, from the corresponding properties of $\scU_1$, that $\scU$ is a nonempty Zariski open subset of $\Mat_{h,h+r}(k)$ invariant under multiplication by $k^{\times}$, depending only on the $a_i$ and $r$.

    Let $z\in\bid{R}{r}J_B$, viewed in $\bigwedge_R^rP$ via Lemma \ref{lem:cycles}. So $\iota_{\beta_i}z=0$ for $i=1,\dots,h$, where $\beta_i$ are the rows of $B$. Define
    \[
x:=\iota_{\tte_{h+r}^*}\cdots\iota_{\tte_{h+2}^*}(z)\in \bigwedge^1_RP=P.
    \]
    Note that for a vector $x \in P$ and a functional $\beta \in P^{\ast}$, we have $\beta(x) = \iota_{\beta}(x)$. So the $i$-th coordinate of $Bx$ is
    \[
    \beta_i(x) = \iota_{\beta_i} \iota_{\tte_{h+r}^*}\cdots\iota_{\tte_{h+2}^*}(z) = (-1)^{r-1} \iota_{\tte_{h+r}^*}\cdots\iota_{\tte_{h+2}^*}(\iota_{\beta_i} z) = 0.
    \]
    So $Bx = 0$. 
    
    We can then compute $x$ further. 
    
    (1) \emph{the coordinates $h+2, \ldots, h+r$ of $x \in P$ vanish}: The $m$-th coordinate is $x_m=\tte_m^*(x)=\iota_{\tte_m^*}x$. For $h+2\le m\le h+r$, $x_m=\iota_{\tte_m^*}\iota_{\tte_{h+r}^*}\cdots\iota_{\tte_{h+2}^*}z$. Here $\iota_{\tte_m^*}$ already occurs among the $r-1$ operators. Anticommute it next to its twin, at the cost of a sign, and use $\iota_{\tte_m^*}^2=0$. So $x_m=0$. 
    
    (2) \emph{the vector $x^{\prime} := [x_1,\ldots, x_{h+1}]^{\rmt} \in \ker_R A_R$}: Let $A_R$ be the matrix formed by the first $h+1$ columns $B^{(1)},\ldots,B^{(h+1)}$ of $B$. Since the other coordinates of $x$ vanish,
\begin{equation} \label{eq:Bx=0}
        0=Bx=\sum_{c\le h+1}x_cB^{(c)}=A_Rx'.    
\end{equation}
Write $\aug^{(r)}(z) = a \omega_0$ with $a\in D$. Since augmentation commutes with contraction, we compute directly that $\aug(x) = \iota_{\tte_{h+r}^{\ast}} \cdots \iota_{\tte_{h+2}^{\ast}}(a \omega_0) =  \pm a \tte_{h+1}$, and hence
\begin{equation} \label{eq:augx}
\aug(x^{\prime}) = \pm a \tte_{h+1} \in D^{h+1}.
\end{equation}
We check the hypotheses of Lemma \ref{lem:rankone} for $A_R$: 
\begin{itemize}
    \item Firstly, $\aug(A_R)$ is the first $h+1$ columns of $[\diag[\varpi^{a_1}, \ldots, \varpi^{a_h}] \mid 0]$, i.e. $[\diag[\varpi^{a_1}, \ldots, \varpi^{a_h}]\mid 0_{h\times1}]$.
    \item Secondly, $[u]A_R=\pr(\dot B)\in\scU_1$, since $\dot B\in\scU=\pr^{-1}(\scU_1)$.
\end{itemize}
By \eqref{eq:Bx=0}, $x^{\prime} \in \ker_{R} A_{R}$. Lemma \ref{lem:rankone} then gives
\[
\pm a \tte_{h+1} = \aug(x^{\prime}) \in \varpi^{\min(b, d_e(n))} D \tte_{h+1}.
\]
This implies that $a \in \varpi^{\min(b, d_e(n))} D$. As $z$ was arbitrary, the inclusion \eqref{eq:upper} is proved, as desired.
\end{proof}

\begin{proof}[Proof of Theorem \ref{thm:algebra}]
    We have proved the lower bound \eqref{eq:lower} and the upper bound \eqref{eq:upper}. For the final conclusion, it follows from the construction of the set $\scU$ in the proof of \eqref{eq:upper} that it does not depend on $n$. 
    
    Since $v_\varpi(p^n)=en$, we have $(\varpi^b,p^n)D=\varpi^{\min(b,en)}D$, so \eqref{eq:lower} reads $\aug^{(r)}(\bid{R}{r}J_B)\supseteq\varpi^{\min(b,en)}D\omega_0$. The case $s=0$ in \eqref{eq:depth} gives $d_e(n)\le en$. If $d_e(n)\ge b$, both minima equal $b$, because $en\ge d_e(n)\ge b$. If $e\le p-1$, then passing from $s$ to $s+1$ in \eqref{eq:depth} changes $e(n-s)+p^s-1$ by $p^s(p-1)-e\geq0$, so the minimum is attained at $s=0$ and $d_e(n)=en$; the two bounds agree.
\end{proof}
\section{Cyclotomic Iwasawa cohomology and its minimal complexes}\label{sec:coh}

Throughout this section $F$ is a number field and $p$ is odd, and we use the notation of Section~\ref{sec:notation}. Recall that $S_0$ is a finite set of places of $F$ which contains $S_p(F)\cup S_\infty(F)$ and all the places where $T$ ramifies, that $S\supseteq S_0$ is finite with $\Cl(\calO_{F,S})=0$, and that
\[
 r=r_F(T)=[F:\QQ]\,d-\sum_{v\mid\infty}\dim_\FF\rmH^0(F_v,\barT).
\]
For $F=\QQ$ this is $\dim_\FF\barT^{c=-1}$.

\subsection{Auxiliary cyclic extensions}\label{sec:auxiliary}
For a finite prime $\frq\notin S$, let
\[
 C_{\frq,S}=\Cl_\frq(F)\big/\left\langle[\frv]:\frv\in S_{\mathrm{fin}}\right\rangle,
\]
where $\Cl_\frq(F)$ is the ray class group of $F$ of modulus $\frq$, and the brackets denote ray classes. By class field theory, $C_{\frq,S}$ is the Galois group of the maximal abelian extension of $F$ of conductor dividing $\frq$ in which every finite place of $S$ splits completely. The ray class sequence \cite[Chapter~V, \S1]{Mi}, after quotienting the ideal groups by the primes of $S_{\mathrm{fin}}$, gives an exact sequence
\begin{equation}\label{eq:ray-F}
 \calO_{F,S}^\times\rightarrow(\calO_F/\frq)^\times\rightarrow C_{\frq,S}\rightarrow\Cl(\calO_{F,S})\rightarrow0 .
\end{equation}
Indeed, the principal ideals supported on $S_{\mathrm{fin}}$ come from $S$-units. Since $\Cl(\calO_{F,S})=0$, the group $C_{\frq,S}$ is a quotient of the cyclic group $(\calO_F/\frq)^\times$, hence cyclic. Let $E(\frq)/F$ be the extension corresponding to the maximal $p$-power quotient of $C_{\frq,S}$, and let $p^{a(\frq)}$ be its degree.

\begin{definition}[Admissible pair]\label{def:adm-pair}
A pair $(\frq,n)$ is \emph{admissible} if $\frq\notin S$ is a finite prime and $1\leq n\leq a(\frq)$.
\end{definition}

For an admissible pair $(\frq,n)$, let $E_{\frq,n}$ be the unique subextension of $E(\frq)/F$ of degree $p^n$, and put
\[
 G_{\frq,n}=\Gal(E_{\frq,n}/F),\qquad S_\frq=S\cup\{\frq\}.
\]
Every place of $S$ splits completely in $E_{\frq,n}$, and $E_{\frq,n}/F$ is unramified outside $\frq$. By \eqref{eq:ray-F}, the image of $(\calO_F/\frq)^\times$, which is the image of the inertia group at $\frq$, is all of $C_{\frq,S}$, so $\frq$ is totally ramified in $E_{\frq,n}$. Since $F_\infty/F$ is unramified at $\frq$, we have $E_{\frq,n}\cap F_\infty=F$. Finally, $p$ divides the order of $(\calO_F/\frq)^\times$, that is, $\Norm\frq\equiv1\bmod p$ and $\mu_p\subseteq F_\frq$.

\subsection{Coefficient rings and Iwasawa deformations}
In this section $E$ always denotes either $F$ or the field $E_{\frq,n}$ for an admissible pair $(\frq,n)$. In the second case $E/F$ is cyclic of degree $p^n$, ramified only at $\frq$, where it is totally ramified, and $E\cap F_\infty=F$. Put $\Delta_E=\Gal(E/F)$, so that $\Gal(EF_m/F)=\Delta_E\times\Gamma_m$, and
\[
 \Lambda_E=\Lambda[\Delta_E]=\calO\lrbracket{\Delta_E\times\Gamma},\qquad\Lambda_{E,m}=\calO[\Delta_E\times\Gamma_m]=\calO[\Gal(EF_m/F)].
\]
Thus $\Lambda_F=\Lambda$ and $\Lambda_{F,m}=\calO[\Gamma_m]$. Since $\Delta_E\times\Gamma$ is a pro-$p$ group, $\Lambda_E$ and $\Lambda_{E,m}$ are complete noetherian local rings with residue field $\FF$. We use the projections and augmentations
\begin{equation}\label{eq:coefficient-maps}
 \pi_m\colon\Lambda_E\rightarrow\Lambda_{E,m},\quad
 \pi_{m+1,m}\colon\Lambda_{E,m+1}\rightarrow\Lambda_{E,m},\quad
 \aug\colon\Lambda_E\rightarrow\Lambda,\quad
 \aug_m\colon\Lambda_{E,m}\rightarrow\calO[\Gamma_m],
\end{equation}
where the last two send every element of $\Delta_E$ to $1$. They satisfy $\pi_{m+1,m}\circ\pi_{m+1}=\pi_m$ and $\aug_m\circ\pi_m=\pi_m\circ\aug$, and $\Lambda_E=\varprojlim_m\Lambda_{E,m}$.

Let $U$ always denote a finite set of places of $F$ containing $S_0$ and the set $S_{\ram}(E/F)$ of primes ramified in $E$, which is empty for $E=F$ and equal to $\{\frq\}$ for $E=E_{\frq,n}$. Let $\Psi_E\colon G_{F,U}\rightarrow\Gal(EF_\infty/F)=\Delta_E\times\Gamma$ be the quotient map. We define the \emph{Iwasawa deformations} of $T$ as
\[
 \TT_E=T\otimes_\calO\Lambda_E(\Psi_E^{-1}),\qquad \TT_{E,m}=\TT_E\otimes_{\Lambda_E,\pi_m}\Lambda_{E,m},
\]
and we write $\Psi=\Psi_F$, $\TT=\TT_F$ and
\[
 \Psi_{\frq,n}=\Psi_{E_{\frq,n}},\qquad \TT_{\frq,n}=\TT_{E_{\frq,n}}=T\otimes_\calO\Lambda[G_{\frq,n}](\Psi_{\frq,n}^{-1}).
\]
The \emph{Iwasawa cohomology complex} of $T$ over $E$ is $\RG_\Iw(E,U,T)=\RG(G_{F,U},\TT_E)$, a complex of $\Lambda_E$-modules, and $\rmH^i_\Iw(E,U,T)=\varprojlim_m\rmH^i(G_{EF_m,U},T)$ is the $i$-th Iwasawa cohomology group (Section~\ref{sec:notation}). They are related by Proposition~\ref{prop:tower}. Finally we put
\[
 R_{\frq,n}=D[G_{\frq,n}]=\Lambda[G_{\frq,n}]\otimes_\Lambda D,
\]
and we consider the \emph{localized Iwasawa cohomology complexes} $\RG_\Iw(E,U,T)_D=\RG_\Iw(E,U,T)\Lten_\Lambda D$. The two most important ones are
\[
 \RG_\Iw(F,S,T)_D=\RG(G_{F,S},\TT)\Lten_\Lambda D,\qquad
 \RG_\Iw(E_{\frq,n},S_\frq,T)_D=\RG(G_{F,S_\frq},\TT_{\frq,n})\Lten_\Lambda D ,
\]
which are complexes of $D$-modules and of $R_{\frq,n}$-modules, respectively.

\subsection{Base change theorems}\label{sec:base-change}
Let $\calG$ be either $G_{F,U}$ or $G_{F_v}$ for a finite place $v$ of $F$. Since $p$ is odd, $\calG$ has finite $p$-cohomological dimension, and its cohomology with finite $p$-primary coefficients is finite. Let $A'$ be a complete noetherian local ring with finite residue field of characteristic $p$, and let $X$ be a finite free $A'$-module with a continuous $A'$-linear action of $\calG$. By \cite[Proposition 1.6.5]{FK} (see also \cite[Propositions 4.1.1 and 4.1.3]{LS}), $\RG(\calG,X)$ is a perfect $A'$-complex. Moreover, for every continuous homomorphism $f\colon A'\rightarrow A''$ of such rings, reduction of coefficients along $f$ induces a canonical isomorphism
\begin{equation}\label{eq:derived-base-change}
 \RG(\calG,X)\Lten_{A',f}A''\xrightarrow{\ \sim\ }\RG(\calG,X\otimes_{A',f}A'')
\end{equation}
in $\bfD(A'')$. We refer to \eqref{eq:derived-base-change} as \emph{derived base change}. In particular $\RG(G_{F,U},\TT_E)$ is a perfect $\Lambda_E$-complex. Perfectness is preserved by the localization $\Lambda\rightarrow D$, so $\RG_\Iw(F,S,T)_D$ is a perfect $D$-complex and $\RG_\Iw(E_{\frq,n},S_\frq,T)_D$ is a perfect $R_{\frq,n}$-complex.

We first describe the maps induced on cohomology by the four homomorphisms in \eqref{eq:coefficient-maps}. They all come from the following statement at finite level.

\begin{lemma}[Shapiro's lemma and corestriction]\label{lem:shapiro-cor}
Let $U\supseteq S_0$ be a finite set of places of $F$. For a finite abelian extension $E'/F$ unramified outside $U$, let $T_{E'}=T\otimes_\calO\calO[\Gal(E'/F)]$, where $g\in G_{F,U}$ acts by $g$ on $T$ and by multiplication by $(g|_{E'})^{-1}$ on the group ring.
\begin{enumerate}[label = \rm (\arabic*)]
    \item There is a canonical isomorphism $\RG(G_{F,U},T_{E'})\simeq\RG(G_{E',U},T)$ in $\bfD(\calO[\Gal(E'/F)])$.
    \item Let $F\subseteq E''\subseteq E'$. Under the isomorphisms in \textup{(1)}, the projection $\calO[\Gal(E'/F)]\rightarrow\calO[\Gal(E''/F)]$ of coefficients induces the corestriction map $\cor_{E'/E''}\colon\rmH^i(G_{E',U},T)\rightarrow\rmH^i(G_{E'',U},T)$ for every $i\geq0$.
    \item If $U\subseteq U'$, then the isomorphisms in \textup{(1)} for $U$ and $U'$ commute with inflation.
\end{enumerate}
\end{lemma}
\begin{proof}
    The $G_{F,U}$-module $T_{E'}$ is $\Coind_{G_{E',U}}^{G_{F,U}}T$, so (1) is Shapiro's lemma. Explicitly, the isomorphism is restriction to $G_{E',U}$ followed by the map $T_{E'}\rightarrow T$ which takes the coefficient at $1\in\Gal(E'/F)$. Because of the inverse in the definition of the action, it is linear for the natural action of $\Gal(E'/F)$ on $\rmH^i(G_{E',U},T)$. Restriction and maps of coefficients commute with inflation, which proves (3).

    For (2), by transitivity of coinduction the projection $T_{E'}\rightarrow T_{E''}$ is obtained by applying $\Coind_{G_{E'',U}}^{G_{F,U}}$ to the map $\Coind_{G_{E',U}}^{G_{E'',U}}T\rightarrow T$ which sums the coefficients over $\Gal(E'/E'')$. So it induces the composite
    \begin{equation} \label{eq:corestriction-H1-remark}
        \rmH^{i}(G_{E',U}, T) \simeq \rmH^{i}\left(G_{E'',U}, \Coind_{G_{E',U}}^{G_{E'',U}} T\right) \rightarrow \rmH^{i}(G_{E'',U}, T).
    \end{equation}
    One checks by unfolding definitions (see \cite[Application 6.3.9 and Exercise 6.7.7]{Weibel} or \cite[Sections 8.1.1 and 8.1.4]{Ne}) that this is exactly the corestriction map.
\end{proof}

\begin{proposition}[Cohomology in the cyclotomic tower]\label{prop:tower}
Let $E$ and $U$ be as above, and let $i,m\geq0$.
\begin{enumerate}[label = \rm (\arabic*)]
    \item There are canonical isomorphisms of $\Lambda_{E,m}$-modules, respectively of $\Lambda_E$-modules,
    \[
    \rmH^i(G_{F,U},\TT_{E,m})\simeq\rmH^i(G_{EF_m,U},T),\qquad \rmH^i(G_{F,U},\TT_E)\simeq\rmH^i_\Iw(E,U,T).
    \]
    \item Under the isomorphisms in \textup{(1)}, reduction of coefficients along the homomorphisms \eqref{eq:coefficient-maps} induces the following maps on cohomology:
    \begin{itemize}
        \item for $\pi_m$, the projection $\rmH^i_\Iw(E,U,T)\rightarrow\rmH^i(G_{EF_m,U},T)$;
        \item for $\pi_{m+1,m}$, the corestriction $\cor_{EF_{m+1}/EF_m}\colon\rmH^i(G_{EF_{m+1},U},T)\rightarrow\rmH^i(G_{EF_m,U},T)$;
        \item for $\aug_m$, the corestriction $\cor_{EF_m/F_m}\colon\rmH^i(G_{EF_m,U},T)\rightarrow\rmH^i(G_{F_m,U},T)$;
        \item for $\aug$, the map $\cor_{E/F,\Iw}:=\varprojlim_m\cor_{EF_m/F_m}\colon\rmH^i_\Iw(E,U,T)\rightarrow\rmH^i_\Iw(F,U,T)$.
    \end{itemize}
    \item If $U\subseteq U'$, then derived base change \eqref{eq:derived-base-change} along the homomorphisms \eqref{eq:coefficient-maps} and the isomorphisms in \textup{(1)} commute with inflation from $U$ to $U'$.
\end{enumerate}
\end{proposition}
\begin{proof}
    (1) The extension $EF_m/F$ is unramified outside $U$, and $\TT_{E,m}$ is the module $T_{EF_m}$ of Lemma \ref{lem:shapiro-cor}. This gives the first isomorphism. For the second, we have $\TT_E=\varprojlim_m\TT_{E,m}$. The transition maps are surjective homomorphisms of finite free $\calO$-modules, so they have continuous sections. Hence the complex of continuous cochains with values in $\TT_E$ is the inverse limit of those with values in $\TT_{E,m}$, with surjective transition maps, and there is an exact sequence
    \[
    0\rightarrow{\varprojlim_m}^1\,\rmH^{i-1}(G_{F,U},\TT_{E,m})\rightarrow\rmH^i(G_{F,U},\TT_E)\rightarrow\varprojlim_m\rmH^i(G_{F,U},\TT_{E,m})\rightarrow0.
    \]
    The groups $\rmH^{i-1}(G_{F,U},\TT_{E,m})$ are finitely generated $\calO$-modules, hence compact, and the transition maps are continuous. So the ${\varprojlim}^1$-term vanishes. By Lemma \ref{lem:shapiro-cor}(2) for $EF_m\subseteq EF_{m+1}$, the transition maps in the last term are the corestrictions, so this term is $\rmH^i_\Iw(E,U,T)$.

    (2) The assertion for $\pi_m$ holds by the construction in (1). The assertions for $\pi_{m+1,m}$ and $\aug_m$ are Lemma \ref{lem:shapiro-cor}(2) for $EF_m\subseteq EF_{m+1}$ and for $F_m\subseteq EF_m$. Since $\pi_m\circ\aug=\aug_m\circ\pi_m$ for all $m$, the map induced by $\aug$ is the inverse limit of the maps induced by the $\aug_m$.

    (3) Inflation is induced on continuous cochains by the group homomorphism $G_{F,U'}\rightarrow G_{F,U}$, so it commutes with maps of coefficients. The rest is Lemma \ref{lem:shapiro-cor}(3).
\end{proof}

\begin{proposition} \label{prop:Shapiro-Iwasawa}
    For every $i \geq 0$,
    \begin{enumerate}[label = \rm (\arabic*)]
        \item there is a canonical isomorphism of $D$-modules $\rmH^{i}\left(\RG_\Iw(F,S,T)_D\right) \simeq \rmH^{i}_{\Iw}(F, S, T)_D$, and
        \item there is a canonical isomorphism of $R_{\frq,n}$-modules $\rmH^{i}(\RG_\Iw(E_{\frq,n},S_\frq,T)_D) \simeq \rmH^{i}_{\Iw}(E_{\frq,n}, S_\frq, T)_D$.
    \end{enumerate}
    From now on we identify these modules, and we call them the \emph{localized Iwasawa cohomology groups}.
\end{proposition}
\begin{proof}
    Since $D$ is a localization of $\Lambda$, it is flat over $\Lambda$. So the two cohomology groups are $\rmH^{i}(G_{F,S}, \TT)\otimes_\Lambda D$ and $\rmH^{i}(G_{F,S_\frq}, \TT_{\frq,n})\otimes_\Lambda D$. Now apply Proposition \ref{prop:tower}(1) with $(E,U)=(F,S)$ and $(E,U)=(E_{\frq,n},S_\frq)$.
\end{proof}

Put $\barLambda=\Lambda/\varpi\Lambda=\FF\lrbracket{t}$, so that $k=\barLambda[1/t]$, and let $\barPsi\colon G_{F,S_0}\rightarrow\barLambda^{\times}$ be the reduction of $\Psi$. Define the $\barLambda$-lattices and the $k$-representations arising from $T$:
\[
 M_{\barLambda}=\barT\otimes_\FF\barLambda(\barPsi^{-1}),\quad M^{\dagger}_{\barLambda}=\Hom_{\barLambda}(M_{\barLambda},\barLambda)(1),\quad M=M_{\barLambda}[1/t],\quad M^{\dagger}=M^{\dagger}_{\barLambda}[1/t].
\]
Thus $M=\TT\otimes_\Lambda k$ is the residual representation of the Iwasawa deformation $\TT$ over $k$, and $M^\dagger$ is its Tate dual.
The Tate twist uses the mod-$p$ cyclotomic character $\barchi:G_{F,S_0}\rightarrow\FF_p^\times$. In particular
\[
 M^{\dagger}=\barT^\vee(1)\otimes_\FF k(\barPsi),\qquad \langle\ ,\ \rangle\colon M\times M^\dagger\rightarrow k(1)
\]
is a perfect equivariant $k$-bilinear pairing. Here $\barT^\vee=\Hom_\FF(\barT,\FF)$, with the contragredient action, and $k(1)$ denotes $k\otimes_{\FF_p}\mu_p$. We equip $k$ and these finite-dimensional spaces with their $t$-adic topology. 

\begin{proposition}[Residual base change] \label{prop:base-change-to-k}
Let $\calG$ be either $G_{F,U}$ for a finite set $U\supseteq S_0$, or $G_{F_v}$ for a finite place $v$ of $F$.
\begin{enumerate}[label = \rm (\arabic*)]
    \item There is a canonical quasi-isomorphism $\RG(\calG,\TT)\Lten_\Lambda k\simeq\RG(\calG,M)$ induced by $\Lambda\twoheadrightarrow \barLambda\subset k$. For $\calG=G_{F,U}$ it commutes with inflation in $U$. In particular, there is a canonical quasi-isomorphism
    \begin{equation}\label{eq:resbase}
     \RG_\Iw(F,S,T)_D \Lten_D k\simeq\RG(G_{F,S},M).
    \end{equation}
    \item We have
    \[
    \sum_i(-1)^i\dim_k\rmH^i(\calG,M)=\sum_i(-1)^i\dim_\FF\rmH^i(\calG,\barT),
    \]
    and the same equality holds with $(M,\barT)$ replaced by $(M^{\dagger},\barT^{\vee}(1))$.
\end{enumerate}
\end{proposition}

\begin{proof}
    (1) Since $\TT\otimes_\Lambda \barLambda=M_{\barLambda}$, derived base change \eqref{eq:derived-base-change} along $\Lambda\rightarrow \barLambda$ gives a canonical quasi-isomorphism
    \begin{equation} \label{eq:QIS-to-k-1}
    \RG(\calG, \TT) \Lten_{\Lambda} \barLambda \simeq \RG(\calG, M_{\barLambda}).
    \end{equation}
    The field $k$ is not covered by \eqref{eq:derived-base-change}, so we treat the inversion of $t$ directly. For each $j \geq 0$, there is a natural homomorphism
    \begin{equation} \label{eq:cochain-homomorphism}
    C_{\cts}^{j}(\calG,M_{\barLambda}) \otimes_{\barLambda} k \rightarrow C_{\cts}^{j}(\calG,M).
    \end{equation}
    We show that it is an isomorphism. Indeed, every continuous cochain $f: \calG^{j} \rightarrow M$ has compact image because $\calG^{j}$ is compact. Since $M = \cup_{N \geq 0} t^{-N} M_{\barLambda}$ and each $t^{-N} M_{\barLambda}$ is open in $M$, compactness implies that there exists an integer $N \geq 0$ such that $f(\calG^{j}) \subset t^{-N} M_{\barLambda}$. Thus $t^{N}f$ is a continuous cochain with target in $M_{\barLambda}$, and $f = t^{-N}(t^N f)$. This proves the surjectivity of \eqref{eq:cochain-homomorphism}. The injectivity follows because $M_{\barLambda}$ is $t$-torsion free. The isomorphisms \eqref{eq:cochain-homomorphism} commute with the cochain differentials, since the Galois action is $\barLambda$-linear. We therefore have $C^{\bullet}_{\cts}(\calG, M_{\barLambda}) \otimes_{\barLambda} k \simeq C_{\cts}^{\bullet}(\calG, M)$. Since $k = \barLambda[1/t]$ is flat over $\barLambda$, it follows that there is a canonical quasi-isomorphism
    \begin{equation} \label{eq:QIS-to-k-2}
    \RG(\calG, M_{\barLambda}) \Lten_{\barLambda} k \simeq \RG(\calG, M).
    \end{equation}
    Combining \eqref{eq:QIS-to-k-1} and \eqref{eq:QIS-to-k-2} gives the first assertion. Both are induced by maps of coefficients, so they commute with inflation. Since $\RG_\Iw(F,S,T)_D\Lten_Dk=\RG(G_{F,S},\TT)\Lten_\Lambda k$, the case $\calG=G_{F,S}$ is \eqref{eq:resbase}.

    (2) The complex $\RG(\calG,M_{\barLambda})$ is a perfect $\barLambda$-complex. The reduction $\barLambda\rightarrow\FF$, $t\mapsto0$, sends $\barPsi$ to the trivial character, so $M_{\barLambda}\otimes_{\barLambda}\FF=\barT$ and $\RG(\calG,M_{\barLambda})\Lten_{\barLambda}\FF\simeq\RG(\calG,\barT)$ by \eqref{eq:derived-base-change}. Its base change to $k$ is $\RG(\calG,M)$ by \eqref{eq:QIS-to-k-2}. The Euler characteristic of a perfect complex over $\barLambda$ (the alternating sum of the ranks of its terms) is unchanged by these two base changes, which gives the equality. The argument only uses that $M_{\barLambda}$ is finite free over $\barLambda$ and reduces to $\barT$, so it applies to $M_{\barLambda}^{\dagger}=\barT^{\vee}(1)\otimes_\FF \barLambda(\barPsi)$ as well.
\end{proof}

\begin{remark}
    We record a useful consequence. Since $D$ is a discrete valuation ring with uniformizer $\varpi$ and $D/\varpi D = k$, the complex $\RG_\Iw(F,S,T)_D \Lten_{D} k$ is the cone of multiplication by $\varpi$ on $\RG_\Iw(F,S,T)_D$. Combining this with \eqref{eq:resbase}, we obtain a distinguished triangle
    \[
    \RG_\Iw(F,S,T)_D \xrightarrow{\varpi} \RG_\Iw(F,S,T)_D \rightarrow \RG(G_{F,S}, M) \rightarrow +1.
    \]
    Its long exact cohomology sequence gives, for every $i \geq 0$, a short exact sequence
    \[
    0 \rightarrow \rmH^{i}_\Iw(F,S,T)_D/\varpi \rmH^{i}_\Iw(F,S,T)_D \rightarrow \rmH^{i}(G_{F,S}, M) \rightarrow \rmH^{i+1}_\Iw(F,S,T)_D[\varpi] \rightarrow 0. 
    \]
    In particular, once we know that $\rmH^3_\Iw(F,S,T)_D=0$ (Proposition~\ref{prop:minimal}), we get $\rmH^{2}(G_{F,S}, M) \simeq \rmH^{2}_{\Iw}(F,S,T)_D/\varpi\rmH^{2}_{\Iw}(F,S,T)_D$.
\end{remark}

The next goal is to prove the base-change theorem in Proposition \ref{prop:basechange}. Before that, we prepare a local acyclicity lemma.

\begin{lemma}[Local acyclicity]\label{lem:local}
For any finite prime $v \nmid p$ of $F$, the local cohomology complexes $\RG(F_v, M)$ and $\RG(F_v, M^{\dagger})$ are acyclic, whereas for $v \mid p$ we have
\[
\rmH^{0}(F_v, M) = \rmH^{2}(F_v, M) = 0, \quad \dim_{k} \rmH^{1}(F_v, M) = [F_v:\QQ_p]\, d,
\]
and the same result holds for $M^{\dagger}$. Moreover, the global invariants $\rmH^{0}(G_{F,S}, M)$ and $\rmH^{0}(G_{F,S}, M^{\dagger})$ are zero.
\end{lemma}

\begin{proof}
    We first record a property of $\barPsi$. Let $\gamma$ be a topological generator of $\Gamma$, so that $\barPsi(\gamma) = 1+t$. If $a = p^{s}a_0 \in \ZZ_p$ is nonzero, with $a_0 \in \ZZ_p^{\times}$, then in $\FF\lrbracket{t}$
    \[
    \barPsi(\gamma^{a}) = (1+t)^{a} = (1+t^{p^{s}})^{a_0} = 1 + \overline{a_0}\, t^{p^{s}} + (\text{terms of higher degree}), \qquad \overline{a_0} \in \FF_p^{\times}.
    \]
    Applying this to every nonzero multiple of $a$, we get
    \begin{equation} \label{eq:Psi-infinite-order}
    \barPsi(\sigma)^{m} \neq 1 \quad \text{for every } 1 \neq \sigma \in \Gamma \text{ and every } m \geq 1.
    \end{equation}
    In particular $\barPsi\colon \Gamma \rightarrow \barLambda^{\times}$ is injective.

    Let $v \nmid p$ be a finite prime of $F$ and let $\Fr_v \in G_{F_v}$ be an arithmetic Frobenius lift. Since $F_{\infty}/F$ is unramified at $v$, the image of $\Fr_v$ in $\Gamma$ does not depend on the lift. It is the element $[v]$ corresponding to the pro-$p$ component of the absolute norm $\Norm v \in \ZZ_p^{\times}$, and we have $[v] \neq 1$, since otherwise the integer $\Norm v > 1$ would be a root of unity in $\ZZ_p^{\times}$. Let $I_v\subseteq G_{F_v}$ be the inertia group. Since $\Psi$ is unramified at $v$, we have $M^{I_v}=\barT^{I_v}\otimes_\FF k(\barPsi^{-1})$ and $(M^\dagger)^{I_v}=(\barT^{\vee}(1))^{I_v}\otimes_\FF k(\barPsi)$. The finite modules $\barT^{I_v}$ and $(\barT^{\vee}(1))^{I_v}$ carry an action of $\Fr_v$, so we may choose an integer $m > 0$ such that $\Fr_v^{m}$ acts trivially on both. Its actions on $M^{I_v}$ and $(M^{\dagger})^{I_v}$ are then respectively the scalars $\barPsi(\Fr_v)^{-m}$ and $\barPsi(\Fr_v)^{m}$, and neither of them is $1$ by \eqref{eq:Psi-infinite-order}, since $[v] \neq 1$. Consequently, 
    \[
    \rmH^{0}(F_v,M) = \rmH^{0}(F_v, M^{\dagger}) = 0,
    \]
    and it follows from local Tate duality over $k$ (Theorem~\ref{thm:duality}(1)) that
    \[
    \rmH^{2}(F_v, M) \simeq \rmH^{0}(F_v, M^{\dagger})^{\vee} = 0, \quad \rmH^{2}(F_v, M^{\dagger}) \simeq \rmH^{0}(F_v, M)^{\vee} = 0.
    \]
    By Proposition \ref{prop:base-change-to-k}(2) for $\calG=G_{F_v}$, we have
    \[
    \sum_{i=0}^{2} (-1)^{i} \dim_{k} \rmH^{i}(F_v, M) = \sum_{i=0}^{2} (-1)^{i} \dim_{\FF} \rmH^{i}(F_v, \barT) = \begin{cases} 0 & v \nmid p, \\ -[F_v:\QQ_p]\, d & v \mid p, \end{cases}
    \]
    where the last equality is Tate's local Euler characteristic formula for the finite module $\barT$ (dividing $\log_p$ of the cardinalities by $[\FF:\FF_p]$ to pass to $\FF$-dimensions). The same applies to $M^{\dagger}$, as $\barT^{\vee}(1)$ also has dimension $d$ over $\FF$. For $v \nmid p$ this gives $\rmH^{1}(F_v, M) = \rmH^{1}(F_v, M^{\dagger}) = 0$, so that both complexes $\RG(F_v, M)$ and $\RG(F_v, M^{\dagger})$ are acyclic.

    Next we consider the case $v \mid p$, whose proof is similar though the Frobenius element is not available. Let $I_v \subseteq G_{F_v}$ be the inertia group. It has finite index in the inertia group of $\QQ_p$, whose image under the cyclotomic character is $\ZZ_p^{\times}$, because $\QQ_p(\mu_{p^{\infty}})/\QQ_p$ is totally ramified. As $\Psi$ is the pro-$p$ part of the cyclotomic character, the image of $I_v$ in $\Gamma$ is infinite. Let $J \subseteq I_v$ be the intersection of the kernels of the $I_v$-actions on $\barT$ and $\barT^{\vee}(1)$. Because those actions have finite image, $J$ has finite index in $I_v$, and hence its image in $\Gamma$ is infinite. This makes it possible to choose $g \in J$ whose image in $\Gamma$ is not the identity. On $M$ and $M^{\dagger}$, the element $g$ acts by the scalars $\barPsi(g)^{-1}$ and $\barPsi(g)$, neither of which is the identity by \eqref{eq:Psi-infinite-order}. Therefore, 
    \[
    \rmH^{0}(F_v, M) = \rmH^{0}(F_v, M^{\dagger}) = 0.
    \]
    Again local Tate duality gives $\rmH^{2}(F_v, M) = \rmH^{2}(F_v, M^{\dagger}) = 0$. By the Euler characteristic computation above,
    \[
    \sum_{i=0}^{2} (-1)^{i} \dim_{k} \rmH^{i}(F_v, M) = -[F_v:\QQ_p]\, d,
    \]
    and hence $\dim_{k}\rmH^{1}(F_v, M) = \dim_{k}\rmH^{1}(F_v, M^{\dagger}) = [F_v:\QQ_p]\, d$, as desired.

    Finally, since $S \supseteq S_p(F)$, the restriction map from $\rmH^{0}(G_{F,S}, M)$ to $\rmH^{0}(F_v, M)$ at a place $v \mid p$ is injective, so the global invariants of $M$, and likewise of $M^{\dagger}$, vanish.
\end{proof}

\begin{lemma}[Enlargement of support]\label{lem:support-F}
Let $S_0 \subseteq U \subseteq U'$ be finite sets of places of $F$, and let $E$ be either $F$, or $E_{\frq,n}$ for an admissible pair $(\frq,n)$ with $\frq\in U$. Put $\Sigma=U'\sminus U$ and $X=\TT_E$.
\begin{enumerate}[label = \rm (\arabic*)]
    \item There is a distinguished triangle of perfect $\Lambda_E$-complexes
    \begin{equation} \label{eq:remove-S-triangle}
    \RG_\Iw(E,U,T) \xrightarrow{\inf} \RG_\Iw(E,U',T) \rightarrow \bigoplus_{v\in\Sigma}\RG(\kappa(v), X(-1))[-1] \rightarrow +1,
    \end{equation}
    where $\kappa(v)$ is the residue field of $v$, and $\RG(\kappa(v),X(-1))$ is represented by the complex $\left[X(-1)\xrightarrow{\Fr_v-1}X(-1)\right]$ in degrees $0$ and $1$.
    \item Inflation induces a canonical quasi-isomorphism
    \[
    \inf_{U,U'}\colon \RG_\Iw(E,U,T)_D \xrightarrow{\sim} \RG_\Iw(E,U',T)_D,
    \]
    of $D$-complexes if $E=F$, and of $R_{\frq,n}$-complexes if $E=E_{\frq,n}$.
    \item These quasi-isomorphisms are transitive: $\inf_{U',U''} \circ \inf_{U,U'} = \inf_{U,U''}$.
\end{enumerate}
\end{lemma}

\begin{proof}
(1) Every $v\in\Sigma$ is a finite prime outside $S_0$, so $v\nmid p$ and $T$ is unramified at $v$. Also $E$ is unramified at $v$, because it is ramified only at $\frq\in U$. Hence the finite free $\Lambda_E$-module $X$ is unramified at $v$. Write $\Fr_v$ for an arithmetic Frobenius at $v$, and consider the \emph{unramified local complex} $\RG_{\ur}(F_v, X) := \RG(\kappa(v), X)$. By \cite[Proposition 7.8.8 (i)]{Ne} there is a distinguished triangle, the change-of-support triangle,
\[
 \RG(G_{F,U}, X) \xrightarrow{\inf} \RG(G_{F,U'}, X) \rightarrow \bigoplus_{v\in\Sigma}\Cone\left(\RG_{\ur}(F_v, X) \rightarrow \RG(F_v, X) \right) \rightarrow +1,
\]
where the maps in the cones are induced by $G_{F_v} \twoheadrightarrow G_{\kappa(v)}$. Since $X$ is unramified at $v\nmid p$, the computation in \cite[Section 7.2]{Ne} gives
\[
 \Cone\left(\RG_{\ur}(F_v, X) \rightarrow \RG(F_v, X) \right) \simeq \RG(\kappa(v), X(-1))[-1].
\]
Finally, $G_{\kappa(v)}\simeq\hatZZ$ is procyclic, topologically generated by $\Fr_v$, and $X(-1)$ is a compact module, so $\RG(\kappa(v),X(-1))$ is represented by $\left[X(-1)\xrightarrow{\Fr_v-1}X(-1)\right]$. This proves (1).

(2) By (1), it suffices to show that $\Fr_v-1$ is invertible on the finite free $D$-module $X(-1)_D=X(-1)\otimes_\Lambda D$ for every $v\in\Sigma$. Modulo $\varpi$, this module becomes $\barT(-1)\otimes_{\FF} k[\Delta_E]$, where the second factor carries the inverse of the character $G_{F,U'}\rightarrow k[\Delta_E]^{\times}$ induced by $\Psi_E$. The image of $G_{F,U'}$ in $\Aut(\barT(-1))\times\Delta_E$ is finite, so we can choose $m \geq 1$ such that $\Fr_v^{m}$ acts trivially on $\barT(-1)$ and has trivial image in $\Delta_E$. Then $\Fr_v^{m}$ acts on this module by the scalar $\barPsi(\Fr_v)^{-m} = \barPsi([v])^{-m}$. As shown in the proof of Lemma \ref{lem:local}, $[v] \in \Gamma$ is not the identity, so that $\barPsi([v])^{m} \neq 1$ in $k^{\times}$ by \eqref{eq:Psi-infinite-order}. Hence $\Fr_v^{m}-1$ is invertible over $k$, and the factorization
\[
 \Fr_v^{m}-1 = (\Fr_v - 1)(1+\Fr_v + \cdots + \Fr_v^{m-1})
\]
shows that $\Fr_v - 1$ is invertible over $k$. So the determinant of $\Fr_v-1$ on $X(-1)_D$ has nonzero reduction modulo $\varpi$, hence it is a unit of the local ring $D$, and $\Fr_v-1$ is invertible on $X(-1)_D$. Thus the third term of \eqref{eq:remove-S-triangle} becomes acyclic after $-\Lten_\Lambda D$, and the inflation map becomes a quasi-isomorphism.

(3) This follows from the property of inflation maps.
\end{proof}

\begin{proposition}\label{prop:basechange}
For every admissible pair $(\frq,n)$, there is a canonical isomorphism
\begin{equation}\label{eq:basechange}
 \RG_\Iw(E_{\frq,n},S_\frq,T)_D\Lten_{R_{\frq,n},\aug} D\simeq  \RG_\Iw(F,S,T)_D,
\end{equation}
where $\aug: R_{\frq,n}\rightarrow D$ is the augmentation map.
\end{proposition}

\begin{proof}
    The canonical isomorphism \eqref{eq:basechange} is given by the composition of the following two canonical isomorphisms
    \begin{equation} \label{eq:base-change-two-isom}
    \RG_\Iw(E_{\frq,n},S_\frq,T)_D \Lten_{R_{\frq,n}} D \xrightarrow{\sim} \RG(G_{F,S_\frq}, \TT) \Lten_{\Lambda} D \xleftarrow{\sim} \RG_\Iw(F,S,T)_D = \RG(G_{F,S}, \TT) \Lten_{\Lambda} D.
    \end{equation}
    The first one is the localization of derived base change \eqref{eq:derived-base-change} along $\aug\colon\Lambda[G_{\frq,n}]\rightarrow\Lambda$, since $\aug$ maps $\Psi_{\frq,n}$ to $\Psi$ and therefore $\TT_{\frq,n} \otimes_{\Lambda[G_{\frq,n}], \aug} \Lambda \simeq \TT$. The second one is Lemma \ref{lem:support-F}(2) for $E=F$, $U = S$ and $U' = S_\frq$.
\end{proof}
    
\begin{remark} \label{rem:basechange-cor}
    We describe \eqref{eq:basechange} on cohomology. Write $\cor_{\frq,n,\Iw}\colon\rmH^1_\Iw(E_{\frq,n},S_\frq,T)\rightarrow\rmH^1_\Iw(F,S_\frq,T)$ for the map $\cor_{E_{\frq,n}/F,\Iw}$ of Proposition \ref{prop:tower}(2) with $U=S_\frq$, and let
    \[
    \cor_{\frq,n}^{D}\colon \rmH^{1}_\Iw(E_{\frq,n},S_\frq,T)_D \rightarrow \rmH^{1}_\Iw(F,S_\frq,T)_D,\qquad \iota^{\frq}\colon \rmH^{1}_\Iw(F,S,T)_D \xrightarrow{\sim} \rmH^{1}_\Iw(F,S_\frq,T)_D
    \]
    be the localization of $\cor_{\frq,n,\Iw}$ and the change-of-support isomorphism induced by the second isomorphism in \eqref{eq:base-change-two-isom}, respectively. By Proposition \ref{prop:tower}(2) for $\aug$, the first isomorphism in \eqref{eq:base-change-two-isom}, composed with the canonical map to the derived tensor product, induces $\cor_{\frq,n}^D$ on $\rmH^1$. Hence the map
    \[
    \rmH^{1}_\Iw(E_{\frq,n},S_\frq,T)_D \rightarrow \rmH^{1}(\RG_\Iw(E_{\frq,n},S_\frq,T)_D \Lten_{R_{\frq,n}} D) \xrightarrow[\eqref{eq:basechange}]{\sim} \rmH^{1}_\Iw(F,S,T)_D
    \]
    is the composite $(\iota^{\frq})^{-1} \circ \cor_{\frq,n}^{D}$.
\end{remark}

\subsection{Minimal complexes}\label{sec:minimal-complexes}
We first recall minimal complexes over a general local ring. The result will be applied to $D$ and $R_{\frq,n}$ in Proposition \ref{prop:minimal}, and to $\Lambda_E$ in Lemma \ref{lem:integral-models}. Two-term models are defined in Section \ref{sec:alt-cycles}.

\begin{lemma}[Minimal complexes]\label{lem:minimal-complex}
Let $R_0$ be a noetherian local ring with maximal ideal $\frm_0$ and residue field $k_0$, and let $C\in\bfD(R_0)$ be a perfect complex.
\begin{enumerate}[label = \rm (\arabic*)]
    \item $C$ is represented by a bounded complex $P^\bullet$ of finite free $R_0$-modules whose differentials have entries in $\frm_0$. We call such a complex \emph{minimal}. It satisfies $\rmH^i(C\Lten_{R_0}k_0)=P^i\otimes_{R_0}k_0$, and hence $\rank_{R_0}P^i=\dim_{k_0}\rmH^i(C\Lten_{R_0}k_0)$.
    \item If $\rmH^i(C\Lten_{R_0}k_0)=0$ for $i\neq1,2$, then $C$ has a two-term model $[P^1\xrightarrow{B}P^2]$ which is minimal. In particular $\rmH^1(C)=\ker B$, $\rmH^2(C)=\coker B$ and $\rmH^i(C)=0$ for $i\neq1,2$.
    \item Let $R_0\rightarrow R_0'$ be a local homomorphism of noetherian local rings. If $P^\bullet$ is minimal and represents $C$, then $P^\bullet\otimes_{R_0}R_0'$ is minimal and represents $C\Lten_{R_0}R_0'$.
    \item Every isomorphism in $\bfD(R_0)$ between two minimal complexes is represented by an isomorphism of complexes.
\end{enumerate}
\end{lemma}
\begin{proof}
    (1) Since $C$ is perfect, it is represented by a bounded complex $P^{\bullet}$ of finite free $R_0$-modules. If a matrix of a differential has a unit entry, invertible row and column operations isolate a map $R_0 \xrightarrow{\id} R_0$. Because consecutive differentials compose to zero, this pair splits off as a contractible direct summand. Remove it and repeat. The total number of free generators decreases, so this procedure terminates, and in the resulting complex every differential has entries in $\frm_0$. After applying $-\otimes_{R_0}k_0$ all differentials become zero, which gives the last assertion.

    (2) By (1) we have $P^i=0$ for $i\neq1,2$.

    (3) The complex $P^\bullet\otimes_{R_0}R_0'$ computes the derived tensor product, and $\frm_0$ maps into the maximal ideal of $R_0'$.

    (4) Let $P^{\bullet}$ and $Q^{\bullet}$ be minimal. An isomorphism between them in $\bfD(R_0)$ is represented by a homotopy equivalence $f: P^{\bullet} \rightarrow Q^{\bullet}$, with homotopy inverse $g$, because both are bounded complexes of projective modules. Reduce modulo $\frm_0$. All differentials become zero, so the homotopies $gf \simeq \id$ and $fg \simeq \id$ become equalities, and $f^{i}\otimes k_0$ is an isomorphism for every $i$. As $P^{i}$ and $Q^{i}$ are finite free over the local ring $R_0$, Nakayama's lemma implies that each $f^{i}$ is an isomorphism.
\end{proof}

\begin{proposition}\label{prop:minimal}
Let $(\frq,n)$ be an admissible pair, and $\aug: R_{\frq,n} \rightarrow D$ be the augmentation homomorphism. Then we have the following.
\begin{enumerate}[label = \rm (\arabic*)]
    \item The $D$-complex $\RG_\Iw(F,S,T)_D$ is quasi-isomorphic to a $D$-complex of finite free $D$-modules, concentrated in degrees $1$ and $2$. Moreover, $\rmH^{1}_\Iw(F,S,T)_D$ is a finite free $D$-module and $\rmH^{2}_\Iw(F,S,T)_D$ is a finitely generated $D$-module.
    \item Write
    \begin{equation}\label{eq:smithY}
    \rmH^{2}_\Iw(F,S,T)_D \simeq D^q\oplus\bigoplus_{i=1}^{h}D/\varpi^{a_i}D,\qquad 1\leq a_1\leq\cdots\leq a_h,
\end{equation}
by the structure theorem over the discrete valuation ring $D$. Then $\rank_{D} \rmH^{1}_\Iw(F,S,T)_D = r+q$, and there is a quasi-isomorphism
\begin{equation}\label{eq:smithB}
 \RG_\Iw(F,S,T)_D\simeq \left[D^{h+q+r}\xrightarrow{B_0}D^{h+q} \right],\quad
B_0=\begin{bmatrix}\diag[\varpi^{a_1},\ldots,\varpi^{a_h}]&0\\0&0\end{bmatrix},
\end{equation}
where the last $q$ rows and the last $q+r$ columns of $B_0$ are zero.
\item Each $\RG_\Iw(E_{\frq,n},S_\frq,T)_D$ is isomorphic to an $R_{\frq,n}$-complex $\left[R_{\frq,n}^{h+q+r}\xrightarrow{B_{\frq,n}}R_{\frq,n}^{h+q}\right]$ whose image under the augmentation map $\aug$ is the $D$-complex \eqref{eq:smithB} under the canonical isomorphism \eqref{eq:basechange}.
\end{enumerate}
\end{proposition}

\begin{proof}
    (1) By \eqref{eq:resbase} we have $\RG_\Iw(F,S,T)_D \Lten_{D} k \simeq \RG(G_{F,S}, M)$. Lemma \ref{lem:local} gives $\rmH^{0}(G_{F,S}, M) = 0$. For $i\geq3$, we have $\rmH^i(G_{F,S},M)=0$. Indeed, as in the proof of Proposition~\ref{prop:base-change-to-k}(1), every continuous cochain with values in $M$ takes values in some $t^{-m}M_{\barLambda}$, so $\rmH^i(G_{F,S},M)=\varinjlim_m\rmH^i(G_{F,S},t^{-m}M_{\barLambda})$, because filtered colimits are exact. Each $t^{-m}M_{\barLambda}\simeq M_{\barLambda}$ is a compact pro-$p$ module, and $G_{F,S}$ has $p$-cohomological dimension two since $p$ is odd and $S \supseteq S_p(F) \cup S_\infty(F)$. So $\RG(G_{F,S}, M)$ has cohomology only in degrees $1$ and $2$, and Lemma \ref{lem:minimal-complex}(2) gives a minimal complex
    \begin{equation} \label{eq:two-term-C}
    \RG_\Iw(F,S,T)_D \simeq \left[ P^1 \xrightarrow{B} P^{2} \right],
    \end{equation}
    with $\rmH^{1}_\Iw(F,S,T)_D = \ker B$, $\rmH^{2}_\Iw(F,S,T)_D = \coker B$ and
    \begin{equation} \label{eq:reduced-to-k-use-step3}
    \rmH^{i}(\RG_\Iw(F,S,T)_D \Lten_{D} k) = P^{i} \otimes_{D} k.
    \end{equation}
    Since $D$ is a DVR, the submodule $\ker B$ of $P^1$ is free. This proves (1).

    (2) By \eqref{eq:reduced-to-k-use-step3} and \eqref{eq:resbase}, $\rank_D P^{i} = \dim_k \rmH^{i}(G_{F,S}, M)$. Proposition \ref{prop:base-change-to-k}(2) for $\calG=G_{F,S}$ and Tate's global Euler characteristic formula for the finite module $\barT$ give
    \begin{align*}
    - \rank_{D} P^{1} + \rank_{D} P^2 &= \sum_{i} (-1)^{i} \dim_{k} \rmH^{i}(G_{F,S}, M) = \sum_{i} (-1)^{i} \dim_{\FF} \rmH^{i}(G_{F,S}, \barT) \\ &= \sum_{v \mid \infty} \dim_{\FF} \rmH^{0}(F_v, \barT) - [F:\QQ]\, d = -r,
    \end{align*}
    where the last equality is the definition of $r = r_F(T)$, and we use that $p$ is odd, so that the archimedean terms in Tate's formula are the ordinary invariants. (For $F = \QQ$ this reads $\dim_{\FF} \barT^{c=1} - \dim_{\FF} \barT = -\dim_{\FF} \barT^{c=-1} = -r$.) Since $D$ is a DVR, we can choose $D$-bases in \eqref{eq:two-term-C} that diagonalize $B$. Denote by $h$ the rank of $B$ over $K$, and put $N_1 := \rank_{D} P^{1}$ and $N_2 := \rank_{D} P^{2}$. Since $P^{\bullet}$ is minimal, every nonzero diagonal entry lies in $\varpi D$, so after absorbing units, we assume that the nonzero block of $B$ is $\diag[\varpi^{a_1}, \ldots, \varpi^{a_h}]$ with $1\leq a_1\leq\cdots\leq a_h$. There are $q := N_2-h$ zero rows. Hence
    \[
    \rmH^{2}_\Iw(F,S,T)_D = \coker B \simeq D^{N_2-h} \oplus \bigoplus_{i=1}^{h} D/\varpi^{a_i} D,
    \]
    and $\rmH^{1}_\Iw(F,S,T)_D=\ker B$ is free of rank $N_1-h=r+q$, since $N_1-N_2=r$. Therefore $N_1 = h+q+r$ and $N_2 = h+q$, which proves (2).

    (3) We write $R = R_{\frq,n}$ and $G = G_{\frq,n}$ for simplicity. The ring $R = D[G]$ is local with residue field $k$, and $\aug\colon R\rightarrow D$ is a local homomorphism. By Proposition \ref{prop:basechange},
    \begin{equation} \label{eq:base-change-Cnl-to-k}
    \RG_\Iw(E_{\frq,n},S_\frq,T)_D \Lten_{R} k \simeq \RG_\Iw(F,S,T)_D \Lten_D k.        
    \end{equation}
    So by Lemma \ref{lem:minimal-complex}(1),(2) and \eqref{eq:reduced-to-k-use-step3}, the perfect $R$-complex $\RG_\Iw(E_{\frq,n},S_\frq,T)_D$ is represented by a minimal complex $P_{\frq,n}^{\bullet}$ concentrated in degrees $1$ and $2$, of ranks $h+q+r$ and $h+q$. We write its differential matrix as $B_{\frq,n}$. By Lemma \ref{lem:minimal-complex}(3), $\aug(P_{\frq,n}^\bullet)$ is a minimal $D$-complex representing $\RG_\Iw(E_{\frq,n},S_\frq,T)_D \Lten_{R} D$. By Lemma \ref{lem:minimal-complex}(4), the canonical isomorphism \eqref{eq:basechange} is then represented by an isomorphism of complexes
    \[
    \aug(P_{\frq,n}^\bullet) \xrightarrow{\ \sim\ } \left[P^1 =D^{h+q+r}\xrightarrow{B_0} P^2 = D^{h+q} \right] \text{ in \eqref{eq:smithB}}.
    \]
    It is given by matrices $\calA_1 \in \GL_{h+q+r}(D)$ and $\calA_{2} \in \GL_{h+q}(D)$, which also lie in the corresponding general linear groups over $R$ via the inclusion $D \hookrightarrow R$ of constant terms. Applying these changes of bases to $P_{\frq,n}^\bullet$, the resulting $R$-complex has augmentation \emph{equal} to the complex in \eqref{eq:smithB}. This proves (3).
\end{proof}

\begin{lemma}\label{lem:smith-ranks}
Let $h,q$ and $a_1,\ldots,a_h$ be as in Proposition~\ref{prop:minimal}(2).
\begin{enumerate}[label=\textup{(\arabic*)}]
\item $\rank_\Lambda\rmH^1_\Iw(F,S,T)=r+q$ and $\rank_\Lambda\rmH^2_\Iw(F,S,T)=q$.
\item The following are equivalent: $\rmH^2_\Iw(F,S,T)$ is a torsion $\Lambda$-module; $q=0$; $\rmH^{2}_\Iw(F,S,T)_D$ has finite length.
\item If these conditions hold, then $\rmH^{1}_\Iw(F,S,T)_D$ is free of rank $r$, $B_0=[\diag(\varpi^{a_1},\ldots,\varpi^{a_h})\mid0_{h\times r}]$, and
\[
 \length_D\rmH^{2}_\Iw(F,S,T)_D=a_1+\cdots+a_h,\qquad \Fitt_D^0\left(\rmH^{2}_\Iw(F,S,T)_D\right)=\varpi^{a_1+\cdots+a_h}D .
\]
\end{enumerate}
\end{lemma}
\begin{proof}
(1) Since $D$ is a localization of $\Lambda$, we have $K=\Frac(D)$ and $\rmH^i_\Iw(F,S,T)_K=\rmH^{i}_\Iw(F,S,T)_D\otimes_DK$. By Proposition~\ref{prop:minimal}(1),(2), $\rmH^{1}_\Iw(F,S,T)_D\simeq D^{r+q}$ and $\rmH^{2}_\Iw(F,S,T)_D\simeq D^q\oplus\bigoplus_{i=1}^hD/\varpi^{a_i}D$. Taking dimensions over $K$ gives (1).

(2) By (1), $\rmH^2_\Iw(F,S,T)$ is torsion if and only if $q=0$. By the structure of $\rmH^{2}_\Iw(F,S,T)_D$ just recalled, it has finite length if and only if $q=0$.

(3) The first two assertions are (1) and \eqref{eq:smithB} with $q=0$. The module $D/\varpi^aD$ has length $a$, which gives the length. The matrix $B_0$ presents $\rmH^{2}_\Iw(F,S,T)_D=\coker B_0$. Its only nonzero $h\times h$ minor is formed by the first $h$ columns and equals $\varpi^{a_1+\cdots+a_h}$. Fitting ideals do not depend on the presentation, which gives the last equality.
\end{proof}

\subsection{Integral models in the cyclotomic tower}\label{sec:integral-models}

An Euler system provides classes only at the finite layers $EF_m$. In this
subsection we show that these can be glued, integrally, into a class over
$\Lambda_E$, namely
\[
\bid{\Lambda_E}{j}\rmH^1_\Iw(E,U,T)\simeq\varprojlim_m
\bid{\Lambda_{E,m}}{j}\rmH^1(G_{EF_m,U},T),
\]
see Lemma~\ref{lem:bidual-iwasawa-comparison}. The tool is a two-term model over $\Lambda_E$ which specializes to every layer.

\emph{Throughout this subsection we assume $\rmH^0(F,\barT)=0$.} This hypothesis replaces the vanishing of $\rmH^0(G_{F,S},M)$, which holds for every $T$ by Lemma \ref{lem:local} and gives the models over $D$ and $R_{\frq,n}$ in Proposition \ref{prop:minimal}. It is needed here because we work before localization at $(\varpi)$. It is automatic if $\barT$ is absolutely irreducible and $d\geq2$.

The field $E$ and the set $U$ are as fixed at the beginning of this section. For a complex $[P\xrightarrow{B}Q]$ of $\Lambda_E$-modules we write $B_m\colon P_m\rightarrow Q_m$ for its base change along $\pi_m\colon\Lambda_E\rightarrow\Lambda_{E,m}$, and $\aug(B)\colon\aug(P)\rightarrow\aug(Q)$ for its base change along $\aug\colon\Lambda_E\rightarrow\Lambda$.

\begin{lemma}\label{lem:integral-models}
Let $E$ and $U$ be as above.
\begin{enumerate}[label=\textup{(\arabic*)}]
\item The complex $\RG(G_{F,U},\TT_E)$ admits a two-term model $(P,Q,B,\alpha)$ over $\Lambda_E$. It induces an isomorphism $\kappa\colon\ker B\simeq\rmH^1_\Iw(E,U,T)$.
\item For every $m\geq0$, the complex $[P_m\xrightarrow{B_m}Q_m]$ is, via $\alpha$, a two-term model of $\RG(G_{EF_m,U},T)$ over $\Lambda_{E,m}$. It induces an isomorphism $\kappa_m\colon\ker B_m\simeq\rmH^1(G_{EF_m,U},T)$. Under these isomorphisms:
\begin{itemize}
\item applying $\pi_m$ to coordinates is the projection $\rmH^1_\Iw(E,U,T)\rightarrow\rmH^1(G_{EF_m,U},T)$;
\item applying $\pi_{m+1,m}$ to coordinates is the corestriction $\cor_{EF_{m+1}/EF_m}$.
\end{itemize}
\item The complex $[\aug(P)\xrightarrow{\aug(B)}\aug(Q)]$ is, via $\alpha$, a two-term model of $\RG(G_{F,U},\TT)$ over $\Lambda$, and its base change to layer $m$ is $\aug_m(B_m)$. Under the isomorphisms of \textup{(1)} and \textup{(2)} for $E$ and for $F$:
\begin{itemize}
\item applying $\aug$ to coordinates, $\ker B\rightarrow\ker\aug(B)$, is $\cor_{E/F,\Iw}$;
\item applying $\aug_m$ to coordinates, $\ker B_m\rightarrow\ker\aug_m(B_m)$, is $\cor_{EF_m/F_m}$.
\end{itemize}
\item Let $U\subseteq U'$ be two such sets, and let $(P,Q,B,\alpha)$ and $(P',Q',B',\alpha')$ be two-term models for $U$ and $U'$. Then inflation $\RG(G_{F,U},\TT_E)\rightarrow\RG(G_{F,U'},\TT_E)$ is represented by a morphism of complexes $\phi\colon[P\rightarrow Q]\rightarrow[P'\rightarrow Q']$, and $\phi_m:=\phi\otimes\Lambda_{E,m}$ represents inflation at the layer $m$. On kernels, $\phi^1$ induces inflation $\rmH^1_\Iw(E,U,T)\rightarrow\rmH^1_\Iw(E,U',T)$, and $\phi^1_m$ induces inflation $\rmH^1(G_{EF_m,U},T)\rightarrow\rmH^1(G_{EF_m,U'},T)$.
\end{enumerate}
\end{lemma}
\begin{proof}
(1) Since $\Psi_E$ becomes trivial modulo the maximal ideal of $\Lambda_E$, derived base change along $\Lambda_E\rightarrow\FF$ gives $\RG(G_{F,U},\TT_E)\Lten_{\Lambda_E}\FF\simeq\RG(G_{F,U},\barT)$. Its cohomology vanishes in degree $0$ by hypothesis, and in degrees $i\geq3$ because $p$ is odd and $U\supseteq S_p(F)\cup S_\infty(F)$. So Lemma \ref{lem:minimal-complex}(2) gives the model. The isomorphism $\kappa$ is $\rmH^1(\alpha)$ followed by Proposition \ref{prop:tower}(1).

(2), (3) Let $f\colon\Lambda_E\rightarrow A''$ be $\pi_m$ or $\aug$. Since $P$ and $Q$ are free, $[P\otimes_fA''\rightarrow Q\otimes_fA'']$ computes the derived tensor product. So $\alpha\Lten_fA''$ followed by derived base change \eqref{eq:derived-base-change} makes it a two-term model of $\RG(G_{F,U},\TT_E\otimes_fA'')$, and applying $f$ to coordinates represents reduction of coefficients along $f$. The same holds for $\pi_{m+1,m}$ and $\aug_m$, starting from $[P_{m+1}\rightarrow Q_{m+1}]$ and $[P_m\rightarrow Q_m]$. The two descriptions at layer $m$ in (3) agree because $\aug_m\circ\pi_m=\pi_m\circ\aug$. The maps on kernels are now given by Proposition \ref{prop:tower}(1) and (2).

(4) Since $[P\rightarrow Q]$ is a bounded complex of projective modules, the morphism $\alpha'^{-1}\circ\inf\circ\alpha$ in $\bfD(\Lambda_E)$ is represented by a morphism of complexes $\phi$. The remaining assertions follow from Proposition \ref{prop:tower}(3).
\end{proof}

For $E=E_{\frq,n}$ and $U=S_\frq$, the maps in (3) are the map $\cor_{\frq,n,\Iw}$ of Remark \ref{rem:basechange-cor} and the corestrictions $\cor_{E_{\frq,n}F_m/F_m}$. The maps on kernels in (4) are determined by inflation, so they do not depend on the choice of $\phi$.

\begin{lemma}\label{lem:bidual-iwasawa-comparison}
Let $E$ and $U$ be as above and let $j\geq1$. Choose a two-term model as in Lemma~\textup{\ref{lem:integral-models}(1)}.
\begin{enumerate}[label=\textup{(\arabic*)}]
\item The maps $\varepsilon_B\circ\bid{\Lambda_E}{j}(\kappa)^{-1}$ and $\varepsilon_{B_m}\circ\bid{\Lambda_{E,m}}{j}(\kappa_m)^{-1}$ are isomorphisms
\[
 \bid{\Lambda_E}{j}\rmH^1_\Iw(E,U,T)\xrightarrow{\sim}\mathrm{Alt}^j(B),\qquad
 \bid{\Lambda_{E,m}}{j}\rmH^1(G_{EF_m,U},T)\xrightarrow{\sim}\mathrm{Alt}^j(B_m).
\]
\item Applying $\pi_{m+1,m}$ to coordinates maps $\mathrm{Alt}^j(B_{m+1})$ into $\mathrm{Alt}^j(B_m)$. Under \textup{(1)} it induces a map
\[
 \nu_m\colon\bid{\Lambda_{E,m+1}}{j}\rmH^1(G_{EF_{m+1},U},T)\rightarrow\bid{\Lambda_{E,m}}{j}\rmH^1(G_{EF_m,U},T).
\]
By Lemma~\ref{lem:bidual-basic}(1),(2), the rationalization $-\otimes_\calO L$ of the $m$-th bidual is $\bigwedge^j_{\Lambda_{E,m}\otimes L}\rmH^1(G_{EF_m,U},V)$. The map $\nu_m$ is the unique map whose rationalization is the $j$-th exterior power of corestriction,
\begin{equation}\label{eq:nu-rational}
 y_1\wedge\cdots\wedge y_j\mapsto\cor_{EF_{m+1}/EF_m}(y_1)\wedge\cdots\wedge\cor_{EF_{m+1}/EF_m}(y_j).
\end{equation}
In particular, the $j$-th exterior power of corestriction preserves the integral exterior biduals.
\item Applying $\pi_m$ to coordinates induces maps
\[
 \rho_m\colon\bid{\Lambda_E}{j}\rmH^1_\Iw(E,U,T)\rightarrow\bid{\Lambda_{E,m}}{j}\rmH^1(G_{EF_m,U},T)
\]
with $\nu_m\circ\rho_{m+1}=\rho_m$, and the induced map
\begin{equation}\label{eq:bidual-iwasawa-comparison}
 (\rho_m)_m\colon\bid{\Lambda_E}{j}\rmH^1_\Iw(E,U,T)\xrightarrow{\ \sim\ }\varprojlim_m\left(\bid{\Lambda_{E,m}}{j}\rmH^1(G_{EF_m,U},T),\ \nu_m\right)
\end{equation}
is an isomorphism.
\item The maps $\nu_m$ and $\rho_m$ do not depend on the choice of the model.
\item If $U\subseteq U'$, then $\rho_m\circ\bid{\Lambda_E}{j}(\inf)=\bid{\Lambda_{E,m}}{j}(\inf)\circ\rho_m$, where the inflation maps are the ones on $\rmH^1_\Iw$ and on $\rmH^1(G_{EF_m,-},T)$.
\end{enumerate}
\end{lemma}
\begin{proof}
(1) This is Lemma~\ref{lem:alt-cycles}(1). For the Iwasawa level take $\Lambda_0=\Lambda$ and $G_0=\Delta_E$; for the layer $m$ take $\Lambda_0=\calO$ and $G_0=\Delta_E\times\Gamma_m$.

(2) Since $B_m=\pi_{m+1,m}(B_{m+1})$, the first assertion is Lemma~\ref{lem:alt-functorial}(1). By Lemma~\ref{lem:alt-cycles}(2) with $K_0=L$, $\mathrm{Alt}^j(B_{m+1})\otimes_\calO L$ is the $j$-th exterior power of $(\ker B_{m+1})_L$. On a pure wedge $y_1\wedge\cdots\wedge y_j$ of elements of $(\ker B_{m+1})_L$, coordinatewise projection gives $\pi_{m+1,m}(y_1)\wedge\cdots\wedge\pi_{m+1,m}(y_j)$. By Lemma~\ref{lem:integral-models}(2), $\pi_{m+1,m}$ on kernels is corestriction. So the rationalization of $\nu_m$ is \eqref{eq:nu-rational}. Uniqueness holds because the target of $\nu_m$ is $\calO$-torsion-free (Lemma~\ref{lem:bidual-basic}(3)).

(3) The relation $\nu_m\circ\rho_{m+1}=\rho_m$ follows from $\pi_{m+1,m}\circ\pi_{m+1}=\pi_m$ and Lemma~\ref{lem:alt-functorial}(1). Choose a basis $(e_1,\ldots,e_N)$ of $P$. Then $\bigwedge^j_{\Lambda_E}P$ is free on the wedges $e_I$, and $\bigwedge^j_{\Lambda_{E,m}}P_m$ is free on their images. Since $\Lambda_E=\varprojlim_m\Lambda_{E,m}$, coordinatewise projection gives isomorphisms
\[
 \bigwedge^j_{\Lambda_E}P\xrightarrow{\sim}\varprojlim_m\bigwedge^j_{\Lambda_{E,m}}P_m,\qquad \bigwedge^{j-1}_{\Lambda_E}P\xrightarrow{\sim}\varprojlim_m\bigwedge^{j-1}_{\Lambda_{E,m}}P_m.
\]
Write $\pi_{m*}$ for these projections. For every row $\beta_i$ of $B$ we have $\iota_{\beta_i\otimes1}(\pi_{m*}x)=\pi_{m*}(\iota_{\beta_i}x)$. Hence $x\in\mathrm{Alt}^j(B)$ if and only if $\pi_{m*}x\in\mathrm{Alt}^j(B_m)$ for every $m$, and every compatible family of alternating cycles comes from a unique element of $\mathrm{Alt}^j(B)$. Thus $\mathrm{Alt}^j(B)\simeq\varprojlim_m\mathrm{Alt}^j(B_m)$. Combined with \textup{(1)}, this gives \eqref{eq:bidual-iwasawa-comparison}.

(4), (5) Let $U\subseteq U'$, choose two-term models for $U$ and $U'$, and write $\nu_m,\rho_m$ and $\nu'_m,\rho'_m$ for the maps defined by them. Let $\phi$ and $\phi_m$ be as in Lemma~\ref{lem:integral-models}(4). By that lemma and Lemma~\ref{lem:alt-functorial}(2), the maps $\bigwedge^j\phi^1$ and $\bigwedge^j\phi^1_m$ correspond under \textup{(1)} to $\bid{\Lambda_E}{j}(\inf)$ and $\bid{\Lambda_{E,m}}{j}(\inf)$. Since $\phi_m=\phi\otimes\Lambda_{E,m}$, they commute with $\pi_m$ and $\pi_{m+1,m}$ on coordinates. Hence
\[
 \rho'_m\circ\bid{\Lambda_E}{j}(\inf)=\bid{\Lambda_{E,m}}{j}(\inf)\circ\rho_m,\qquad
 \nu'_m\circ\bid{\Lambda_{E,m+1}}{j}(\inf)=\bid{\Lambda_{E,m}}{j}(\inf)\circ\nu_m.
\]
For $U=U'$ inflation is the identity, and this is (4). By (4) the first identity is (5).
\end{proof}

\subsection{Duality theorems}\label{sec:duality}

We next introduce the global Poitou--Tate duality and the local Tate duality in this setting. Let $N$ be a finite free $\barLambda$-module with continuous $G_{F,S}$-action. The \emph{local cohomology complex} of $N$ at a finite place $v$ is
\[
\RG(F_v, N) := \RG_{\cts}(G_{F_v}, N),
\]
and the \emph{compact-support cohomology complex} is defined to be the mapping fibre
\begin{equation} \label{eq:defn_RGc}
\RGc(G_{F,S}, N) := \Cone \left( \RG(G_{F,S}, N) \xrightarrow{(\res_v)_{v \in S_{\rmf}}} \bigoplus_{v \in S_{\rmf}} \RG(F_v, N)\right)[-1],
\end{equation}
where $S_{\rmf}$ is the set of finite places in $S$ and $\res_v$ are restriction maps. Since $p$ is odd, the Tate-modified cohomology at the archimedean places of $F$ vanishes for the coefficients considered here, so it is enough to use the finite places in the definition of $\RGc$. It fits into the distinguished triangle
\[
\RGc(G_{F,S}, N) \rightarrow \RG(G_{F,S}, N) \rightarrow \bigoplus_{v \in S_{\rmf}} \RG(F_v, N) \rightarrow +1.
\]
We put $N^{\dagger} = \Hom_{\barLambda}(N,\barLambda)(1)$. Then we have the following duality theorems.

\begin{theorem}[Duality theorems]\label{thm:duality}
    We put $N_{k} := N \otimes_{\barLambda} k$. There are canonical quasi-isomorphisms as follows.
    \begin{enumerate}[label = \rm (\arabic*)]
        \item (Local Tate duality) We have
        \[
        \RG(F_v, N) \simeq \RHom_{\barLambda}(\RG(F_v, N^{\dagger}), \barLambda)[-2], \quad \RG(F_v, N_k) \simeq \RHom_{k}(\RG(F_v, N_k^{\dagger}), k)[-2]
        \]
        \item (Global Poitou--Tate duality) We have
        \[
\RG(G_{F,S},N)\simeq\RHom_{\barLambda}(\RGc(G_{F,S},N^{\dagger}),\barLambda)[-3],
\]
 and
 \begin{equation} 
\label{eq:pt}
 \RG(G_{F,S},N_k)\simeq\RHom_k(\RGc(G_{F,S},N_k^{\dagger}),k)[-3].    
 \end{equation}
 
    \end{enumerate}
\end{theorem}

\begin{proof}
    For the results with $\barLambda$-coefficients, see \cite[Propositions 5.2.4(ii) and 5.4.3(ii)]{Ne}. To derive the result over $k = \FF((t))$, for $N_k = N \otimes_{\barLambda} k$, since the cohomology complexes appearing here are perfect, we may represent each of them by a bounded complex $P$ of finite projective $\barLambda$-modules. For a finite projective $\barLambda$-module $X$ one has $\Hom_{\barLambda}(X,\barLambda)\otimes_{\barLambda}k=\Hom_k(X\otimes_{\barLambda}k,k)$, so termwise
    \[
    \RHom_{\barLambda}(P,\barLambda) \otimes_{\barLambda} k \simeq \RHom_{k}(P \otimes_{\barLambda} k, k).
    \]
    The results then follow.
\end{proof}

\subsection{Residual Iwasawa cohomology groups} 
\label{sec:UW}
For $N\in\{M,M^\dagger\}$ and $i\geq1$ put
\[
\Sha^i_S(N)=\ker\left(\rmH^i(G_{F,S},N)\rightarrow\bigoplus_{v\in S_{\rmf}}\rmH^i(F_v,N)\right).
\]

\begin{lemma} \label{lem:Sha1-Sha2}
    We have $\Sha^1_S(M^\dagger)=\rmH^1_c(G_{F,S},M^\dagger)$ and $\Sha^2_S(M)=\rmH^2(G_{F,S},M)$.
\end{lemma}
\begin{proof}
    The triangle defining $\RGc$ gives an exact sequence
\[
 \bigoplus_{v\in S_{\rmf}} \rmH^0(F_v,M^\dagger)\rightarrow \rmH^1_c(G_{F,S},M^\dagger)\rightarrow
 \rmH^1(G_{F,S},M^\dagger)\rightarrow\bigoplus_{v\in S_{\rmf}} \rmH^1(F_v,M^\dagger).
\]
The first term vanishes by Lemma~\ref{lem:local} (there are no archimedean terms since $p$ is odd). This proves that $\Sha^1_S(M^\dagger)=\rmH^1_c(G_{F,S},M^\dagger)$. Moreover, by Lemma \ref{lem:local}, $\rmH^{2}(F_v,M)=0$ for all finite places of $F$, which implies that $\Sha_{S}^{2}(M) = \rmH^{2}(G_{F,S},M)$.
\end{proof}

Since $\rmH^3(G_{F,S},k(1))=0$, the long exact sequence identifies
\[
\rmH^3_c(G_{F,S}, k(1))=\coker\left(\rmH^2(G_{F,S}, k(1))\rightarrow\bigoplus_{v}\rmH^2(F_v,k(1))\right).
\]
Let $\inv_v: \rmH^2(F_v,k(1))\xrightarrow{\sim}k$ be the local invariant map. The \emph{trace map} $\tr: \rmH^3_c(G_{F,S}, k(1))\rightarrow k$ is the map with $\tr\circ\delta=\sum_v\inv_v$. This is the normalization of the pairing in \eqref{eq:pt}. 

\begin{lemma} \label{lem:cup-product-pairing}
There is a perfect pairing
\[
\lrangle{-,-}_{S}: \rmH^2(G_{F,S},M)\times\Sha^1_S(M^\dagger) \xrightarrow{\cup} \rmH^{3}_c(G_{F,S}, k(1)) \xrightarrow{\tr} k.
\]
\end{lemma}
\begin{proof}
    
More precisely, for a complex of $k$-vector spaces, $\Hom_{k}(-,k)$ is an exact functor, so
\[
\rmH^{j}(\RHom_{k}(\RGc(G_{F,S}, M^\dagger), k)) = \Hom_{k}(\rmH^{-j}(\RGc(G_{F,S}, M^\dagger)), k).
\]
Taking $\rmH^{2}$ in \eqref{eq:pt} gives
\begin{align*}
    \rmH^2(G_{F,S},M)&\simeq \rmH^{-1}\left(\RHom_k(\RGc(G_{F,S}, M^\dagger),k)\right)\\ &=\Hom_k\left(\rmH^1_c(G_{F,S},M^\dagger),k\right) \xrightarrow[\sim]{\text{Lemma \ref{lem:Sha1-Sha2}}} \Hom_k(\Sha_{S}^{1}(M^\dagger),k).
\end{align*}
By construction of \eqref{eq:pt}, this isomorphism sends $\alpha$ to $\beta\mapsto\tr(\alpha\cup\beta)$. 

For the perfectness of this pairing, note that $\rmH^2(G_{F,S},M)=P^2\otimes k$ is finite-dimensional, so $\Sha^1_S(M^\dagger)$ is finite-dimensional too. Then 
\[
\dim_k \rmH^2(G_{F,S}, M)= \dim_k \Sha^{1}_S(M^\dagger)^{\ast} =\dim_k \Sha^1_{S}(M^\dagger), 
\]
so the map $\Sha^1_S(M^\dagger)\rightarrow \rmH^2(G_{F,S},M)^*$ is injective between spaces of equal finite dimension, hence also an isomorphism. The pairing is therefore perfect.
\end{proof}

We can describe the pairing in Lemma \ref{lem:cup-product-pairing} explicitly using cocycles. Following the definition in \eqref{eq:defn_RGc}, for any $G_{F,S}$-module $N$, we put
\[
 C^n_c(G_{F,S},N)=C^n(G_{F,S},N)\oplus\bigoplus_{v\in S_{\rmf}}C^{n-1}(G_{F_v},N),\quad
 d\left(a,(c_v)_v\right)=\left(\partial a,\ (a|_{G_{F_v}}-\partial c_v)_v\right).
\]
This is the fibre of restriction map $C^\bullet(G_{F,S},N)\rightarrow\bigoplus_vC^\bullet(G_{F_v},N)$, so there is a long exact sequence
\[
 \rmH^{n-1}(G_{F,S},N) \rightarrow\bigoplus_{v} \rmH^{n-1}(F_v,N)\xrightarrow{\ \delta\ } \rmH^n_c(G_{F,S},N) \rightarrow \rmH^n(G_{F,S},N) \rightarrow \bigoplus_v \rmH^n(F_v,N),
\]
where $\delta[c]=[(0,c)]$.
A \emph{primitive} of a cocycle $c$ is a cochain $e$ of one degree lower with $\partial e=c$.
It exists if and only if the class of $c$ vanishes, and two primitives differ by a cocycle.

\begin{lemma}\label{lem:pairing-formula}
Let $\alpha\in Z^2(G_{F,S},M)$, and let $y\in Z^1(G_{F,S},M^\dagger)$ be a cocycle with class in $\Sha^1_S(M^\dagger)$, and for $v\in S_{\rmf}$ let $D_v\in M^\dagger$ be the unique primitive of $y|_{G_{F_v}}$, i.e.\ $\partial D_v=y|_{G_{F_v}}$ (it is unique because $\rmH^0(F_v,M^\dagger)=0$ by Lemma~\ref{lem:local}).
\begin{enumerate}[label=\rm(\arabic*)]
\item The cup product $\rmH^2(G_{F,S}, M)\times \rmH^1_c(G_{F,S}, M^\dagger)\rightarrow \rmH^3_c(G_{F,S}, k(1))$ is computed on cochains by
\[
 \alpha\cup\left(y,(D_v)_v\right)=\left(\alpha\cup y,\ (\alpha|_{G_{F_v}}\cup D_v)_v\right),
\]
where $(\alpha\cup y)(g_1,g_2,g_3)=\langle\alpha(g_1,g_2),g_1g_2\,y(g_3)\rangle$ and $(\alpha|_{G_{F_v}}\cup D_v)(g_1,g_2)=\langle\alpha(g_1,g_2),g_1g_2D_v\rangle$.
\item Choose $b\in C^2(G_{F,S}, k(1))$ with $\partial b=\alpha\cup y$, which is possible since $\rmH^3(G_{F,S}, k(1))=0$. Then $z_v:=\alpha|_{G_{F_v}}\cup D_v-b|_{G_{F_v}}$ is a $2$-cocycle on $G_{F_v}$, and
\[
 \langle[\alpha],[y]\rangle_{S} =\sum_{v\in S_{\rmf}}\inv_v[z_v],
\]
where $\lrangle{-,-}_{S}$ is the pairing of Lemma~\ref{lem:cup-product-pairing}. In particular the right-hand side does not depend on $\alpha$, $y$, $b$ within their classes.
\end{enumerate}
\end{lemma}
\begin{proof}
(1) The cup product of a global cochain with a cone cochain is taken componentwise.
Since $\deg\alpha=2$ is even, $\partial(\alpha\cup c)=\partial\alpha\cup c+\alpha\cup\partial c$.
Using $\partial\alpha=0$, $\partial y=0$ and $\partial D_v=y|_{G_{F_v}}$, the global part is a cocycle, and
$\partial(\alpha|_{G_{F_v}}\cup D_v)=\alpha|_{G_{F_v}}\cup y|_{G_{F_v}}=(\alpha\cup y)|_{G_{F_v}}$.
So the local entries of $d(\alpha\cup y,(\alpha|_{G_{F_v}}\cup D_v))$, namely $(\alpha\cup y)|_{G_{F_v}}-\partial(\alpha|_{G_{F_v}}\cup D_v)$, vanish.

(2) We have $d(b,0)=(\partial b,\ (b|_{G_{F_v}})_v)$. Hence
\[
 \left(\alpha\cup y,(\alpha|_{G_{F_v}}\cup D_v)_v\right)-d(b,0)=\left(0,(z_v)_v\right).
\]
The right-hand side is a cocycle, so $\partial z_v=0$; explicitly $\partial z_v=\alpha|_{G_{F_v}}\cup y|_{G_{F_v}}-(\partial b)|_{G_{F_v}}=0$.
Thus the class of the cup product in $\rmH^3_c$ is $\delta\left([z_v]_v\right)$, and applying $\tr$ gives the formula.
Independence of choices holds because the left-hand side only depends on the classes, and $\tr$ is well defined on $\rmH^3_c$.
\end{proof}

\begin{remark}
The term $\alpha|_{G_{F_v}}\cup D_v$ alone is not a cocycle: its coboundary is $(\alpha\cup y)|_{G_{F_v}}$.
The cochains $\alpha|_{G_{F_v}}\cup D_v$ and $b|_{G_{F_v}}$ are the local and the global primitive of the same $3$-cochain $\alpha\cup y$ on $G_{F_v}$, and $z_v$ is their difference.
\end{remark}

\begin{lemma} \label{lem:UW}
We have $\dim_k \rmH^1(G_{F,S},M)=h+q+r$, $\dim_k \rmH^2(G_{F,S},M)=h+q$ and $\dim_k\Sha^1_S(M^\dagger)=h+q$.
\end{lemma}

\begin{proof}
By \eqref{eq:resbase}, $\RG(G_{F,S},M)\simeq \RG_\Iw(F,S,T)_D\Lten_D k$. By Proposition \ref{prop:minimal}, $\RG_\Iw(F,S,T)_D$ is quasi-isomorphic to the minimal complex $P^\bullet=[D^{h+q+r}\xrightarrow{B_0}D^{h+q}]$. The differential of $P^\bullet$ reduces to $0$ modulo $\varpi$. Hence $\rmH^i(\RG_\Iw(F,S,T)_D \Lten_D k)= P^i\otimes_D k$, as in \eqref{eq:reduced-to-k-use-step3}. Therefore, 
\[
\dim_k \rmH^1(G_{F,S},M)= \rank_{D} P^1=h+q+r,\quad \dim_k \rmH^2(G_{F,S},M)= \rank_D P^2= h+q.
\]
By the perfectness of the pairing in Lemma \ref{lem:cup-product-pairing}, $\dim_k\Sha^1_S(M^\dagger)=\dim_k \rmH^2(G_{F,S},M)=h+q$. The lemma is therefore proved.
\end{proof}

\begin{lemma}\label{lem:UW-support}
Let $\frq\notin S$ be a finite prime. Then we have the following results.
\begin{enumerate}[label = \rm (\arabic*)]
    \item For $i=1,2$, we have isomorphisms $\inf: \rmH^{i}(G_{F,S}, M) \simeq \rmH^{i}(G_{F,S_\frq},M)$ induced by the inflation map.
    \item We have the $k$-isomorphism
    \begin{equation} \label{eq:map-Sha1}
    \Phi: \Sha_{S}^{1}(M^\dagger) \xrightarrow{\sim} \rmH^{1}_{c}(G_{F,S_{\frq}}, M^\dagger), \quad (y,(D_v)_{v\in S_{\rmf}}) \mapsto (y,(D_v)_{v\in S_{\rmf}},D_\frq),
    \end{equation}
    where $D_{\frq} \in M^\dagger$ is the unique primitive of $y|_{G_{F_{\frq}}}$, i.e. $\partial D_{\frq} = y|_{G_{F_\frq}}$.
\end{enumerate}
\end{lemma}

\begin{proof}
    Lemma \ref{lem:support-F}(2) says that inflation $\RG_\Iw(F,S,T)_D\rightarrow\RG_\Iw(F,S_\frq,T)_D$ is a quasi-isomorphism of $D$-complexes. Apply $- \Lten_D k$ and Proposition~\ref{prop:base-change-to-k}(1) for $U=S$ and $U=S_\frq$. Since the latter commutes with inflation, the map $\inf\colon\RG(G_{F,S},M) \rightarrow \RG(G_{F,S_{\frq}},M)$ is a quasi-isomorphism. Hence it is an isomorphism on every $\rmH^i$, in particular $\rmH^1$ and $\rmH^2$. This proves (1). Next we show (2).

Firstly, we show that the map \eqref{eq:map-Sha1} is well defined. Let $y\in Z^1(G_{F,S},M^\dagger)$ be a cocycle whose class lies in $\Sha^1_S(M^\dagger)$, with local primitives $D_v$ ($v\in S_{\rmf}$), and let $\tilde y$ be its inflation to $G_{F,S_\frq}$. For $v\in S$ the restriction of $\tilde y$ to $G_{F_v}$ equals that of $y$, so the same $D_v$ remain primitives. Since $\frq\nmid p$, Lemma~\ref{lem:local} gives $\rmH^0(F_\frq,M^\dagger)=\rmH^1(F_\frq,M^\dagger)=0$. The vanishing of $\rmH^1(F_\frq,M^\dagger)$ gives a primitive $D_\frq$ of $\tilde y|_{G_{F_\frq}}$, and the vanishing of $\rmH^0(F_\frq,M^\dagger)$ makes it unique. Hence $(\tilde y,(D_v)_{v\in S_{\rmf}},D_\frq)$ is a cocycle in $C^1_c(G_{F,S_\frq},M^\dagger)$. Replacing $y$ by $y+\partial a$ with $a\in M^\dagger$ replaces every primitive by its translate by $a$, i.e. changes the cocycle by $d(a)$; so its class in
$\rmH^1_c(G_{F,S_\frq},M^\dagger)$ depends only on the class of $y$.

Secondly, we show that the map \eqref{eq:map-Sha1} is injective. Let $F_U$ denote the maximal extension of $F$ unramified outside $U$, and put
\[
N=\Gal(F_{S_\frq}/F_S)=\ker(G_{F,S_\frq}\twoheadrightarrow G_{F,S}).
\]
The module $M^\dagger$ is a $G_{F,S}$-module, so $N$ acts trivially on it and $(M^\dagger)^N=M^\dagger$. The inflation--restriction sequence for $N\trianglelefteq G_{F,S_\frq}$ therefore begins
\[
0\rightarrow \rmH^1(G_{F,S},M^\dagger)\xrightarrow{\inf} \rmH^1(G_{F,S_\frq},M^\dagger) \rightarrow \rmH^1(N,M^\dagger)^{G_{F,S}},
\]
so inflation is injective on $\rmH^1(G_{F,S},M^\dagger)$. Now compose the map \eqref{eq:map-Sha1} with the forgetful map
$\rmH^1_c(G_{F,S_\frq},M^\dagger)\rightarrow \rmH^1(G_{F,S_\frq},M^\dagger)$, which sends the class of $(\tilde y,(D_v),D_\frq)$ to $[\tilde y]$. The composite is the restriction of $\inf$ to $\Sha^1_S(M^\dagger)\subseteq \rmH^1(G_{F,S},M^\dagger)$,
hence injective. Therefore \eqref{eq:map-Sha1} is injective.

Finally we show the surjectivity of \eqref{eq:map-Sha1}. Lemmas \ref{lem:Sha1-Sha2} and \ref{lem:cup-product-pairing} hold for $S_\frq$ as well, since $\rmH^0(F_v,M^\dagger)=0$ and $\rmH^2(F_v,M)=0$ for all $v\in S_{\frq,\rmf}$, including $\frq$.
Hence, using (1) and Lemma \ref{lem:cup-product-pairing} at $S$,
\[
 \dim_k \rmH^1_c(G_{F,S_\frq},M^\dagger)=\dim_k \rmH^2(G_{F,S_\frq},M)=\dim_k \rmH^2(G_{F,S},M)=\dim_k \Sha^1_S(M^\dagger).
\]
An injective map between finite-dimensional spaces of the same dimension is an isomorphism.
\end{proof}

\begin{lemma}\label{lem:pairing-support}
Let $\frq\notin S$ be a finite prime, and let $\Phi\colon\Sha^1_S(M^\dagger)\rightarrow \rmH^1_c(G_{F,S_\frq},M^\dagger)$ be the map \eqref{eq:map-Sha1}. For all $\alpha\in \rmH^2(G_{F,S},M)$ and $y\in\Sha^1_S(M^\dagger)$, we have the following compatibility of the pairings $\lrangle{-,-}_{S}$ and $\lrangle{-,-}_{S_{\frq}}$ in Lemma \ref{lem:cup-product-pairing} with respect to the inflation map in Lemma \ref{lem:UW-support}(1):
\[
 \langle\inf\alpha, \Phi(y)\rangle_{S_\frq}=\langle\alpha,y\rangle_S.
\]
Consequently, if $(\tte_i)$ and $(\tty_j)$ are dual bases of $\rmH^2(G_{F,S},M)$ and $\Sha^1_S(M^\dagger)$, then $(\inf \tte_i)$ and $(\Phi(\tty_j))$ are dual bases of
$\rmH^2(G_{F,S_\frq},M)$ and $\rmH^1_c(G_{F,S_\frq},M^\dagger)$; equivalently, every $\beta\in \rmH^2(G_{F,S_\frq},M)$ satisfies
$\beta= \sum_j\langle\beta,\Phi(\tty_j)\rangle_{S_\frq}\,\inf \tte_j$.
\end{lemma}
\begin{proof}
Let $\alpha,y,b$ be as in Lemma~\ref{lem:pairing-formula} for $S$, and let
$\tilde\alpha,\tilde y,\tilde b$ be their inflations. Inflation commutes with
cup products and coboundaries, so $\partial\tilde b=\tilde\alpha\cup\tilde y$
and the recipe of Lemma~\ref{lem:pairing-formula} applies at $S_\frq$ with the
same $b$ and the primitives $(D_v)_v,D_\frq$ of $\Phi(y)$.
The terms at $v\in S_{\rmf}$ are unchanged, hence
\[
 \langle\tilde\alpha,\Phi(y)\rangle_{S_\frq}
 =\langle\alpha,y\rangle_S+\inv_\frq[z_\frq],\qquad
 z_\frq=\tilde\alpha|_{G_{F_\frq}}\cup D_\frq-\tilde b|_{G_{F_\frq}}.
\]
Since $\frq\notin S$, the map $G_{F_\frq}\rightarrow G_{F,S}$ kills inertia and factors
through $G_{\kappa(\frq)}\simeq\hatZZ$, and inertia acts trivially
on $k(1)$. So $\tilde\alpha|_{G_{F_\frq}}$, $\tilde b|_{G_{F_\frq}}$ and
$D_\frq$ are pulled back from $\hatZZ$, and $[z_\frq]$ lies in the
image of $\rmH^2(\hatZZ,k(1))=0$. Thus $\inv_\frq[z_\frq]=0$,
which proves the displayed identity.

For the final consequence, $\inf \tte_i$ and $\Phi(\tty_j)$ are bases because $\inf$ and $\Phi$ are isomorphisms by Lemma~\ref{lem:UW-support}, and the identity gives 
\[
\langle\inf \tte_i,\Phi(\tty_j)\rangle_{S_\frq}=\langle \tte_i,\tty_j\rangle_S=\delta_{ij}.
\]
The last formula is the expansion of $\beta$ in a basis with dual basis $(\Phi(\tty_j))$.
\end{proof}

\begin{remark}[Fixing bases] \label{rem:fixing-bases}
By the minimal model \eqref{eq:smithB}, $\rmH^1(G_{F,S},M)=P^1\otimes k$ has dimension $h+q+r$ and $\rmH^2(G_{F,S},M)=P^2\otimes k$ has dimension $h+q$ by Lemma~\ref{lem:UW}. Let $\ttx_1,\dots,\ttx_{h+q+r}$ be cocycles representing the basis of $\rmH^1(G_{F,S},M)=P^1\otimes k$ induced by the standard basis of $P^1=D^{h+q+r}$, let $\tte_1,\dots,\tte_{h+q}$ be the basis of $\rmH^2(G_{F,S},M)=P^2\otimes k$ induced by the standard basis of $P^2=D^{h+q}$, and let $\tty_1,\dots,\tty_{h+q}$ be the dual basis of $\Sha^1_S(M^\dagger)$, i.e. $\langle \tte_i,\tty_j\rangle=\delta_{ij}$, which is possible by Lemma \ref{lem:cup-product-pairing}. Fix cocycle representatives $\tty_j$, and always use them with their lifts $(\tty_j,(D_{j,v})_{v\in S_{\rmf}})$ to $C^1_c(G_{F,S},M^\dagger)$. By Lemmas~\ref{lem:UW-support} and \ref{lem:pairing-support}, these choices serve at every support $S_\frq$.
\end{remark}

\section{Bockstein maps}\label{sec:bockstein}

Starting from this section, \emph{we assume that $\barT$ is absolutely irreducible}. 

For an admissible pair $(\frq,n)$, Proposition \ref{prop:minimal}(3) gives a minimal complex
\[
\RG_\Iw(E_{\frq,n},S_\frq,T)_D\simeq\left[R^{h+q+r}\xrightarrow{B_{\frq,n}}R^{h+q}\right],\qquad R=R_{\frq,n}=D[G_{\frq,n}]=D[u]/(q_n),
\]
where $u=\delta-1$ for a generator $\delta$ of $G_{\frq,n}$ and $q_n=(1+u)^{p^n}-1$ (Lemma~\ref{lem:property-R}). Its augmentation is the Smith model \eqref{eq:smithB}, and minimality means $B_{\frq,n}\equiv0\pmod{(\varpi,u)}$. So modulo $\varpi$, the matrix $B_{\frq,n}$ has no constant term, and
\[
B_{\frq,n}\bmod\varpi=u\cdot[u]B_{\frq,n}+O(u^2),
\]
where $[u]B_{\frq,n}$ is the linear coefficient of Section~\ref{sec:cyclic}. This \emph{first-order matrix} has size $(h+q)\times(h+q+r)$, so it lies in $\Mat_{b',a}(k)$ with $b'=h+q$ and $a=h+q+r$. The goal of this section is to prove the following proposition.

\begin{proposition}\label{prop:generic}
Let $\scU \subseteq\Mat_{(h+q)\times(h+q+r)}(k)$ be a nonempty Zariski-open subset stable under multiplication by $k^\times$, and let $m\ge1$. Then there are infinitely many finite primes $\frq\notin S$ with $a(\frq)\ge m$ for which the following holds. There are generators $\delta_n$ of $G_{\frq,n}$ for $1\leq n\leq m$, compatible under the projections $G_{\frq,m}\twoheadrightarrow G_{\frq,n}$, such that, with $u_n=\delta_n-1$, the first-order matrix $[u_n]B_{\frq,n}\bmod\varpi$, taken in the fixed bases of Remark~\ref{rem:fixing-bases}, lies in $\scU$ for all $1\le n\le m$.
\end{proposition}

\subsection{The Bockstein map and the first order term}\label{sec:bockstein-first-order}
We write $G_n=G_{\frq,n}\cong\ZZ/p^n$, with generator $\delta=\delta_n$ and $u=\delta-1$. Let 
\[
\ell:G_{F,S_\frq}\rightarrow G_n\xrightarrow{\sim}\ZZ/p^n
\]
be the map sending $g$ to the exponent of $\delta$ in the image of $g$ in $G_n$. Then $\lambda_\frq :=\ell\bmod p$ is a homomorphism $G_{F,S_\frq}\rightarrow\FF_p$, whose kernel is the subgroup fixing $E_{\frq,1}$.

By the definition of an admissible pair, every place of $S$ splits completely in $E_{\frq,n}$. So for $v\in S$, the image of $G_{F_v}$ in $G_n$ is trivial, and $\lambda_\frq|_{G_{F_v}}=0$ as a cochain. If $\delta_n$ is the image of $\delta_m$ under $G_m\twoheadrightarrow G_n$, then $\delta_m\mapsto\delta_n\mapsto\delta_1$. The exponent mod $p$ is therefore the same at every depth $n$.

\begin{definition} \label{def:bockstein}
  The \emph{Bockstein map at $\frq$} is defined as
\[
  \calB_\frq\colon \rmH^1(G_{F,S},M)\rightarrow \rmH^2(G_{F,S},M),\qquad
  \calB_\frq(x)=\inf{}^{-1}\left[\lambda_\frq\cup\inf(x)\right],
\] 
where $\inf$ denotes the inflation isomorphisms $\rmH^i(G_{F,S},M)\xrightarrow{\sim}\rmH^i(G_{F,S_\frq},M)$ of Lemma~\ref{lem:UW-support}, and 
\[
(\lambda_\frq\cup x)(g,g')=\lambda_\frq(g)\,g\,x(g').
\]
Via the perfect pairing of Lemma~\ref{lem:cup-product-pairing} we regard $\calB_\frq$ as a map $\calB_{\frq}: \rmH^1(G_{F,S},M)\rightarrow\Sha^1_S(M^\dagger)^{*}$, or equivalently as the bilinear form
\[
  \langle x,y\rangle_\frq:=\langle \calB_\frq(x),y\rangle_S ,\quad\text{ for } x\in\rmH^1(G_{F,S},M),\, y\in\Sha^1_S(M^\dagger).
\]
\end{definition}

Lemma \ref{lem:pairing-support} says that using the pairing $\lrangle{-,-}_{S_{\frq}}$ at $S_\frq$ with $\Phi(\Sha_{S}^{1}(M^\dagger))$ gives the same identification. The following lemma identifies the first-order coefficient $[u]B_{\frq,n} \bmod{\varpi}$ with the matrix of the Bockstein map at $\frq$ under the bases in Remark \ref{rem:fixing-bases}.

\begin{lemma}\label{lem:bockstein}
In the fixed bases of Remark \ref{rem:fixing-bases}, one has $[u]B_{\frq,n}=-\calB_\frq$.
\end{lemma}

\begin{proof}
For a commutative ring $C$ we write $C[\epsilon]:=C[T]/(T^2)$, where $\epsilon$ is the class of $T$, so $\epsilon^2=0$.
Fix $n$ and the generator $\delta=\delta_n$ of $G_{\frq,n}$, so that $\lambda_\frq=\ell\bmod p$
for the exponent $\ell\colon G_{F,S_\frq}\rightarrow\ZZ/p^n$.

A ring homomorphism $\Lambda[G_{\frq,n}]=\Lambda[X]/(X^{p^n}-1)\rightarrow \barLambda[\epsilon]$ is the same as a ring homomorphism on $\Lambda$ together with an element $y$ with $y^{p^n}=1$. Take reduction $\Lambda\rightarrow \barLambda=\Lambda/\varpi\subset \barLambda[\epsilon]$ and $y=1+\epsilon$. This is allowed since $(1+\epsilon)^{p^n}=1+p^n\epsilon=1$, as $p=0$ in $\barLambda$ and $\epsilon^2=0$. We obtain a ring homomorphism
\[
\varphi\colon\Lambda[G_{\frq,n}]\rightarrow \barLambda[\epsilon]\subset k[\epsilon],\qquad \delta\mapsto1+\epsilon .
\]
Every element of $\Lambda\setminus\varpi\Lambda$ has nonzero image in the domain $\barLambda$, hence maps to a unit of $k$, hence to a unit of $k[\epsilon]$. Since $R=(\Lambda\setminus\varpi\Lambda)^{-1}\Lambda[G_{\frq,n}]$, the universal property of localization gives a ring homomorphism
\[
\varphi_k\colon R\rightarrow k[\epsilon],\qquad \varpi\mapsto0,\quad u=\delta-1\mapsto\epsilon .
\]
We regard $k[\epsilon]$ as an $R$-module via $\varphi_k$. The subgroup $\epsilon k$ is stable under $R$, and $\varpi$ and $u$ act as $0$ on $\epsilon k$ and on the quotient  $k[\epsilon]/\epsilon k$, so both are isomorphic to $R/(\varpi,u)=k$. Thus
\begin{equation}\label{eq:sequence-k-epsilon}
0\rightarrow k\xrightarrow{\ \cdot\epsilon\ }k[\epsilon]\rightarrow k\rightarrow0
\end{equation}
is a short exact sequence of $R$-modules.

By the definition of $\TT_{\frq,n}$, an element $g\in G_{F,S_\frq}$ acts on $\TT_{\frq,n}\otimes_{\Lambda[G_{\frq,n}],\varphi}k[\epsilon]$
through $\delta^{-\ell(g)}\mapsto(1+\epsilon)^{-\ell(g)}=1-\lambda_\frq(g)\epsilon$. Hence
\begin{equation} \label{eq:Tqn-k-epsilon}
\TT_{\frq,n}\otimes_{\Lambda[G_{\frq,n}],\varphi}k[\epsilon]=M[\epsilon]:=M\oplus\epsilon M,\qquad
g(m_0+\epsilon m_1)=gm_0+\epsilon\left(gm_1-\lambda_\frq(g)\,gm_0\right),
\end{equation}
and tensoring \eqref{eq:sequence-k-epsilon} with $\TT_{\frq,n}$ gives the extension of $G_{F,S_\frq}$-modules
\begin{equation}\label{eq:sequence-M-epsilon}
0\rightarrow\epsilon M\rightarrow M[\epsilon]\rightarrow M\rightarrow0.
\end{equation}

Let $x\in Z^1(G_{F,S_\frq},M)$ and let $\hat x\in C^1(G_{F,S_\frq},M[\epsilon])$ be the lift with zero $\epsilon$-part.
Using \eqref{eq:Tqn-k-epsilon}, we can compute $\partial \hat x \in C^{2}(G_{F,S_{\frq}}, M[\epsilon])$ as
\[
(\partial\hat x)(g,g')=g\cdot x(g')-x(gg')+x(g)=(\partial x)(g,g')-\epsilon\,\lambda_\frq(g)\,g\,x(g')=-\epsilon\,(\lambda_\frq\cup x)(g,g'),
\]
because $\partial x=0$. This lies in $\epsilon\,C^2(G_{F,S_\frq},M)$, so by the definition of the connecting map $\delta^{\coh}: \rmH^{1}(G_{F,S_{\frq}}, M) \rightarrow \rmH^{2}(G_{F,S_{\frq}}, \epsilon M)$ derived from \eqref{eq:sequence-M-epsilon}, we have
\begin{equation} \label{eq:connection-delta-coh}
\delta^{\coh}[x]=-[\lambda_\frq\cup x]\in\rmH^2(G_{F,S_\frq},\epsilon M)\cong\rmH^2(G_{F,S_\frq},M).
\end{equation}

Tensor the minimal model $P_{\frq,n}=\left[R^a\xrightarrow{B_{\frq,n}}R^{b'}\right]$ in degrees $1,2$ with
\eqref{eq:sequence-k-epsilon}. Since $P_{\frq,n}$ is free, we get an exact sequence of complexes
\begin{equation} \label{eq:sequence-complex}
0\rightarrow[k^a\rightarrow k^{b'}]\rightarrow\left[k[\epsilon]^a\xrightarrow{\ \varphi_k(B_{\frq,n})\ }k[\epsilon]^{b'}\right]\rightarrow[k^a\rightarrow k^{b'}]\rightarrow0 .    
\end{equation}
The differentials in outer terms are $B_{\frq,n}\bmod(\varpi,u)=0$. Since $B_{\frq,n}\bmod\varpi=u\beta+O(u^2)$ and $\varphi_k(u)=\epsilon$,
$\varphi_k(u^2)=0$, the middle-term differential is $\epsilon\beta$. For $v\in k^a$, lift it to $v\in k[\epsilon]^a$ with zero $\epsilon$-part;
its image is $\epsilon\beta v\in\epsilon k^{b'}$. So the connecting map $\rmH^1\rightarrow\rmH^2$ of the sequence \eqref{eq:sequence-complex} is $\beta$.

Now we compare the two connecting maps. As in the proof of Proposition~\ref{prop:base-change-to-k}(1), derived base change along $\varphi\colon\Lambda[G_{\frq,n}]\rightarrow\barLambda[\epsilon]$, followed by the inversion of $t$, gives quasi-isomorphisms
\[
\RG_\Iw(E_{\frq,n},S_\frq,T)_D\Lten_R X\simeq\RG\left(G_{F,S_\frq},\TT_{\frq,n}\otimes_{\Lambda[G_{\frq,n}]}X\right)
\]
for the $R$-modules $X=k$ and $X=k[\epsilon]$, which are natural in $X$. Since $P_{\frq,n}$ represents $\RG_\Iw(E_{\frq,n},S_\frq,T)_D$, applying this to \eqref{eq:sequence-k-epsilon} gives a map of distinguished triangles from the one induced by \eqref{eq:sequence-complex} to the one induced by \eqref{eq:sequence-M-epsilon}, so the two connecting maps agree. The outer terms are $\RG(G_{F,S_\frq},M)$, since $\TT_{\frq,n}\otimes_{\Lambda[G_{\frq,n}]}k=M$, the character becoming $\barPsi^{-1}$ after $\delta\mapsto1$. Hence $\boxed{\beta=-\calB_\frq}$ as maps $\rmH^1(G_{F,S_\frq},M)\rightarrow\rmH^2(G_{F,S_\frq},M)$.

Lastly, by the normalization that $\aug(P_{\frq,n})$ is the fixed model in Proposition~\ref{prop:minimal}(3), together with \eqref{eq:basechange} and $\inf$, the bases of $P^1_{\frq,n}\otimes k$ and $P^2_{\frq,n}\otimes k$ induce the fixed
bases of $\rmH^1(G_{F,S},M)$ and $\rmH^2(G_{F,S},M)$; Lemmas~\ref{lem:UW-support} and~\ref{lem:pairing-support} carry
these from $S$ to $S_\frq$ and from $\rmH^2(G_{F,S}, M)$ to $\Sha_{S}^{1}(M^\dagger)^*$. Moreover, if $B'=A_2 B_{\frq,n} A_1^{-1}$ is another normalized model, with
$A_i\in\GL(R)$ and $A_i\equiv I\pmod{(\varpi,u)}$, then over $k$ we have $\bar B_{\frq,n}=u\beta+O(u^2)$ and $\bar A_i=I+O(u)$, so
\[
\bar A_2\,\bar B_{\frq,n}\,\bar A_1^{-1}=u\beta+O(u^2),
\]
i.e.\ $[u]B'=\beta$. Thus $\beta$ does not depend on the normalized minimal model.
\end{proof}

\subsection{The matrix of Bockstein pairing}\label{sec:scalar}

Recall that $\barLambda = \FF\lrbracket{t}$ and $k = \barLambda[1/t]$, and put $\barLambda(1) = \barLambda \otimes_{\FF_p} \mu_p$ and $k(1) = k \otimes_{\FF_p} \mu_p$.

\begin{lemma}\label{lem:scalar-F}
Suppose $\Cl(\calO_{F,S})[p^\infty]=0$, then the restriction map $\res_{k}\colon \rmH^2(G_{F,S},k(1))\rightarrow\bigoplus_{v\in S}\rmH^2(F_v,k(1))$ is injective, i.e. $\Sha_S^{2}(k(1))$ vanishes.
\end{lemma}
\begin{proof}
We first show that $\boxed{\Sha_{S}^{2}(\barLambda(1)) = 0}$.
Choose an $\FF_p$-basis $e_1,\dots,e_f$ of $\FF$. As a topological $\FF_p$-vector space,
\[
\barLambda=\prod_{n\ge0}\FF\,t^n=\prod_{I}\FF_p\,e_it^n,\qquad I=\NN\times\{1,\dots,f\},
\]
with the product topology of the discrete spaces $\FF_p$. Each line $\FF_p e_it^n\otimes\mu_p$ is $G$-stable, and $G$ acts on it exactly as on $\mu_p$. Therefore $\barLambda(1)\cong\prod_{I}\mu_p$ as topological $G$-modules. A map $G^n\rightarrow\prod_I\mu_p$ is continuous exactly when each coordinate is. The group $G^n$ is compact and $\mu_p$ is finite, so
\[
C^\bullet_{\rm cts}(G,\barLambda(1))=\prod_I C^\bullet_{\rm cts}(G,\mu_p),
\]
for $G=G_{F,S}$ and for each $G_{F_v}$ with $v\in S$ finite, compatibly with restriction. Products are exact in abelian groups, so $\rmH^i$ commutes with products: $\rmH^i(G,\barLambda(1))=\prod_I\rmH^i(G,\mu_p)$. The restriction map $\rmH^2(G_{F,S},\barLambda(1))\rightarrow\bigoplus_{v\in S}\rmH^2(F_v,\barLambda(1))$ is then the product over $I$ of the maps
\[
r_{\mu_p}\colon\rmH^2(G_{F,S},\mu_p)\rightarrow\bigoplus_{v\in S}\rmH^2(F_v,\mu_p).
\]
Note that since the sum over $S$ is finite,  it commutes with $\prod_I$. So to show that $\Sha_{S}^{2}(\barLambda(1))=0$, it suffices to show that $r_{\mu_p}$ is injective.

For a finite $G_{F,S}$-module $N$ of $p$-power order with $S\supseteq S_p\cup S_\infty$, Poitou–Tate duality gives $\Sha^2_S(N)^\vee\cong\Sha^1_S(N^\vee(1))$ with Tate cohomology at the real places. Take $N=\mu_p$. Then $N^\vee=\Hom(\mu_p,\QQ_p/\ZZ_p)=\ZZ/p(-1)$, so $N^\vee(1)=\FF_p$. Hence
\[
\ker(r_{\mu_p})^\vee\cong\Sha^1_S(\FF_p)=\ker\left(\rmH^1(G_{F,S},\FF_p)\rightarrow\bigoplus_{v\in S}\rmH^1(F_v,\FF_p)\right).
\]
Everything is a finite-dimensional $\FF_p$-vector space, so $r_{\mu_p}$ is injective if and only if $\Sha^1_S(\FF_p)=0$. By class field theory, 
\[
\Sha^1_S(\FF_p)\cong\Hom(\Cl(\calO_{F,S}),\FF_p).
\]
The class group is finite, so $\Hom(\Cl(\calO_{F,S}),\FF_p)=0$ if and only if $\Cl(\calO_{F,S})[p^\infty]=0$. So $\Sha^1_S(\FF_p)=0$, hence $r_{\mu_p}$ is injective. This shows that $\Sha_{S}^{2}(\barLambda(1))=0$, as desired.

The module $k(1)=\bigcup_m t^{-m}\barLambda(1)$ carries the topology in which each $t^{-m}\barLambda(1)$ is open and compact. A continuous cochain $G^n\rightarrow k(1)$ has compact image, so its image lies in some $t^{-m}\barLambda(1)$. Hence
\[
C^\bullet(G,k(1))=\varinjlim_m C^\bullet(G,t^{-m}\barLambda(1)),
\]
and this is compatible with restriction to the $G_{F_v}$. Filtered colimits are exact, and multiplication by $t^{-m}$ gives a $G$-isomorphism $\barLambda(1)\cong t^{-m}\barLambda(1)$. The transition maps are multiplication by $t$. Therefore $\rmH^i(G,k(1))=\rmH^i(G,\barLambda(1))[1/t]$ and likewise for each $G_{F_v}$. So the restriction map for $k(1)$ is $\res_{\barLambda} \otimes_{\barLambda} k$, which is injective because $k$ is flat over $\barLambda$.
\end{proof}

\begin{remark}
    The module $k(1)=\mu_p\otimes_{\FF_p}k$ is a one-dimensional $k$-vector space. Fixing a basis vector $\zeta\otimes1$ lets us write elements of $k(1)$ as scalars in $k$, with $G_{F,S}$ still acting through the mod $p$ cyclotomic character.
\end{remark}

We now construct a matrix $Z_g$ which gives the Bockstein pairing $\lrangle{x,y}_{\frq} = \lrangle{\calB_{\frq}(x), y}_{S}$ in Definition \ref{def:bockstein}. Suppose $\Cl(\calO_{F,S})[p^{\infty}] = 0$. Take $x\in Z^1(G_{F,S},M)$ representing a fixed basis element of $\rmH^1(G_{F,S},M)$, and $y\in Z^1(G_{F,S},M^\dagger)$ representing a fixed basis element of $\Sha^1_S(M^\dagger)$. Then we have
\[
(x\cup y)(g,g')=\langle x(g),g\,y(g')\rangle
\]
where the pairing at the right-hand-side is $M\times M^\dagger\rightarrow k(1)$. It is a $2$-cocycle, since $\partial(x\cup y)=\partial x\cup y-x\cup\partial y=0$.

The cup product $x\cup y$ is locally exact at each $v\in S$. Indeed, since $y\in\Sha^1_S(M^\dagger)$, we have $y|_{G_{F_v}}=\partial D_v$ for some $D_v\in M^\dagger$. For a $1$-cocycle $x$ and a $0$-cochain $D$, $\partial(x\cup D)=\partial x\cup D-x\cup\partial D$. Directly, with $(x\cup D)(g)=\langle x(g),gD\rangle$ and $x(gg')=x(g)+gx(g')$, we have
\[
\partial(x\cup D_v)(g,g')=-\langle x(g),g(g'D_v-D_v)\rangle=-(x\cup y)(g,g').
\]
So $(x\cup y)|_v=\partial(-x|_v\cup D_v)$, which is exact. At archimedean places there is nothing to check, since $p$ is odd and Tate cohomology vanishes. This shows that the class 
\[
[x\cup y]\in\ker \left( \rmH^2(G_{F,S},k(1))\rightarrow\bigoplus_{v\in S}\rmH^2(F_v,k(1)) \right).
\]
By Lemma \ref{lem:scalar-F}, we see that $[x\cup y]=0$ globally. Hence there is a continuous cochain $b_{xy}\in C^1(G_{F,S},k(1))$ with $\partial b_{xy}=x\cup y$. The cochain $b_{xy}$ is only determined up to a $1$-cocycle $a\in Z^1(G_{F,S},k(1))$.

For $g\in G_{F,S}$ we write $M(g)$ and $M^\dagger(g)$ for the $k$-linear automorphisms of $M$ and $M^\dagger$ given by $g$. For any $g\in G_{F,S}$ for which $M^\dagger(g)-1$ is invertible, put
\begin{equation}\label{eq:Z}
 D_y(g)=(M^\dagger(g)-1)^{-1}y(g),\qquad Z_g(x,y):=b_{xy}(g)+\langle x(g),gD_y(g)\rangle.
\end{equation}
We define the matrix $Z_g\in \Mat_{b',a}(k)$ with $(j,i)$ entry $Z_g(\ttx_i,\tty_j)$, for the fixed basis cocycles $\ttx_i$ and $\tty_j$ of Remark~\ref{rem:fixing-bases} and fixed choices of the cochains $b_{\ttx_i\tty_j}$. It is built from continuous functions of $g$, namely the cochains $\ttx_i,\tty_j,b_{\ttx_i\tty_j}$ and the representation $M^\dagger$. Hence $g \mapsto Z_g$ is continuous for the $t$-adic topology on $k$ on the open locus $\{g \in G_{F,S}:\det(M^\dagger(g)-1)\ne0\}$.

\begin{lemma}\label{lem:eval}
Let $\frq\notin S$ with $a(\frq)\geq1$, so $\lambda_\frq|_{G_{F_v}}=0$ for every $v\in S$. Let $w$ be a place of $\barF$ above $\frq$, let $G_w\subseteq G_{F,S}$ be the image of its decomposition group, and let $g=\Fr_w$ be its arithmetic Frobenius. Suppose $M^\dagger(g)-1$ is invertible. Then there is a scalar $c_\frq \in k^\times$, depending on $w$ but not on $x,y$, with
\[
 \lrangle{x,y}_{\frq} = \lrangle{\calB_\frq(x), y} = c_\frq Z_g(x,y).
\]
Equivalently, the matrix of $\calB_{\frq}$ in the fixed bases is $c_{\frq}Z_{g}$.
\end{lemma}

\begin{proof}
    By Definition \ref{def:bockstein}, we have $\inf\calB_\frq(x)=[\lambda_\frq\cup x]$, and by Lemma \ref{lem:pairing-support},  $\langle\inf\alpha,\Phi(y)\rangle_{S_\frq}=\langle\alpha,y\rangle_S$. Hence
    \[
    \langle\calB_\frq(x),y\rangle_S=\langle[\lambda_\frq\cup x],\Phi(y)\rangle_{S_\frq},\qquad\Phi(y)=\left(y,(D_v)_{v\in S},D_\frq\right),
    \]
where $D_v,D_\frq\in M^\dagger$ are the local primitives of $y|_{G_{F_v}}$ and $y|_{G_{F_\frq}}$. By Lemma \ref{lem:pairing-formula}, for a $2$-cocycle $\alpha$ and a primitive $\partial b=\alpha\cup y$,
\begin{equation} \label{eq:frobenius-1}
\langle\alpha,\Phi(y)\rangle_{S_\frq}=\sum_{v\in S_\frq}\inv_v\left[\alpha|_v\cup D_v-b|_v\right].
\end{equation}
Each term is a $2$-cocycle, because $\partial(\alpha|_v\cup D_v)=\alpha|_v\cup\partial D_v=\alpha|_v\cup y|_v=\partial b|_v$. Since $\partial\lambda=0$, 
\[
\partial(\lambda\cup b_{xy})=-\lambda\cup\partial b_{xy}=-\lambda\cup(x\cup y).
\]
So $b:=-\lambda\cup b_{xy}$ is a primitive of $\alpha\cup y$, where all cochains are inflated to $G_{F,S_\frq}$.

For $v\in S$, $\lambda|_{G_{F_v}}=0$ as a cochain, so $\alpha|_v=0$ and $b|_v=0$. These places contribute $0$ whatever $D_v$ is. Archimedean places contribute $0$ since $p$ is odd. This shows that
\begin{equation} \label{eq:frobenius-2}
\sum_{v\in S_\frq}\inv_v\left[\alpha|_v\cup D_v-b|_v\right] = \inv_\frq\left[\alpha|_\frq\cup D_\frq-b|_\frq\right]
\end{equation}

We then compute
\begin{equation} \label{eq:frobenius-3}
\alpha|_\frq\cup D_\frq-b|_\frq=(\lambda\cup x)\cup D_\frq+\lambda\cup b_{xy}=\lambda\cup c,\qquad c:=b_{xy}|_{G_{F_\frq}}+x|_{G_{F_\frq}}\cup D_\frq .    
\end{equation}
Then $c(h)=b_{xy}(h)+\langle x(h),hD_\frq\rangle$. We check that:
\begin{itemize}
    \item \underline{$c$ is a cocycle}. Since $\partial x=0$, $\partial(x\cup D_\frq)=-x\cup\partial D_\frq=-x\cup y$. Hence $\partial c=x\cup y-x\cup y=0$.
    \item \underline{$c$ is a homomorphism}. Since $a(\frq)\geq1$, we have $\mu_p\subseteq F_\frq$ (Section~\ref{sec:auxiliary}), so $G_{F_\frq}$ acts trivially on $k(1)=k\zeta$. So $c\colon G_{F_\frq}\rightarrow k$ is an additive homomorphism.
    \item \underline{$c$ kills inertia}. Since $\frq\notin S$, the cochains $x$, $b_{xy}$ and $y$ factor through $G_{F,S}$, so they vanish on $I_\frq$. Also $D_\frq$ is fixed by $I_\frq$. Hence $c|_{I_\frq}=0$.
\end{itemize}
So $c$ factors through $G_{F_\frq}/I_\frq=\hatZZ$ and is determined by $c(g)$, independently of the Frobenius lift.

Write $c(g)=\tilde c\,\zeta$ with $\tilde c\in k$, and let $\ur\in\rmH^1(F_\frq,\mu_p)$ be the unramified class with $\ur(g)=\zeta$. Then $c=\tilde c\cdot\ur$ and
\begin{equation} \label{eq:frobenius-4}
\inv_\frq(\lambda_\frq\cup c)=\tilde c\cdot c_\frq,\qquad c_\frq:=\inv_\frq(\lambda_\frq\cup\ur)\in\FF_p .
\end{equation}
This scalar depends only on $\frq$, $\lambda_\frq$ and the chosen $\zeta$.

To see $c_\frq\neq0$, we use local Tate duality 
\[
\rmH^1(F_\frq,\FF_p)\times\rmH^1(F_\frq,\mu_p)\rightarrow\rmH^2(F_\frq,\mu_p)=\FF_p.
\]
This pairing is perfect, both spaces are $2$-dimensional because $\mu_p\subseteq F_\frq$ and $\frq \nmid p$, and the unramified lines are exact annihilators of each other. So $\lambda_\frq\cup\ur=0$ if and only if $\lambda_\frq$ is unramified. Since $\lambda_\frq|_{I_\frq}\neq0$, we see that $c_\frq\neq0$.

The local primitive satisfies $(h-1)D_\frq=y(h)$ for $h\in G_{F_\frq}$. Both sides are cocycles of $\hatZZ=G_{F_\frq}/I_\frq$, so it suffices to impose this at the generator $g$. If $M^\dagger(g)-1$ is invertible there is exactly one solution, $D_\frq=(g-1)^{-1}y(g)=D_y(g)$. This also shows existence: $\rmH^1(\hatZZ,M^\dagger)=M^\dagger/(g-1)M^\dagger=0$, so $y|_{G_{F_\frq}}$ is exact.

To conclude, we have
\begin{align*}
    \langle\calB_\frq(x),y\rangle_S=\inv_\frq(\lambda_\frq\cup c)=c_\frq\,c(g)=c_\frq\left(b_{xy}(g)+\langle x(g),gD_y(g)\rangle\right)=c_\frq Z_g(x,y).
\end{align*}
Here the first equality is a combination of \eqref{eq:frobenius-1},\eqref{eq:frobenius-2} and \eqref{eq:frobenius-3}; the second equality follows from \eqref{eq:frobenius-4}; the third equality follows from \eqref{eq:frobenius-2}, and the last equality is the definition of $Z_{g}$. Note that the sign conventions for the cup product and for $\inv$ are absorbed into $c_\frq$. This proves the lemma.
\end{proof}

\subsection{A density result}\label{sec:density}
Recall that $\barrho$ denotes the action of $G_F$ on $\barT$, and let $\barchi\colon G_{F,S}\rightarrow\FF_p^\times$ be the mod $p$ cyclotomic character. Put
\[
 G_1=\ker(\barrho,\barchi)\subseteq G_{F,S},\qquad J=\ker(\barrho,\barchi,\Psi)=G_1\cap\ker\Psi .
\]
Here $G_1$ is an open normal subgroup of $G_{F,S}$, $J$ is a closed normal subgroup, and $J$ acts trivially on $M$, $M^\dagger$ and $k(1)$. Hence the restriction to $J$ of every cocycle with values in $M$ or $M^\dagger$ is an additive homomorphism. Let $\ttx_1,\ldots,\ttx_a$ and $\tty_1,\ldots,\tty_{b'}$ be the fixed cocycles of Remark~\ref{rem:fixing-bases}, and put
\[
 \calA=M^a\oplus(M^\dagger)^{b'},\qquad
 \ev(v)=\left(\ttx_1(v),\ldots,\ttx_a(v);\tty_1(v),\ldots,\tty_{b'}(v)\right),\qquad
 \calW=\ev(J)\subseteq\calA .
\]
We regard $\calA$ as an affine space over $k$, and we put $d=\dim_kM=\dim_kM^\dagger$.

For $g\in G_{F,S}$ and $v\in J$, the cocycle relation and the triviality of the action of $J$ give
\begin{equation}\label{eq:cocycle-conjugation}
 \ttx_i(gvg^{-1})=\ttx_i(g)+g\,\ttx_i(v)-(gvg^{-1})\,\ttx_i(g)=g\,\ttx_i(v),
\end{equation}
and similarly for the $\tty_j$. Writing $\rho_\calA$ for the diagonal action of $G_{F,S}$ on $\calA$, this says $\ev(gvg^{-1})=\rho_\calA(g)\ev(v)$. In particular $\calW$ is stable under $\rho_\calA(g)$ for every $g\in G_{F,S}$.

\begin{lemma}\label{lem:density}
The subset $\calW$ is Zariski dense in the affine $k$-space $\calA$.
\end{lemma}

\begin{proof}
We must show that no nonzero polynomial function on $\calA$ vanishes on $\calW$. Suppose the contrary, and let $P\in k[\calA]$ be a nonzero polynomial vanishing on $\calW$ of minimal degree $\nu$. Then $\nu\geq1$, since $0=\ev(1)\in\calW$.

\emph{Step 1: $P$ is additive.} For $w\in\calW$, the polynomial $z\mapsto P(z+w)-P(z)$ vanishes on $\calW$, since $\calW+w=\calW$ because $\ev|_J$ is a homomorphism, and it has degree less than $\nu$. By minimality it is zero. Put $R(z,z')=P(z+z')-P(z)-P(z')$. For $z\in\calW$ we get $R(z,z')=0$. For each fixed $z'\in\calA$, the polynomial $R(-,z')$ has degree less than $\nu$ in $z$ and vanishes on $\calW$, so it is zero. Since $k$ is infinite, $R=0$ as a polynomial. So $P(z+z')=P(z)+P(z')$, and since $k$ has characteristic $p$, this forces
\begin{equation} \label{eq:expansion-P_1}
P=\sum_{c=1}^{(a+b')d}\sum_{m\geq0}a_{c,m}\,z_c^{p^m},
\end{equation}
where $z_1,\ldots,z_{(a+b')d}$ are linear coordinates on $\calA$, the first $ad$ of them on $M^a$ (the \emph{$M$-coordinates}) and the last $b'd$ of them on $(M^\dagger)^{b'}$ (the \emph{$M^\dagger$-coordinates}).

\emph{Step 2: reduction to a single weight.} For $\lambda\in k^\times$ let $\tau_\lambda\colon\calA\rightarrow\calA$ be the linear map
\[
 \tau_\lambda(m_1,\ldots,m_a;\,m'_1,\ldots,m'_{b'})=(\lambda^{-1}m_1,\ldots,\lambda^{-1}m_a;\ \lambda m'_1,\ldots,\lambda m'_{b'}).
\]
An element $h\in G_1$ acts trivially on $\barT$, on $\barT^\vee$ and on $\mu_p$, and it acts on $k(\barPsi^{-1})$ and $k(\barPsi)$ by $s_h^{-1}$ and $s_h$, where $s_h=\barPsi(h)$. Hence $\rho_\calA(h)=\tau_{s_h}$. The group $G_1$ has finite index in $G_{F,S}$ and $\Psi\colon G_{F,S}\rightarrow\Gamma$ is surjective, so $\Psi(G_1)$ is open in $\Gamma$. Choose $h\in G_1$ with $\Psi(h)\neq1$, and write $\Psi(h)=\gamma^{p^{s_0}c_0}$ with $s_0\geq0$ and $c_0\in\ZZ_p^\times$. In $\barLambda=\FF\lrbracket{t}$ we get
\[
 s_h=(1+t)^{p^{s_0}c_0}=\left(1+t^{p^{s_0}}\right)^{c_0}=1+\bar c_0\,t^{p^{s_0}}+\cdots\neq1 .
\]
The roots of unity of $k=\FF((t))$ lie in $\FF$, because $\FF$ is algebraically closed in $\FF((t))$. So $s_h$ is not a root of unity, and $s_h^{\omega}\neq s_h^{\omega'}$ for distinct integers $\omega\neq\omega'$. Since $\calW$ is stable under $\rho_\calA(h^n)=\tau_{s_h^n}$, the polynomial $P\circ\tau_{s_h^n}$ vanishes on $\calW$ for every $n\geq0$.

For an $M$-coordinate $z_c$ we have $z_c^{p^m}\circ\tau_\lambda=\lambda^{-p^m}z_c^{p^m}$, and for an $M^\dagger$-coordinate $z_c^{p^m}\circ\tau_\lambda=\lambda^{p^m}z_c^{p^m}$. For $\omega=-p^m$, let $P_\omega$ be the sum of the terms $a_{c,m}z_c^{p^m}$ of \eqref{eq:expansion-P_1} with $z_c$ an $M$-coordinate, and for $\omega=p^m$, the sum of those with $z_c$ an $M^\dagger$-coordinate. Then $P=\sum_{\omega\in\Omega}P_\omega$ for a finite set $\Omega$, and $P_\omega\circ\tau_\lambda=\lambda^\omega P_\omega$. For $w\in\calW$ and $0\leq n<|\Omega|$ we get
\[
 0=P(\tau_{s_h^n}w)=\sum_{\omega\in\Omega}\left(s_h^{\omega}\right)^{n}P_\omega(w).
\]
The Vandermonde matrix $\left((s_h^\omega)^n\right)_{n,\omega}$ is invertible, so every $P_\omega$ vanishes on $\calW$. Since $P\neq0$, some $P_\omega$ is a nonzero polynomial vanishing on $\calW$.

\emph{Step 3: reduction to a linear form.} Write $P_\omega=\sum_{c\in I}a_cz_c^{p^m}$, where $\omega=\pm p^m$ and $I$ is the set of $M$-coordinates if $\omega<0$ and of $M^\dagger$-coordinates if $\omega>0$. Over the field $k^{1/p^m}$ we have
\[
 P_\omega(w)=\sum_{c\in I}a_c\,w_c^{p^m}=\left(\sum_{c\in I}a_c^{1/p^m}w_c\right)^{p^m}\qquad\text{for }w\in\calW .
\]
So the linear form $L_\omega=\sum_{c\in I}a_c^{1/p^m}z_c$ over $k^{1/p^m}$, which is supported on $M^a$ if $\omega<0$ and on $(M^\dagger)^{b'}$ if $\omega>0$, vanishes on $\calW$, hence on the $k^{1/p^m}$-span of $\calW$, which is $\Span_k(\calW)\otimes_kk^{1/p^m}$. Therefore it suffices to prove the following claim.

\textbf{Claim}: \emph{The projection $\calW_M$ of $\calW$ to $M^a$ spans $M^a$ over $k$, and the projection $\calW_{M^\dagger}$ of $\calW$ to $(M^\dagger)^{b'}$ spans $(M^\dagger)^{b'}$.}

Granting the claim, $L_\omega=0$, so all $a_c=0$, contradicting $P_\omega\neq0$. Hence $\calW$ is Zariski dense.

\emph{Proof of the claim.} Let $\calK\subseteq(M^*)^a$ be the space of $\varphi=(\varphi_i)_i$ with $\sum_i\varphi_i(\ttx_i(v))=0$ for all $v\in J$. It suffices to show $\calK=0$.

(1) \underline{$\calK$ is $G_{F,S}$-stable}. For $g\in G_{F,S}$ and $v\in J$, \eqref{eq:cocycle-conjugation} gives $\sum_i\varphi_i(g^{-1}\ttx_i(v))=\sum_i\varphi_i\left(\ttx_i(g^{-1}vg)\right)=0$, using $g^{-1}vg\in J$.

(2) \underline{$\calK$ is of the form $M^*\otimes_k\calK_0$}. As a $G_{F,S}$-module, $(M^*)^a=M^*\otimes_kk^a$, with $G_{F,S}$ acting on the first factor only. Since $\barT$ is absolutely irreducible, $M=\barT\otimes_\FF k(\barPsi^{-1})$ is simple with $\End_{k[G_{F,S}]}(M)=k$, and the same holds for $M^*$. Hence $(M^*)^a$ is semisimple and isotypic, and
\[
 \Hom_{G_{F,S}}\left(M^*,M^*\otimes_kk^a\right)=\End_{G_{F,S}}(M^*)\otimes_kk^a=k^a .
\]
So every $G_{F,S}$-submodule is a sum of images of maps $\varphi\mapsto\varphi\otimes c$ with $c\in k^a$, and
\[
 \calK=M^*\otimes_k\calK_0,\qquad\calK_0=\left\{c\in k^a:\ M^*\otimes c\subseteq\calK\right\}.
\]

(3) \underline{$\calK_0=0$}. Let $c\in\calK_0$. Then $\varphi\left(\sum_ic_i\ttx_i(v)\right)=0$ for all $\varphi\in M^*$ and $v\in J$, so the cocycle $\ttx_c=\sum_ic_i\ttx_i$ vanishes on $J$. Since $J$ is normal and acts trivially on $M$, the cocycle relation gives $\ttx_c(gv)=\ttx_c(g)=\ttx_c(vg)$ for $v\in J$, so $\ttx_c$ is inflated from $Q=G_{F,S}/J$, and $[\ttx_c]\in\inf\rmH^1(Q,M)$. We show that $\rmH^1(Q,M)=0$. The image $Q_1=G_1/J$ is a normal subgroup of $Q$ with finite quotient $\Delta=G_{F,S}/G_1$. We observe:
\begin{itemize}
 \item \underline{$Q_1$ is procyclic}. Since $J=G_1\cap\ker\Psi$, the character $\Psi$ induces an isomorphism of profinite groups $Q_1\xrightarrow{\sim}\Psi(G_1)$. This is a nonzero closed subgroup of $\Gamma\simeq\ZZ_p$, hence isomorphic to $\ZZ_p$, with a topological generator $\gamma_1$.
 \item \underline{$Q_1$ acts on $M$ by scalars}. For $h\in G_1$ we have $\barrho(h)=1$, so $h$ acts on $M$ only through $\barPsi^{-1}(h)$. Thus $\gamma_1$ acts by $s_1^{-1}$, where $s_1=\barPsi(\gamma_1)\in\barLambda^\times$ and $s_1\neq1$. So $c_1=s_1^{-1}-1$ is a nonzero, hence invertible, element of $k$.
\end{itemize}
Then $\rmH^i(Q,M)=0$ for all $i$, as follows.
\begin{enumerate}[label = (\roman*)]
 \item \underline{We have $\rmH^j(Q_1,M)=0$ for all $j$}. For $Q_1\simeq\ZZ_p$ acting on a profinite module $N$, one has $\rmH^0=\ker(\gamma_1-1)$, $\rmH^1=N/(\gamma_1-1)N$ and $\rmH^j=0$ for $j\geq2$. The module $M$ is the union of the profinite $Q$-stable submodules $N_m=\barT\otimes_\FF t^{-m}\barLambda$. A continuous cochain on the compact group $Q_1^n$ has compact image, hence lands in some $N_m$. So $C^\bullet(Q_1,M)=\varinjlim_mC^\bullet(Q_1,N_m)$, and since filtered colimits are exact, $\rmH^j(Q_1,M)=\varinjlim_m\rmH^j(Q_1,N_m)$. For $j=0$ this is $\ker(c_1)=0$, for $j=1$ it is $\varinjlim_mN_m/c_1N_m=M/c_1M=0$, since $c_1$ is invertible on $M$, and for $j\geq2$ it is $0$.
 \item \underline{Hochschild--Serre}. The spectral sequence for $Q_1\trianglelefteq Q$,
 \[
 E_2^{ij}=\rmH^i\left(\Delta,\rmH^j(Q_1,M)\right)\Rightarrow\rmH^{i+j}(Q,M),
 \]
 has $E_2^{ij}=0$ for all $i,j$ by (i), so $\rmH^n(Q,M)=0$ for all $n$.
\end{enumerate}
Therefore $\sum_ic_i[\ttx_i]=0$. Since $[\ttx_1],\ldots,[\ttx_a]$ is a $k$-basis of $\rmH^1(G_{F,S},M)$, we get $c=0$. So $\calK_0=0$, hence $\calK=0$, and $\calW_M$ spans $M^a$. The same argument with $M^\dagger$ and the cocycles $\tty_j$, whose classes are linearly independent in $\rmH^1(G_{F,S},M^\dagger)$, gives the other half of the claim.
\end{proof}

\begin{remark}
The assumption that $\barT$ is absolutely irreducible is used in Step~(2) of the proof of the claim. In forthcoming work, we plan to treat the residually reducible case under suitable technical assumptions.
\end{remark}

\subsection{Chebotarev argument}\label{sec:chebotarev}
With the preparations of the previous subsections, we now prove Proposition~\ref{prop:generic}.

Fix $m\geq1$ and generators $\xi_1,\ldots,\xi_s$ of the finitely generated group $\calO_{F,S}^\times$, including the torsion ones. We define
\[
 L_m=F\left(\barT,\ \mu_{p^m},\ \xi_1^{1/p^m},\ldots,\xi_s^{1/p^m}\right),
\]
where $F(\barT)$ is the field cut out by $\barrho$.

\begin{lemma} \label{lem:property_L_m}
For $m \geq 1$, the field $L_{m}$ has the following properties.
\begin{enumerate}[label = \rm (\arabic*)]
 \item $L_m$ is finite Galois over $F$ and unramified outside $S$. Hence it corresponds to an open normal subgroup $H_m=\ker\left(G_{F,S}\rightarrow\Gal(L_m/F)\right)$.
 \item If a finite prime $\frq\notin S$ splits completely in $L_m$, then $a(\frq) \geq m$.
 \item The commutators of elements of $J$ fix $L_{m}$, that is, $[J,J] \subseteq H_m$.
\end{enumerate}
\end{lemma}

\begin{proof}
(1) The field $F(\barT)$ is the fixed field of $\ker\barrho$, so it is finite Galois over $F$ and unramified outside $S_0\subseteq S$. The field $F(\mu_{p^m},\xi_1^{1/p^m},\ldots,\xi_s^{1/p^m})$ is the splitting field of $\prod_i(X^{p^m}-\xi_i)$, so it is Galois. At a finite place $v\notin S$ we have $v\nmid p$ and $\xi_i\in\calO_{F_v}^\times$. The discriminant of $X^{p^m}-\xi_i$ is, up to sign, $(p^m)^{p^m}\xi_i^{p^m-1}$, which is a $v$-unit. So these Kummer extensions are unramified at $v$, and so is $F(\mu_{p^m})$.

(2) Take a prime $\frQ$ of $L_m$ above $\frq$. Splitting completely means $L_{m,\frQ}=F_\frq$, so $\kappa(\frQ)=\kappa(\frq)$. Reduction is injective on $\mu_{p^m}$ because the characteristic of $\kappa(\frq)$ is not $p$, so $p^m\mid\Norm\frq-1$. Each $\xi_i^{1/p^m}$ is a $\frQ$-unit, and its reduction $\eta_i\in\kappa(\frq)^\times$ satisfies $\eta_i^{p^m}=\bar\xi_i$. So every $S$-unit reduces into $(\kappa(\frq)^\times)^{p^m}$. By the ray class sequence \eqref{eq:ray-F} and $\Cl(\calO_{F,S})=0$,
\[
 C_{\frq,S}\simeq\kappa(\frq)^\times/\im(\calO_{F,S}^\times)\twoheadrightarrow\kappa(\frq)^\times/(\kappa(\frq)^\times)^{p^m}\simeq\ZZ/p^m .
\]
The last isomorphism holds because $\kappa(\frq)^\times$ is cyclic of order divisible by $p^m$. Hence the $p$-part of the cyclic group $C_{\frq,S}$ has order $p^{a(\frq)}\geq p^m$.

(3) First, $J$ fixes $F(\barT,\mu_{p^\infty})$. Indeed, since $p$ is odd, $\ZZ_p^\times=\mu_{p-1}\times(1+p\ZZ_p)$. For $v\in G_{F,S}$, the $\mu_{p-1}$-component of $\chi_\cyc(v)$ is the Teichm\"uller lift of $\barchi(v)$, and its $(1+p\ZZ_p)$-component is the image of $v$ in $\Gal(\QQ_\infty/\QQ)$, which is determined by $\Psi(v)$. For $v\in J$ both components are trivial, so $\chi_\cyc(v)=1$. For the Kummer part, for $v\in J$ write $v(\xi_i^{1/p^m})=\kappa_i(v)\,\xi_i^{1/p^m}$ with $\kappa_i(v)\in\mu_{p^m}$. Because $v$ fixes $\mu_{p^m}$,
\[
 \kappa_i(vw)=v\left(\kappa_i(w)\right)\kappa_i(v)=\kappa_i(w)\kappa_i(v),
\]
so $\kappa=(\kappa_i)_i\colon J\rightarrow\mu_{p^m}^{\,s}$ is a homomorphism to an abelian group. An element of $J$ fixes $L_m$ exactly when it lies in $\ker\kappa$. Commutators lie in this kernel, so $[J,J]\subseteq H_m$.
\end{proof}

By Lemma~\ref{lem:bockstein}, $[u_n]B_{\frq,n}\bmod\varpi=-\calB_\frq$, and by Lemma~\ref{lem:eval}, the matrix of $\calB_\frq$ is $c_\frq Z_g$ for a Frobenius element $g\in G_{F,S}$ at $\frq$ with $M^\dagger(g)-1$ invertible, where $c_\frq\in k^\times$. Since $\scU$ is invariant under $k^\times$, Proposition~\ref{prop:generic} follows from the following claim.

\textbf{Claim}: \emph{There are infinitely many finite primes $\frq\notin S$ which split completely in $L_m$ and have a Frobenius element $g_\frq\in G_{F,S}$ with $M^\dagger(g_\frq)-1$ invertible and $Z_{g_\frq}\in\scU$.}

We first treat the nondegenerate case $a,b'>0$. The remaining cases are treated at the end.

\underline{Step 1: commutator translation of $Z_g$.}
For $b=b_{\ttx_i\tty_j}$ the identity $\partial b=\ttx_i\cup\tty_j$ reads
\begin{equation} \label{eq:claim_1.1}
 g\,b(h)-b(gh)+b(g)=\langle \ttx_i(g),\,g\,\tty_j(h)\rangle\qquad(g,h\in G_{F,S}).
\end{equation}
Every $v\in J$ acts trivially on $M$, $M^\dagger$ and $k(1)$. So for $v,w\in J$, \eqref{eq:claim_1.1} becomes
\begin{equation} \label{eq:claim_1.2}
 b(vw)=b(v)+b(w)-\langle \ttx_i(v),\tty_j(w)\rangle .
\end{equation}
Let $h=[v,w]=vwv^{-1}w^{-1}\in J$. Since $\ttx_i|_J$ and $\tty_j|_J$ are homomorphisms into abelian groups, $\ttx_i(h)=\tty_j(h)=0$. Applying \eqref{eq:claim_1.2} to the pair $(h,wv)$ and using $vw=h\cdot wv$, we get $b(vw)=b(h)+b(wv)$. Expanding $b(vw)$ and $b(wv)$ by \eqref{eq:claim_1.2} gives
\begin{equation} \label{eq:claim_1.3}
 b([v,w])=-\langle \ttx_i(v),\tty_j(w)\rangle+\langle \ttx_i(w),\tty_j(v)\rangle .
\end{equation}
Now let $g\in G_{F,S}$ with $M^\dagger(g)-1$ invertible, and let $h\in J$ with $\ttx_i(h)=\tty_j(h)=0$ for all $i,j$. Then \eqref{eq:claim_1.1} for the pair $(h,g)$ gives $b(hg)=b(g)+b(h)$. Moreover $\ttx_i(hg)=\ttx_i(g)$, $\tty_j(hg)=\tty_j(g)$, $M^\dagger(hg)=M^\dagger(g)$, hence $D_{\tty_j}(hg)=D_{\tty_j}(g)$, and $h$ acts trivially on $M^\dagger$. Therefore
\begin{equation} \label{eq:claim_1c}
 Z_{hg}=Z_g+\left(b_{\ttx_i\tty_j}(h)\right)_{j,i}.
\end{equation}
Let $N\geq1$ and $c=h_1\cdots h_N$ with each $h_l=[v_l,w_l]$ a commutator of elements of $J$. Applying \eqref{eq:claim_1c} successively to $h_N g$, $h_{N-1}h_Ng$, \dots, which is allowed because every partial product acts on $M^\dagger$ as $g$ does, we get
\[
 Z_{cg}=Z_g+\sum_{l=1}^N\left(b_{\ttx_i\tty_j}(h_l)\right)_{j,i}.
\]
Define the $k$-bilinear map
\[
 \Theta\colon\calA\times\calA\rightarrow\Mat_{b',a}(k),\qquad \Theta(\alpha,\beta)_{ji}=-\langle\alpha_i,\beta'_j\rangle+\langle\beta_i,\alpha'_j\rangle,
\]
for $\alpha=(\alpha_i;\alpha'_j)$ and $\beta=(\beta_i;\beta'_j)$. Then \eqref{eq:claim_1.3} says $\left(b_{\ttx_i\tty_j}([v,w])\right)_{j,i}=\Theta(\ev v,\ev w)$, and therefore
\begin{equation} \label{eq:Z_cg_2}
 Z_{cg} = Z_g + \sum_{l=1}^{N} \Theta\left(\ev(v_l), \ev(w_l)\right).
\end{equation}

\underline{Step 2: choice of $c\in[J,J]$ with $Z_{cg}\in\scU$.}
Take $N=ab'$, and consider the polynomial map
\[
 \Sigma\colon\calA^{2N}\rightarrow\Mat_{b',a}(k),\qquad(\alpha_l,\beta_l)_{l}\mapsto\sum_{l=1}^{N} \Theta(\alpha_l,\beta_l).
\]
It is surjective. Indeed, fix $(j,i)$. Since the pairing $M\times M^\dagger\rightarrow k(1)\simeq k$ is perfect, there are $m_0\in M$ and $m_0'\in M^\dagger$ with $\langle m_0,m_0'\rangle=-1$. If $\alpha$ has $\alpha_i=\lambda m_0$ and all other entries $0$, and $\beta$ has $\beta'_j=m'_0$ and all other entries $0$, then $\Theta(\alpha,\beta)=\lambda E_{ji}$. Summing $N=ab'$ such terms gives every matrix.

Since $\scU$ is nonempty and Zariski-open, so is $\scU-Z_g$, and since $\Sigma$ is a surjective polynomial map, $\Sigma^{-1}(\scU-Z_g)$ is a nonempty Zariski-open subset of $\calA^{2N}$. By Lemma~\ref{lem:density}, $\calW$ is Zariski dense in $\calA$. Since $k$ is infinite, $\calW^{2N}$ is then Zariski dense in $\calA^{2N}$: a polynomial vanishing on a product of Zariski dense subsets vanishes identically, by induction on the number of factors. Hence there are $v_1,w_1,\ldots,v_N,w_N\in J$ with $\left(\ev(v_l),\ev(w_l)\right)_l\in\Sigma^{-1}(\scU-Z_g)$. With $c_J=\prod_{l=1}^N[v_l,w_l]$, \eqref{eq:Z_cg_2} gives $Z_{c_Jg}\in\scU$.

\underline{Step 3: Chebotarev argument.}
We now choose the starting element $g$. The image $\Psi(H_m)$ equals $\Gal(F_\infty/F_\infty\cap L_m)$, which is open since $L_m\cap F_\infty$ is finite over $F$. Choose $g\in H_m$ with $\Psi(g)\neq1$. Then $\barrho(g)=1$, because $g$ fixes $F(\barT)$, and $\barchi(g)=1$, because $g$ fixes $\mu_p$. So $g$ acts on $M$ by the scalar $\barPsi(g)^{-1}$ and on $M^\dagger$ by the scalar $\barPsi(g)$. Write $\Psi(g)=\gamma^{p^{s_0}c_0}$ with $c_0\in\ZZ_p^\times$. Then
\[
 \barPsi(g)-1=\left(1+t^{p^{s_0}}\right)^{c_0}-1=\bar c_0t^{p^{s_0}}+\cdots\neq0,
\]
so $M^\dagger(g)-1$ is invertible over $k=\FF((t))$. By Lemma~\ref{lem:property_L_m}(3), $g_1:=c_Jg\in H_m$, and $M^\dagger(g_1)=M^\dagger(g)$ because $c_J$ acts trivially on $M^\dagger$. Step~2 gives $Z_{g_1}\in\scU$.

Let
\[
 \scG=\left\{g'\in G_{F,S}:\ \det\left(M^\dagger(g')-1\right)\neq 0\ \text{and}\ Z_{g'}\in\scU\right\}.
\]
This is an open subset of $G_{F,S}$:
\begin{itemize}
 \item the representation $g'\mapsto M^\dagger(g')=\barrho^\vee(1)(g')\,\barPsi(g')$ is continuous, since $\barrho$ has finite image and $\gamma^{a}\mapsto(1+t)^{a}$ is continuous for the $t$-adic topology;
 \item the determinant is continuous and $k^\times$ is open in $k$, and on the locus where it does not vanish, $g'\mapsto(M^\dagger(g')-1)^{-1}=\adj(M^\dagger(g')-1)/\det(M^\dagger(g')-1)$ is continuous;
 \item $g'\mapsto Z_{g'}$ is continuous on this locus, since the cochains $\ttx_i$, $\tty_j$ and $b_{\ttx_i\tty_j}$, the action map and the pairing $M\times M^\dagger\rightarrow k$ are continuous;
 \item $\scU$ is $t$-adically open, being a finite union of nonvanishing loci of polynomials.
\end{itemize}
The set $\scG$ contains $g_1$. Open normal subgroups form a neighbourhood basis of $1$ in the profinite group $G_{F,S}$, so there is an open normal subgroup $N_1$ with $g_1N_1\subseteq\scG$. Put $N_0=N_1\cap H_m$. Then $g_1N_0\subseteq\scG\cap H_m$, since $g_1\in H_m$.

Let $L'$ be the fixed field of $N_0$. It is finite Galois over $F$, unramified outside $S$, contains $L_m$, and $\Gal(L'/F)=G_{F,S}/N_0$. By the Chebotarev density theorem, the set of finite primes $\frq\notin S$ whose Frobenius conjugacy class in $\Gal(L'/F)$ is the class of $\bar g_1=g_1N_0$ has positive density, hence is infinite.

\underline{Step 4: end of the proof of Proposition~\ref{prop:generic}.}
For such a prime $\frq$, the Frobenius elements $\Frob_{\frQ'/\frq}$ of the primes $\frQ'\mid\frq$ of $L'$ run over the whole conjugacy class, so we can pick $\frQ'$ with $\Frob_{\frQ'/\frq}=\bar g_1$. Choose a place $w$ of the maximal extension of $F$ unramified outside $S$ above $\frQ'$. The arithmetic Frobenius elements in the decomposition group $D_w\subseteq G_{F,S}$ form a coset of the image of inertia, and each of them maps to $\bar g_1$. So every such element $g_\frq$ lies in $g_1N_0\subseteq\scG$. Changing $w$ conjugates $D_w$ by an element of $G_{F,S}$, and conjugation does not change the local invariant at $\frq$ of a global class, so Lemma~\ref{lem:eval} applies with this choice of $w$. For each such $\frq$ and $g_\frq$:
\begin{enumerate}[label=(\arabic*)]
 \item Since $g_\frq\in H_m$, the Frobenius of the unramified prime $\frq$ is trivial in $\Gal(L_m/F)$. Thus $\frq$ splits completely in $L_m$, and $a(\frq)\geq m$ by Lemma~\ref{lem:property_L_m}(2). Hence $(\frq,n)$ is admissible for $1\leq n\leq m$.
 \item Choose a generator $\delta_m$ of $G_{\frq,m}$, and let $\delta_n$ be its image in $G_{\frq,n}$, which is again a generator. If $g\mapsto\delta_m^{\ell}$, then $g\mapsto\delta_n^{\ell}$. So the characters $\lambda_\frq$ defined with $\delta_1,\ldots,\delta_m$ all coincide, and $\calB_\frq$ does not depend on $n$.
 \item The character $\lambda_\frq$ vanishes on $D_v$ for $v\in S$, since these places split completely in $E(\frq)$, and it is ramified at $\frq$. So Lemma~\ref{lem:eval} gives that $\calB_\frq$ has matrix $c_\frq Z_{g_\frq}$ with $c_\frq\neq0$, and Lemma~\ref{lem:bockstein} gives $[u_n]B_{\frq,n}\bmod\varpi=-c_\frq Z_{g_\frq}\in\scU$ for every $1\leq n\leq m$, with $u_n=\delta_n-1$, since $\scU$ is stable under $k^\times$.
\end{enumerate}
Since there are infinitely many such $\frq$, Proposition~\ref{prop:generic} is proved in the nondegenerate case.

In the degenerate case $a=0$ or $b'=0$, we have $\Mat_{b',a}(k)=\{0\}$, so $\scU=\{0\}$ and the matrix condition is empty. The Chebotarev density theorem gives infinitely many primes $\frq\notin S$ splitting completely in $L_m$, and $a(\frq)\geq m$ for them by Lemma~\ref{lem:property_L_m}(2). This finishes the proof of Proposition~\ref{prop:generic}.

\section{Euler systems and localized cyclic norm systems}
\label{sec:classical-to-cyclic}

In this section, we first construct the corestriction maps $\cor^{(j)}_{\frq,n}$, prove that they are well defined, and define the localized cyclic norm systems to which Theorems~\ref{thm:WL}--\ref{thm:main} apply. Second, we show that higher-rank Euler systems give rise to such systems. Here we mean Euler systems in the sense of Rubin \cite{Ru} in rank one and of Burns--Sano and Burns--Sakamoto--Sano \cite{BS,BSS} in higher rank. The proofs of the main theorems are given in Section~\ref{sec:mainproof}.

We keep the notation of Sections~\ref{sec:algebra} and~\ref{sec:coh}. For an admissible pair $(\frq,n)$ we write $G=G_{\frq,n}$, $R=R_{\frq,n}=D[G]$ and $\aug\colon R\rightarrow D$ for the augmentation. By Propositions~\ref{prop:Shapiro-Iwasawa} and~\ref{prop:minimal}(1), the localized Iwasawa cohomology groups $\rmH^1_\Iw(F,S,T)_D$ and $\rmH^1_\Iw(E_{\frq,n},S_\frq,T)_D$ are the first cohomology groups of $\RG_\Iw(F,S,T)_D$ and of $\RG_\Iw(E_{\frq,n},S_\frq,T)_D$, and $\rmH^1_\Iw(F,S,T)_D$ is free over $D$. The constructions of Sections~\ref{sec:cor-def}--\ref{sec:iw-norm} use no hypothesis on $T$. In Section~\ref{sec:ES-to-norm} we use the integral models of Section~\ref{sec:integral-models}, and we assume $\rmH^0(F,\barT)=0$ there.

\subsection{Determinant corestriction}\label{sec:cor-def}
Fix an admissible pair $(\frq,n)$, and choose a two-term model $(P,Q,B,\alpha)$ of $\RG_\Iw(E_{\frq,n},S_\frq,T)_D$ over $R$ (Section~\ref{sec:alt-cycles}), for instance the one of Proposition~\ref{prop:minimal}(3). Thus
\begin{equation}\label{eq:model-qn}
 \alpha\colon \left[P\xrightarrow{B} Q\right] \xrightarrow{\sim} \RG_\Iw(E_{\frq,n},S_\frq,T)_D
\end{equation}
with $P$ and $Q$ finite free over $R$, placed in degrees $1$ and $2$, and we put
\[
 P_0=P\otimes_{R,\aug}D,\qquad Q_0=Q\otimes_{R,\aug}D,\qquad B_0=\aug(B).
\]
Since $P$ and $Q$ are free, $[P_0\rightarrow Q_0]=[P\rightarrow Q]\otimes_RD$ computes $\RG_\Iw(E_{\frq,n},S_\frq,T)_D\Lten_{R} D$. Thus $\alpha\Lten_RD$ followed by the isomorphism \eqref{eq:basechange} is a quasi-isomorphism
\begin{equation} \label{eq:smithB_1}
 \alpha_0 \colon \left[ P_0 \xrightarrow{B_0} Q_0 \right]\xrightarrow{\sim}\RG_\Iw(F,S,T)_D.
\end{equation}
The two models \eqref{eq:model-qn} and \eqref{eq:smithB_1} give isomorphisms
\[
 \kappa: \ker B\xrightarrow{\sim}\rmH^1_\Iw(E_{\frq,n},S_\frq,T)_D,\quad\kappa_0: \ker B_0\xrightarrow{\sim}\rmH^1_\Iw(F,S,T)_D.
\]
Denote by
\[
 \cor_{\frq,n}=(\iota^\frq)^{-1}\circ\cor^D_{\frq,n}\colon \rmH^1_\Iw(E_{\frq,n},S_\frq,T)_D\rightarrow \rmH^1_\Iw(F,S,T)_D,
\]
where $\cor^D_{\frq,n}\colon \rmH^1_\Iw(E_{\frq,n},S_\frq,T)_D\rightarrow\rmH^1_\Iw(F,S_\frq,T)_D$ is induced by
corestriction from $E_{\frq,n}$ to $F$ along the cyclotomic tower, and
$\iota^\frq\colon \rmH^1_\Iw(F,S,T)_D\xrightarrow{\sim}\rmH^1_\Iw(F,S_\frq,T)_D$ is induced by inflation
(Lemma~\ref{lem:support-F}). By Remark~\ref{rem:basechange-cor}, $\cor_{\frq,n}$ is the map induced on $\rmH^1$ by the canonical morphism $\RG_\Iw(E_{\frq,n},S_\frq,T)_D\rightarrow\RG_\Iw(E_{\frq,n},S_\frq,T)_D\Lten_RD$ followed by \eqref{eq:basechange}. On the models this canonical morphism is represented by the reduction map $x\mapsto x\otimes1$ from $[P\rightarrow Q]$ to $[P_0\rightarrow Q_0]$. Taking $\rmH^1$, we obtain
\begin{equation}\label{eq:cor-model}
 \kappa_0\circ\aug|_{\ker B}=\cor_{\frq,n}\circ\kappa,
\end{equation}
where $\aug|_{\ker B}\colon\ker B\rightarrow\ker B_0$ applies $\aug$ to coordinates. In particular 
\[
\cor_{\frq,n}(\lambda x)=\aug(\lambda)\cor_{\frq,n}(x)
\]
for $\lambda\in R$.

Since $R=R_{\frq,n}$ is the group ring of a cyclic $p$-group over $D$, we have the
$j$-th augmentation map $\aug^{(j)}\colon\bid{R}{j}\ker B\rightarrow\bigwedge^j_D\ker B_0$
of \eqref{eq:augj}.

\begin{definition}[The $j$-th corestriction]\label{def:cor}
For $j\geq1$ we define the \emph{$j$-th corestriction map} as
\begin{equation}\label{eq:corj}
 \cor^{(j)}_{\frq,n}=\bigwedge^j_D\kappa_0\circ\aug^{(j)}\circ\bid{R}{j}(\kappa)^{-1}
 \colon\ \bid{R_{\frq,n}}{j}\rmH^1_\Iw(E_{\frq,n},S_\frq,T)_D\rightarrow\bigwedge^j_D\rmH^1_\Iw(F,S,T)_D.
\end{equation}
\end{definition}

We prove some properties of this corestriction map, including verifying that it does not depend on the two-term model $(P,Q,B,\alpha)$.

\begin{proposition}\label{prop:cor-welldef}
Let $(\frq,n)$ be admissible and $j\geq1$.
\begin{enumerate}[label=\textup{(\arabic*)}]
\item The map $\cor^{(j)}_{\frq,n}$ is $D$-linear and satisfies $\cor^{(j)}_{\frq,n}(\lambda z)=\aug(\lambda)\cor^{(j)}_{\frq,n}(z)$ for $\lambda\in R$.
\item Lemma~\ref{lem:bidual-basic} identifies $(\bid{R}{j}\rmH^1_\Iw(E_{\frq,n},S_\frq,T)_D)\otimes_DK$ with $\bigwedge^j_{K[G]}\rmH^1_\Iw(E_{\frq,n},S_\frq,T)_K$. Under this identification, the $K$-linear extension of $\cor^{(j)}_{\frq,n}$ is the $j$-th exterior power of $\cor_{\frq,n}$:
\[
 x_1\wedge\cdots\wedge x_j\mapsto\cor_{\frq,n}(x_1)\wedge\cdots\wedge\cor_{\frq,n}(x_j),
\]
where $x_i\in \rmH^1_\Iw(E_{\frq,n},S_\frq,T)_K$ for $i=1,\ldots, j$.
\item The map $\cor^{(j)}_{\frq,n}$ does not depend on the choice of the two-term model $(P,Q,B,\alpha)$.
\item For $j=1$ the evaluation map $\rmH^1_\Iw(E_{\frq,n},S_\frq,T)_D\rightarrow\bid{R}{1}\rmH^1_\Iw(E_{\frq,n},S_\frq,T)_D$ is an isomorphism, and $\cor^{(1)}_{\frq,n}\circ\ev=\cor_{\frq,n}$.
\item Take the model $[R^{h+q+r}\xrightarrow{B_{\frq,n}}R^{h+q}]$ of Proposition~\ref{prop:minimal}(3). Then $(P_0,Q_0,B_0,\alpha_0)$ is the fixed Smith model \eqref{eq:smithB}. In the coordinates of these models, $\cor^{(j)}_{\frq,n}$ is the map $\aug^{(j)}$ of \eqref{eq:augj}. In particular
\[
 \im\cor^{(j)}_{\frq,n}=\aug^{(j)}\left(\bid{R}{j}J_{B_{\frq,n}}\right)\subseteq\bigwedge_D^jJ_0=\bigwedge_D^j\rmH^1_\Iw(F,S,T)_D.
\]
\end{enumerate}
\end{proposition}
\begin{proof}
(1) The maps $\bid{R}{j}(\kappa)^{-1}$ and $\varepsilon_B$ are $R$-linear and $\bigwedge^j\kappa_0$ is $D$-linear. By Lemma~\ref{lem:alt-functorial}(1), $\aug^{(j)}(\lambda x)=\aug(\lambda)\aug^{(j)}(x)$.

(2) The ring $R\otimes_DK=K[G]$ is a flat $R$-algebra and a finite product of fields, so Lemma~\ref{lem:bidual-basic}(1)--(2) gives the identification. Let $x_1,\ldots,x_j\in \rmH^1_\Iw(E_{\frq,n},S_\frq,T)_K$ and $y_i=\kappa^{-1}(x_i)\in(\ker B)_K$. By naturality of evaluation maps, $\bid{R}{j}(\kappa)^{-1}\otimes K$ sends $x_1\wedge\cdots\wedge x_j$ to $y_1\wedge\cdots\wedge y_j$. By Lemma~\ref{lem:alt-cycles}(2), $\varepsilon_B\otimes K$ sends $y_1\wedge\cdots\wedge y_j$ to the same wedge, viewed in $\bigwedge^j_{K[G]}P_K$. By Lemma~\ref{lem:alt-functorial}(1), the extension of $\aug^{(j)}$ sends it to $\aug(y_1)\wedge\cdots\wedge\aug(y_j)$, with $\aug(y_i)\in(\ker B_0)_K$. Applying $\bigwedge^j\kappa_0$ and \eqref{eq:cor-model} gives $\cor_{\frq,n}(x_1)\wedge\cdots\wedge\cor_{\frq,n}(x_j)$. Pure wedges generate $\bigwedge^j_{K[G]}\rmH^1_\Iw(E_{\frq,n},S_\frq,T)_K$, and hence this concludes the proof of (2).

(3) Let $\cor'$ be the map obtained from a second model. By (2) and the fact that $\cor_{\frq,n}$ does not involve the model, $\cor^{(j)}_{\frq,n}-\cor'$ vanishes after $\otimes_DK$. Its values lie in the free $D$-module $\bigwedge^j_D\rmH^1_\Iw(F,S,T)_D$, which injects into its rationalization. Hence $\cor^{(j)}_{\frq,n}=\cor'$, as desired.

(4) For $j=1$ we have $\mathrm{Alt}^1(B)=\{x\in P:\beta_i(x)=0\text{ for all }i\}=\ker B$. Since $\varepsilon_B\circ\ev_{\ker B}$ is the inclusion and $\varepsilon_B$ is a bijection onto $\ker B$, the map $\ev_{\ker B}$ is an isomorphism. By naturality, so is $\ev_{\rmH^1_\Iw(E_{\frq,n},S_\frq,T)_D}$. The formula follows from \eqref{eq:cor-model}.

(5) By Proposition~\ref{prop:minimal}(3), the model can be chosen so that its augmentation, together with $\alpha_0$, is the Smith model \eqref{eq:smithB}. The assertion is then \eqref{eq:corj} read in these coordinates, with $J_{B_{\frq,n}}=\ker B_{\frq,n}$ and $J_0=\ker B_0$ as in Section~\ref{sec:algebra}.
\end{proof}

\begin{remark}\label{rem:cor-trivial-character}
Since $K[G]$ is a product of fields and $\aug\colon K[G]\rightarrow K$ is the projection onto one factor, $K$ is a flat $K[G]$-module. Hence $(\ker B)_K\otimes_{K[G],\aug}K=(\ker B_0)_K$, and $\cor_{\frq,n}$ induces an isomorphism $\rmH^1_\Iw(E_{\frq,n},S_\frq,T)_K\otimes_{K[G],\aug}K\simeq \rmH^1_\Iw(F,S,T)_K$. Proposition~\ref{prop:cor-welldef}(2) therefore says the following. Rationally, $\cor^{(j)}_{\frq,n}$ is the projection of $\bigwedge^j_{K[G]}\rmH^1_\Iw(E_{\frq,n},S_\frq,T)_K$ onto its trivial-character component $\bigwedge^j_K(\rmH^1_\Iw(E_{\frq,n},S_\frq,T)_K\otimes_{K[G],\aug}K)$, followed by this identification. The content of Definition~\ref{def:cor} is integrality. On the possibly larger lattice $\bid{R}{j}\rmH^1_\Iw(E_{\frq,n},S_\frq,T)_D$ of $R$-valued alternating functionals, this rational map takes values in $\bigwedge^j_D\rmH^1_\Iw(F,S,T)_D$.
\end{remark}

\subsection{Localized cyclic norm systems}\label{sec:norm-systems}

\begin{definition}[Localized cyclic norm system]\label{def:norm}
Let $j\geq1$. A \emph{localized cyclic norm system of rank $j$} consists of the following data:
\begin{itemize}
\item an element $z\in\bigwedge^j_D\rmH^1_\Iw(F,S,T)_D$, called the \emph{base class};
\item for every admissible pair $(\frq,n)$, a class $z_{\frq,n}\in\bid{R_{\frq,n}}{j}\rmH^1_\Iw(E_{\frq,n},S_\frq,T)_D$ and a unit $a_{\frq,n}\in D^\times$,
\end{itemize}
such that for every admissible pair
\begin{equation}\label{eq:normrel}
 \cor^{(j)}_{\frq,n}(z_{\frq,n})=a_{\frq,n}z .
\end{equation}
The system is \emph{nonzero} if $z\neq0$.
\end{definition}

\begin{remark}\label{rem:norm-intersection}
(1) Put $\calN^{(j)}_{\frq,n}=\im\cor^{(j)}_{\frq,n}$. For a fixed $z\in\bigwedge^j_D\rmH^1_\Iw(F,S,T)_D$, auxiliary classes satisfying \eqref{eq:normrel} exist if and only if
\[
 z\in\bigcap_{(\frq,n)\ \mathrm{admissible}}\calN^{(j)}_{\frq,n}.
\]
Indeed, $\bid{R}{j}\rmH^1_\Iw(E_{\frq,n},S_\frq,T)_D$ is a $D$-module via $D\subseteq R$, and $\cor^{(j)}_{\frq,n}$ is $D$-linear by Proposition~\ref{prop:cor-welldef}(1). So $a_{\frq,n}^{-1}z_{\frq,n}$ maps to $z$. Conversely one may take $a_{\frq,n}=1$. Allowing units makes it possible to use the usual Euler factors directly, see Lemma~\ref{lem:unit}.

(2) Since $\rmH^1_\Iw(F,S,T)_D$ is free, $\bigwedge^j_D\rmH^1_\Iw(F,S,T)_D=0$ for $j>\rank_D\rmH^1_\Iw(F,S,T)_D$. So a nonzero system of rank $j$ forces $j\leq\rank_D\rmH^1_\Iw(F,S,T)_D=r+q$, in the notation of Proposition~\ref{prop:minimal}(2).
\end{remark}

\begin{lemma}\label{lem:unit}
Let $\frq\nmid p$ be a finite prime. Let $P\in\calO[X,X^{-1}]$ be a Laurent polynomial with at least one coefficient in $\calO^\times$. Then $P([\frq])$ and $P([\frq]^{-1})$ belong to $D^\times$. In particular $P([\frq]^{\pm1})\in D^\times$ whenever $P(0)=1$.
\end{lemma}
\begin{proof}
As in the proof of Lemma~\ref{lem:local}, $[\frq]\neq1$ in $\Gamma$. By \eqref{eq:Psi-infinite-order}, its image $x=\barPsi([\frq])$ in $\FF\lrbracket{t}^\times\subseteq k^\times$ has infinite multiplicative order. An element of $k$ algebraic over the finite field $\FF$ lies in a finite subfield of $k$ and, if nonzero, has finite multiplicative order. Hence $x$ and $x^{-1}$ are transcendental over $\FF$.

By assumption, $\barP=P\bmod\varpi$ is nonzero. Choose $N$ such that $Q(X)=X^N\barP(X) \in \FF[X]$. Since $Q\neq0$ and $x$, $x^{-1}$ are transcendental over $\FF$, we have $\barP(x)=x^{-N}Q(x)\neq0$ and $\barP(x^{-1}) = x^{N} Q(x^{-1}) \neq 0$. The composite $\Lambda\rightarrow D\rightarrow k$ is the reduction
\[
\Lambda\rightarrow\Lambda/\varpi=\FF\lrbracket{t}\hookrightarrow\FF((t)).
\]
So the image of $P([\frq]^{\pm1})$ in $k$ is $\barP(x^{\pm1})\neq0$. Therefore $P([\frq]^{\pm1})\in D^\times$. If $P(0)=1$, then the constant coefficient is a unit, so the hypothesis holds automatically.
\end{proof}

\begin{remark}
The unit property of the Euler factors as Lemma \ref{lem:unit} is a statement in $D$. At another height-one prime an Euler factor can have positive valuation. For example, when $T=\ZZ_p(1)$ one has $T^\dagger=\ZZ_p$ and $P_\frq(X)=1-X$. Then $1-[\frq]^{-1}$ lies in $t\Lambda$, while it is a unit at $(\varpi)$. Accordingly, the comparison of characteristic ideals at all height-one primes in Section~\ref{sec:allprimes} retains these Euler factors and the specified support.
\end{remark}

\subsection{Euler systems}\label{sec:higher-rank-ES}
We use the classical definition of an Euler system in \cite[Chapter~II, Definition~1.1]{Ru}, and its exterior-bidual generalization in higher rank of Burns--Sakamoto--Sano \cite[Definition~6.1 and Remark~6.2]{BSS}.\footnote{The convention in \cite{BS} places the classes in the cohomology of the Tate dual of the representation used to define the Euler polynomials. Thus, to obtain classes with coefficients in our $T$, their coefficient representation is $T^\dagger$. The convention of \cite[\S6.1]{BSS} places the classes directly in the cohomology of $T$.}

\subsubsection{Fields, Frobenius elements and Euler polynomials}
Let $\scK\subseteq\barF$ be an abelian extension of $F$ containing $F_\infty$ and the field $E(\frq)$ of Section~\ref{sec:auxiliary} for every finite prime $\frq\notin S$. For instance, Rubin's field in \cite[Chapter~II, Definition~1.1]{Ru} contains the maximal $p$-power subextension of the ray class field of conductor $\frq$, and hence $E(\frq)$. In particular $\scK$ contains
\[
 E_{\frq,n,m}:=E_{\frq,n}F_m
\]
for every admissible pair $(\frq,n)$ and every $m\geq0$. Write $\Omega(\scK)$ for the set of finite extensions of $F$ contained in $\scK$. For $E\in\Omega(\scK)$ put
\[
 \Delta_E=\Gal(E/F),\qquad S(E)=S\cup S_{\ram}(E/F),
\]
where $S_{\ram}(E/F)$ is the set of finite primes of $F$ ramified in $E$. More generally, for a finite set $S'$ of places with $S_0\subseteq S'$ we put $S'(E)=S'\cup S_{\ram}(E/F)$.

For a finite prime $\frq\notin S_0$, choose an arithmetic Frobenius $\Fr_\frq$ and define
\[
 P_\frq(X)=\det_\calO\left(1-X\Fr_\frq^{-1}\mid T^\dagger\right)\in\calO[X].
\]
The representation $T^\dagger$ is unramified at $\frq$, so this polynomial does not depend on the choice of Frobenius lift. Its constant term is $1$. When $\frq$ is unramified in $E/F$, let $\sigma_{\frq,E}\in\Delta_E$ be its arithmetic Frobenius. Then $P_\frq(\sigma_{\frq,E}^{-1})$ is the evaluation of $P_\frq$ in $\calO[\Delta_E]$. Note that the coefficients of $P_\frq$ are formed with the action of $\Fr_\frq$ on $T^\dagger$, whereas the argument $\sigma_{\frq,E}^{-1}$ acts through the field extension. For $E\subseteq E'$ in $\Omega(\scK)$, the projection $\pi_{E'/E}\colon\calO[\Delta_{E'}]\rightarrow\calO[\Delta_E]$ maps $\sigma_{\frq,E'}$ to $\sigma_{\frq,E}$.

\subsubsection{Corestriction, inflation and rational exterior powers}
Let $E\in\Omega(\scK)$ and let $U$ be a finite set of places with $U\supseteq S_0(E)$. The $\calO[\Delta_E]$-module $\rmH^1(G_{E,U},T)$ is finitely generated, and $\rmH^1(G_{E,U},T)\otimes_\calO L=\rmH^1(G_{E,U},V)$. Since $L[\Delta_E]$ is a finite product of fields, Lemma~\ref{lem:bidual-basic} gives an injection
\begin{equation}\label{eq:rational-embedding}
 \bid{\calO[\Delta_E]}{j}\rmH^1(G_{E,U},T)\hookrightarrow\left(\bid{\calO[\Delta_E]}{j}\rmH^1(G_{E,U},T)\right)\otimes_\calO L=\bigwedge^j_{L[\Delta_E]}\rmH^1(G_{E,U},V).
\end{equation}
We use it to regard integral exterior biduals as lattices in rational exterior powers.

For $E\subseteq E'$ in $\Omega(\scK)$ and $U\supseteq S_0(E')$, corestriction
\[
 \cor_{E'/E,U}\colon\rmH^1(G_{E',U},V)\rightarrow\rmH^1(G_{E,U},V)
\]
is semilinear with respect to $\pi_{E'/E}$. Hence it induces a map
\[
 \cor^{(j)}_{E'/E,U}\colon\bigwedge^j_{L[\Delta_{E'}]}\rmH^1(G_{E',U},V)\rightarrow\bigwedge^j_{L[\Delta_E]}\rmH^1(G_{E,U},V),\quad x_1\wedge\cdots\wedge x_j\mapsto\cor(x_1)\wedge\cdots\wedge\cor(x_j).
\]
To see that it is well-defined, note that it is the composite of
\[
 \bigwedge^j_{L[\Delta_{E'}]}N'\rightarrow\left(\bigwedge^j_{L[\Delta_{E'}]}N'\right)\otimes_{L[\Delta_{E'}]}L[\Delta_E]=\bigwedge^j_{L[\Delta_E]}\left(N'\otimes_{L[\Delta_{E'}]}L[\Delta_E]\right)
\]
with the exterior power of the $L[\Delta_E]$-linear map induced by $\cor$. For finite sets $U\subseteq U'$ with $U\supseteq S_0(E)$, inflation is an injective $\calO[\Delta_E]$-linear map
\[
 \inf_{E,U,U'}\colon\rmH^1(G_{E,U},T)\hookrightarrow\rmH^1(G_{E,U'},T).
\]
We write $\iota^{(j)}_{E,U,U'}$ for its $j$-th exterior power over $L[\Delta_E]$. By functoriality of exterior biduals, $\bid{\calO[\Delta_E]}{j}(\inf_{E,U,U'})$ is an integral map whose rationalization is $\iota^{(j)}_{E,U,U'}$. These maps are transitive in towers and in the supports. Corestriction commutes with inflation, and 
\[
\cor^{(j)}_{E'/E,U}(\lambda x)=\pi_{E'/E}(\lambda)\cor^{(j)}_{E'/E,U}(x)
\]
for $\lambda\in L[\Delta_{E'}]$.

We now give the definition of Euler systems following \cite[Definition~6.1 and Remark~6.2]{BSS}.
\begin{definition}[Euler systems]\label{def:ES}
Let $j\geq1$ and let $S'$ be a finite set of places with $S_0\subseteq S'\subseteq S$. An \emph{Euler system of rank $j$ relative to $S'$} is a family
\[
 c=(c_E)_{E\in\Omega(\scK)},\qquad c_E\in\bid{\calO[\Delta_E]}{j}\rmH^1(G_{E,S'(E)},T),
\]
such that for all $E\subseteq E'$ in $\Omega(\scK)$,
\begin{equation}\label{eq:classical-es-relation}
 \cor^{(j)}_{E'/E,S'(E')}(c_{E'})=\left(\prod_{\frq\in S'(E')\smallsetminus S'(E)}P_\frq(\sigma_{\frq,E}^{-1})\right)\,\iota^{(j)}_{E,S'(E),S'(E')}(c_E)
 \quad\text{in }\bigwedge^j_{L[\Delta_E]}\rmH^1(G_{E,S'(E')},V).
\end{equation}
A prime $\frq\in S'(E')\smallsetminus S'(E)$ lies outside $S'$, ramifies in $E'$ and is unramified in $E$, so $\sigma_{\frq,E}$ is defined.
\end{definition}

\begin{remark}\label{rem:ES-literature}
(1) Let $j=1$. Then \eqref{eq:classical-es-relation} is the norm relation of \cite[Chapter~II, Definition~1.1]{Ru}, with the primes of $\frN$ given by $S'_{\mathrm{fin}}$. If $(c_E)_E$ is an Euler system in Rubin's sense, then each $c_E$ is unramified outside $S'(E)$. Indeed, $F_\infty/F$ is unramified outside $p$ and $p\mid\frN$, so $(c_{EF_m})_m$ is a corestriction-compatible family, and \cite[Corollary~B.3.5]{Ru} over $E$ shows that it comes from $\varprojlim_m\rmH^1(G_{EF_m,S_0},T)$, because no finite prime splits completely in $EF_\infty/E$. Hence $(\ev(c_E))_E$ is an
Euler system of rank one in the sense of Definition~\ref{def:ES}. Conversely, Rubin's definition also requires that $\scK$ contains $F^{\mathrm{ray}}(\frq)$ for every finite prime $\frq\notin S'$, whereas Definition~\ref{def:ES} only requires $E(\frq)\subseteq\scK$ for $\frq\notin S$. If $\scK$ satisfies Rubin's condition and $\rmH^0(E,\barT)=0$ for all $E\in\Omega(\scK)$, the two notions coincide; see also \cite[Remark 6.10]{BSS}, and Remark~\ref{rem:H0} for the condition $\rmH^{0}(E,\barT)=0$.

(2) Euler systems are usually constructed relative to a small set $S'$, for instance $S'=S_0$, whereas the set $S$ of this paper is enlarged so that $\Cl(\calO_{F,S})=0$. Lemma~\ref{lem:change-S} converts the former into the latter.
\end{remark}

\begin{lemma}\label{lem:change-S}
Let $S_0\subseteq S'\subseteq S$ and let $c'$ be an Euler system of rank $j$ relative to $S'$. For $E\in\Omega(\scK)$, let $\Sigma(E)$ be the set of primes $\frq\in S\smallsetminus S'$ that are unramified in $E$, and put
\[
 \calE_E=\prod_{\frq\in\Sigma(E)}P_\frq(\sigma_{\frq,E}^{-1})\in\calO[\Delta_E],\qquad
 c_E := \calE_E\cdot\bid{\calO[\Delta_E]}{j}(\inf_{E,S'(E),S(E)})(c'_E).
\]
Then $c=(c_E)_E$ is an Euler system of rank $j$ relative to $S$.
\end{lemma}
\begin{proof}
The primes in $S\smallsetminus S'$ are finite, do not lie above $p$, and lie outside $S_0$, so $P_\frq$ is defined for them. Moreover $S'(E)\subseteq S(E)$, so $c_E$ is well defined and lies in the asserted bidual. Let $E\subseteq E'$. Then $\Sigma(E')\subseteq\Sigma(E)$, and $\pi_{E'/E}(\calE_{E'})=\prod_{\frq\in\Sigma(E')}P_\frq(\sigma_{\frq,E}^{-1})$. In $\bigwedge^j_{L[\Delta_E]}\rmH^1(G_{E,S(E')},V)$, semilinearity, the commutation of corestriction with inflation and the corestriction relation for $c'$ give
\begin{align}
 \cor^{(j)}_{E'/E,S(E')}(c_{E'})
 &=\pi_{E'/E}(\calE_{E'})\,\iota^{(j)}_{E,S'(E'),S(E')}\left(\cor^{(j)}_{E'/E,S'(E')}(c'_{E'})\right) \notag \\
 &=\pi_{E'/E}(\calE_{E'})\prod_{\frq\in S'(E')\smallsetminus S'(E)}P_\frq(\sigma_{\frq,E}^{-1})\ \iota^{(j)}_{E,S'(E),S(E')}(c'_E). \label{eq:support-S-1}
\end{align}
A prime in $S'(E')\smallsetminus S'(E)$ lies outside $S'$, ramifies in $E'$ and is unramified in $E$. Either it lies outside $S$, and then it belongs to $S(E')\smallsetminus S(E)$, or it lies in $S\smallsetminus S'$, and then it belongs to $\Sigma(E)\smallsetminus\Sigma(E')$. Conversely, both of these sets are contained in $S'(E')\smallsetminus S'(E)$. Hence
\[
 S'(E')\smallsetminus S'(E)=\left(S(E')\smallsetminus S(E)\right)\sqcup\left(\Sigma(E)\smallsetminus\Sigma(E')\right),
\]
and $\pi_{E'/E}(\calE_{E'})\prod_{\frq\in\Sigma(E)\smallsetminus\Sigma(E')}P_\frq(\sigma_{\frq,E}^{-1})=\calE_E$. By transitivity of inflation, the right-hand-side of \eqref{eq:support-S-1} becomes
\begin{multline*} 
 \prod_{\frq\in S(E')\smallsetminus S(E)}P_\frq(\sigma_{\frq,E}^{-1})\ \iota^{(j)}_{E,S(E),S(E')}\left(\calE_E\,\iota^{(j)}_{E,S'(E),S(E)}(c'_E)\right)
 \\ 
 =\prod_{\frq\in S(E')\smallsetminus S(E)}P_\frq(\sigma_{\frq,E}^{-1})\ \iota^{(j)}_{E,S(E),S(E')}(c_E).
\end{multline*}
Together with \eqref{eq:support-S-1}, this verfies the corestriction relation required for $c$. The lemma is therefore proved.
\end{proof}

\subsubsection{Relations in the cyclotomic towers}
Let $c$ be an Euler system of rank $j$ relative to $S$. Let $(\frq,n)$ be an admissible pair and $m\geq0$. The extension $F_m/F$ is unramified outside $S_p(F)\subseteq S$. The extension $E_{\frq,n}/F$ is ramified exactly at $\frq$, where it is totally ramified. Hence
\[
 S(F_m)=S,\qquad S(E_{\frq,n,m})=S_\frq,\qquad\Delta_{E_{\frq,n,m}}=G_{\frq,n}\times\Gamma_m,
\]
where the last equality holds because $E_{\frq,n}\cap F_\infty=F$. Since $\frq\nmid p$ is unramified in $F_\infty$, its Frobenius $\sigma_{\frq,F_m}\in\Gamma_m$ is the image of $[\frq]\in\Gamma$. Relation \eqref{eq:classical-es-relation} therefore gives the following relations, in which the product of Euler factors is empty or reduces to the single factor $P_\frq$.
\begin{equation}\label{eq:vertical-es}
 \cor^{(j)}_{F_{m+1}/F_m,S}(c_{F_{m+1}})=c_{F_m},\qquad
 \cor^{(j)}_{E_{\frq,n,m+1}/E_{\frq,n,m},S_\frq}(c_{E_{\frq,n,m+1}})=c_{E_{\frq,n,m}},
\end{equation}
and
\begin{equation}\label{eq:horizontal-es}
 \cor^{(j)}_{E_{\frq,n,m}/F_m,S_\frq}(c_{E_{\frq,n,m}})=P_\frq(\sigma_{\frq,F_m}^{-1})\,\iota^{(j)}_{F_m,S,S_\frq}(c_{F_m}).
\end{equation}
Similarly, for $1\leq n\leq n'\leq a(\frq)$, the sets of ramified primes of $E_{\frq,n',m}$ and $E_{\frq,n,m}$ agree, so
\[
 \cor^{(j)}_{E_{\frq,n',m}/E_{\frq,n,m},S_\frq}(c_{E_{\frq,n',m}})=c_{E_{\frq,n,m}}.
\]
Consequently, if one is only given classes at the maximal depth $n=a(\frq)$ satisfying \eqref{eq:vertical-es} and \eqref{eq:horizontal-es}, one obtains classes at every smaller positive depth by corestriction, and they satisfy the same relations.

\subsection{Iwasawa-level cyclic norm systems}\label{sec:iw-norm}
For an admissible pair $(\frq,n)$, corestriction from $E_{\frq,n,m}$ to $F_m$ and inflation from $S$ to $S_\frq$ are compatible with corestriction in $m$. Passing to the inverse limit gives maps
\[
 \cor_{\frq,n,\Iw}\colon\rmH^1_\Iw(E_{\frq,n},S_\frq,T)\rightarrow\rmH^1_\Iw(F,S_\frq,T),\qquad
 \iota_{\frq,\Iw}\colon\rmH^1_\Iw(F,S,T)\rightarrow\rmH^1_\Iw(F,S_\frq,T).
\]
The first is semilinear for $\aug\colon\Lambda[G_{\frq,n}]\rightarrow\Lambda$ and the second is $\Lambda$-linear. By Remark~\ref{rem:basechange-cor} and Lemma~\ref{lem:support-F}, their localizations at $(\varpi)$ are the maps $\cor^D_{\frq,n}$ and $\iota^\frq$, and $\iota^\frq$ is an isomorphism. Hence $\iota_{\frq,\Iw}\otimes_\Lambda K$ is an isomorphism. By Lemma~\ref{lem:bidual-basic}, applied to the flat maps $\Lambda[G_{\frq,n}]\rightarrow K[G_{\frq,n}]$ and $\Lambda\rightarrow K$, we have
\[
 \left(\bid{\Lambda[G_{\frq,n}]}{j}\rmH^1_\Iw(E_{\frq,n},S_\frq,T)\right)\otimes_\Lambda K=\bigwedge^j_{K[G_{\frq,n}]}\rmH^1_\Iw(E_{\frq,n},S_\frq,T)_K,
\]
and similarly over $\Lambda$, where the subscript $K$ denotes $-\otimes_\Lambda K$. We write
\[
 \cor^{(j)}_{\frq,n,K}\colon\bigwedge^j_{K[G_{\frq,n}]}\rmH^1_\Iw(E_{\frq,n},S_\frq,T)_K\rightarrow\bigwedge^j_K\rmH^1_\Iw(F,S_\frq,T)_K,
\]
and
\[
\iota^{(j)}_{\frq,K}\colon\bigwedge^j_K\rmH^1_\Iw(F,S,T)_K\xrightarrow{\sim}\bigwedge^j_K\rmH^1_\Iw(F,S_\frq,T)_K
\]
for the exterior powers of $\cor_{\frq,n,\Iw}\otimes K$ and $\iota_{\frq,\Iw}\otimes K$. The first is defined as in Section~\ref{sec:higher-rank-ES}.

\begin{definition}[Iwasawa-level cyclic norm system]\label{def:iw-norm}
Let $j\geq1$. An \emph{Iwasawa-level cyclic norm system of rank $j$} consists of the following data:
\begin{itemize}
\item a class $\bfc_F\in\bid{\Lambda}{j}\rmH^1_\Iw(F,S,T)$;
\item for every admissible pair $(\frq,n)$, a class $\bfc_{\frq,n}\in\bid{\Lambda[G_{\frq,n}]}{j}\rmH^1_\Iw(E_{\frq,n},S_\frq,T)$ and a unit $a_{\frq,n}\in D^\times$,
\end{itemize}
such that for every admissible pair
\begin{equation}\label{eq:iwasawa-es-relation}
 \cor^{(j)}_{\frq,n,K}(\bfc_{\frq,n})=a_{\frq,n}\,\iota^{(j)}_{\frq,K}(\bfc_F)\qquad\text{in }\bigwedge^j_K\rmH^1_\Iw(F,S_\frq,T)_K .
\end{equation}
It is \emph{nonzero} if $\bfc_F\neq0$.
\end{definition}

\begin{proposition}\label{prop:iw-to-loc}
Let $(\bfc_F,\bfc_{\frq,n},a_{\frq,n})$ be an Iwasawa-level cyclic norm system of rank $j$. Put
\[
 z=\bfc_F\otimes1,\qquad z_{\frq,n}=\bfc_{\frq,n}\otimes1,
\]
using the identifications of Lemma~\ref{lem:bidual-basic}(1), we have
\begin{gather*}
 \left(\bid{\Lambda}{j}\rmH^1_\Iw(F,S,T)\right)\otimes_\Lambda D=\bid{D}{j}\rmH^1_\Iw(F,S,T)_D=\bigwedge^j_D\rmH^1_\Iw(F,S,T)_D,\\
 \left(\bid{\Lambda[G_{\frq,n}]}{j}\rmH^1_\Iw(E_{\frq,n},S_\frq,T)\right)\otimes_\Lambda D=\bid{R_{\frq,n}}{j}\rmH^1_\Iw(E_{\frq,n},S_\frq,T)_D.
\end{gather*}
Then $(z,z_{\frq,n},a_{\frq,n})$ is a localized cyclic norm system of rank $j$. It is nonzero if and only if $\bfc_F\neq0$.
\end{proposition}
\begin{proof}
The displayed identifications hold by Lemma~\ref{lem:bidual-basic}(1) applied to the flat maps $\Lambda\rightarrow D$ and $\Lambda[G_{\frq,n}]\rightarrow\Lambda[G_{\frq,n}]\otimes_\Lambda D=R_{\frq,n}$, together with Proposition~\ref{prop:Shapiro-Iwasawa}. The equality $\bid{D}{j}\rmH^1_\Iw(F,S,T)_D=\bigwedge^j_D\rmH^1_\Iw(F,S,T)_D$ holds because $\rmH^1_\Iw(F,S,T)_D$ is free. By Lemma~\ref{lem:bidual-basic}(3), $\bid{\Lambda}{j}\rmH^1_\Iw(F,S,T)$ is $\Lambda$-torsion-free, so it injects into its localization. Hence $z\neq0$ if and only if $\bfc_F\neq0$.

Both sides of \eqref{eq:normrel} lie in the free $D$-module $\bigwedge^j_D\rmH^1_\Iw(F,S,T)_D$, so it suffices to compare them after $\otimes_DK$. Write the image of $z_{\frq,n}$ in $\bigwedge^j_{K[G]}\rmH^1_\Iw(E_{\frq,n},S_\frq,T)_K$ as a sum of pure wedges. By Proposition~\ref{prop:cor-welldef}(2), the image of $\cor^{(j)}_{\frq,n}(z_{\frq,n})$ in $\bigwedge^j_K\rmH^1_\Iw(F,S,T)_K$ is obtained by applying $\cor_{\frq,n}=(\iota^\frq)^{-1}\circ\cor^D_{\frq,n}$ to each factor. Since $\cor^D_{\frq,n}$ and $\iota^\frq$ are the localizations of $\cor_{\frq,n,\Iw}$ and $\iota_{\frq,\Iw}$, this image is
\[
 \left(\iota^{(j)}_{\frq,K}\right)^{-1}\left(\cor^{(j)}_{\frq,n,K}(\bfc_{\frq,n})\right)
 =\left(\iota^{(j)}_{\frq,K}\right)^{-1}\left(a_{\frq,n}\iota^{(j)}_{\frq,K}(\bfc_F)\right)
 =a_{\frq,n}z,
\]
by \eqref{eq:iwasawa-es-relation}.
\end{proof}

\begin{remark}\label{rem:iw-to-loc}
Proposition~\ref{prop:iw-to-loc} needs no hypothesis on $T$. The relation \eqref{eq:iwasawa-es-relation} is imposed only rationally over $\Lambda$. The integrality needed in Definition~\ref{def:norm} is supplied by the integrality of $\cor^{(j)}_{\frq,n}$.
\end{remark}

\subsection{From Euler systems to localized cyclic norm systems}\label{sec:ES-to-norm}

\begin{proposition}\label{prop:ES-to-Iw}
Assume $\rmH^0(F,\barT)=0$. Let $S_0\subseteq S'\subseteq S$, and let $c$ be an Euler system of rank $j\geq1$ relative to $S'$.
\begin{enumerate}[label=\textup{(\arabic*)}]
\item There is a unique $\bfc_F\in\bid{\Lambda}{j}\rmH^1_\Iw(F,S',T)$ with $\rho_m(\bfc_F)=c_{F_m}$ for all $m\geq0$. Here $\rho_m$ is the map of Lemma~\textup{\ref{lem:bidual-iwasawa-comparison}(3)} for $(E,U)=(F,S')$.
\item One has $\bfc_F\neq0$ if and only if $c_{F_m}\neq0$ for some $m\geq0$.
\item Assume $S'=S$. For every admissible pair $(\frq,n)$ there is a unique
\[
 \bfc_{\frq,n}\in\bid{\Lambda[G_{\frq,n}]}{j}\rmH^1_\Iw(E_{\frq,n},S_\frq,T)
\]
with $\rho_m(\bfc_{\frq,n})=c_{E_{\frq,n,m}}$ for all $m\geq0$, where $\rho_m$ is the map for $(E,U)=(E_{\frq,n},S_\frq)$. The data $(\bfc_F,\bfc_{\frq,n},a_{\frq,n})$ with $a_{\frq,n}=P_\frq([\frq]^{-1})$ form an Iwasawa-level cyclic norm system of rank $j$.
\end{enumerate}
\end{proposition}
\begin{proof}
(1) The extension $F_m/F$ is unramified outside $S_p(F)\subseteq S'$, so $S'(F_m)=S'$ for all $m$. Hence \eqref{eq:classical-es-relation} for $F_m\subseteq F_{m+1}$ reads $\cor^{(j)}_{F_{m+1}/F_m,S'}(c_{F_{m+1}})=c_{F_m}$. For $S'=S$ this is the first relation in \eqref{eq:vertical-es}. Take $(E,U)=(F,S')$ in Lemma~\ref{lem:bidual-iwasawa-comparison}. By part (2) of that lemma, the rationalization of $\nu_m$ is $\cor^{(j)}_{F_{m+1}/F_m,S'}$. So $\nu_m(c_{F_{m+1}})$ and $c_{F_m}$ have the same rationalization. Both lie in the bidual at the layer $m$, which is $\calO$-torsion-free, so $\nu_m(c_{F_{m+1}})=c_{F_m}$. Thus $(c_{F_m})_m$ lies in the inverse limit in \eqref{eq:bidual-iwasawa-comparison}, and this isomorphism gives a unique $\bfc_F$.

(2) This follows from the injectivity of \eqref{eq:bidual-iwasawa-comparison}.

(3) The argument of (1) for $(E,U)=(E_{\frq,n},S_\frq)$, with the second relation in \eqref{eq:vertical-es}, gives $\bfc_{\frq,n}$. By Lemma~\ref{lem:unit}, $a_{\frq,n}=P_\frq([\frq]^{-1})$ lies in $\Lambda\cap D^\times$. It remains to prove \eqref{eq:iwasawa-es-relation}. Fix an admissible pair $(\frq,n)$, and put $E=E_{\frq,n}$, so that $EF_m=E_{\frq,n,m}$ and $\Lambda_E=\Lambda[G_{\frq,n}]$. We construct two elements
\[
 w_1,w_2\in\bid{\Lambda}{j}\rmH^1_\Iw(F,S_\frq,T),
\]
which lift the two sides of \eqref{eq:iwasawa-es-relation}, and show that they are equal.

\underline{Step 1: construction of $w_1$ and $w_2$.} Let $\inf\colon\rmH^1_\Iw(F,S,T)\rightarrow\rmH^1_\Iw(F,S_\frq,T)$ be the inflation map, and put
\[
 w_2=P_\frq([\frq]^{-1})\cdot\bid{\Lambda}{j}(\inf)(\bfc_F).
\]
For $w_1$, choose a two-term model $(P,Q,B,\alpha)$ of $\RG(G_{F,S_\frq},\TT_{\frq,n})$ over $\Lambda_E$, by Lemma~\ref{lem:integral-models}(1). By Lemma~\ref{lem:integral-models}(3), $[\aug(P)\xrightarrow{\aug(B)}\aug(Q)]$ is a two-term model of $\RG(G_{F,S_\frq},\TT)$ over $\Lambda$. Hence Lemma~\ref{lem:bidual-iwasawa-comparison}(1) for $(E,S_\frq)$ and for $(F,S_\frq)$ gives isomorphisms
\[
 \bid{\Lambda_E}{j}\rmH^1_\Iw(E,S_\frq,T)\simeq\mathrm{Alt}^j(B),\qquad
 \bid{\Lambda}{j}\rmH^1_\Iw(F,S_\frq,T)\simeq\mathrm{Alt}^j(\aug(B)).
\]
Let $x\in\mathrm{Alt}^j(B)$ correspond to $\bfc_{\frq,n}$. By Lemma~\ref{lem:alt-functorial}(1), applying $\aug$ to coordinates gives an element $\aug_*(x)\in\mathrm{Alt}^j(\aug(B))$. Let $w_1$ be the element corresponding to $\aug_*(x)$.

\underline{Step 2: $\aug_*$ is rationally the corestriction.} We claim that, under Lemma~\ref{lem:bidual-iwasawa-comparison}(1), the maps
\begin{equation}\label{eq:aug-rational}
 \aug_*\colon\mathrm{Alt}^j(B)\rightarrow\mathrm{Alt}^j(\aug(B)),\qquad
 (\aug_m)_*\colon\mathrm{Alt}^j(B_m)\rightarrow\mathrm{Alt}^j(\aug_m(B_m))
\end{equation}
become $\cor^{(j)}_{\frq,n,K}$ after $\otimes_\Lambda K$, respectively $\cor^{(j)}_{E_{\frq,n,m}/F_m,S_\frq}$ after $\otimes_\calO L$. Indeed, by Lemma~\ref{lem:alt-cycles}(2) the four modules become the $j$-th exterior powers of the corresponding kernels. By Lemma~\ref{lem:alt-functorial}(1), the two maps send a pure wedge $y_1\wedge\cdots\wedge y_j$ of elements of the kernel to the wedge of the augmentations of the $y_i$. By Lemma~\ref{lem:integral-models}(3), $\aug$ and $\aug_m$ on kernels are $\cor_{\frq,n,\Iw}$ and $\cor_{E_{\frq,n,m}/F_m}$.

\underline{Step 3: $w_1=w_2$.} By the injectivity of \eqref{eq:bidual-iwasawa-comparison} for $(F,S_\frq)$, it suffices to show that $\rho_m(w_1)=\rho_m(w_2)$ for every $m\geq0$. Both sides lie in $\bid{\calO[\Gamma_m]}{j}\rmH^1(G_{F_m,S_\frq},T)$, which is $\calO$-torsion-free. So we may compare them in $\bigwedge^j_{L[\Gamma_m]}\rmH^1(G_{F_m,S_\frq},V)$.

We first compute $\rho_m(w_2)$. The map $\rho_m$ is semilinear with respect to $\pi_m\colon\Lambda\rightarrow\calO[\Gamma_m]$, and $\pi_m([\frq])=\sigma_{\frq,F_m}$. By Lemma~\ref{lem:bidual-iwasawa-comparison}(5) and $\rho_m(\bfc_F)=c_{F_m}$, the image of $\rho_m(w_2)$ is
\[
 P_\frq(\sigma_{\frq,F_m}^{-1})\,\iota^{(j)}_{F_m,S,S_\frq}(c_{F_m}).
\]

We next compute $\rho_m(w_1)$. By Lemma~\ref{lem:bidual-iwasawa-comparison}(4), we may use the model $[\aug(P)\rightarrow\aug(Q)]$. Then $\rho_m(w_1)$ corresponds to $\pi_{m*}(\aug_*(x))$. Since $\pi_m\circ\aug=\aug_m\circ\pi_m$, this is equal to $(\aug_m)_*(\pi_{m*}(x))$, and $\pi_{m*}(x)$ corresponds to $\rho_m(\bfc_{\frq,n})=c_{E_{\frq,n,m}}$. So by Step 2 the image of $\rho_m(w_1)$ is
\[
 \cor^{(j)}_{E_{\frq,n,m}/F_m,S_\frq}(c_{E_{\frq,n,m}}).
\]
The two images agree by \eqref{eq:horizontal-es}.

\underline{Step 4: proof of \eqref{eq:iwasawa-es-relation}.} We compute the images of $w_1$ and $w_2$ in $\bigwedge^j_K\rmH^1_\Iw(F,S_\frq,T)_K$. By Step 2, the image of $w_1$ is $\cor^{(j)}_{\frq,n,K}(\bfc_{\frq,n})$. By Lemma~\ref{lem:bidual-basic}(1), the image of $w_2$ is $P_\frq([\frq]^{-1})\,\iota^{(j)}_{\frq,K}(\bfc_F)$. Since $w_1=w_2$, this proves \eqref{eq:iwasawa-es-relation}.
\end{proof}

\begin{proposition}[Euler systems give localized cyclic norm systems]\label{prop:classical-to-cyclic}
Assume $\rmH^0(F,\barT)=0$. Let $c$ be an Euler system of rank $j\geq1$ relative to $S$ whose base family $(c_{F_m})_{m\geq0}$ is not identically zero. Let $\bfc_F$ and $\bfc_{\frq,n}$ be the classes of Proposition~\ref{prop:ES-to-Iw}, with $S'=S$. Then
\[
 z=\bfc_F\otimes1,\qquad z_{\frq,n}=\bfc_{\frq,n}\otimes1,\qquad a_{\frq,n}=P_\frq([\frq]^{-1})
\]
form a nonzero localized cyclic norm system of rank $j$ in the sense of Definition~\ref{def:norm}.
\end{proposition}
\begin{proof}
Combine Proposition~\ref{prop:ES-to-Iw} with Proposition~\ref{prop:iw-to-loc}.
\end{proof}

\begin{remark}[The hypothesis on invariants]\label{rem:H0}
Suppose $\barT$ is absolutely irreducible. A nonzero vector of $\rmH^0(F,\barT)$ spans a $G_F$-stable line. Hence $\rmH^0(F,\barT)\neq0$ if and only if $\barT$ is the trivial one-dimensional representation, and $\rmH^0(F,\barT)=0$ is automatic if $d\geq2$. Over a general number field, $r\geq1$ does not exclude the trivial case. For example, the trivial representation $T=\calO$ over an imaginary quadratic field has $r=1$. The hypothesis enters only through the integral models of Section~\ref{sec:integral-models}. The construction of $\cor^{(j)}_{\frq,n}$, Proposition~\ref{prop:iw-to-loc} and Theorems~\ref{thm:WL}--\ref{thm:main} rest on the models over $D$ and $R_{\frq,n}$ in Proposition~\ref{prop:minimal}, which exist for every $T$.
\end{remark}

\section{Proof of the main theorems}\label{sec:mainproof}

In this section we prove Theorems~\ref{thm:WL}, \ref{thm:corestr}, \ref{thm:main} and \ref{main:ES-main-varpi}.

\subsection{Weak Leopoldt property: proof of Theorem~\ref{thm:WL}}\label{sec:proof-WL}

\begin{theorem}[{Weak Leopoldt property: Theorem \ref{thm:WL}}]
Assume that $\barT$ is absolutely irreducible. Suppose that there exists a nonzero localized cyclic norm system of some rank $j\geq1$. Then $\rmH^2_\Iw(F,S,T)$ is a torsion $\Lambda$-module, $\rank_\Lambda\rmH^1_\Iw(F,S,T)=r$, the $D$-module $\rmH^1_\Iw(F,S,T)_D$ is free of rank $r$, and $j\leq r$. In particular $r\geq1$.
\end{theorem}

\begin{proof}
Let $z\in\bigwedge^j_D\rmH^1_\Iw(F,S,T)_D$, with classes $z_{\frq,n}$ and units $a_{\frq,n}\in D^\times$, be a nonzero localized cyclic norm system of rank $j\geq1$. Fix the  model $\left[P_0\xrightarrow{B_0}Q_0\right]$ of \eqref{eq:smithB}, with $P_0=D^{h+q+r}$ and $Q_0=D^{h+q}$. Let $\tte_1,\ldots,\tte_{h+q+r}$ be the standard basis of $P_0$, and identify $\rmH^1_\Iw(F,S,T)_D$ with $J_0=\ker B_0$ through the model. For every admissible pair $(\frq,n)$, let $\left[P\xrightarrow{B_{\frq,n}}Q\right]$, with $P=R_{\frq,n}^{h+q+r}$, be the model of Proposition~\ref{prop:minimal}(3), so that $\aug(B_{\frq,n})=B_0$.

We first show that $q=0$. Suppose to the contrary that $q\geq1$. By Lemma~\ref{lem:alt-cycles}(3), $\rmH^1_\Iw(F,S,T)_D=J_0$ is a direct summand of $P_0$, so $\bigwedge^j_D\rmH^1_\Iw(F,S,T)_D$ is a direct summand of $\bigwedge^j_DP_0$. We regard $z$ as a nonzero element of the free $D$-module $\bigwedge^j_DP_0$. Let $\alpha\geq0$ be the smallest valuation of its coordinates in the basis $(\tte_I)_{|I|=j}$. Then
\[
 z=\varpi^\alpha z_0,\qquad z_0\in\textstyle\bigwedge^j_DP_0,
\]
and the reduction $\barz_0$ of $z_0$ in $\bigwedge^j_k\barP_0$, with $\barP_0=P_0/\varpi P_0$, is nonzero.

Put $\rho=h+1$. Since $q\geq1$, the $\rho$-th row of $B_{0}$ is one of the last $q$ rows of it, which are zero by \eqref{eq:smithB}. For $L\in\Mat_{h+q,h+q+r}(k)$, let $L_\rho\in\barP_0^{\,*}$ be the functional given by its row $\rho$ in the dual basis $(\overline\tte_i^{\,*})$. Put
\[
 \scU=\left\{L\in\Mat_{h+q,h+q+r}(k):\ \iota_{L_\rho}(\barz_0)\neq0\right\}.
\]
The coordinates of $\iota_{L_\rho}(\barz_0)$ in the basis of $\bigwedge^{j-1}_k\barP_0$ are linear forms in the entries of $L$. Hence the complement of $\scU$ is the common zero set of these forms, and $\scU$ is Zariski-open. It is invariant under $k^\times$, since $\iota_{\lambda L_\rho}=\lambda\iota_{L_\rho}$. It is nonempty. Indeed, write $\barz_0=\sum_Ic_I\overline\tte_I$, choose $I$ with $c_I\neq0$ and $i\in I$, and let $L$ have row $\rho$ equal to $\overline\tte_i^{\,*}$. The operator $\iota_{\overline\tte_i^{*}}$ kills $\overline\tte_{I'}$ if $i\notin I'$ and sends it to $\pm\overline\tte_{I'\smallsetminus\{i\}}$ if $i\in I'$. The map $I'\mapsto I'\smallsetminus\{i\}$ is injective on the sets containing $i$. So the coefficient of $\overline\tte_{I\smallsetminus\{i\}}$ in $\iota_{L_\rho}(\barz_0)$ is $\pm c_I\neq0$.

Put $n=\alpha+1$. Since $\barT$ is absolutely irreducible, Proposition~\ref{prop:generic} with $m=n$ and the open set $\scU$ gives a prime $\frq\notin S$ with $a(\frq)\geq n$ and a generator $\delta$ of $G_{\frq,n}$ such that $\dot B:=[u]B_{\frq,n}\in\scU$, where $u=\delta-1$. The pair $(\frq,n)$ is admissible. Write $R=R_{\frq,n}$ and $B=B_{\frq,n}$.

Let $\beta\in P^*$ be row $\rho$ of $B$. Its augmentation is row $\rho$ of $\aug(B)=B_0$, which is zero. By Lemma~\ref{lem:zero}, $\beta=u\eta$ for some $\eta\in P^*$, and $\eta_0:=\aug(\eta)\in P_0^*$ satisfies:
\begin{enumerate}[label=\textup{(\alph*)}]
\item $\iota_{\eta_0}\left(\aug^{(j)}x\right)\in p^n\bigwedge^{j-1}_DP_0$ for every $x\in\bid{R}{j}J_B$;
\item the reduction $\bareta_0$ of $\eta_0$ modulo $\varpi$ is row $\rho$ of $\dot B$.
\end{enumerate}
By (b) and the previous paragraph, $\bareta_0=\dot B_\rho$ with $\dot B\in\scU$, that is, $\boxed{\iota_{\bareta_0}(\barz_0)\neq0}$.

By Proposition~\ref{prop:cor-welldef}(5), the auxiliary class $z_{\frq,n}$ corresponds to an element $x\in\bid{R}{j}J_B$ with $\aug^{(j)}(x)=\cor^{(j)}_{\frq,n}(z_{\frq,n})$. The norm relation \eqref{eq:normrel} gives
\[
 \aug^{(j)}(x)=a_{\frq,n}z=a_{\frq,n}\varpi^\alpha z_0 .
\]
Since $\iota_{\eta_0}$ is $D$-linear, (a) gives $a_{\frq,n}\varpi^\alpha\iota_{\eta_0}(z_0)\in p^n\bigwedge^{j-1}_DP_0$. Write $p=\varpi^ev$ with $v\in\calO^\times$, so that $p^nD=\varpi^{en}D$. The module $\bigwedge^{j-1}_DP_0$ is free and $a_{\frq,n}$ is a unit, so comparing coordinates gives
\[
 \iota_{\eta_0}(z_0)\in\varpi^{en-\alpha}\textstyle\bigwedge^{j-1}_DP_0 .
\]
Here $en-\alpha\geq n-\alpha=1$. Reduction modulo $\varpi$ commutes with contraction (Lemma~\ref{lem:alt-functorial}(1)), so $\iota_{\bareta_0}(\barz_0)=0$. This contradicts the boxed result above. Hence $q=0$.

Finally, by Lemma~\ref{lem:smith-ranks}, $q=0$ means that $\rmH^2_\Iw(F,S,T)$ is $\Lambda$-torsion, that $\rank_\Lambda \rmH^1_\Iw(F,S,T)=r$ and that $\rmH^1_\Iw(F,S,T)_D$ is free of rank $r$. If $j>r$, then $\bigwedge^j_D\rmH^1_\Iw(F,S,T)_D=0$, which contradicts $z\neq0$. Hence $j\leq r$, and in particular $r\geq1$.
\end{proof}

\subsection{Proof of Theorem~\ref{thm:corestr}}\label{sec:proof-corestr}
We first record two properties of the integers $d_e(n)$ of \eqref{eq:depth}. For $n\geq1$ we have
\begin{equation}\label{eq:depth-bounds}
 n\leq d_e(n)\leq en .
\end{equation}
The upper bound is the term $s=0$. For the lower bound, $p^s-1\geq s$ for $s\geq0$, and $e\geq1$, so $e(n-s)+p^s-1\geq(n-s)+s=n$ for $0\leq s\leq n$.

\begin{theorem}[{Theorem \ref{thm:corestr}}]
Assume that $r\geq1$ and that $\rmH^2_\Iw(F,S,T)$ is a torsion $\Lambda$-module. Then $\rmH^1_\Iw(F,S,T)_D$ is free of rank $r$ over $D$ and $\rmH^2_\Iw(F,S,T)_D$ has finite length $b$. For an admissible pair $(\frq,n)$ put
\[
 \calN^{(r)}_{\frq,n}=\im\left(\cor^{(r)}_{\frq,n}\right)\subseteq\bigwedge^r_D\rmH^1_\Iw(F,S,T)_D .
\]
\begin{enumerate}[label=\textup{(\roman*)}]
\item For every admissible pair $(\frq,n)$,
\[
 \varpi^{\min(b,en)}\bigwedge^r_D\rmH^1_\Iw(F,S,T)_D\subseteq\calN^{(r)}_{\frq,n}.
\]
\end{enumerate}
Assume moreover that $\barT$ is absolutely irreducible. Then the following also hold.
\begin{enumerate}[label=\textup{(\roman*)},start=2]
\item For every $m\geq1$ there are infinitely many primes $\frq\notin S$ with $a(\frq)\geq m$ such that
\[
 \calN^{(r)}_{\frq,n}\subseteq\varpi^{\min(b,d_e(n))}\bigwedge^r_D\rmH^1_\Iw(F,S,T)_D\qquad\text{for all }1\leq n\leq m.
\]
For each such prime and each $1\leq n\leq m$ with $d_e(n)\geq b$, one has $\calN^{(r)}_{\frq,n}=\varpi^b\bigwedge^r_D\rmH^1_\Iw(F,S,T)_D$.
\item One has the equality of lattices
\[
 \bigcap_{(\frq,n)\ \mathrm{admissible}}\calN^{(r)}_{\frq,n}=\Fitt^0_D\left(\rmH^2_\Iw(F,S,T)_D\right)\bigwedge^r_D\rmH^1_\Iw(F,S,T)_D=\varpi^b\bigwedge^r_D\rmH^1_\Iw(F,S,T)_D .
\]
\item Suppose that $e\leq p-1$. Then $\length_D\left(\bigwedge^r_D\rmH^1_\Iw(F,S,T)_D/\calN^{(r)}_{\frq,n}\right)\leq\min(b,en)$ for every admissible pair $(\frq,n)$. For every $m\geq1$ there are infinitely many primes $\frq\notin S$ with $a(\frq)\geq m$ for which equality holds for all $1\leq n\leq m$. In particular, for every $n\geq1$,
\[
 \max_{\frq\notin S,\ a(\frq)\geq n}\length_D\left(\bigwedge^r_D\rmH^1_\Iw(F,S,T)_D\Big/\calN^{(r)}_{\frq,n}\right)=\min(b,en).
\]
\end{enumerate}
\end{theorem}

\begin{proof}
By Lemma~\ref{lem:smith-ranks}, $q=0$, the module $\rmH^1_\Iw(F,S,T)_D$ is free of rank $r$, $\rmH^2_\Iw(F,S,T)_D$ has finite length $b=a_1+\cdots+a_h$, and $\Fitt_D^0(\rmH^2_\Iw(F,S,T)_D)=\varpi^bD$. Fix the Smith model $[P_0\xrightarrow{B_0}Q_0]$ of \eqref{eq:smithB}. Since $q=0$, we have $P_0=D^{h+r}$, $Q_0=D^h$ and $B_0=[\diag(\varpi^{a_1},\ldots,\varpi^{a_h})\mid0_{h\times r}]$. Identify $\rmH^1_\Iw(F,S,T)_D$ with $J_0=\ker B_0$ through the model. For every admissible pair $(\frq,n)$, let $[P\xrightarrow{B_{\frq,n}}Q]$, with $P=R_{\frq,n}^{h+r}$ and $Q=R_{\frq,n}^h$, be the model of Proposition~\ref{prop:minimal}(3), so that $B_{\frq,n}\in\Mat_{h,h+r}(R_{\frq,n})$ and $\aug(B_{\frq,n})=B_0$. Put $J_{B_{\frq,n}}=\ker B_{\frq,n}$.

Let $\tte_1,\ldots,\tte_{h+r}$ be the standard basis of $P_0$. As before Theorem~\ref{thm:algebra},
\[
 \textstyle\bigwedge^r_D\rmH^1_\Iw(F,S,T)_D=\bigwedge^r_DJ_0=D\omega_0,\qquad \omega_0=\tte_{h+1}\wedge\cdots\wedge\tte_{h+r}.
\]
By Proposition~\ref{prop:cor-welldef}(5), for every admissible pair $(\frq, n)$, we have $\calN^{(r)}_{\frq,n}=\aug^{(r)}(\bid{R_{\frq,n}}{r}J_{B_{\frq,n}})$. A $D$-submodule of $D\omega_0$ is either $0$ or of the form $\varpi^cD\omega_0$ with $c\geq0$, and then the quotient has length $c$.

\textbf{Case 1}: \emph{The case $h=0$.}

Then $b=0$, $\rmH^2_\Iw(F,S,T)_D=0$ and $Q_0=0$, so the auxiliary model is $[R_{\frq,n}^r\rightarrow0]$ and $J_{B_{\frq,n}}=R_{\frq,n}^r$. Hence $\bid{R_{\frq,n}}{r}J_{B_{\frq,n}}=\bigwedge^r_{R_{\frq,n}}R_{\frq,n}^r$ is generated by $\omega_0$, whose augmentation generates $D\omega_0$. So $\calN^{(r)}_{\frq,n}=\bigwedge^r_D\rmH^1_\Iw(F,S,T)_D=\varpi^0\bigwedge^r_D\rmH^1_\Iw(F,S,T)_D$ for every admissible pair. This proves (i), (iii), the inequality in (iv), and the inclusions in (ii). For (ii) and (iv) it remains to find infinitely many primes $\frq\notin S$ with $a(\frq)\geq m$. Proposition~\ref{prop:generic} gives them, applied to the open set $\scU=\Mat_{0,r}(k)$, which is a point.

\textbf{Case 2}: \emph{From now on assume $h\geq1$}. 

In this case, Theorem~\ref{thm:algebra} applies to $B=B_{\frq,n}$, with $N=h+r$ and $M=h$.

(i) By Theorem~\ref{thm:algebra}(1), $\calN^{(r)}_{\frq,n}\supseteq(\varpi^b,p^n)D\omega_0$. Since $p^nD=\varpi^{en}D$, we have $(\varpi^b,p^n)=\varpi^{\min(b,en)}D$.

(ii) Let $\cU\subseteq\Mat_{h,h+r}(k)$ be the open set of Theorem~\ref{thm:algebra}(2). It is nonempty, Zariski-open and invariant under $k^\times$, and it depends only on $a_1,\ldots,a_h$ and $r$, not on $n$ or on the generator of $G_{\frq,n}$. Fix $m\geq1$. Since $\barT$ is absolutely irreducible, Proposition~\ref{prop:generic} applied to $\scU$ gives infinitely many primes $\frq\notin S$ with $a(\frq)\geq m$, and generators $\delta_n$ of $G_{\frq,n}$, such that $[u_n]B_{\frq,n}\bmod\varpi\in\cU$ for $1\leq n\leq m$, where $u_n=\delta_n-1$. For each such $\frq$ and $1\leq n\leq m$, the pair $(\frq,n)$ is admissible, and Theorem~\ref{thm:algebra}(2), for $G=G_{\frq,n}$ with the generator $\delta_n$, gives
\[
 \calN^{(r)}_{\frq,n}\subseteq\varpi^{\min(b,d_e(n))}D\omega_0 .
\]
If moreover $d_e(n)\geq b$, then $en\geq b$ by \eqref{eq:depth-bounds}, so $\min(b,d_e(n))=\min(b,en)=b$. Together with (i) this gives $\calN^{(r)}_{\frq,n}=\varpi^bD\omega_0$.

(iii) For every admissible pair, $\varpi^bD\omega_0\subseteq\varpi^{\min(b,en)}D\omega_0\subseteq\calN^{(r)}_{\frq,n}$ by (i). Hence the intersection contains $\varpi^b\bigwedge^r_D\rmH^1_\Iw(F,S,T)_D$. Conversely, put $n=\max(1,b)$. Then $d_e(n)\geq n\geq b$ by \eqref{eq:depth-bounds}. By (ii) with $m=n$, there is a prime $\frq$ with $a(\frq)\geq n$ and $\calN^{(r)}_{\frq,n}=\varpi^b\bigwedge^r_D\rmH^1_\Iw(F,S,T)_D$. So the intersection is contained in $\varpi^b\bigwedge^r_D\rmH^1_\Iw(F,S,T)_D$. Finally $\varpi^bD=\Fitt_D^0(\rmH^2_\Iw(F,S,T)_D)$ by Lemma~\ref{lem:smith-ranks}(3).

(iv) Suppose $e\leq p-1$. By the last assertion of Theorem~\ref{thm:algebra}, the bounds \eqref{eq:lower} and \eqref{eq:upper} coincide for every $n\geq1$, that is, $\min(b,d_e(n))=\min(b,en)$. By (i), $\calN^{(r)}_{\frq,n}=\varpi^cD\omega_0$ with $c\leq\min(b,en)$ for every admissible pair, which is the inequality. For the primes of (ii), (i) and (ii) give $\calN^{(r)}_{\frq,n}=\varpi^{\min(b,en)}D\omega_0$ for all $1\leq n\leq m$, which is the equality. The last formula follows, since such primes exist for $m=n$.
\end{proof}
\subsection{The proof of Theorem~\ref{thm:main}}\label{sec:proof-main}

In this subsection, we prove Theorem \ref{thm:main}. Before that, we introduce some backgrounds on the determinant line.

\subsubsection{Interlude: the determinant line}
For a finite free $D$-module $X$ of rank $s$, we put 
\[
\det_DX :=\bigwedge^s_D X, \quad (\det_DX)^{-1} :=\Hom_D(\det_DX,D).
\]
Let $(P,Q,B,\alpha)$ be a two-term model of $\RG_\Iw(F,S,T)_D$ over $D$, with $P$ placed in degree $1$ (Section~\ref{sec:alt-cycles}). With the convention that 
\[
\det C :=\bigotimes_i(\det C^i)^{(-1)^i}
\]
for any perfect $D$-complex $C$, its inverse determinant is
\[
 \Delta_\Iw(F,S,T)_D := \det_{D}^{-1}(\RG_\Iw(F,S,T)_D) = \det_DP\otimes_D(\det_DQ)^{-1}.
\]
Let $\kappa_B\colon\ker B\xrightarrow{\sim}\rmH^1_\Iw(F,S,T)_D$ be the isomorphism given by the model, and suppose that $\rmH^2_\Iw(F,S,T)_D$ has finite length. Then $\coker B\simeq \rmH^2_\Iw(F,S,T)_D$ is torsion, so $B_K=B\otimes_DK$ is surjective. By flatness, $(\ker B)_K=\ker B_K$, which has dimension $r':=\rank P-\rank Q$. There is an exact sequence
\[
 0\rightarrow(\ker B)_K\rightarrow P_K\xrightarrow{B_K}Q_K\rightarrow0 .
\]

Let $B\colon P\rightarrow Q$ be a map of finite free modules over a domain with fraction
field $K$. Assume that $B_K$ is surjective. Put $s=\rank Q$ and
$r'=\rank P-s=\dim_K(\ker B)_K$. For $x\in\bigwedge^{r'}_K(\ker B)_K$ and
$y_1,\ldots,y_s\in P_K$ the element $x\wedge y_1\wedge\cdots\wedge y_s\in\det_KP_K$
depends only on $x$ and on $B_Ky_1,\ldots,B_Ky_s$. Indeed, changing $y_i$ by an
element of $(\ker B)_K$ adds a term containing $r'+1$ vectors of the
$r'$-dimensional space $(\ker B)_K$, which vanishes. Since $B_K$ is surjective, every
$(z_1,\ldots,z_s)\in Q_K^s$ is of the form $(B_Ky_1,\ldots,B_Ky_s)$. The element
is multilinear and alternating in $(z_1,\ldots,z_s)$, so it defines a $K$-linear map
\[
 \phi_B\colon\textstyle\bigwedge^{r'}_K(\ker B)_K\otimes_K\det_KQ_K\rightarrow\det_KP_K,\quad
 x\otimes(z_1\wedge\cdots\wedge z_s)\mapsto x\wedge y_1\wedge\cdots\wedge y_s .
\]
It sends a basis vector to a basis vector: a basis of $(\ker B)_K$ together with
lifts of a basis of $Q_K$ is a basis of $P_K$, by the exact sequence
$0\rightarrow(\ker B)_K\rightarrow P_K\rightarrow Q_K\rightarrow0$. Both sides are one-dimensional $K$-vector spaces, so $\phi_B$ is an isomorphism. We define the \emph{trivialization map} $\vartheta_B$ as the composite
\begin{equation}\label{eq:trivialization_map}
\begin{split}
 \vartheta_B\colon \Delta_\Iw(F,S,T)_D\otimes_DK&=\det_KP_K\otimes_K(\det_KQ_K)^{-1}
 \xrightarrow{\ \ev\circ(\phi_B^{-1}\otimes1)\ }\textstyle\bigwedge^{r'}_K(\ker B)_K\\
 &\xrightarrow{\ \bigwedge^{r'}\kappa_B\ }\textstyle\bigwedge^{r'}_K\rmH^1_\Iw(F,S,T)_K ,
\end{split}
\end{equation}
where the map
\[
 \ev\colon\textstyle\bigwedge^{r'}_K(\ker B)_K\otimes_K\det_KQ_K\otimes_K(\det_KQ_K)^{-1}\rightarrow\bigwedge^{r'}_K(\ker B)_K
\]
is induced by the evaluation pairing $\det_KQ_K\otimes_K(\det_KQ_K)^{-1}\rightarrow K$.

\begin{lemma}[The determinant lattice]\label{lem:det-lattice}
Assume that $\rmH^2_\Iw(F,S,T)$ is a torsion $\Lambda$-module. Then $\rmH^1_\Iw(F,S,T)_D$ is free of rank $r$. For every two-term model $(P,Q,B,\alpha)$ of $\RG_\Iw(F,S,T)_D$ over $D$, one has $\rank P-\rank Q=r$ and
\begin{equation}\label{eq:detlattice}
 \vartheta_B(\Delta_\Iw(F,S,T)_D)=\Fitt_D^0(\rmH^2_\Iw(F,S,T)_D)\textstyle\bigwedge^r_D\rmH^1_\Iw(F,S,T)_D
\end{equation}
as lattices in $\bigwedge^r_K\rmH^1_\Iw(F,S,T)_K$. In particular, the lattice $\vartheta_B(\Delta_\Iw(F,S,T)_D)$ does not depend on the choice of the model of $\RG_\Iw(F,S,T)_D$.
\end{lemma}
\begin{proof}
By Lemma~\ref{lem:smith-ranks}, $q=0$, $\rmH^1_\Iw(F,S,T)_D$ is free of rank $r$ and $\rmH^2_\Iw(F,S,T)_D$ has finite length. Since $D$ is a principal ideal domain, the Smith normal form of $B$ gives bases $f_1,\ldots,f_s$ of $Q$ and $\tilde e_1,\ldots,\tilde e_s,g_1,\ldots,g_{r'}$ of $P$, and integers $c_1,\ldots,c_s\geq0$, such that
\[
 B\tilde e_i=\varpi^{c_i}f_i\quad(1\leq i\leq s),\qquad Bg_a=0\quad(1\leq a\leq r').
\]
There is no zero row, because $B_K$ is surjective. Hence $\ker B=\bigoplus_aDg_a$, so $r'=\rank_D\ker B=\rank_D\rmH^1_\Iw(F,S,T)_D=r$. Moreover $\coker B\simeq\bigoplus_iD/\varpi^{c_i}D$. Since $\coker B\simeq \rmH^2_\Iw(F,S,T)_D$, we get $\sum_ic_i=\length_D\rmH^2_\Iw(F,S,T)_D=b$, and $\Fitt_D^0(\rmH^2_\Iw(F,S,T)_D)=\varpi^bD$ by Lemma~\ref{lem:smith-ranks}(3).

The $D$-module $\Delta_\Iw(F,S,T)_D$ is free of rank one, generated by
\[
 \Omega=(\tilde e_1\wedge\cdots\wedge\tilde e_s\wedge g_1\wedge\cdots\wedge g_r)\otimes(f_1\wedge\cdots\wedge f_s)^\vee,
\]
where $(f_1\wedge\cdots\wedge f_s)^\vee$ is the dual generator of $(\det_DQ)^{-1}$. Put $g=g_1\wedge\cdots\wedge g_r$. By definition of $\phi_B$, applied with $y_i=\tilde e_i$,
\[
 \phi_B\left(g\otimes(B\tilde e_1\wedge\cdots\wedge B\tilde e_s)\right)=g\wedge\tilde e_1\wedge\cdots\wedge\tilde e_s=(-1)^{rs}\,\tilde e_1\wedge\cdots\wedge\tilde e_s\wedge g .
\]
Since $B\tilde e_1\wedge\cdots\wedge B\tilde e_s=\varpi^bf_1\wedge\cdots\wedge f_s$, we get $\vartheta_B(\Omega)=(-1)^{rs}\varpi^b\bigwedge^r\kappa_B(g)$. The elements $\kappa_B(g_a)$ form a basis of $\rmH^1_\Iw(F,S,T)_D$, so $\bigwedge^r\kappa_B(g)$ generates $\bigwedge^r_D\rmH^1_\Iw(F,S,T)_D$. Hence \[
\vartheta_B(\Delta_\Iw(F,S,T)_D)=\varpi^b\bigwedge^r_D\rmH^1_\Iw(F,S,T)_D=\Fitt_D^0(\rmH^2_\Iw(F,S,T)_D)\bigwedge^r_D \rmH^1_\Iw(F,S,T)_D
\]
as desired.
\end{proof}

\begin{lemma}\label{lem:char-length}
Let $U\supseteq S_0$ be a finite set of places of $F$. Suppose that $\rmH^2_\Iw(F,U,T)$ is a torsion $\Lambda$-module and that $\rmH^1_\Iw(F,U,T)_D$ is free of rank $r$. Let $\bfc\in\bid{\Lambda}{r}\rmH^1_\Iw(F,U,T)$ be nonzero, and let $z=\bfc\otimes1\in\bigwedge^r_D\rmH^1_\Iw(F,U,T)_D$ under Lemma~\textup{\ref{lem:bidual-basic}(1)}. Then the following hold.
\begin{enumerate}[label = \rm (\arabic*)]
    \item $Q_\bfc=\bid{\Lambda}{r}\rmH^1_\Iw(F,U,T)/\Lambda\bfc$ is a finitely generated torsion $\Lambda$-module.
    \item We have
\[
 \Char_\Lambda(Q_\bfc)D=\varpi^{\length_D\left(\bigwedge^r_D\rmH^1_\Iw(F,U,T)_D/Dz\right)}D,\qquad \Char_\Lambda\left(\rmH^2_\Iw(F,U,T)\right)D=\varpi^{\length_D\rmH^2_\Iw(F,U,T)_D}D .
\]
\end{enumerate}
In particular, $\Char_\Lambda(Q_\bfc)D\subseteq\Char_\Lambda(\rmH^2_\Iw(F,U,T))D$ if and only if $\length_D\left(\bigwedge^r_D\rmH^1_\Iw(F,U,T)_D/Dz\right)\geq\length_D\rmH^2_\Iw(F,U,T)_D$.
\end{lemma}
\begin{proof}
The module $\bid{\Lambda}{r}\rmH^1_\Iw(F,U,T)$ is finitely generated, being a module of homomorphisms between finitely generated modules over the noetherian ring $\Lambda$. By Lemma~\ref{lem:bidual-basic}(1) for the flat map $\Lambda\rightarrow D$, and since $\rmH^1_\Iw(F,U,T)_D$ is free,
\[
 \left(\bid{\Lambda}{r}\rmH^1_\Iw(F,U,T)\right)_D=\bid{D}{r}\rmH^1_\Iw(F,U,T)_D=\bigwedge^r_D\rmH^1_\Iw(F,U,T)_D,
\]
which is free of rank one. So $\bid{\Lambda}{r}\rmH^1_\Iw(F,U,T)$ has rank one. It is $\Lambda$-torsion-free by Lemma~\ref{lem:bidual-basic}(3), so $\Lambda\bfc\simeq\Lambda$, and $Q_\bfc$ has rank zero, that is, it is torsion. By flatness, $(Q_\bfc)_D=\bigwedge^r_D\rmH^1_\Iw(F,U,T)_D/Dz$. Both formulas in (2) now follow from \eqref{eq:char-at-varpi}, and the last assertion follows from (2).
\end{proof}

\begin{theorem}[{Euler system divisibility: Theorem \ref{thm:main}}]
Assume that $\barT$ is absolutely irreducible and that $r\geq1$. Let $z$ be the base class of a nonzero localized cyclic norm system of rank $r$. Then the following hold.
\begin{enumerate}[label=\textup{(\arabic*)}]
\item $\rmH^2_\Iw(F,S,T)$ is a torsion $\Lambda$-module, and $\rmH^1_\Iw(F,S,T)_D$ is free of rank $r$ over $D$.
\item One has $z\in\Fitt^0_D\left(\rmH^2_\Iw(F,S,T)_D\right)\bigwedge^r_D\rmH^1_\Iw(F,S,T)_D$. Equivalently,
\[
 \length_D\left(\bigwedge^r_D\rmH^1_\Iw(F,S,T)_D\Big/Dz\right)\geq\length_D\rmH^2_\Iw(F,S,T)_D .\tag{\ref{eq:mainlength}}
\]
\item Let $\Delta_\Iw(F,S,T)_D=\det^{-1}_D\RG_\Iw(F,S,T)_D$ be the inverse determinant line, and let $\vartheta\colon\Delta_\Iw(F,S,T)_D\otimes_DK\xrightarrow{\sim}\bigwedge^r_K\rmH^1_\Iw(F,S,T)_K$ be its trivialization by cohomology \eqref{eq:trivialization_map}. Then $\vartheta^{-1}(z)\in\Delta_\Iw(F,S,T)_D$.
\item Suppose that $z=\bfc_F\otimes1$ for some $\bfc_F\in\bid{\Lambda}{r}\rmH^1_\Iw(F,S,T)$. Then $Q_{\bfc_F}$ is a finitely generated torsion $\Lambda$-module, and
\[
 \Char_\Lambda\left(Q_{\bfc_F}\right)D\subseteq\Char_\Lambda\left(\rmH^2_\Iw(F,S,T)\right)D .\tag{\ref{eq:mainchar}}
\]
\end{enumerate}
\end{theorem}

\begin{proof}
Let $z$, $z_{\frq,n}$ and $a_{\frq,n}$ be a nonzero localized cyclic norm system of rank $r$.

(1) By Theorem~\ref{thm:WL} with $j=r$, $\rmH^2_\Iw(F,S,T)$ is $\Lambda$-torsion and $\rmH^1_\Iw(F,S,T)_D$ is free of rank $r$.

(2) By (1), the hypotheses of Theorem~\ref{thm:corestr} hold. Put $b=\length_D\rmH^2_\Iw(F,S,T)_D$. For every admissible pair, $z\in\calN^{(r)}_{\frq,n}$. Indeed $a_{\frq,n}^{-1}\in D\subseteq R_{\frq,n}$, and Proposition~\ref{prop:cor-welldef}(1) and \eqref{eq:normrel} give $\cor^{(r)}_{\frq,n}(a_{\frq,n}^{-1}z_{\frq,n})=a_{\frq,n}^{-1}a_{\frq,n}z=z$. Put $n=\max(1,b)$, so that $d_e(n)\geq b$ by \eqref{eq:depth-bounds}. Theorem~\ref{thm:corestr}(ii) with $m=n$ gives a prime $\frq$ with $a(\frq)\geq n$ and $\calN^{(r)}_{\frq,n}=\varpi^b\bigwedge^r_D\rmH^1_\Iw(F,S,T)_D$. Hence
\[
 z\in\varpi^b\textstyle\bigwedge^r_D\rmH^1_\Iw(F,S,T)_D=\Fitt_D^0(\rmH^2_\Iw(F,S,T)_D)\bigwedge^r_D\rmH^1_\Iw(F,S,T)_D .
\]
For the equivalence, let $\omega$ be a generator of the free rank-one module $\bigwedge^r_D\rmH^1_\Iw(F,S,T)_D$. Since $z\neq0$, we can write $z=\varpi^cv\omega$ with $c\geq0$ and $v\in D^\times$. Then $\length_D(\bigwedge^r_D\rmH^1_\Iw(F,S,T)_D/Dz)=c$, and $z\in\varpi^b\bigwedge^r_D\rmH^1_\Iw(F,S,T)_D$ if and only if $c\geq b=\length_D\rmH^2_\Iw(F,S,T)_D$. This is \eqref{eq:mainlength}.

(3) By Lemma~\ref{lem:det-lattice} and (2), $z\in\Fitt_D^0(\rmH^2_\Iw(F,S,T)_D)\bigwedge^r_D\rmH^1_\Iw(F,S,T)_D=\vartheta(\Delta_\Iw(F,S,T)_D)$, that is, $\vartheta^{-1}(z)\in\Delta_\Iw(F,S,T)_D$.

(4) Since $z\neq0$, also $\bfc_F\neq0$. By (1), Lemma~\ref{lem:char-length} applies with $U=S$ and $\bfc=\bfc_F$. It shows that $\bid{\Lambda}{r}\rmH^1_\Iw(F,S,T)/\Lambda\bfc_F$ is finitely generated and torsion, and that \eqref{eq:mainchar} is equivalent to \eqref{eq:mainlength}, which holds by (2).
\end{proof}

\begin{corollary}[Reconstruction of the determinant lattice]\label{cor:det}
Assume that $\barT$ is absolutely irreducible, that $r\geq1$ and that $\rmH^2_\Iw(F,S,T)$ is a torsion $\Lambda$-module. Then
\[
 \vartheta(\Delta_\Iw(F,S,T)_D)=\bigcap_{(\frq,n)\ \mathrm{admissible}}\calN^{(r)}_{\frq,n}.
\]
\end{corollary}
\begin{proof}
Both sides equal $\Fitt_D^0(\rmH^2_\Iw(F,S,T)_D)\bigwedge^r_D\rmH^1_\Iw(F,S,T)_D$, by \eqref{eq:detlattice} and Theorem~\ref{thm:corestr}(iii).
\end{proof}

\subsection{Application to Euler systems: proof of Theorem \ref{main:ES-main-varpi}}\label{sec:mainproof-ES}
Recall that we take the finite set of primes $S$ such that $\Cl(\calO_{F,S})[p^{\infty}] = 0$ throughout this article, but Euler systems are usually constructed relative to a smaller set $S'$ than $S$ (Remark~\ref{rem:ES-literature}(2)). The following corollary states the consequences of Theorems~\ref{thm:WL} and~\ref{thm:main} in this generality.

For a finite set $U$ with $S_0\subseteq U\subseteq S$, Lemma~\ref{lem:support-F}(2), Proposition~\ref{prop:Shapiro-Iwasawa} and Proposition~\ref{prop:tower}(3) show that inflation induces $D$-linear isomorphisms
\begin{equation}\label{eq:inf-D}
 \inf_D\colon\rmH^i_\Iw(F,U,T)_D\xrightarrow{\ \sim\ }\rmH^i_\Iw(F,S,T)_D
\end{equation}
for $i = 1,2$.

The following lemma is a statement about Iwasawa cohomology over $\Lambda$, and it is independent of Euler systems.

\begin{lemma}\label{lem:N-free}
Assume that $\rmH^0(F,\barT)=0$ and $S_0\subseteq U\subseteq S$. Then $\rmH^1_\Iw(F,U,T)$ is a free $\Lambda$-module. If $\rmH^2_\Iw(F,U,T)$ is torsion, its rank is $r$.
\end{lemma}
\begin{proof}
By Lemma \ref{lem:integral-models}(1), there are finite free $\Lambda$-modules $P,Q$ and a map $B\colon P\rightarrow Q$ such that $\RG_{\Iw}(F,U,T)\simeq[P\xrightarrow{B}Q]$ with $P$ and $Q$ in degrees $1$ and $2$. So $\rmH^1_\Iw(F,U,T)=\ker B$ and $C:=\coker B=\rmH^2_\Iw(F,U,T)$, and there is an exact sequence
\begin{equation} \label{eq:NU-exact}
0\rightarrow \rmH^1_\Iw(F,U,T)\rightarrow P\xrightarrow{B}Q\rightarrow C\rightarrow0 .
\end{equation}
We first prove that $\rmH^1_\Iw(F,U,T)$ is free.

(a) Put $I=\im B$. The sequence \eqref{eq:NU-exact} splits into two short exact sequences
\[
0\rightarrow I\rightarrow Q\rightarrow C\rightarrow0,\qquad 0\rightarrow \rmH^1_\Iw(F,U,T)\rightarrow P\rightarrow I\rightarrow0 .
\]
The ring $\Lambda=\calO\lrbracket{t}$ is regular local of dimension $2$, so every finitely generated $\Lambda$-module has projective dimension at most $2$. In particular $\mathrm{pd}\,C\leq2$.

(b) For any $\Lambda$-module $X$ and $i\geq1$, the long exact $\Ext$-sequence of $0\rightarrow I\rightarrow Q\rightarrow C\rightarrow0$ gives $\Ext^{i}_{\Lambda}(I,X)\simeq\Ext^{i+1}_{\Lambda}(C,X)$, since $Q$ is free. Similarly $\Ext^{i}_{\Lambda}(\rmH^1_\Iw(F,U,T),X)\simeq\Ext^{i+1}_{\Lambda}(I,X)$. Thus $\Ext^1_{\Lambda}(\rmH^1_\Iw(F,U,T),X)\simeq\Ext^{3}_{\Lambda}(C,X)=0$, because $\mathrm{pd}\,C\leq2$. Since this holds for every $\Lambda$-module $X$, the module $\rmH^1_\Iw(F,U,T)$ is projective. A finitely generated projective module over a local ring is free.

Next we compute the rank. Suppose that $C=\rmH^2_\Iw(F,U,T)$ is torsion. Tensoring \eqref{eq:NU-exact} with $K$ preserves exactness, and $C_K=0$. So $B_K$ is surjective, and
\[
 \rank_\Lambda\rmH^1_\Iw(F,U,T)=\rank P-\rank Q .
\]
Now reduce modulo the maximal ideal of $\Lambda$. The complex $[P\rightarrow Q]\otimes_\Lambda\FF$ computes $\RG(G_{F,U},\barT)$, which has cohomology only in degrees $1$ and $2$ since $\rmH^0(F,\barT)=0$. Hence
\[
 \rank P-\rank Q=\dim_\FF\rmH^1(G_{F,U},\barT)-\dim_\FF\rmH^2(G_{F,U},\barT)=r,
\]
where the last equality is Tate's global Euler characteristic formula.
\end{proof}

\begin{theorem}[{Theorem \ref{main:ES-main-varpi}: Euler systems divisibility at $(\varpi)$}]\label{thm:ES-main}
Assume that $\barT$ is absolutely irreducible and that $\rmH^0(F,\barT)=0$. Let $S_0\subseteq S'\subseteq S$, let $j\geq1$, and let $c'$ be an Euler system of rank $j$ relative to $S'$ such that $c'_{F_m}\neq0$ for some $m\geq0$. Let $\bfc'_F\in\bid{\Lambda}{j}\rmH^1_\Iw(F,S',T)$ be its cyclotomic class (Proposition~\ref{prop:ES-to-Iw}(1)), and put $z'=\bfc'_F\otimes1\in\bigwedge^j_D\rmH^1_\Iw(F,S',T)_D$.
\begin{enumerate}[label=\textup{(\arabic*)}]
\item For $U\in\{S',S\}$, the $\Lambda$-module $\rmH^2_\Iw(F,U,T)$ is torsion, $\rmH^1_\Iw(F,U,T)$ is a free $\Lambda$-module of rank $r$, and the $D$-module $\rmH^1_\Iw(F,U,T)_D$ is free of rank $r$. Moreover $j\leq r$.
\item Suppose that $j=r$. Then $z'\in\Fitt_D^0\left(\rmH^2_\Iw(F,S',T)_D\right)\bigwedge^r_D\rmH^1_\Iw(F,S',T)_D$, or equivalently
\[
 \length_D\left(\bigwedge^r_D\rmH^1_\Iw(F,S',T)_D\Big/Dz'\right)\geq\length_D\rmH^2_\Iw(F,S',T)_D .
\]
Moreover $Q_{\bfc'_F}$ is a finitely generated torsion $\Lambda$-module, and
\[
 \Char_\Lambda\left(Q_{\bfc'_F}\right)D\subseteq\Char_\Lambda\left(\rmH^2_\Iw(F,S',T)\right)D .
\]
\item Let $c$ be the Euler system relative to $S$ of Lemma~\ref{lem:change-S}, and let $\bfc_F\in\bid{\Lambda}{j}\rmH^1_\Iw(F,S,T)$ be its cyclotomic class. Then
\[
 \bfc_F=\calE_{S/S'}\cdot\bid{\Lambda}{j}(\inf)(\bfc'_F),\qquad \calE_{S/S'}=\prod_{\frq\in S\sminus S'}P_\frq([\frq]^{-1})\in\Lambda\cap D^\times ,
\]
where $\inf\colon\rmH^1_\Iw(F,S',T)\rightarrow\rmH^1_\Iw(F,S,T)$ is inflation. Moreover $\bfc_F\neq0$, and $z=\bfc_F\otimes1$ satisfies $z=\calE_{S/S'}\cdot\bid{D}{j}(\inf_D)(z')$.
\end{enumerate}
For $S'=S$ one has $c=c'$ and $\calE_{S/S'}=1$.
\end{theorem}
\begin{proof}
We first prove (3). Let $m\geq0$. Every prime in $S\smallsetminus S'$ is finite, prime to $p$ and outside $S_0$. So it is unramified in $F_m$, and its Frobenius in $\Gamma_m$ is $\sigma_{\frq,F_m}=\pi_m([\frq])$. In the notation of Lemma~\ref{lem:change-S} this gives $\Sigma(F_m)=S\smallsetminus S'$, $\calE_{F_m}=\pi_m(\calE_{S/S'})$ and
\[
 c_{F_m}=\pi_m(\calE_{S/S'})\cdot\bid{\calO[\Gamma_m]}{j}(\inf)(c'_{F_m}).
\]
Put $w=\calE_{S/S'}\cdot\bid{\Lambda}{j}(\inf)(\bfc'_F)$. The map $\rho_m$ is induced by applying $\pi_m$ to coordinates, so $\rho_m(\lambda y)=\pi_m(\lambda)\rho_m(y)$ for $\lambda\in\Lambda$ (Lemma~\ref{lem:alt-functorial}(1)). Together with Lemma~\ref{lem:bidual-iwasawa-comparison}(5) for $(E,U)=(F,S')$ and $U'=S$, this gives
\[
 \rho_m(w)=\pi_m(\calE_{S/S'})\cdot\bid{\calO[\Gamma_m]}{j}(\inf)\left(\rho_m(\bfc'_F)\right)=\pi_m(\calE_{S/S'})\cdot\bid{\calO[\Gamma_m]}{j}(\inf)(c'_{F_m})=c_{F_m}
\]
for all $m$. By the uniqueness in Proposition~\ref{prop:ES-to-Iw}(1) for $c$, we get $\bfc_F=w$. The polynomials $P_\frq$ have constant term $1$, so $\calE_{S/S'}\in\Lambda\cap D^\times$ by Lemma~\ref{lem:unit}.

We show that $\bfc_F\neq0$. By Proposition~\ref{prop:ES-to-Iw}(2), $\bfc'_F\neq0$. Since $\bid{\Lambda}{j}\rmH^1_\Iw(F,S',T)$ is $\Lambda$-torsion-free (Lemma~\ref{lem:bidual-basic}(3)), it injects into its localization, so $z'\neq0$. By Lemma~\ref{lem:bidual-basic}(1), $\bid{\Lambda}{j}(\inf)\otimes_\Lambda D=\bid{D}{j}(\inf_D)$, which is an isomorphism by \eqref{eq:inf-D}. Hence $z=\bfc_F\otimes1=\calE_{S/S'}\cdot\bid{D}{j}(\inf_D)(z')$. As $\calE_{S/S'}$ is a unit in $D$, this is nonzero, so $\bfc_F\neq0$.

(1) By Proposition~\ref{prop:ES-to-Iw}(2) for $c$ and $\bfc_F\neq0$, the base family of $c$ is not identically zero. So Proposition~\ref{prop:classical-to-cyclic} gives a nonzero localized cyclic norm system of rank $j$ with base class $z$. By Theorem~\ref{thm:WL}, $\rmH^2_\Iw(F,S,T)$ is torsion, $\rmH^1_\Iw(F,S,T)$ has rank $r$, $\rmH^1_\Iw(F,S,T)_D$ is free of rank $r$, and $j\leq r$. By \eqref{eq:inf-D}, $\rmH^1_\Iw(F,S',T)_D\simeq \rmH^1_\Iw(F,S,T)_D$ and $\rmH^2_\Iw(F,S',T)_D\simeq \rmH^2_\Iw(F,S,T)_D$. Ranks over $\Lambda$ are dimensions after $\otimes_\Lambda K=\otimes_\Lambda D\otimes_DK$, so the assertions for $S'$ follow. Finally, since $\rmH^0(F,\barT)=0$ and $\rmH^2_\Iw(F,U,T)$ is torsion, Lemma~\ref{lem:N-free} shows that $\rmH^1_\Iw(F,U,T)$ is free of rank $r$ for $U\in\{S',S\}$.

(2) Let $j=r$. By Theorem~\ref{thm:main}(2) for the norm system of (1), $\length_D(\bigwedge^r_D\rmH^1_\Iw(F,S,T)_D/Dz)\geq\length_D\rmH^2_\Iw(F,S,T)_D$. Since $\rmH^1_\Iw(F,S',T)_D$ and $\rmH^1_\Iw(F,S,T)_D$ are free by (1), $\bid{D}{r}(\inf_D)=\bigwedge^r(\inf_D)$ is an isomorphism $\bigwedge^r_D\rmH^1_\Iw(F,S',T)_D\xrightarrow{\sim}\bigwedge^r_D\rmH^1_\Iw(F,S,T)_D$. By (3) it maps $Dz'$ onto $D\calE_{S/S'}^{-1}z=Dz$. Hence
\begin{align*}
 \length_D\left(\textstyle\bigwedge^r_D\rmH^1_\Iw(F,S',T)_D/Dz'\right)&=\length_D\left(\textstyle\bigwedge^r_D\rmH^1_\Iw(F,S,T)_D/Dz\right)\\
 &\geq\length_D\rmH^2_\Iw(F,S,T)_D=\length_D\rmH^2_\Iw(F,S',T)_D .
\end{align*}
As in the proof of Theorem~\ref{thm:main}(2), this is equivalent to $z'\in\varpi^{\length_D\rmH^2_\Iw(F,S',T)_D}\bigwedge^r_D\rmH^1_\Iw(F,S',T)_D=\Fitt_D^0(\rmH^2_\Iw(F,S',T)_D)\bigwedge^r_D\rmH^1_\Iw(F,S',T)_D$, where the last equality holds because $\rmH^2_\Iw(F,S',T)_D\simeq \rmH^2_\Iw(F,S,T)_D$. Finally, Lemma~\ref{lem:char-length} with $U=S'$ and $\bfc=\bfc'_F\neq0$ turns the length inequality into the inclusion of characteristic ideals.
\end{proof}

\begin{remark}
By \eqref{eq:inf-D} and Theorem~\ref{thm:ES-main}(3), at the height-one prime $(\varpi)$, the choice of the auxiliary set is immaterial: the modules $\rmH^1_\Iw(F,S',T)_D,\rmH^2_\Iw(F,S',T)_D$ and the line $Dz'$ correspond to $\rmH^1_\Iw(F,S,T)_D,\rmH^2_\Iw(F,S,T)_D$ and $Dz$. At other height-one primes, the factor $\calE_{S/S'}$ can contribute. For example, if $T=\ZZ_p(1)$, then $T^\dagger=\ZZ_p$ and $P_\frq(X)=1-X$, and $1-[\frq]^{-1}$ lies in $t\Lambda$.
\end{remark}
\section{Cyclotomic Iwasawa main conjecture}\label{sec:allprimes}

Sections~\ref{sec:classical-to-cyclic}--\ref{sec:mainproof} work at the height-one prime $(\varpi)$ of $\Lambda$. Here we pass to the full cyclotomic Iwasawa algebra $\Lambda$. We combine Theorem~\ref{thm:main} at $(\varpi)$ with Rubin's Euler system theorem at the other height-one primes to obtain the cyclotomic Iwasawa main conjecture as a divisibility of characteristic ideals in $\Lambda$ (Theorem~\ref{thm:glue}).

\subsection{Cyclotomic Iwasawa main conjecture}

We keep the notation of Sections~\ref{sec:notation}, \ref{sec:coh} and~\ref{sec:classical-to-cyclic}. In particular $S_0\subseteq S$ are finite sets of places of $F$, $S_0\supseteq S_p(F)\cup S_\infty(F)$ contains the places where $T$ ramifies, and $\Cl(\calO_{F,S})=0$. Recall that $T^\dagger=\Hom_\calO(T,\calO)(1)$, $V^\dagger=T^\dagger\otimes_\calO L$ and $W^\dagger=T^\dagger\otimes_\calO L/\calO$. For a finite set $U$ with $S_0\subseteq U\subseteq S$, the $\Lambda$-modules $\rmH^i_\Iw(F,U,T)$ are finitely generated, being cohomology groups of perfect complexes (Section~\ref{sec:coh}). As in Section~\ref{sec:intro-norm-systems}, for $r\geq1$ and a nonzero $\bfc\in\bid{\Lambda}{r}\rmH^1_\Iw(F,U,T)$ we put
\[
 Q_\bfc=\bid{\Lambda}{r}\rmH^1_\Iw(F,U,T)\big/\Lambda\bfc .
\]

\begin{definition}[Cyclotomic Iwasawa main conjecture]\label{def:IMC}
Let $S_0\subseteq U\subseteq S$ and let $\bfc\in\bid{\Lambda}{r}\rmH^1_\Iw(F,U,T)$ be nonzero. We say that the \emph{cyclotomic Iwasawa main conjecture holds for $(T,U,\bfc)$} if $\rmH^2_\Iw(F,U,T)$ and $Q_\bfc$ are torsion $\Lambda$-modules and
\begin{equation}\label{eq:globalcoh}
 \Char_\Lambda(Q_{\bfc})=\Char_\Lambda\left(\rmH^2_\Iw(F,U,T)\right).
\end{equation}
\end{definition}

In practice $\bfc$ is the cyclotomic class of an Euler system, for instance the class of a system of zeta elements, and the main conjecture is the statement that this class generates the expected lattice. The next remark shows that the normalization of $\bfc$ matters.

\begin{remark}\label{rem:normalization}
Let $\bfc_F$ be the base class of an Iwasawa-level cyclic norm system (Definition~\ref{def:iw-norm}) and let $a\in\Lambda$ be nonzero. Multiplying $\bfc_F$ and all $\bfc_{\frq,n}$ by $a$ gives again such a system, since the corestriction maps are $\Lambda$-linear. The module $\bid{\Lambda}{r}\rmH^1_\Iw(F,S,T)$ is torsion-free (Lemma~\ref{lem:bidual-basic}(3)), so $\Lambda\bfc_F\simeq\Lambda$, and the exact sequence $0\rightarrow\Lambda\bfc_F/\Lambda a\bfc_F\rightarrow Q_{a\bfc_F}\rightarrow Q_{\bfc_F}\rightarrow0$ has first term isomorphic to $\Lambda/(a)$. Hence, if $Q_{\bfc_F}$ is torsion, then so is $Q_{a\bfc_F}$, and $\Char_\Lambda(Q_{a\bfc_F})=(a)\Char_\Lambda(Q_{\bfc_F})$. Thus Definition~\ref{def:IMC} is a statement about a specific normalization of the class $\bfc$.
\end{remark}

For a finite prime $\frq$ of $F$ write $F^{\mathrm{ray}}(\frq)$ for the maximal $p$-extension of $F$ inside the ray class field of modulus $\frq$. It contains $E(\frq)$ if $\frq\notin S$. Write $F(1)$ for the maximal $p$-extension of $F$ inside the Hilbert class field and recall that
\[
 F_{p^\infty}=\bigcup_{m\geq1}F(1)\left(\mu_{p^m},(\calO_F^\times)^{1/p^m}\right).
\]
Here we take radicals of the units of $F$, as in the definition of $\Hyp(F_\infty,V)$ in \cite[Chapter~II, \S3]{Ru}, which uses the fields of \cite[Chapter~II, \S2]{Ru}. Since $F_\infty\subseteq F_{p^\infty}$, every element of $G_{F_{p^\infty}}$ fixes $F_\infty$. For a place $w$ of $F_\infty$ above $v$ we write $F_{\infty,w}=\bigcup_mF_{m,w_m}$, where $w_m$ is the place of $F_m$ below $w$.

\begin{theorem}[{Theorem \ref{main:glue}: Euler systems divisibility over $\Lambda$}]\label{thm:glue}
Let $S_0\subseteq S'\subseteq S$. Assume that $\barT$ is absolutely irreducible, that $\rmH^0(F,\barT)=0$ and that $r=r_F(T)\geq1$. Let $c=(c_E)_E$ be an Euler system of rank $r$ relative to $S'$ such that $c_{F_m}\neq0$ for some $m\geq0$, and such that $\scK$ contains $F_\infty$ and $F^{\mathrm{ray}}(\frq)$ for every finite prime $\frq\notin S'$. Let $\bfc\in\bid{\Lambda}{r}\rmH^1_\Iw(F,S',T)$ be its cyclotomic class (Proposition~\ref{prop:ES-to-Iw}(1)). Suppose that
\begin{enumerate}[label=\textup{(\roman*)}]
\item $V$ is irreducible over $L[G_{F_\infty}]$ and there is $\tau\in G_{F_{p^\infty}}$ with $\dim_L\left(V/(\tau-1)V\right)=1$, that is, $\Hyp(F_\infty,V)$ holds;
\item $\rmH^0(F_{\infty,w},V^\dagger)=0$ for every place $w$ of $F_\infty$ above $S'_{\mathrm{fin}}$.
\end{enumerate}
Then the following hold.
\begin{enumerate}[label=\textup{(\arabic*)}]
\item $\rmH^2_\Iw(F,S',T)$ is $\Lambda$-torsion, $\rmH^1_\Iw(F,S',T)$ is a free $\Lambda$-module of rank $r$, $\bid{\Lambda}{r}\rmH^1_\Iw(F,S',T)=\bigwedge_\Lambda^r\rmH^1_\Iw(F,S',T)$ is free of rank one, and $Q_{\bfc}$ is a finitely generated torsion $\Lambda$-module.
\item We have the inclusion
\begin{equation}\label{eq:integral-glue}
 \Char_\Lambda(Q_{\bfc})\subseteq\Char_\Lambda\left(\rmH^2_\Iw(F,S',T)\right).
\end{equation}
Equivalently, $\vartheta_\Lambda^{-1}(\bfc)\in\Delta_\Iw(F,S',T)$, in the notation of Proposition~\ref{prop:det-Lambda}.
\end{enumerate}
\end{theorem}

The remaining part of this section is devoted to the proof of Theorem~\ref{thm:glue}. At the height-one prime $(\varpi)$ of $\Lambda$, the inclusion \eqref{eq:integral-glue} follows from Theorem~\ref{thm:ES-main}. To get it at the other height-one primes of $\Lambda$, we use Rubin's result \cite[Chapter~II, Theorem~3.4]{Ru}. This is not immediate, for two reasons.
\begin{itemize}
    \item Rubin's result is formulated with the \emph{strict Selmer group} attached to $T$ over $F_{\infty}$, and we need to relate it to $\rmH^2_\Iw(F,S',T)$. This is where condition (ii) of Theorem~\ref{thm:glue} is needed.
    \item Rubin's result is proved for Euler systems of rank one. To apply it to higher-rank Euler systems, we \emph{contract} them to Euler systems of rank one.
\end{itemize}
These two steps are carried out in the following two subsections, and then we prove Theorem~\ref{thm:glue}.

\subsection{Selmer groups in Rubin's formulation}

\begin{lemma}\label{lem:unrestricted}
Let $S_0\subseteq U$ be finite. Inflation induces an isomorphism
\[
\rmH^1_\Iw(F,U,T)=\varprojlim_m\rmH^1(G_{F_m,U},T) \xrightarrow{\sim} \varprojlim_m\rmH^1(F_m,T),
\]
where the transition maps on both sides are corestriction.
\end{lemma}
\begin{proof}
We write $G_m :=G_{F_m}$, and let $G_m'=\ker(G_m\rightarrow G_{F_m,U})$. The module $T$ is unramified outside $U$, since $U\supseteq S_0$, so $G'_m$ acts trivially on $T$.

The inflation–restriction sequence gives
\[
0\rightarrow\rmH^1(G_m/G'_m,T^{G'_m})\rightarrow\rmH^1(G_m,T)\rightarrow\rmH^1(G'_m,T)^{G_m},
\]
with $T^{G'_m}=T$. So $\rmH^1(G_{F_m,U},T)\hookrightarrow\rmH^1(F_m,T)$, and its image consists exactly of the classes whose restriction to $G'_m$ vanishes. Inflation commutes with corestriction and is injective on each layer, so we have the injection
\[
\varprojlim_{m}\rmH^1(G_{F_m,U},T)\hookrightarrow \varprojlim_{m} \rmH^1(F_m,T)
\]
after taking the inverse limit with respect to corestriction. The remaining part of the proof is to show that this map is surjective, i.e. taking $(x_m)_m\in\varprojlim\rmH^1(F_m,T)$, we need to show that each $x_m$ lies in the image of inflation. The group $G'_m$ is topologically generated by conjugates of inertia groups at places outside $U$, so it suffices to show the following claim:

\textbf{Claim}: \emph{ $\res_{I_w}x_m=0$ for every $(x_m)_m\in\varprojlim\rmH^1(F_m,T)$, every $m$, and every place $w\nmid U$ of $F_m$.}

\emph{Proof of the claim}: Let $v$ be the place of $F$ below $w$. Then $v\nmid p$, and $F_\infty/F$ is unramified at $v$. By the proof of Lemma~\ref{lem:local}, $[v]\neq1$ in $\Gamma$, so the decomposition group of $v$ in $\Gamma$ is open. Choose $s$ such that the decomposition group of every place of $F_s$ above $v$ in $\Gamma^{p^s}=\Gal(F_\infty/F_s)$ is $\Gamma^{p^s}$. 

(a) For $m\geq s$, each place of $F_m$ above $v$ is inert in $F_\infty$. Let $m\geq s$ and let $w_m$ be a place of $F_m$ above $v$, with $w_{m+b}$ the unique place of $F_{m+b}$ above it. The local extension $F_{m+b,w_{m+b}}/F_{m,w_m}$ is unramified cyclic of degree $p^b$, so these local fields have the same inertia group $I$. 

Put $\mathsf B=\rmH^1(I,T)=\Hom_{\cts}(I,T)$ since $I$ acts trivially on $T$. Since $v\nmid p$, $\mathsf B\simeq T(-1)$ is a finitely generated $\calO$-module. Let $\phi$ be a Frobenius lift in $G_{F_{m,w_m}}$, acting on $\mathsf B$. The restriction of $x_{m+b}$ to $I$ is invariant under $G_{F_{m+b,w_{m+b}}}/I$, which is generated by $\phi^{p^b}$. Since $x_m=\cor_{F_{m+b}/F_m}(x_{m+b})$, the Mackey formula for the normal subgroup $I$ gives
\[
 \res_Ix_m=\sum_{i=0}^{p^b-1}\phi^i\res_Ix_{m+b},\quad \text{ with }y_b := \res_Ix_{m+b}\in\mathsf B_b:=\mathsf B^{\phi^{p^b}=1}.
\]
The increasing chain $(\mathsf B_b)_b$ of submodules of the noetherian module $\mathsf B$ stabilizes, say for $b\geq b_0$, and $\mathsf B_{b_0}$ is $\phi$-stable. For $y\in\mathsf B_{b_0}$ and $b\geq b_0$,
\[
 \sum_{i=0}^{p^b-1}\phi^iy=\left(\sum_{i=0}^{p^{b_0}-1}\phi^i\right)\left(\sum_{k=0}^{p^{b-b_0}-1}\phi^{kp^{b_0}}y\right)=p^{b-b_0}\sum_{i=0}^{p^{b_0}-1}\phi^iy\in p^{b-b_0}\mathsf B
\]
because $\phi^{p^{b_0}}y=y$ for $y\in\mathsf B_{b_0}$. Hence $\res_Ix_m\in\bigcap_bp^{b-b_0}\mathsf B=0$. This proves the claim for $m\geq s$ and every place of $F_m$ above $v$.

(b) For $m<s$ and a place $w$ of $F_m$ above $v$, we have $x_m=\cor_{F_s/F_m}(x_s)$. The extension $F_s/F_m$ is unramified at $v$, so every place $w'$ of $F_s$ above $w$ has inertia group $I_{w'}=I_w=:I$. The Mackey formula for the normal subgroup $I$ expresses $\res_Ix_m$ as a sum of conjugates of the restrictions of the local components of $x_s$ to $I$. These vanish by (a) applied to $m=s$. Hence $\res_I x_m=0$.

The cases (a) and (b) altogether prove the \textbf{Claim}, and hence the lemma is proved.
\end{proof}

\begin{definition}[Strict Selmer group]\label{def:strict-Selmer}
For $m\geq0$ and a finite place $w$ of $F_m$, we put $\rmH^1_f(F_{m,w},W^\dagger)$ be the image of $\rmH^1_{\ur}(F_{m,w},V^\dagger)$ in $\rmH^1(F_{m,w},W^\dagger)$, if $w\nmid p$. We define the \emph{strict Selmer group over $F_{m}$} as \footnote{This is Rubin's Selmer group $S_{\Sigma_p}(F_m,W^\dagger)$ \cite[Chapter~I, Definitions~3.4 and~5.1]{Ru}.}
\[
 \Sel_m(W^\dagger) :=\left\{x\in\rmH^1(F_m,W^\dagger):\ \loc_wx=0, \text{ for }w\mid p,\ \ \loc_wx\in\rmH^1_f(F_{m,w},W^\dagger) \text{ for }w\nmid p \right\}.
\]
Restriction maps give $\Sel_m(W^\dagger) \rightarrow\Sel_{m+1}(W^\dagger)$. We therefore define the \emph{strict Selmer group over $F_{\infty}$} as
\[
\Sel_{\infty}(W^\dagger) := \varinjlim_m \Sel_{m}(W^\dagger),
\]
and define its Pontryagin dual
\[
 X_{\infty}(W^\dagger) := \Hom_{\ZZ_p}\left(\Sel_{\infty}(W^\dagger),\QQ_p/\ZZ_p\right).
\]
Rubin uses $\Hom_\calO(\Sel_\infty(W^\dagger),L/\calO)$ instead \cite[Chapter~II, Definition~3.1]{Ru}. The two are isomorphic $\Lambda$-modules, since $\Hom_{\ZZ_p}(\calO,\QQ_p/\ZZ_p)\simeq L/\calO$ as $\calO$-modules.
\end{definition}

\begin{proposition}\label{prop:selmer-X}
Let $S'\supseteq S_0$ be finite. There is an exact sequence of $\Lambda$-modules
\begin{equation} \label{eq:compare-exact}
 0\rightarrow X_{\infty}(W^\dagger)\rightarrow \rmH^2_\Iw(F,S',T)\rightarrow\bigoplus_{v\in S'_{\mathrm{fin}}}\ \varprojlim_m\bigoplus_{w\mid v}\rmH^2(F_{m,w},T),
\end{equation}
whose last term is finitely generated over $\calO$. In particular, $X_\infty(W^\dagger)$ is torsion if $\rmH^2_\Iw(F,S',T)$ is, and $X_\infty(W^\dagger)_D\simeq\rmH^2_\Iw(F,S',T)_D$. If moreover \textup{(ii)} of Theorem~\ref{thm:glue} holds for $S'$, then the last term of \eqref{eq:compare-exact} is finite, and $\Char_\Lambda(X_{\infty}(W^\dagger))=\Char_\Lambda(\rmH^2_\Iw(F,S',T))$ whenever $\rmH^2_\Iw(F,S',T)$ is torsion.
\end{proposition}
\begin{proof}
Let $w\nmid S'$ be a finite place. Then $W^\dagger$ is unramified at $w$, and $\rmH^1_{\ur}(F_w,W^\dagger)=W^\dagger/(\Fr_w-1)W^\dagger$ is the image of $V^\dagger/(\Fr_w-1)V^\dagger=\rmH^1_{\ur}(F_w,V^\dagger)$, because $V^\dagger\rightarrow W^\dagger$ is surjective. So $\rmH^1_f(F_{m,w},W^\dagger) = \rmH^{1}_{\ur}(F_{m,w}, W^\dagger)$. Hence every class of $\Sel_m(W^\dagger)$ is unramified outside $S'$, that is, it comes from $\rmH^1(G_{F_m,S'},W^\dagger)$. Put
\[
 \Sha^1(F_m,W^\dagger):=\ker\left(\rmH^1(G_{F_m,S'},W^\dagger)\rightarrow\bigoplus_{w\in S'_{\mathrm{fin}}(F_m)}\rmH^1(F_{m,w},W^\dagger)\right),
\]
so that $\Sha^1(F_m,W^\dagger)\subseteq\Sel_m(W^\dagger)$.

We show that $\varinjlim_m\Sha^1(F_m,W^\dagger)=\Sel_\infty(W^\dagger)$. Let $v\in S'_{\mathrm{fin}}$ with $v\nmid p$, let $w$ be a place of $F_\infty$ above $v$, and let $w_m$ be the place of $F_m$ below $w$. Since $F_\infty/F$ is unramified at $v$, all the local fields $F_{m,w_m}$ and $F_{\infty,w}$ have the same inertia group $I$. By the proof of Lemma~\ref{lem:local}, $[v]\neq1$, so the decomposition group of $v$ in $\Gamma$ is open, and $F_{\infty,w}/F_v$ is an unramified extension with Galois group isomorphic to $\ZZ_p$. Hence $\Gal(F_v^{\ur}/F_{\infty,w})\simeq\prod_{\ell\neq p}\ZZ_\ell$ is pro-prime-to-$p$, and, since $(W^\dagger)^I$ is a $p$-primary torsion module,
\[
 \varinjlim_m\rmH^1_{\ur}(F_{m,w_m},W^\dagger)=\rmH^1\left(\Gal(F_v^{\ur}/F_{\infty,w}),(W^\dagger)^I\right)=0 .
\]
Now let $x\in\Sel_m(W^\dagger)$. For each of the finitely many places $w$ of $F_\infty$ above $S'_{\mathrm{fin}}$ and not above $p$, the class $\loc_{w_m}x$ lies in $\rmH^1_f(F_{m,w_m},W^\dagger)\subseteq\rmH^1_{\ur}(F_{m,w_m},W^\dagger)$, so its restriction to $F_{m',w_{m'}}$ vanishes for $m'$ large. At the places above $p$ the local conditions are zero. Hence the image of $x$ in $\Sel_{m'}(W^\dagger)$ lies in $\Sha^1(F_{m'},W^\dagger)$ for some $m'\geq m$, and the two direct limits agree.

For each $m$, Poitou--Tate duality identifies
\[
\Sha^2(F_m,T) :=\ker\left(\rmH^2(G_{F_m,S'},T)\rightarrow\bigoplus_{w\in S'_{\mathrm{fin}}(F_m)}\rmH^2(F_{m,w},T)\right)
\]
with $\Sha^1(F_m,W^\dagger)^\vee$. The duality is compatible with the conjugation action of $\Gal(F_m/F)$ on both sides, with the contragredient action on the dual, and it exchanges restriction on $W^\dagger$ with corestriction on $T$. Passing to the limit, we therefore have $X_{\infty}(W^\dagger) \simeq\varprojlim_m\Sha^2(F_m,T)$. Inverse limits of exact sequences of compact $\calO$-modules are exact, so $\varprojlim_m\Sha^2(F_m,T)$ fits into the exact sequence
\[
0 \rightarrow \varprojlim_m\Sha^2(F_m,T) \rightarrow \varprojlim_m\rmH^2(G_{F_m,S'},T)=\rmH^2_\Iw(F,S',T)\rightarrow\bigoplus_{v\in S'_{\mathrm{fin}}}\varprojlim_m\bigoplus_{w\mid v}\rmH^2(F_{m,w},T).
\]
This is the exact sequence \eqref{eq:compare-exact}.

By local duality, $\rmH^2(F_{m,w},T)\simeq\rmH^0(F_{m,w},W^\dagger)^\vee$, with corestriction dual to the inclusion. Each $v\in S'_{\mathrm{fin}}$ has finitely many places $w$ in $F_\infty$, and the places of $F_m$ above $v$ correspond to them for $m \gg 0$. So the $v$-term is dual to $\bigoplus_w\rmH^0(F_{\infty,w},W^\dagger)$. Each $\rmH^0(F_{\infty,w},W^\dagger)$ is a cofinitely generated $\calO$-module, so the last term of \eqref{eq:compare-exact} is finitely generated over $\calO$. Such a $\Lambda$-module is annihilated by a monic polynomial in $t$, by the Cayley--Hamilton theorem, and this polynomial is a unit in $D$. So its localization at $(\varpi)$ vanishes, and $X_\infty(W^\dagger)_D\simeq\rmH^2_\Iw(F,S',T)_D$. Under \textup{(ii)}, the $\varpi$-adic Tate module $(T^\dagger)^{G_{F_{\infty,w}}}$ of $\rmH^0(F_{\infty,w},W^\dagger)$ vanishes, so $\rmH^0(F_{\infty,w},W^\dagger)$ is finite. Then the last term of \eqref{eq:compare-exact} is finite, hence pseudo-null, and the assertion on characteristic ideals follows.
\end{proof}

\subsection{Contraction of Euler systems}\label{sec:contraction}
Throughout this subsection we assume that $\rmH^{0}(F,\barT) = 0$.

\subsubsection{Residual coordinate forms}
We fix an $\calO$-basis of $T$, which gives $T\simeq\calO^d$ and hence $\barT=T/\varpi T\simeq\FF^d$. For $v\in\barT$ and $1\leq j\leq d$, write $(v)_j$ for its $j$-th coordinate. For $g\in G_F$ and $1\le j\le d$, this defines an $\FF$-linear form
\[
 \bar\lambda_{g,j}\colon\barT\rightarrow\FF,\qquad v\mapsto\left((g-1)v\right)_j .
\]
We claim that one can choose $d$ pairs $(g_1,j_1),\dots,(g_d,j_d)$ such that
\[
 \bar\lambda\colon \barT\rightarrow\FF^d,\qquad v\mapsto\left(\bar\lambda_{g_i,j_i}(v)\right)_{i=1}^d
\]
is an isomorphism, that is, such that $\bar\lambda_{g_1,j_1},\dots,\bar\lambda_{g_d,j_d}$ form a basis of the dual space $\barT^{*}$. Indeed, let $v\in\barT$ be killed by all the forms $\bar\lambda_{g,j}$. Then every coordinate of $(g-1)v$ vanishes, so $(g-1)v=0$ for all $g\in G_F$, that is, $v\in\rmH^0(F,\barT)=0$. Hence the forms $\bar\lambda_{g,j}$ have no common nonzero zero. If their span in $\barT^{*}$ were a proper subspace, its common kernel would be nonzero. So they span $\barT^{*}$, and some $d$ of them form a basis. We fix such pairs $(g_i,j_i)$ once and for all.

\subsubsection{Normalized cocycles and coordinate forms}
Let $B$ be a commutative noetherian local $\calO$-algebra with maximal ideal $\frm_B$ and residue field $\FF$, let $U\supseteq S_0$ be a finite set of places of $F$, and let $\iota\colon G_{F,U}\rightarrow B^\times$ be a continuous character with $\iota(g)-1\in\frm_B$ for all $g$. Put
\[
 \TT_{B,\iota}=T\otimes_\calO B(\iota^{-1}),\qquad g\cdot(t\otimes b)=\rho(g)t\otimes\iota(g)^{-1}b .
\]
This is free of rank $d$ over $B$ on the chosen basis of $T$, and for $m\in\TT_{B,\iota}$ we write $(m)_j\in B$ for its $j$-th coordinate. For example, $\TT_{\Lambda,\Psi}=\TT$.

In this subsection, a \emph{cocycle} means a continuous $1$-cocycle $x\in\rmZ^{1}(G_{F,U}, \TT_{B,\iota})$, where $B$ carries its $\frm_B$-adic topology. For $g\in G_F$ we write $x(g)_j$ for the $j$-th coordinate of $x(g)$, with $g$ acting through $G_{F,U}$. Evaluating a cocycle at a fixed $g\in G_F$ does not give a function on cohomology: if $x$ is replaced by $x+\partial m$, where $\partial m(g)=(g-1)m$, then $x(g)$ changes by $(g-1)m$. We fix this by choosing a canonical representative in each cohomology class, and the pairs $(g_i,j_i)$ chosen above are exactly what makes this possible.

\begin{definition}
A cocycle $x\colon G_{F,U}\rightarrow \TT_{B,\iota}$ is \emph{normalized} if $x(g_i)_{j_i}=0$ for $i=1,\dots,d$.
\end{definition}

\begin{lemma}\label{lem:normalized}
Every class in $\rmH^1(G_{F,U},\TT_{B,\iota})$ contains exactly one normalized cocycle, denoted $x^{\mathrm n}$ for a representative $x$ of the class, and $[x]\mapsto x^{\mathrm n}$ is $B$-linear.
\end{lemma}
\begin{proof}
Let $\calA \colon \TT_{B,\iota}\rightarrow B^d$ be the $B$-linear map $m\mapsto\left(((g_i-1)m)_{j_i}\right)_{i=1}^d$. Since $\iota(g)\equiv1\bmod\frm_B$, every $g$ acts on $\TT_{B,\iota}/\frm_B\TT_{B,\iota}=\barT$ through $\barrho(g)$. Hence $\calA \otimes_B\FF$ is the isomorphism $\bar\lambda\colon\barT\rightarrow\FF^d$ attached to the pairs $(g_i,j_i)$. The determinant of the matrix of $\calA$ therefore reduces to a nonzero element of $\FF$, so it is a unit of the local ring $B$, and $\calA$ is an isomorphism.

Let $x$ be a cocycle and put $m_x=\calA ^{-1}\left((x(g_i)_{j_i})_i\right)$ and $x^{\mathrm n}=x-\partial m_x$. Then $x^{\mathrm n}$ is a cocycle in the class of $x$, and for every $i$
\[
 x^{\mathrm n}(g_i)_{j_i}=x(g_i)_{j_i}-\left((g_i-1)m_x\right)_{j_i}=x(g_i)_{j_i}-(\calA m_x)_i=0 .
\]
Let $x,x'$ be normalized cocycles in the same class, so $x'-x=\partial m$ for some $m$. Evaluating at $g_i$ and taking the $j_i$-th coordinate gives $(\calA m)_i=0$ for all $i$, so $m=0$ and $x'=x$. In particular $x^{\mathrm n}$ depends only on the class of $x$. The maps $x\mapsto m_x$ and $m\mapsto\partial m$ are $B$-linear, because $G_{F,U}$ acts $B$-linearly. Hence $x\mapsto x^{\mathrm n}$ is $B$-linear, and so is its descent to cohomology.
\end{proof}

\begin{definition}[Coordinate forms]\label{def:coordinate-forms}
For $g\in G_F$ and $1\le j\le d$, the \emph{coordinate form}
\[
 \lambda^{B,\iota}_{g,j}\colon \rmH^1(G_{F,U},\TT_{B,\iota})\rightarrow B,\qquad [x]\mapsto x^{\mathrm n}(g)_j ,
\]
sends a class to the $j$-th coordinate of the value at $g$ of its normalized representative (Lemma~\ref{lem:normalized}). It is $B$-linear, and $\lambda^{B,\iota}_{g_i,j_i}=0$. When $B$ and $\iota$ are clear from the context, we write $\lambda_{g,j}$.
\end{definition}

\begin{lemma}\label{lem:forms-compat}
\begin{enumerate}[label=\textup{(\arabic*)}]
\item Let $\theta\colon B\rightarrow B'$ be a local $\calO$-algebra homomorphism of algebras as above, and put $\iota'=\theta\circ\iota$. Let $\theta_*\colon\rmH^1(G_{F,U},\TT_{B,\iota})\rightarrow\rmH^1(G_{F,U},\TT_{B',\iota'})$ be induced by $\id_T\otimes\theta$. Then for all $g\in G_F$ and $1\le j\le d$,
\[
 \lambda^{B',\iota'}_{g,j}\circ\theta_*=\theta\circ\lambda^{B,\iota}_{g,j}\colon\ \rmH^1(G_{F,U},\TT_{B,\iota})\rightarrow B' .
\]
\item Let $U\subseteq U'$, with $\iota$ inflated to $G_{F,U'}$. Then $\lambda^{B,\iota}_{g,j}\circ\inf=\lambda^{B,\iota}_{g,j}$, where $\inf\colon\rmH^1(G_{F,U},\TT_{B,\iota})\rightarrow\rmH^1(G_{F,U'},\TT_{B,\iota})$, and the form on the left is the one on $\rmH^1(G_{F,U'},\TT_{B,\iota})$.
\end{enumerate}
\end{lemma}
\begin{proof}
(1) Since $\theta$ is local, $\iota'(g)-1\in\theta(\frm_B)\subseteq\frm_{B'}$, so $B'$ satisfies the same hypotheses and the same pairs $(g_i,j_i)$ are used. The map $\theta_\TT=\id_T\otimes\theta\colon \TT_{B,\iota}\rightarrow \TT_{B',\iota'}$ is $G_{F,U}$-equivariant, because $\theta(\iota(g)^{-1})=\iota'(g)^{-1}$, and $(\theta_\TT m)_j=\theta(m_j)$. If $x$ is normalized, then $(\theta_\TT\circ x)(g_i)_{j_i}=\theta(0)=0$, so $\theta_\TT\circ x$ is a normalized cocycle representing $\theta_*[x]$. By the uniqueness in Lemma~\ref{lem:normalized}, $(\theta_*[x])^{\mathrm n}=\theta_\TT\circ x^{\mathrm n}$. Hence
\[
 \lambda^{B',\iota'}_{g,j}(\theta_*[x])=\theta\left(x^{\mathrm n}(g)_j\right)=\theta\left(\lambda^{B,\iota}_{g,j}[x]\right).
\]

(2) Let $\pr\colon G_{F,U'}\rightarrow G_{F,U}$ be the projection, so that $\inf x=x\circ\pr$. The elements $g_i\in G_F$ have compatible images in both quotients, so $\inf x$ is normalized if $x$ is. By uniqueness, $(\inf x)^{\mathrm n}=\inf(x^{\mathrm n})$, and evaluating at $g$ gives the claim.
\end{proof}

We use the coordinate forms for two kinds of coefficients.
\begin{itemize}
\item $B=\Lambda$ and $\iota=\Psi$. Then $\TT_{\Lambda,\Psi}=\TT$ and $\rmH^1(G_{F,U},\TT)=\rmH^1_\Iw(F,U,T)$ by Proposition~\ref{prop:tower}(1). We write $\lambda_{\infty,g,j}=\lambda^{\Lambda,\Psi}_{g,j}$ for the forms on $\rmH^1_\Iw(F,U,T)$.
\item $B=B_E:=\calO[\Delta_E]$ and $\iota\colon G_{F,U}\rightarrow\Delta_E\subseteq B_E^\times$ the tautological character, where $\Delta_E=\Gal(E/F)$, where $E/F$ is a finite abelian $p$-extension and $U\supseteq S_0(E)$. Since $\Delta_E$ is a $p$-group, $B_E$ is local with residue field $\FF$ and $\iota(g)-1\in\frm_{B_E}$. In this case $\TT_{B_E,\iota}$ is the module $T_E$ of Lemma~\ref{lem:shapiro-cor}, and Shapiro's lemma identifies $\rmH^1(G_{F,U},T_E)$ with $\rmH^1(G_{E,U},T)$, $B_E$-linearly. We write $\lambda_{E,g,j}=\lambda^{B_E,\iota}_{g,j}$ for the forms on $\rmH^1(G_{E,U},T)$.
\end{itemize}
For finite abelian $p$-extensions $F\subseteq E\subseteq E'$ let $\pi_{E'/E}\colon B_{E'}\rightarrow B_E$ be the projection, and let $\pi_m\colon\Lambda\rightarrow B_{F_m}=\calO[\Gamma_m]$ be the projection. We also write $\pi_m\colon\rmH^1_\Iw(F,U,T)\rightarrow\rmH^1(G_{F_m,U},T)$ for the projection.

\begin{corollary}\label{cor:forms-ES}
Let $g\in G_F$ and $1\le j\le d$.
\begin{enumerate}[label=\textup{(\arabic*)}]
\item Let $F\subseteq E\subseteq E'$ be finite abelian $p$-extensions, let $U\supseteq S_0(E')$, and let $x\in\rmH^1(G_{E',U},T)$. Then
\[
 \lambda_{E,g,j}\left(\cor_{E'/E}x\right)=\pi_{E'/E}\left(\lambda_{E',g,j}(x)\right).
\]
\item Let $m\geq0$, and let $x\in\rmH^1_\Iw(F,U,T)$. Then
\[
 \lambda_{F_m,g,j}(\pi_mx)=\pi_m\left(\lambda_{\infty,g,j}(x)\right).
\]
\item For $U\subseteq U'$, all these forms commute with inflation $\rmH^1(G_{F,U},-)\rightarrow\rmH^1(G_{F,U'},-)$.
\end{enumerate}
\end{corollary}
\begin{proof}
(1) Under Shapiro's lemma, $\cor_{E'/E}$ is induced by the projection $\pi_{E'/E}$ of coefficients (Lemma~\ref{lem:shapiro-cor}(2)). So the identity is Lemma~\ref{lem:forms-compat}(1) for $\theta=\pi_{E'/E}$.

(2) Under Shapiro's lemma, the projection $\pi_m$ is induced by $\pi_m\colon\Lambda\rightarrow B_{F_m}$ (Proposition~\ref{prop:tower}(2)). So the identity is Lemma~\ref{lem:forms-compat}(1) for $\theta=\pi_m$.

(3) This is Lemma~\ref{lem:forms-compat}(2), together with Lemma~\ref{lem:shapiro-cor}(3) and Proposition~\ref{prop:tower}(3).
\end{proof}

\subsubsection{Contraction of Euler systems}
Let $S_0\subseteq S'$, and let $c$ be an Euler system of rank $r\geq1$ relative to $S'$. Let $\scK_p\subseteq\scK$ be the maximal pro-$p$ subextension of $\scK/F$. It contains $F_\infty$, every $E(\frq)$ with $\frq\notin S$, and every field $F^{\mathrm{ray}}(\frq)$ contained in $\scK$. Since $\scK_p$ is an abelian pro-$p$ extension of $F$, every $E\in\Omega(\scK_p)$ is a finite abelian $p$-extension of $F$ and $\Delta_E$ is a $p$-group. Hence the coordinate forms of Corollary~\ref{cor:forms-ES} are available on $\rmH^1(G_{E,U},T)$ and on $\rmH^1_\Iw(F,U,T)$. The restriction of $c$ to $\Omega(\scK_p)$ is again an Euler system relative to $S'$, since \eqref{eq:classical-es-relation} involves only pairs $E\subseteq E'$.

\begin{definition}[Contraction of an Euler system]\label{def:contract-ES}
Let $(g_a,j_a)$, with $1\le a\le r-1$, be pairs with $g_a\in G_F$ and $1\le j_a\le d$. For $E\in\Omega(\scK_p)$ let $\lambda^{(a)}_E=\lambda_{E,g_a,j_a}$ be the corresponding $B_E$-linear coordinate form on $\rmH^1(G_{E,S'(E)},T)$, and put
\[
 d_E=\iota_{\lambda^{(1)}_E\wedge\cdots\wedge\lambda^{(r-1)}_E}(c_E)\ \in\ \bid{B_E}{1}\rmH^1(G_{E,S'(E)},T),
\]
using the contraction of Definition~\ref{def:contraction}. We call $d=(d_E)_{E\in\Omega(\scK_p)}$ the \emph{contraction} of the Euler system $c$. Similarly, with $\lambda^{(a)}_\infty=\lambda_{\infty,g_a,j_a}$ on $\rmH^1_\Iw(F,S',T)$ and the cyclotomic class $\bfc\in\bid{\Lambda}{r}\rmH^1_\Iw(F,S',T)$ of $c$ (Proposition~\ref{prop:ES-to-Iw}), we call $d^{\mathrm c}_\infty=\iota_{\lambda^{(1)}_\infty\wedge\cdots\wedge\lambda^{(r-1)}_\infty}(\bfc)$ the \emph{contraction} of $\bfc$.
\end{definition}

\begin{lemma} \label{lem:contract-ES}
In the situation of Definition~\ref{def:contract-ES}, the following hold.
\begin{enumerate}[label=\textup{(\arabic*)}]
\item For every $E\in\Omega(\scK_p)$ and finite $U\supseteq S_0(E)$, the module $\rmH^1(G_{E,U},T)$ is free over $\calO$ and $\bid{B_E}{1}\rmH^1(G_{E,U},T)=\rmH^1(G_{E,U},T)$. In particular $d_E\in\rmH^1(G_{E,S'(E)},T)$.
\item $d$ is an Euler system of rank one relative to $S'$.
\item If $\rmH^1_\Iw(F,S',T)$ is a free $\Lambda$-module, then $\bfc\in\bigwedge_\Lambda^r\rmH^1_\Iw(F,S',T)$, and $(d_{F_m})_m=d^{\mathrm c}_\infty$ in $\rmH^1_\Iw(F,S',T)$. In particular the cyclotomic class $d_\infty$ of $d$ is the contraction of $\bfc$.
\end{enumerate}
\end{lemma}
\begin{proof}
(1) Since $\Delta_E$ is a $p$-group, $\rmH^0(E,\barT)=0$: a nonzero $G_E$-fixed subspace of $\barT$ would carry an action of the $p$-group $\Delta_E$ with a nonzero fixed vector, which is fixed by $G_F$. The sequence $0\rightarrow T\xrightarrow{\varpi}T\rightarrow\barT\rightarrow0$ over $G_{E,U}$ shows that $\rmH^1(G_{E,U},T)[\varpi]$ is a quotient of $\rmH^0(G_{E,U},\barT)=0$. Hence $\rmH^1(G_{E,U},T)$ is torsion-free, so free over $\calO$. By Lemma~\ref{lem:group-ring-duality}(2), applied twice, the double dual over $B_E$ is the double dual over $\calO$, which is $\rmH^1(G_{E,U},T)$.

(2) By \eqref{eq:rational-embedding}, $\bid{B_E}{r}\rmH^1(G_{E,U},T)$ is a lattice in $\bigwedge^r_{L[\Delta_E]}\rmH^1(G_{E,U},V)$, and the contraction of Definition~\ref{def:contraction} is compatible with this embedding, since both are given by \eqref{eq:contraction-formula} on pure wedges. Let $E\subseteq E'$ in $\Omega(\scK_p)$ and $U=S'(E')$. By Corollary~\ref{cor:forms-ES}(1), $\lambda^{(a)}_E(\cor x)=\pi_{E'/E}(\lambda^{(a)}_{E'}(x))$. Applying \eqref{eq:contraction-formula} iteratively to a pure wedge $x_1\wedge\cdots\wedge x_r$, the contraction of $\cor^{(r)}_{E'/E}(x_1\wedge\cdots\wedge x_r)=\cor x_1\wedge\cdots\wedge\cor x_r$ is the image under $\cor$ of the contraction of $x_1\wedge\cdots\wedge x_r$, where $\cor$ is $\pi_{E'/E}$-semilinear. Hence contraction commutes with $\cor^{(\cdot)}_{E'/E,U}$ and, by Corollary~\ref{cor:forms-ES}(3), with $\iota^{(\cdot)}_{E,S'(E),U}$. It is $B_E$-linear, so it commutes with multiplication by the Euler factor. Applying it to \eqref{eq:classical-es-relation} gives
\[
 \cor_{E'/E,U}(d_{E'})=\left(\prod_{\frq\in S'(E')\sminus S'(E)}P_\frq(\sigma_{\frq,E}^{-1})\right)\inf_{E,S'(E),U}(d_E)\quad\text{in }\rmH^1(G_{E,U},V),
\]
hence in $\rmH^1(G_{E,U},T)$, because $\rmH^1(G_{E,U},T)$ is torsion-free by (1). This is \eqref{eq:classical-es-relation} for $j=1$.

(3) Put $N_\Iw=\rmH^1_\Iw(F,S',T)$. Since it is free, $\bid{\Lambda}{r}N_\Iw=\bigwedge^r_\Lambda N_\Iw$ is spanned by pure wedges $y=x_1\wedge\cdots\wedge x_r$ with $x_i\in N_\Iw$. By Lemma~\ref{lem:bidual-iwasawa-comparison}(3) and its proof, $\rho_m(y)=\ev(\pi_mx_1\wedge\cdots\wedge\pi_mx_r)$. By \eqref{eq:contraction-formula} and Corollary~\ref{cor:forms-ES}(2),
\[
 \iota_{\lambda^{(1)}_{F_m}\wedge\cdots\wedge\lambda^{(r-1)}_{F_m}}\rho_m(y)=\pi_m\left(\iota_{\lambda^{(1)}_\infty\wedge\cdots\wedge\lambda^{(r-1)}_\infty}(y)\right).
\]
Both sides are $\Lambda$-linear in $y$, so this holds for all $y\in\bid{\Lambda}{r}N_\Iw$. Take $y=\bfc$, with $\rho_m(\bfc)=c_{F_m}$ by Proposition~\ref{prop:ES-to-Iw}(1). We get $d_{F_m}=\pi_m(d^{\mathrm c}_\infty)$ for all $m$. Since an element of $N_\Iw=\varprojlim_m\rmH^1(G_{F_m,S'},T)$ is determined by its images under the $\pi_m$, we get $(d_{F_m})_m=d^{\mathrm c}_\infty$.
\end{proof}

\subsubsection{Rubin's index ideal}

\begin{lemma}\label{lem:forms-div}
Let $U\supseteq S_0$ be finite, let $f\in\Lambda$ be nonzero, and let $x\in\rmH^1_\Iw(F,U,T)$. Then
\[
 x\in f\,\rmH^1_\Iw(F,U,T)\iff\lambda_{\infty,g,j}(x)\in f\Lambda\ \text{ for all }g\in G_F\text{ and }1\le j\le d .
\]
\end{lemma}
\begin{proof}
Here $B=\Lambda\simeq\calO\lrbracket{t}$ is a local noetherian domain with residue field $\FF$, $\iota=\Psi$ satisfies $\Psi(g)-1\in(t)\subseteq\frm_\Lambda$, and $\TT=\Lambda^d$ is compact. If $x=fy$, then $\lambda_{\infty,g,j}(x)=f\lambda_{\infty,g,j}(y)\in f\Lambda$ by $\Lambda$-linearity. Conversely, let $x^{\mathrm n}$ be the normalized representative of $x$. By hypothesis, every coordinate of $x^{\mathrm n}(g)$ lies in $f\Lambda$, so $x^{\mathrm n}(g)\in f\TT$ for all $g$. Multiplication by $f$ is injective on $\TT$, because $\Lambda$ is a domain. It is a continuous bijection from the compact space $\TT$ onto $f\TT$, which is compact and hence closed in the Hausdorff space $\TT$, so it is a homeomorphism $\TT\rightarrow f\TT$. Therefore $x'=f^{-1}\circ x^{\mathrm n}\colon G_{F,U}\rightarrow\TT$ is a well-defined continuous map. It is a cocycle: for $g,h\in G_{F,U}$,
\[
 f\,x'(gh)=x^{\mathrm n}(gh)=x^{\mathrm n}(g)+g\,x^{\mathrm n}(h)=f\left(x'(g)+g\,x'(h)\right),
\]
and multiplication by $f$ is injective. Finally $x=[x^{\mathrm n}]=f\,[x']$.
\end{proof}

Following \cite[Chapter~II, Definition~3.1]{Ru}, we use the \emph{index ideal} \eqref{eq:index_ideal} of the contracted Euler system. The following lemma shows that the contraction $d_{\infty}$ still detects the size of $Q_{\bfc}$ at a given height-one prime.

\begin{lemma}\label{lem:index}
Assume that $N_\Iw=\rmH^1_\Iw(F,S',T)$ is a free $\Lambda$-module of rank $r\geq1$. Let $\frP=(f)$ be a height-one prime of $\Lambda$ and let $0\neq\bfc\in\bigwedge_\Lambda^rN_\Iw$.
\begin{enumerate}[label=\textup{(\arabic*)}]
\item There are coordinate forms $\lambda_1,\ldots,\lambda_r$ of the form $\lambda_{\infty,g,j}$ which form a $\Lambda_{\frP}$-basis of $\Hom_{\Lambda_{\frP}}(N_{\Iw,\frP},\Lambda_{\frP})$, where $N_{\Iw,\frP}=(N_\Iw)_\frP$.
\item For such a basis, put $d_\infty=\iota_{\lambda_1\wedge\cdots\wedge\lambda_{r-1}}(\bfc)\in N_\Iw$, and define its \emph{index ideal} as
\begin{equation} \label{eq:index_ideal}
 \ind_\Lambda(d_\infty)=\left\{\varphi(d_\infty):\varphi\in\Hom_\Lambda(N_\Iw,\Lambda)\right\}.
\end{equation}
Then there is $0\neq\alpha\in\Lambda_\frP$ with
\[
 \ind_\Lambda(d_\infty)\Lambda_{\frP}=\alpha \Lambda_{\frP},\qquad (Q_{\bfc})_{\frP}\simeq \Lambda_{\frP}/\alpha \Lambda_{\frP}.
\]
In particular $m_{\frP}(Q_{\bfc})=v_{\frP}(\alpha)$.
\end{enumerate}
\end{lemma}
\begin{proof}
(1) Let $\kappa=\Frac(\Lambda/\frP)$, so that $N_{\Iw,\frP}/fN_{\Iw,\frP}=(N_\Iw/fN_\Iw)\otimes_{\Lambda/f}\kappa$ is a $\kappa$-vector space of dimension $r$. We claim that the reductions of the forms $\lambda_{\infty,g,j}$ span its dual. Otherwise there is a nonzero $\bar v\in N_{\Iw,\frP}/fN_{\Iw,\frP}$ killed by all of them. After multiplying by an element of $\Lambda\sminus\frP$, it is the image of some $x\in N_\Iw$, and $\lambda_{\infty,g,j}(x)\in f\Lambda$ for all $g,j$, since $\Lambda/f\rightarrow\kappa$ is injective. Then $x\in fN_\Iw$ by Lemma~\ref{lem:forms-div}, so $\bar v=0$, a contradiction. Choose $r$ of the forms whose reductions form a basis of the dual of $N_{\Iw,\frP}/fN_{\Iw,\frP}$. They generate the free $\Lambda_\frP$-module $\Hom_{\Lambda_{\frP}}(N_{\Iw,\frP},\Lambda_{\frP})$ of rank $r$ modulo $f$, hence they form a basis by Nakayama's lemma.

(2) Let $e_1,\ldots,e_r$ be the dual basis of $N_{\Iw,\frP}$. Write $\bfc=\alpha\,e_1\wedge\cdots\wedge e_r$ in $\bigwedge^r_{\Lambda_{\frP}}N_{\Iw,\frP}$, where $\alpha\neq0$, since $\bigwedge_\Lambda^rN_\Iw$ is torsion-free and $\bfc\neq0$. Iterating \eqref{eq:contraction-formula} gives $\iota_{\lambda_1\wedge\cdots\wedge\lambda_{r-1}}(e_1\wedge\cdots\wedge e_r)=\pm e_r$, so $d_\infty=\pm\alpha e_r$. Since $\Hom_\Lambda(N_\Iw,\Lambda)\otimes_\Lambda\Lambda_{\frP}=\Hom_{\Lambda_{\frP}}(N_{\Iw,\frP},\Lambda_{\frP})$ and $\lambda_r(e_r)=1$, we obtain $\ind_\Lambda(d_\infty)\Lambda_{\frP}=\alpha \Lambda_{\frP}$. Finally $(Q_{\bfc})_{\frP}=\Lambda_{\frP}e_1\wedge\cdots\wedge e_r/\Lambda_{\frP}\bfc\simeq \Lambda_{\frP}/\alpha \Lambda_{\frP}$.
\end{proof}

\subsection{Proof of Theorem \ref{main:glue}}\label{sec:proof-glue}

\subsubsection{Iwasawa cohomology over $\Lambda$}
We first record how the Iwasawa cohomology over $\Lambda$ depends on the support. This explains why the Euler factor $\calE_{S/S'}$ of Theorem~\ref{thm:ES-main}(3) is harmless at $(\varpi)$, but not at the other height-one primes.

\begin{lemma}\label{lem:support-Lambda}
Let $S_0\subseteq S'\subseteq S$ and put $\Sigma=S\sminus S'$. For $v\in\Sigma$ let $P_v(X)=\det_\calO(1-X\Fr_v^{-1}\mid T^\dagger)$ be as in Section~\ref{sec:higher-rank-ES}, and put $\calE_{S/S'}=\prod_{v\in\Sigma}P_v([v]^{-1})$.
\begin{enumerate}[label=\textup{(\arabic*)}]
\item Inflation $\rmH^1_\Iw(F,S',T)\rightarrow \rmH^1_\Iw(F,S,T)$ is an isomorphism.
\item There is an exact sequence
\[
 0\rightarrow \rmH^2_\Iw(F,S',T)\rightarrow \rmH^2_\Iw(F,S,T)\rightarrow\bigoplus_{v\in\Sigma}C_v\rightarrow0,\qquad C_v=\coker\left(\Fr_v-1\mid\TT(-1)\right),
\]
where $C_v$ is a torsion $\Lambda$-module with $\Char_\Lambda(C_v)=(P_v([v]^{-1}))$.
\item $\calE_{S/S'}\in\Lambda\cap D^\times$, and $\rmH^2_\Iw(F,S',T)$ is torsion if and only if $\rmH^2_\Iw(F,S,T)$ is. In this case
\[
 \Char_\Lambda\left(\rmH^2_\Iw(F,S,T)\right)=(\calE_{S/S'})\Char_\Lambda\left(\rmH^2_\Iw(F,S',T)\right).
\]
\end{enumerate}
\end{lemma}
\begin{proof}
Every $v\in\Sigma$ is a finite prime outside $S_0$, so $v\nmid p$ and $T$ is unramified at $v$. Lemma~\ref{lem:support-F}(1) for $E=F$, $U=S'$ and $U'=S$ gives a distinguished triangle
\begin{equation} \label{eq:triangle-1}
\RG_\Iw(F,S',T)\rightarrow\RG_\Iw(F,S,T)\rightarrow\bigoplus_{v\in\Sigma}\RG(\kappa(v),\TT(-1))[-1]\rightarrow + 1,
\end{equation}
where $\RG(\kappa(v),\TT(-1))\simeq\left[\TT(-1)\xrightarrow{\Fr_v-1}\TT(-1)\right]$, in degrees $0$ and $1$. The Frobenius $\Fr_v$ acts on $\TT(-1)=T(-1)\otimes_\calO\Lambda(\Psi^{-1})$ as $\Fr_v|_{T(-1)}\otimes[v]^{-1}$. Since $T^\dagger=\Hom_\calO(T(-1),\calO)$, the operator $\Fr_v^{-1}$ on $T^\dagger$ is the transpose of $\Fr_v$ on $T(-1)$. Hence
\[
 P_v(X)=\det(1-X\Fr_v\mid T(-1)),\qquad\det\nolimits_\Lambda(1-\Fr_v\mid\TT(-1))=P_v([v]^{-1}).
\]
This is a unit in $D$ by Lemma~\ref{lem:unit}, since $P_v(0)=1$. In particular it is nonzero, so $\Fr_v-1$ is injective on the free $\Lambda$-module $\TT(-1)$, and its cokernel $C_v$ is a torsion module with
\[
 \Char_\Lambda(C_v)= \left(\det\nolimits_\Lambda(\Fr_v-1\mid\TT(-1))\right) = \left(P_v([v]^{-1})\right),
\]
since $\det(\Fr_v-1)=(-1)^d\det(1-\Fr_v)$. The third term of \eqref{eq:triangle-1} has cohomology only in degree $2$, equal to $\bigoplus_{v\in\Sigma}C_v$. We have $\rmH^3_\Iw(F,S',T)=0$, since $p$ is odd. The long exact sequence of \eqref{eq:triangle-1} gives (1) and (2), and (3) follows from (2), since characteristic ideals are multiplicative in exact sequences of torsion modules.
\end{proof}

\begin{remark}\label{rem:IMC-support}
In the situation of Theorem~\ref{thm:ES-main}(3) with $j=r$, put $\bfc'=\bfc'_F$ and $\bfc=\bfc_F=\calE_{S/S'}\cdot\bid{\Lambda}{r}(\inf)(\bfc')$. If $\rmH^1_\Iw(F,S',T)$ is free (Lemma~\ref{lem:N-free}), then $\bid{\Lambda}{r}(\inf)$ is an isomorphism by Lemma~\ref{lem:support-Lambda}(1), so $\Char_\Lambda(Q_{\bfc})=(\calE_{S/S'})\Char_\Lambda(Q_{\bfc'})$. Together with Lemma~\ref{lem:support-Lambda}(3), this shows that the cyclotomic Iwasawa main conjecture holds for $(T,S',\bfc')$ if and only if it holds for $(T,S,\bfc)$.
\end{remark}

\subsubsection{The proof}
\begin{proof}[Proof of Theorem~\ref{main:glue}]
Since $F^{\mathrm{ray}}(\frq)\supseteq E(\frq)$ for every $\frq\notin S$, the field $\scK$ satisfies the standing assumption of Section~\ref{sec:higher-rank-ES}, so Theorem~\ref{thm:ES-main} applies to $c$ with $j=r$. By Proposition~\ref{prop:ES-to-Iw}(2), $\bfc\neq0$.

(1) By Theorem~\ref{thm:ES-main}(1), $\rmH^2_\Iw(F,S',T)$ is torsion and $\rmH^1_\Iw(F,S',T)$ is free of rank $r$. So $\bid{\Lambda}{r}\rmH^1_\Iw(F,S',T)$ equals $\bigwedge_\Lambda^r\rmH^1_\Iw(F,S',T)$, which is free of rank one. By Theorem~\ref{thm:ES-main}(2), $Q_{\bfc}$ is a finitely generated torsion module.

(2) By the definition of characteristic ideals (Section~\ref{sec:notation}), it suffices to show $m_\frP(Q_\bfc)\geq m_\frP\left(\rmH^2_\Iw(F,S',T)\right)$ for every height-one prime $\frP$ of $\Lambda$.

\underline{(a) The height-one prime $(\varpi)$.} By Theorem~\ref{thm:ES-main}(2), we have
\[
 \Char_\Lambda(Q_\bfc)D\subseteq\Char_\Lambda\left(\rmH^2_\Iw(F,S',T)\right)D,
\]
that is, $m_{(\varpi)}(Q_\bfc)\geq m_{(\varpi)}(\rmH^2_\Iw(F,S',T))$ by \eqref{eq:char-at-varpi}.

\underline{(b) A height-one prime $\frP\neq(\varpi)$.} Fix $\frP=(f)$ and put $N_\Iw=\rmH^1_\Iw(F,S',T)$, which is free of rank $r$ by (1). Replacing $\scK$ by $\scK_p$ of Section~\ref{sec:contraction} is harmless, since $\scK_p$ contains $F_\infty$ and $F^{\mathrm{ray}}(\frq)$ for every finite prime $\frq\notin S'$. By Lemma~\ref{lem:index}(1), choose coordinate forms $\lambda_1,\ldots,\lambda_r$ forming a $\Lambda_{\frP}$-basis of $\Hom_{\Lambda_{\frP}}(N_{\Iw,\frP},\Lambda_{\frP})$, and let $d$ be the contraction of $c$ defined by $\lambda_1,\ldots,\lambda_{r-1}$ (Definition~\ref{def:contract-ES}; for $r=1$ we take $d=c$). By Lemma~\ref{lem:contract-ES}, $d$ is an Euler system of rank one, and its cyclotomic class $d_\infty=\iota_{\lambda_1\wedge\cdots\wedge\lambda_{r-1}}(\bfc)\in N_\Iw$ is the element of Lemma~\ref{lem:index}(2). Let $\alpha\neq0$ be as there.

We verify the hypotheses of \cite[Chapter~II, Theorem~3.4]{Ru} for $d$. First, $d$ is an Euler system for $(T,\scK_p,\frN)$ in the sense of \cite[Chapter~II, Definition~1.1]{Ru}, where $\frN=p\calO_F\prod_{\frq\in S'_{\mathrm{fin}},\ \frq\nmid p}\frq$:
\begin{itemize}
    \item $\frN$ is divisible by $p$ and by the primes where $T$ ramifies, and the primes dividing $\frN$ are those of $S'_{\mathrm{fin}}$;
    \item the field $\scK_p$ contains $F^{\mathrm{ray}}(\frq)$ for all $\frq\nmid\frN$, and it contains $F_\infty$;
    \item Lemma~\ref{lem:contract-ES}(2), together with Remark~\ref{rem:ES-literature}(1), gives the norm relations, with exactly the primes $\frq\nmid\frN$ ramified in $E'$ and not in $E$;
    \item no finite prime splits completely in $F_\infty/F$: for $v\nmid p$ this is $[v]\neq1$, and for $v\mid p$ it holds because the image of the inertia group at $v$ in $\Gamma$ is infinite, as shown in the proof of Lemma~\ref{lem:local}.
\end{itemize}
Hypothesis (i) of Theorem~\ref{thm:glue} is exactly Rubin's $\Hyp(F_\infty,V)$. It remains to check Rubin's $\Hyp(F_\infty/F)$ \cite[Chapter~II, \S3]{Ru}. Since $\Gamma$ has $\ZZ_p$-rank one, it says: if $G_{F_\infty}$ acts on $V$ trivially or through the cyclotomic character, then $F$ is either totally real and satisfies Leopoldt's conjecture, or imaginary quadratic. So it suffices to show that $G_{F_\infty}$ acts on $V$ neither trivially nor through the cyclotomic character. Indeed:
\begin{itemize}
    \item if $G_{F_\infty}$ acts trivially on $V$, it acts trivially on $T$ and on $\barT$, so $G_F$ acts on $\barT$ through the pro-$p$ group $\Gamma$, and $\barT$ has a nonzero $G_F$-fixed vector, contradicting $\rmH^0(F,\barT)=0$;
    \item if $G_{F_\infty}$ acts on $V$ through the cyclotomic character, then it acts trivially on $V^\dagger=\Hom_L(V,L(1))$, so $\rmH^0(F_{\infty,w},V^\dagger)=V^\dagger\neq0$ for every $w$ above a place of $S'_{\mathrm{fin}}$, which exist since $S'\supseteq S_p(F)$. This contradicts hypothesis (ii) of Theorem~\ref{thm:glue}.
\end{itemize}
By Lemma~\ref{lem:unrestricted}, $N_\Iw=\varprojlim_m\rmH^1(F_m,T)$ is Rubin's module $\rmH^1_\infty(F,T)$, and $d_\infty$ is Rubin's class $c_{F,\infty}$ for $d$. It is not $\Lambda$-torsion, since $N_\Iw$ is torsion-free and $d_\infty=\pm\alpha e_r\neq0$ in $N_{\Iw,\frP}$. By Definition~\ref{def:strict-Selmer}, Rubin's module $X_\infty$ of \cite[Chapter~II, Definition~3.1]{Ru} is $X_{\infty}(W^\dagger)$, and Proposition~\ref{prop:selmer-X}, together with \textup{(ii)}, gives $\Char_\Lambda(X_{\infty}(W^\dagger))=\Char_\Lambda(\rmH^2_\Iw(F,S',T))$. Rubin's theorem \cite[Chapter~II, Theorem~3.4]{Ru} (i.e. Theorem \ref{thm:Rubin_original}) therefore gives an integer $t\geq0$ with
\[
 p^t\ind_\Lambda(d_\infty)\subseteq\Char_\Lambda\left(X_{\infty}(W^\dagger)\right)=\Char_\Lambda\left(\rmH^2_\Iw(F,S',T)\right).
\]
Since $\frP\neq(\varpi)$, $p$ is a unit in $\Lambda_{\frP}$, so Lemma~\ref{lem:index}(2) gives $\alpha \Lambda_{\frP}\subseteq\frP^{m_{\frP}(\rmH^2_\Iw(F,S',T))}\Lambda_{\frP}$, that is, $m_{\frP}(Q_{\bfc})=v_{\frP}(\alpha)\geq m_{\frP}(\rmH^2_\Iw(F,S',T))$. The Euler system $d$ and the integer $t$ depend on $\frP$, but the conclusion does not.

Combining (a) and (b), we obtain \eqref{eq:integral-glue}. The equivalent formulation follows from Proposition~\ref{prop:det-Lambda} with $U=S'$.
\end{proof}

For the strict Selmer group, hypothesis \textup{(ii)} of Theorem~\ref{thm:glue} can be replaced by Rubin's hypothesis $\Hyp(F_\infty/F)$.

\begin{corollary}\label{cor:strict-Selmer}
Keep the assumptions of Theorem~\ref{thm:glue}, except that \textup{(ii)} is replaced by Rubin's hypothesis $\Hyp(F_\infty/F)$ \cite[Chapter~II, \S3]{Ru}. Then $\rmH^1_\Iw(F,S',T)$ is a free $\Lambda$-module of rank $r$, the $\Lambda$-modules $Q_\bfc$ and $X_\infty(W^\dagger)$ are torsion, and
\[
 \Char_\Lambda(Q_\bfc)\subseteq\Char_\Lambda\left(X_\infty(W^\dagger)\right).
\]
If $r=1$, then $\Char_\Lambda(Q_\bfc)=\ind_\Lambda(c)$, so that $\ind_\Lambda(c)\subseteq\Char_\Lambda(X_\infty(W^\dagger))$. This is the conclusion of \cite[Chapter~II, Theorem~3.3]{Ru} without the hypothesis $\Hyp(F_\infty,T)$.
\end{corollary}
\begin{proof}
Part (1) of the proof of Theorem~\ref{thm:glue} does not use \textup{(ii)}. So $\rmH^2_\Iw(F,S',T)$ is torsion, $\rmH^1_\Iw(F,S',T)$ is free of rank $r$ and $Q_\bfc$ is torsion. By Proposition~\ref{prop:selmer-X}, $X_\infty(W^\dagger)$ is torsion. It suffices to show $m_\frP(Q_\bfc)\geq m_\frP(X_\infty(W^\dagger))$ for every height-one prime $\frP$ of $\Lambda$.

At $(\varpi)$, Proposition~\ref{prop:selmer-X} gives $X_\infty(W^\dagger)_D\simeq\rmH^2_\Iw(F,S',T)_D$. So the claim follows from part (a) of the proof of Theorem~\ref{thm:glue} and \eqref{eq:char-at-varpi}.

Let $\frP\neq(\varpi)$. Part (b) of the proof of Theorem~\ref{thm:glue} used \textup{(ii)} only to verify $\Hyp(F_\infty/F)$, which we now assume, and to replace $X_\infty(W^\dagger)$ by $\rmH^2_\Iw(F,S',T)$ by means of Proposition~\ref{prop:selmer-X}. Without this replacement, the same argument gives $p^t\ind_\Lambda(d_\infty)\subseteq\Char_\Lambda(X_\infty(W^\dagger))$ for some $t\geq0$. Since $p$ is a unit in $\Lambda_\frP$, Lemma~\ref{lem:index}(2) gives $\alpha\Lambda_\frP\subseteq\frP^{m_\frP(X_\infty(W^\dagger))}\Lambda_\frP$, that is, $m_\frP(Q_\bfc)=v_\frP(\alpha)\geq m_\frP(X_\infty(W^\dagger))$.

For $r=1$, write $\rmH^1_\Iw(F,S',T)=\Lambda\omega$ and $\bfc=f\omega$. Then $Q_\bfc\simeq\Lambda/(f)$. Every $\phi\in\Hom_\Lambda(\rmH^1_\Iw(F,S',T),\Lambda)$ is determined by $\phi(\omega)\in\Lambda$, and every element of $\Lambda$ occurs, so $\ind_\Lambda(c)=(f)$. Here $\rmH^1_\Iw(F,S',T)$ is Rubin's module $\rmH^1_\infty(F,T)$ by Lemma~\ref{lem:unrestricted}.
\end{proof}

\subsubsection{Determinant interpretation}

For a finite set $U$ with $S_0\subseteq U\subseteq S$, put $\Delta_\Iw(F,U,T)=\det_\Lambda^{-1}\RG_\Iw(F,U,T)$, the inverse determinant of the perfect $\Lambda$-complex $\RG_\Iw(F,U,T)$. Assume that $\rmH^0(F,\barT)=0$ and that $\rmH^2_\Iw(F,U,T)$ is torsion. Then $\rmH^2_\Iw(F,U,T)_K=0$, and, exactly as in \eqref{eq:trivialization_map}, cohomology gives a canonical isomorphism
\[
 \vartheta_\Lambda\colon \Delta_\Iw(F,U,T) \otimes_\Lambda K\xrightarrow{\sim}\bigwedge_K^r\rmH^1_\Iw(F,U,T)_K .
\]

\begin{proposition}\label{prop:det-Lambda}
Assume that $\rmH^0(F,\barT)=0$ and that $\rmH^2_\Iw(F,U,T)$ is torsion. Then
\[
 \vartheta_\Lambda\left(\Delta_\Iw(F,U,T)\right)=\Char_\Lambda\left(\rmH^2_\Iw(F,U,T)\right)\cdot\bigwedge_\Lambda^r\rmH^1_\Iw(F,U,T)\quad\text{inside }\bigwedge_K^r\rmH^1_\Iw(F,U,T)_K .
\]
Let $0\neq\bfc\in\bid{\Lambda}{r}\rmH^1_\Iw(F,U,T)=\bigwedge_\Lambda^r\rmH^1_\Iw(F,U,T)$. Then $\Char_\Lambda(Q_{\bfc})\subseteq\Char_\Lambda(\rmH^2_\Iw(F,U,T))$ if and only if $\vartheta_\Lambda^{-1}(\bfc)\in \Delta_\Iw(F,U,T)$, and \eqref{eq:globalcoh} holds if and only if $\vartheta_\Lambda^{-1}(\bfc)$ generates $\Delta_\Iw(F,U,T)$.
\end{proposition}
\begin{proof}
By Lemma~\ref{lem:integral-models}(1) with $E=F$, the perfect complex $\RG_\Iw(F,U,T)=\RG(G_{F,U},\TT)$ has a two-term model $[P\xrightarrow{B}Q]$ of finite free $\Lambda$-modules in degrees $1$ and $2$. Hence $\ker B=\rmH^1_\Iw(F,U,T)$, which is free of rank $r$ by Lemma~\ref{lem:N-free}, $\coker B=\rmH^2_\Iw(F,U,T)$, and $\Delta_\Iw(F,U,T)=\det_\Lambda P\otimes_\Lambda(\det_\Lambda Q)^{-1}$.

Let $\frP$ be a height-one prime and $\pi$ a uniformizer of $\Lambda_{\frP}$. Over the discrete valuation ring $\Lambda_{\frP}$, Smith normal form gives bases $e_1,\ldots,e_h,k_1,\ldots,k_r$ of $P_{\frP}$ and $f_1,\ldots,f_h$ of $Q_{\frP}$ with $B(e_i)=\pi^{a_i}f_i$ and $B(k_a)=0$, where $\sum_ia_i=m_{\frP}(\rmH^2_\Iw(F,U,T))$ and the $k_a$ form a basis of $\rmH^1_\Iw(F,U,T)_{\frP}$. The localization $\Delta_\Iw(F,U,T)_{\frP}$ is generated by $(e_1\wedge\cdots\wedge e_h\wedge k_1\wedge\cdots\wedge k_r)\otimes(f_1\wedge\cdots\wedge f_h)^{-1}$. The trivialization over $K$ sends it to $\pm\pi^{\sum a_i}k_1\wedge\cdots\wedge k_r$, since $B$ maps $e_1\wedge\cdots\wedge e_h$ to $\pi^{\sum a_i}f_1\wedge\cdots\wedge f_h$. Hence
\[
 \vartheta_\Lambda\left(\Delta_\Iw(F,U,T)\right)_{\frP}=\frP^{m_{\frP}(\rmH^2_\Iw(F,U,T))}\bigwedge^r_{\Lambda_\frP}\rmH^1_\Iw(F,U,T)_{\frP}
\]
for every $\frP$. Both sides of the claimed equality are free $\Lambda$-lattices of rank one in $\bigwedge^r_K\rmH^1_\Iw(F,U,T)_K$, and a free lattice over the normal noetherian domain $\Lambda$ is the intersection of its localizations at height-one primes. So they agree.

Write $\bigwedge^r_\Lambda \rmH^1_\Iw(F,U,T)=\Lambda\omega$, $\bfc=f\omega$ and $\Char_\Lambda(\rmH^2_\Iw(F,U,T))=(g)$. Then $Q_{\bfc}\simeq\Lambda/(f)$, so $\Char_\Lambda(Q_{\bfc})=(f)$, and $\vartheta_\Lambda(\Delta_\Iw(F,U,T))=\Lambda g\omega$. Thus $\bfc\in\vartheta_\Lambda(\Delta_\Iw(F,U,T))$ if and only if $g\mid f$, that is, $(f)\subseteq(g)$, and $\Lambda\bfc=\vartheta_\Lambda(\Delta_\Iw(F,U,T))$ if and only if $(f)=(g)$.
\end{proof}

\begin{remark}[Without the vanishing of $\rmH^0(F,\barT)$]\label{rem:without-H0}
By Remark~\ref{rem:H0}, $\rmH^0(F,\barT)\neq0$ for absolutely irreducible $\barT$ only if $\barT$ is trivial of rank one. Then $\rmH^1_\Iw(F,U,T)$ need not be free, the exterior bidual $\bid{\Lambda}{r}\rmH^1_\Iw(F,U,T)$ only sees the torsion-free quotient of $\rmH^1_\Iw(F,U,T)$, and the determinant formulation acquires a correction by the torsion of $\rmH^1_\Iw(F,U,T)$ at height-one primes. We do not use this case. Its correction vanishes at $(\varpi)$ by Proposition~\ref{prop:minimal}.
\end{remark}

\section{Application: Iwasawa main conjecture for $p$-ordinary modular forms}\label{sec:application}
We now apply Theorem~\ref{thm:ES-main} to Kato's Euler system and prove the cyclotomic Iwasawa main conjecture for $p$-ordinary modular forms, improving the main result of \cite{Xu} \footnote{Please refer to the second version of \cite{Xu} uploaded on \texttt{arXiv}.}. In this section $F=\QQ$, so that $F_\infty=\QQ_\infty$ is the cyclotomic $\ZZ_p$-extension of $\QQ$, $\Gamma=\Gal(\QQ_\infty/\QQ)$ and $\Lambda=\calO\lrbracket{\Gamma}$. The letter $k$ denotes the weight of a modular form, not the field $\FF((t))$.

\subsection{Setup}\label{sec:application-setup}
Let $f \in S_{k}(\Gamma_{0}(N))$ be a normalized newform of even weight $k \geq 2$, level $N$ and trivial nebentype. Let $p \geq 5$ be a prime with $p \nmid N$. Fix an embedding $\iota_{p}\colon \barQQ \hookrightarrow \barQQ_p$, and assume that $f$ is $p$-ordinary, that is, its $p$-th Fourier coefficient is a $p$-adic unit under $\iota_p$. We take $L$ large enough to contain the images of all Fourier coefficients of $f$ under $\iota_p$.

Let $T_f$ be the canonical lattice of \cite[\S8.3]{Ka} in the representation $V_f$ attached to $f$, put $T=T_f(k-1)$, and let $\barV_f=T_f/\varpi T_f$ be the residual representation. As $f$ is $p$-ordinary, there is a filtration $0\rightarrow T^+\rightarrow T\rightarrow T^-\rightarrow0$ of $\calO[G_{\QQ_p}]$-modules, with $T^+$ and $T^-$ free of rank one over $\calO$.

\subsubsection*{Kato's results over $\QQ_\infty$}
Kato's results \cite{Ka} are formulated over $\QQ(\mu_{p^\infty})$, for the lattice $T_f$ and its Tate twists. Let $\Delta=\Gal(\QQ(\mu_p)/\QQ)$, so that $\Gal(\QQ(\mu_{p^\infty})/\QQ)=\Delta\times\Gamma$. Since the order of $\Delta$ is prime to $p$, corestriction identifies the global and local Iwasawa cohomology of $T$ over $\QQ_\infty$ with the $\Delta$-invariant part of the corresponding Iwasawa cohomology over $\QQ(\mu_{p^\infty})$. We transport Kato's results to $T=T_f(k-1)$ over $\QQ_\infty$ by the twisting isomorphism, followed by this identification.

Let $\calL_p(f/\QQ)\in\Lambda$ be the cyclotomic $p$-adic $L$-function of $f$ of \cite[Theorem~3.3]{Xu}, on the branch $\eta=\omega^{1-k/2}$ fixed in \cite[Warning~4.4]{Xu}, where $\omega$ is the Teichm\"uller character. This is the branch attached to $T=T_f(k-1)$ and $\Gamma$ in the sense above. Its periods are attached to the canonical lattice: up to a unit of $\calO$, $\calL_p(f/\QQ)$ is the restriction to this branch of the $p$-adic $L$-function of \cite[Theorem~16.2]{Ka} attached to a pair $(\omega_f,\gamma)$ that is good for $T_f$ in the sense of \cite[17.5]{Ka}. This is the normalization for which \cite[Theorem~5.7 and Proposition~5.8]{Xu} are stated.

\subsubsection*{Ordinary Selmer groups}
Let $S$ be the set of places of $\QQ$ consisting of $\infty$, $p$ and the primes dividing $N$. Put $T^\dagger=\Hom_\calO(T,\calO(1))$ and $W^\dagger=T^\dagger\otimes_\calO L/\calO$, and let $W^{\dagger,+}=\Hom_\calO(T^-,\calO(1))\otimes_\calO L/\calO\subseteq W^\dagger$ be the orthogonal complement of $T^+$. Following \cite{Xu}, for $m\geq0$ the ordinary Selmer group $\Sel_\ordi(f/\QQ_m)\subseteq\rmH^1(G_{\QQ_m,S},W^\dagger)$ consists of the classes $x$ such that
\begin{itemize}
    \item $\loc_wx\in\rmH^1_{\ur}(\QQ_{m,w},W^\dagger)$ for every place $w\nmid p$ of $\QQ_m$ above $S_{\mathrm{fin}}$;
    \item $\loc_wx$ maps to zero in $\rmH^1(\QQ_{m,w},W^\dagger/W^{\dagger,+})$ for the place $w\mid p$.
\end{itemize}
Let $X_{\ordi}(f/\QQ_\infty)=\left(\varinjlim_m\Sel_\ordi(f/\QQ_m)\right)^\vee$ be the Pontryagin dual. It is a finitely generated $\Lambda$-module.

\subsubsection*{Quadratic twists}
Let $\delta$ be a quadratic Dirichlet character of conductor prime to $p$, possibly trivial. Let $f^\delta$ be the newform attached to $f\otimes\delta$. It has trivial nebentype, its level divides $N\cond(\delta)^2$ and is prime to $p$, and it is $p$-ordinary because $a_p(f^\delta)=\delta(p)a_p(f)$. We define $T_{f^\delta}$, $T_\delta=T_{f^\delta}(k-1)$, $T_\delta^\pm$, $W_\delta^\dagger$, $\calL_p(f^\delta/\QQ)$ and $X_\ordi(f^\delta/\QQ_\infty)$ in the same way, with $S$ replaced by the set $S_\delta$ obtained from $S$ by adding the primes dividing the conductor of $\delta$.

\subsubsection*{Auxiliary quadratic fields}
The base change argument of \cite{Xu} uses a real quadratic field $F_+$ and an imaginary quadratic field $F_-$ satisfying the conditions \textup{(BC1)--(BC7)} of \cite[Section~5.1.1]{Xu}, where they are denoted $F$ and $K$. Their existence is proved in \cite[Lemma 5.1]{Xu}. Let $\eta_+$ and $\eta_-$ be their quadratic characters, and put $\eta_\pm=\eta_+\eta_-$.

Such fields exist if $\barV_f|_{G_{\QQ(\mu_p)}}$ is absolutely irreducible \cite[Section~5.1.1]{Xu}. This hypothesis holds automatically unless $p\equiv3\pmod4$ and $k\equiv(p+1)/2\pmod{p-1}$; in particular it holds for $k=2$.

\subsection{Divisibility at $(\varpi)$}
\begin{theorem}\label{thm:imc-at-p}
Assume that $\barV_f$ is absolutely irreducible, and let $\delta$ be a quadratic Dirichlet character of conductor prime to $p$, possibly trivial. Then the $D$-module $X_{\ordi}(f^\delta/\QQ_\infty)_D$ has finite length, $\calL_p(f^\delta/\QQ)\neq0$, and
\[
 v_{(\varpi)}\left(\calL_p(f^\delta/\QQ)\right)\geq\length_D\left(X_{\ordi}(f^\delta/\QQ_\infty)_D\right).
\]
\end{theorem}

\begin{proof}
Since $\barV_{f^\delta}\simeq\barV_f\otimes\bar\delta$ is absolutely irreducible of dimension $2$, the residual representation $\barT_\delta$ is absolutely irreducible and $\rmH^0(\QQ,\barT_\delta)=0$. Complex conjugation has eigenvalues $1$ and $-1$ on $T_\delta$, so $r=r_\QQ(T_\delta)=1$. The set $S_\delta$ contains $\infty$, $p$ and the primes where $T_\delta$ ramifies, and $\Cl(\ZZ[1/S'_{\mathrm{fin}}])=0$ for every finite set $S'$ of places of $\QQ$. We apply the results of the previous sections with $F=\QQ$ and $T=T_\delta$, with $S_0=S_\delta$, and with any finite set $S'\supseteq S_\delta$ in the role of the auxiliary set $S$. In particular $\TT=T_\delta\otimes_\calO\Lambda(\Psi^{-1})$ and $M=\TT\otimes_\Lambda k$. For $S'\supseteq S_\delta$, inflation $\rmH^1_\Iw(\QQ,S_\delta,T_\delta)\rightarrow\rmH^1_\Iw(\QQ,S',T_\delta)$ is an isomorphism by Lemma~\ref{lem:support-Lambda}(1), and the localized complexes $\RG_\Iw(\QQ,S_\delta,T_\delta)_D$ and $\RG_\Iw(\QQ,S',T_\delta)_D$ are quasi-isomorphic by Lemma~\ref{lem:support-F}(2). We use these identifications throughout.

For a place $v\in S_{\delta,\mathrm{fin}}$ and a finite free $\calO$-module $X$ with a continuous action of $G_{\QQ_v}$, put $\rmH^i_\Iw(\QQ_v,X)=\rmH^i(\QQ_v,X\otimes_\calO\Lambda(\Psi^{-1}))$. By Shapiro's lemma it is $\varprojlim_m\bigoplus_{w\mid v}\rmH^i(\QQ_{m,w},X)$. We use the following facts on these local terms.
\begin{enumerate}[label=\textup{(\alph*)}]
\item A $\Lambda$-module $Y$ that is finitely generated over $\calO$ satisfies $Y_D=0$. Indeed, by the Cayley--Hamilton theorem $Y$ is annihilated by a monic polynomial in $t$ with coefficients in $\calO$, and such a polynomial is a unit in $D$. In particular, finite $\Lambda$-modules vanish in $D$.
\item $\rmH^i_\Iw(\QQ_v,T_\delta)_D=0$ for all $i$ if $v\neq p$, and $\rmH^2_\Iw(\QQ_p,T_\delta)_D=0$. Indeed, the complex $\RG(\QQ_v,\TT)_D$ is perfect over $D$, and by Proposition~\ref{prop:base-change-to-k}(1) for $\calG=G_{\QQ_v}$ its derived reduction to $k$ is $\RG(\QQ_v,M)$. By Lemma~\ref{lem:local}, the latter is acyclic if $v\neq p$, and it has no cohomology in degree $2$ if $v=p$. Nakayama's lemma for perfect complexes over $D$ gives the claim.
\item $\rmH^2_\Iw(\QQ_p,T_\delta^+)_D=0$. Indeed, by local Tate duality $\rmH^2_\Iw(\QQ_p,T_\delta^+)$ is the Pontryagin dual of $\rmH^0\left(\QQ_{\infty,p},(T_\delta^+)^\dagger\otimes_\calO L/\calO\right)$, where $(T_\delta^+)^\dagger=\Hom_\calO(T_\delta^+,\calO(1))$. This dual is finitely generated over $\calO$, so (a) applies.
\end{enumerate}

\underline{Step 1: Kato's Euler system.} For $\gamma\in T_{f^\delta}$, let $\mathbf z_\gamma\in\rmH^1_\Iw(\QQ,S_\delta,T_\delta)\otimes_\calO L$ be Kato's zeta element \cite[Theorem~12.5(1)]{Ka}, transported to $T_\delta$ and $\QQ_\infty$ as in Section~\ref{sec:application-setup}. Let $Z_\delta$ be the $\Lambda$-submodule of $\rmH^1_\Iw(\QQ,S_\delta,T_\delta)\otimes_\calO L$ generated by all $\mathbf z_\gamma$.

For each admissible choice of the auxiliary data $(c,d,\xi)$ in \cite[Example~13.3]{Ka}, Kato's elements form an Euler system of rank one for $T_\delta$ in the sense of \cite[Chapter~II, Definition~1.1]{Ru}, with norm relations given by \cite[Proposition~8.12]{Ka}. Its classes are integral, and it is relative to the finite set $S'\supseteq S_\delta$ obtained from $S_\delta$ by adding the primes occurring in the auxiliary data. By Remark~\ref{rem:ES-literature}(1), it is an Euler system of rank one relative to $S'$ in the sense of Definition~\ref{def:ES}, and its cyclotomic class lies in $\rmH^1_\Iw(\QQ,S',T_\delta)=\rmH^1_\Iw(\QQ,S_\delta,T_\delta)$. Let $Z'_\delta\subseteq\rmH^1_\Iw(\QQ,S_\delta,T_\delta)$ be the $\Lambda$-submodule generated by these cyclotomic classes, over all admissible choices. By \cite[Theorem~12.6]{Ka}, proved in \cite[\S13.12]{Ka}, we have $Z'_\delta\subseteq Z_\delta$, and $Z_\delta/Z'_\delta$ is finite. By (a),
\[
 (Z_\delta)_D=(Z'_\delta)_D\subseteq\rmH^1_\Iw(\QQ,S_\delta,T_\delta)_D .
\]
In particular, the zeta elements become integral after localization at $(\varpi)$.

We show in \underline{Step~3} that $Z_\delta\neq0$. Since $\rmH^1_\Iw(\QQ,S_\delta,T_\delta)$ is torsion-free over $\Lambda$ \cite[Theorem~12.4(2)]{Ka}, the nonzero module $Z_\delta$ is not finite, so $Z'_\delta\neq0$, and some Euler system as above has a nonzero cyclotomic class. By Theorem~\ref{thm:ES-main}(1) for this Euler system, $\rmH^2_\Iw(\QQ,S',T_\delta)$ is torsion and $\rmH^1_\Iw(\QQ,S',T_\delta)_D$ is free of rank one over $D$. By Lemma~\ref{lem:support-Lambda}(3) and the identifications above, the same holds for $S_\delta$. Hence $(Z_\delta)_D$ is a nonzero $D$-submodule of the free $D$-module $\rmH^1_\Iw(\QQ,S_\delta,T_\delta)_D$ of rank one. It is generated by the cyclotomic classes above, and $D$ is a discrete valuation ring, so it is generated by one of them. Let $\bfc_\delta$ be such a cyclotomic class, of an Euler system $c_\delta$ relative to some $S'\supseteq S_\delta$, and put $z_\delta=\bfc_\delta\otimes1$. Then $Dz_\delta=(Z_\delta)_D$. Theorem~\ref{thm:ES-main}(2) (i.e. Theorem \ref{main:ES-main-varpi}(2)) for $c_\delta$, with $S'$ as the auxiliary set and $j=r=1$, together with the identifications above, gives
\begin{equation}\label{eq:Y-bound}
 \length_D\left(\rmH^1_\Iw(\QQ,S_\delta,T_\delta)_D/Dz_\delta\right)\geq\length_D\rmH^2_\Iw(\QQ,S_\delta,T_\delta)_D .
\end{equation}

\underline{Step 2: Poitou--Tate exact sequence.} For $m\geq0$ and a place $w$ of $\QQ_m$ above $S_{\delta,\mathrm{fin}}$, let $L_{m,w}\subseteq\rmH^1(\QQ_{m,w},T_\delta)$ be the orthogonal complement, under local Tate duality, of the local condition defining $\Sel_{\ordi}(f^\delta/\QQ_m)$ at $w$. For $w\mid p$, the map $\rmH^1(\QQ_{m,w},W_\delta^\dagger)\rightarrow\rmH^1(\QQ_{m,w},W_\delta^\dagger/W_\delta^{\dagger,+})$ is dual to the map $\rmH^1(\QQ_{m,w},T_\delta^+)\rightarrow\rmH^1(\QQ_{m,w},T_\delta)$, so $L_{m,w}$ is the image of $\rmH^1(\QQ_{m,w},T_\delta^+)$. At each finite level, Poitou--Tate duality gives an exact sequence
\begin{multline*}
 \rmH^1(G_{\QQ_m,S_\delta},T_\delta)\rightarrow\bigoplus_{w\mid S_{\delta,\mathrm{fin}}}\frac{\rmH^1(\QQ_{m,w},T_\delta)}{L_{m,w}}
 \rightarrow\Sel_{\ordi}(f^\delta/\QQ_m)^\vee\\
 \rightarrow\rmH^2(G_{\QQ_m,S_\delta},T_\delta)\rightarrow\bigoplus_{w\mid S_{\delta,\mathrm{fin}}}\rmH^2(\QQ_{m,w},T_\delta).
\end{multline*}
These sequences are compatible with corestriction, and all terms are compact. Taking the inverse limit over $m$ and tensoring with the flat $\Lambda$-algebra $D$, we obtain an exact sequence. By (b), the local terms at $v\neq p$ and the term $\rmH^2_\Iw(\QQ_p,T_\delta)_D$ vanish. By (c), the long exact sequence of the filtration of $T_\delta$ gives
\[
 \rmH^1_\Iw(\QQ_p,T_\delta)_D\Big/\im\left(\rmH^1_\Iw(\QQ_p,T_\delta^+)_D\right)\simeq\rmH^1_\Iw(\QQ_p,T_\delta^-)_D .
\]
Hence there is an exact sequence
\begin{equation}\label{eq:selmer-delta}
 \rmH^1_\Iw(\QQ,S_\delta,T_\delta)_D\xrightarrow{\loc_p}\rmH^1_\Iw(\QQ_p,T_\delta^-)_D\rightarrow X_{\ordi}(f^\delta/\QQ_\infty)_D\rightarrow\rmH^2_\Iw(\QQ,S_\delta,T_\delta)_D\rightarrow0 .
\end{equation}
Here $\loc_p\colon\rmH^1_\Iw(\QQ,S_\delta,T_\delta)\rightarrow\rmH^1_\Iw(\QQ_p,T_\delta^-)$ is localization at $p$ followed by the map induced by $T_\delta\rightarrow T_\delta^-$.

\underline{Step 3: Explicit reciprocity law.} Fix $\omega_f$ and $\gamma$ good for $T_{f^\delta}$ in the sense of \cite[17.5]{Ka}. By \cite[Proposition~17.11]{Ka}, the map of \cite[Theorem~16.4]{Ka} attached to $\omega_f$ induces, on our branch, an injective $\Lambda$-linear map
\[
 \Cole\colon\rmH^1_\Iw(\QQ_p,T_\delta)\Big/\im\left(\rmH^1_\Iw(\QQ_p,T_\delta^+)\right)\rightarrow\Lambda
\]
with finite cokernel. Its source is a submodule of $\rmH^1_\Iw(\QQ_p,T_\delta^-)$, and the two agree after localization at $(\varpi)$ by (c). So, by (a), $\Cole$ induces an isomorphism $\Cole_D\colon\rmH^1_\Iw(\QQ_p,T_\delta^-)_D\xrightarrow{\sim}D$. By Kato's explicit reciprocity law \cite[Theorem~16.6]{Ka}, see also \cite[\S17.13]{Ka}, and by the normalization of $\calL_p(f^\delta/\QQ)$ in Section~\ref{sec:application-setup}, the image of $Z_\delta$ under $\Cole\circ\loc_p$ is the principal ideal $\Lambda\calL_p(f^\delta/\QQ)$. By Rohrlich's non-vanishing theorem \cite{Ro}, $\calL_p(f^\delta/\QQ)\neq0$, so $Z_\delta\neq0$, as claimed in \underline{Step~1}. Since $Dz_\delta=(Z_\delta)_D$, it follows that
\[
 \Cole_D\left(\loc_pz_\delta\right)=u_\delta\,\calL_p(f^\delta/\QQ),\qquad u_\delta\in D^\times .
\]

Choose generators $h$ of $\rmH^1_\Iw(\QQ,S_\delta,T_\delta)_D$ and $w$ of $\rmH^1_\Iw(\QQ_p,T_\delta^-)_D$, and write $z_\delta=\alpha h$ and $\loc_p(h)=\beta w$ with $\alpha,\beta\in D$. Since $\Cole_D(w)\in D^\times$, we get $u_\delta\calL_p(f^\delta/\QQ)=\alpha\beta\Cole_D(w)$. So $\alpha\beta\neq0$ and
\begin{equation}\label{eq:val-add}
 v_{(\varpi)}\left(\calL_p(f^\delta/\QQ)\right)=v_{(\varpi)}(\alpha)+v_{(\varpi)}(\beta),
\end{equation}
where $v_{(\varpi)}(\alpha)=\length_D\left(\rmH^1_\Iw(\QQ,S_\delta,T_\delta)_D/Dz_\delta\right)$ and $v_{(\varpi)}(\beta)=\length_D\left(\coker\loc_p\right)$. As $\beta\neq0$, the map $\loc_p$ is injective, and \eqref{eq:selmer-delta} becomes a short exact sequence
\[
 0\rightarrow\coker\loc_p\rightarrow X_{\ordi}(f^\delta/\QQ_\infty)_D\rightarrow\rmH^2_\Iw(\QQ,S_\delta,T_\delta)_D\rightarrow0 .
\]
Both outer terms have finite length, since $\rmH^2_\Iw(\QQ,S_\delta,T_\delta)$ is torsion. By \eqref{eq:Y-bound} and \eqref{eq:val-add},
\begin{align*}
 \length_D\left(X_{\ordi}(f^\delta/\QQ_\infty)_D\right)&=v_{(\varpi)}(\beta)+\length_D\rmH^2_\Iw(\QQ,S_\delta,T_\delta)_D\\
 &\leq v_{(\varpi)}(\beta)+v_{(\varpi)}(\alpha)=v_{(\varpi)}\left(\calL_p(f^\delta/\QQ)\right),
\end{align*}
as desired.
\end{proof}

\subsection{The main conjecture}
\begin{theorem}[{Theorem \ref{main:kimc}: Kato's Iwasawa main conjecture}] \label{thm:kimc}
Let $f \in S_{k}(\Gamma_{0}(N))$ be a normalized newform of even weight $k \geq 2$ with trivial nebentype. Suppose that $p \geq 5$, that $p \nmid N$, that $f$ is $p$-ordinary, and that $\barV_f|_{G_{\QQ(\mu_p)}}$ is absolutely irreducible. Then the following hold.
\begin{enumerate}[label=\textup{(\arabic*)}]
    \item The module $X_{\ordi}(f/\QQ_{\infty})$ is $\Lambda$-torsion.
    \item The equality $\left(\calL_{p}(f/\QQ)\right) = \Char_\Lambda X_\ordi(f/\QQ_{\infty})$ holds as ideals of $\Lambda$.
\end{enumerate}
\end{theorem}

\begin{proof}
Since $\barV_f|_{G_{\QQ(\mu_p)}}$ is absolutely irreducible, we may choose quadratic fields $F_+$ and $F_-$ satisfying \textup{(BC1)--(BC7)} of \cite[Section~5.1.1]{Xu}. By \cite[Theorem~5.7(1)]{Xu}, the module $X_{\ordi}(f/\QQ_{\infty})$ is $\Lambda$-torsion, and the equality of ideals $(\calL_{p}(f/\QQ)) = \Char_\Lambda X_\ordi(f/\QQ_{\infty})$ holds after inverting $\varpi$. It remains to compare the two ideals at the height-one prime $(\varpi)$ of $\Lambda$.

By \cite[Proposition~5.8]{Xu}, we have the inclusion of principal ideals of $\Lambda$
\begin{equation} \label{eq:fourfold-upper}
 \left(\prod_{\delta}\calL_p(f^\delta/\QQ)\right)\supseteq\prod_\delta\Char_\Lambda X_{\ordi}(f^\delta/\QQ_{\infty}),
\end{equation}
where $\delta$ runs over $\{1,\eta_+,\eta_-,\eta_\pm\}$. These characters have conductor prime to $p$, since $p$ is inert in $F_+$ by \textup{(BC2)} and splits in $F_-$ by \textup{(BC1)}. Localizing \eqref{eq:fourfold-upper} at $(\varpi)$ and using \eqref{eq:char-at-varpi}, we get
\[
 \sum_{\delta}v_{(\varpi)}\left(\calL_p(f^\delta/\QQ)\right)\leq\sum_\delta\length_D\left(X_{\ordi}(f^\delta/\QQ_\infty)_D\right).
\]
Put $d_\delta=v_{(\varpi)}\left(\calL_p(f^\delta/\QQ)\right)-\length_D\left(X_{\ordi}(f^\delta/\QQ_\infty)_D\right)$. By Theorem~\ref{thm:imc-at-p}, $d_\delta\geq0$ for every $\delta$, and the inequality above says $\sum_\delta d_\delta\leq0$. Hence $d_\delta=0$ for every $\delta$. In particular,
\[
 v_{(\varpi)}\left(\calL_p(f/\QQ)\right) = \length_D\left(X_{\ordi}(f/\QQ_\infty)_D\right),
\]
so by \eqref{eq:char-at-varpi} the principal ideals $\left(\calL_p(f/\QQ)\right)$ and $\Char_\Lambda X_{\ordi}(f/\QQ_\infty)$ have the same valuation at $(\varpi)$. They also have the same valuation at every height-one prime $\frP\neq(\varpi)$, since they agree after inverting $\varpi$. Two principal ideals of the unique factorization domain $\Lambda$ with the same valuation at every height-one prime are equal.
\end{proof}

\begin{remark}
We emphasize that the proofs of Theorems~\ref{thm:imc-at-p} and~\ref{thm:kimc} use Theorem~\ref{thm:ES-main} (i.e. Theorem \ref{main:ES-main-varpi}), but not Theorem~\ref{thm:glue} (i.e. Theorem \ref{main:glue}), although Kato's Euler system attached to $f$ is available over $\Lambda$. Condition~(i) of Theorem~\ref{thm:glue} can be guaranteed under the more restrictive assumption that $f$ has no complex multiplication. We do not need this assumption, because the opposite divisibility \eqref{eq:fourfold-upper} over $\Lambda$ is obtained by the base change technique of \cite{Xu}, which goes back to \cite{BCS}. Its key input is Wan's Iwasawa main conjecture for Hilbert modular forms \cite{Wan}, proved via Eisenstein congruences on the unitary group $\rmU(2,2)$.
\end{remark}

\printbibliography
\end{document}